\documentclass[10pt]{article}
\usepackage[margin=1in]{geometry}
\usepackage{amsmath,amssymb,amsthm,mathtools,bm}
\usepackage{booktabs,array,multirow}
\usepackage{setspace,titletoc}
\usepackage{enumitem}
\usepackage[nopatch=footnote]{microtype}
\usepackage[hypertexnames=false]{hyperref}
\usepackage{graphicx}
\usepackage{needspace}
\usepackage{placeins}
\usepackage{tikz}
\usetikzlibrary{positioning,arrows.meta}
\usepackage{xcolor}
\usepackage[authoryear,round]{natbib}
\usepackage[T1]{fontenc}
\usepackage{lmodern}

\hypersetup{colorlinks=true,citecolor=blue,linkcolor=black,urlcolor=blue,
  pdftitle={Weak Limits and Phase Transitions in Variational Inference for Mixture Models},
  pdfauthor={Tuan Minh Pham, Dung Le, Nhat Ho}}
\setdisplayskipstretch{0.5}
\newtheorem{theorem}{Theorem}[section]
\newtheorem{proposition}[theorem]{Proposition}
\newtheorem{lemma}[theorem]{Lemma}
\newtheorem{corollary}[theorem]{Corollary}
\newtheorem{assumption}[theorem]{Assumption}

\theoremstyle{remark}

\newtheorem{remark}[theorem]{Remark}

\newcommand{\Pstar}{P_*}
\newcommand{\pstar}{p_{G_*}}
\newcommand{\Gstar}{G_*}
\newcommand{\E}{\mathbb E}
\newcommand{\Pp}{\mathbb P}
\newcommand{\R}{\mathbb R}
\newcommand{\T}{\mathcal T}
\newcommand{\Q}{\mathcal Q}
\newcommand{\Hh}{\mathcal H}
\newcommand{\W}{\mathbb W}
\newcommand{\V}{\mathcal V}
\newcommand{\cO}{\mathcal O}
\newcommand{\cP}{\mathcal P}
\newcommand{\cL}{\mathcal L}
\newcommand{\cM}{\mathcal M}
\newcommand{\cK}{\mathcal K}
\newcommand{\norm}[1]{\left\lVert #1\right\rVert}
\newcommand{\ip}[2]{\left\langle #1,#2\right\rangle_*}
\newcommand{\tr}{\operatorname{tr}}
\newcommand{\rank}{\operatorname{rank}}
\newcommand{\diag}{\operatorname{diag}}
\newcommand{\KL}{\operatorname{KL}}
\newcommand{\TV}{\operatorname{TV}}
\newcommand{\BL}{\operatorname{BL}}
\newcommand{\argmax}{\operatorname*{arg\,max}}
\newcommand{\argmin}{\operatorname*{arg\,min}}
\newcommand{\dist}{\operatorname{dist}}
\newcommand{\supp}{\operatorname{supp}}
\newcommand{\weakto}{\rightsquigarrow}

\title{\bfseries Weak Limits and Phase Transitions in Variational Inference for Mixture Models}
\author{Tuan Minh Pham \and Dung Le \and Nhat Ho}
\date{December 6, 2026}

\providecommand{\step}[1]{\par\medskip\noindent\textit{#1}\enspace}
\providecommand{\Cov}{\operatorname{Cov}}

\makeatletter\providecommand{\exttablebody}[1]{\input{#1} }\makeatother
\begin{document}
\begingroup
\centering
{\fontsize{17.28}{17.28}\selectfont\bfseries Weak Limits and Phase Transitions in Variational Inference for Mixture Models\par}
\vspace*{.2in}
{\large{
\begin{tabular}{ccccc}
Tuan Minh Pham$^{\diamond}$ & Dung Le$^{\dagger}$ & Nhat Ho$^{\dagger}$  
\end{tabular}
}}

\vspace*{.2in}

\begin{tabular}{cc}
$^{\diamond}$ Purdue University\\
$^{\dagger}$The University of Texas at Austin

\end{tabular}

\vspace*{.2in}

\today

\vspace*{.2in}

\begin{abstract}
We study mixing-measure weak limits under mean-field variational inference in overfitted finite mixtures, where emptying and merging rates alone do not determine the limiting distribution of estimation error. To identify this distribution, we connect density directions selected by the evidence lower bound (ELBO) to transportation costs through a sequential Wasserstein expansion, formulating this connection for general kernels under explicit localization and profile conditions and establishing the laws for natural exponential families under the standing assumptions, with arbitrary fixed dimension and component orders, symmetric Dirichlet weights and a common component prior. Within this class, the threshold $\phi_0=(d+1)/2$ separates three regimes: below it, the density limit is the efficient regular projection, while the transportation law depends on the true order. With one true atom, a finer root-$n$ law retains prior-dependent redundant-factor contributions, with subsequential limits at profile ties; with several truths, regular mass fluctuations retain fourth-root behavior. Above the threshold, local splitting yields Gaussian maximization over a merging cone and fourth-root Wasserstein limits, whereas at equality an order-one prior penalty produces a zero-loss atom for one truth that nonsingular regular mass fluctuations remove with several truths. To relate these sampling laws to variational uncertainty, we derive joint factor limits that distinguish plug-in estimates, posterior mean measures and variational draws and quantify credible-interval calibration. We complement these limits with objective-deficit bounds specifying the optimization accuracy needed to preserve them and with Gaussian and Poisson experiments examining the distributions, prior effects and coverage.
\end{abstract}
\endgroup

\section{Introduction}\label{sec:intro}

Finite mixture models describe population heterogeneity through latent component locations and masses. Recovering this mixing measure differs from estimating its observable density. We study the sampling distribution of the mixing-measure estimator obtained by mean-field variational inference.

Let $\Theta\subset\mathbb R^d$ be a compact parameter space and let $\{f(\cdot\mid\theta):\theta\in\Theta\}$ be a known family of densities. We observe independent data $X_1,\ldots,X_n$ from
\begin{equation}\label{eq:intromodel}
p_{G_*}(x)=\int_\Theta f(x\mid\theta)\,dG_*(\theta),
\qquad G_*=\sum_{i=1}^{k_*}\pi_i^*\delta_{\theta_i^*},
\end{equation}
where the $k_*$ true atoms are distinct with positive weights. We fit a mixture with $k>k_*$ labels and a symmetric Dirichlet weight prior $\phi_0>0$, approximating the joint posterior by a product over weights, component parameters and allocations. The resulting plug-in measure $\widehat G_n^{\rm VI}$ places each variational mean weight at its mean parameter. This is our primary estimator; Section~\ref{sec:model} also defines the posterior mean measure and the conditional law of a posterior draw.

Extra components make estimation nonregular: fitted atoms can approach a true atom or remain separated while their weights vanish, yet perturb the density at the same order. Splitting a one-dimensional location atom into equally weighted atoms at $\pm n^{-1/4}$ cancels the first-order location terms, leaving a density change of order $n^{-1/2}$. Placing mass of order $n^{-1/2}$ at a fixed nonzero displacement produces the same density order. Both paths have squared Wasserstein loss of order $n^{-1/2}$, but this rate leaves their selection and loss distribution undetermined.

For variational inference, selection is governed by the evidence lower bound (ELBO). Its leading complexity cost favors emptying or merging according to $\phi_0$ and each component's effective allocation count. Order-one differences then select a localized configuration within that regime. Identifying the weak limit therefore requires connecting the attainable density directions, their selection by the optimized ELBO, and the transportation cost of the selected direction.

\subsection{Related literature}

The density-to-mixing-measure connection is central to mixture asymptotics. Overfitting produces nonstandard likelihood limits and estimation rates \citep{Chen1995,DacunhaGassiat1997,DacunhaGassiat1999,LiuShao2003}, while strong identifiability and inverse inequalities relate density and mixing-measure errors \citep{Nguyen2013,HoNguyen2016a}. Moving beyond rates, \citet{LePhamRinaldoHo2026} characterize attainable density directions and their sequential transportation costs for maximum likelihood. We use this geometry to determine how the variational objective restricts the available directions and selects their limiting values.

Variational inference also requires distinguishing conditional uncertainty from sampling variation. Consistency and contraction are established in several settings \citep{PatiBhattacharyaYang2018,AlquierRidgway2020,YangPatiBhattacharya2020,ZhangGao2020}, and regular-model distributional results show that an efficient sampling limit can coexist with a conditional covariance mismatch \citep{WangBlei2019,WestlingMcCormick2019,HanYang2019,ZhangYang2024}. Applying this regular theory to overfitted mixtures first requires removing the redundant directions.

Whether this reduction occurs depends on the prior. For the exact posterior, \citet{RousseauMengersen2011} establish prior-dependent emptying and merging regimes. For mean-field variational inference, the two-sided ELBO bounds of \citet{WangYang2026} identify the threshold $\phi_0=(d+1)/2$. Below it, redundant weights empty at essentially an $n^{-1}$ rate, up to logarithmic factors, and surviving parameters have nearly root-$n$ rates, formalizing the component-selection behavior associated with variational mixture fitting \citep{CorduneanuBishop2001,Bishop2006,TitteringtonWang2006}. These occupancy bounds leave the order-one ELBO profile to determine the selected direction and its distribution.

Related work on stochastic complexity and variational free energy examines singular objectives \citep{WatanabeWatanabe2006,WatanabeWatanabe2007,Watanabe2009,BhattacharyaPatiPlummer2020,PlummerEtAl2025}, including the phase transition of \citet{KariyaWatanabe2020} for a Gaussian homogeneity-testing statistic. Our Gaussian analysis also yields the optimized value, but density and transportation laws require convergence of the maximizing configurations. Our target is therefore a global optimum or an approximation with specified global objective error.

\subsection{Contributions}

The results have three levels of generality. The general-kernel framework assumes localization, occupancy and profile convergence; its sparse posterior conclusions additionally require a regular variational approximation. For natural exponential families satisfying the standing assumptions, we derive localization and regime laws directly from the ELBO, without the abstract occupancy Assumption~\ref{ass:occupancy}. We verify the sparse and stated one-truth profiles in full; several-truth dense and critical selection follows from direct upper bounds and matching recovery. Gaussian specializations give closed forms.

Throughout, dimension and fitted and true orders are fixed, with symmetric Dirichlet weights and one common component prior.

\paragraph{Variational selection and transportation laws.}
We separate model geometry from variational selection. The attainable tangents and sequential transportation expansion come from the companion paper of \citet{LePhamRinaldoHo2026}, and the occupancy threshold $\kappa=(d+1)/2$ from \citet{WangYang2026}. Beyond emptying and merging rates, we determine which density direction the ELBO selects in the regular, merging and critical regimes, and prove joint weak limits for the density and the mixing measure.

The component budget constrains which local split ranks and nonlocal atoms can coexist. With several truths, label allocations and the full score correlations enter the dense criterion. Regular mass fluctuations retain fourth-root Wasserstein behavior despite sparse emptying; one truth instead permits a finer sparse root-$n$ scale. Smooth reparameterizations transfer the stated localization, occupancy and first-order sparse, dense and critical laws under transformed priors and the required geometric conditions.

\paragraph{Critical selection and finer sparse limits.}
At criticality, a prior-dependent penalty compares regular fluctuations, local splitting and nonlocal mass, retaining allocation and mass coordinates with several truths. For one truth, the transportation law has an atom at zero and a positive tail, while a positive pure local split has zero selection probability. With several truths and nonsingular regular information, mass fluctuations remove the zero-loss atom.

Below the threshold, bounded redundant counts and location factors determine the finer one-truth root-$n$ Wasserstein law. Their prior-dependent contribution requires joint subsequential selections at profile ties. For a scalar Gaussian kernel with a prior symmetric about the truth and log-concave, selected redundant means vanish, giving the full-sequence plug-in law even at tied counts. Gaussian closed forms recover the benchmark one-truth, two-component setting.

\paragraph{Variational posterior and inference.}
Joint factor approximations connect sampling variation to conditional uncertainty. They distinguish plug-in, posterior-mean and posterior-draw transportation laws and give an observed-mean Poisson approximation for redundant allocation counts. Redundant location dispersion survives in the finer transportation losses of posterior draws and posterior mean measures, despite negligible weights at the first-order density scale.

The sparse covariance order $I_c^{-1}\preceq I_{\rm obs}^{-1}$ determines directional coverage. In the two-component Gaussian model with one true atom and a centered truncated Gaussian prior, the overall observable mean remains calibrated in all three regimes. With exactly profiled factors, bounded global deficit suffices for this calibration despite singular mixing-measure behavior.

\paragraph{Optimization accuracy and factor stability.}
Objective-deficit and global-factor bounds specify the accuracy needed to preserve these laws: tight deficits preserve the stated exponential-family localization and occupancy bounds, while vanishing deficits preserve the sharper distributional conclusions. An exact factor-KL decomposition controls approximate factors. For every fixed exponential-family dimension and component order, a softmax reduction yields a deterministic grid certificate for the global deficit.

Gaussian and Poisson experiments examine these transportation and coverage predictions; the appendices give the full designs and optimization diagnostics.

\subsection{Organization of the article}

Section~\ref{sec:model} fixes the model, variational summaries and kernel assumptions. Sections~\ref{sec:likgeom}--\ref{sec:wass} then develop density selection and its transfer to transportation loss. Sections~\ref{sec:ef-verify}--\ref{sec:explicit} establish exponential-family localization and regular limits before resolving the regime-specific selection laws. Section~\ref{sec:posterior} turns to conditional posterior uncertainty, followed by experiments and discussion in Sections~\ref{sec:experiments}--\ref{sec:implications}. Proofs and full experimental designs are collected in the appendices.

\section{Notation, model, and assumptions}\label{sec:model}

We begin by fixing the model and distinguishing the variational summaries whose errors will be studied. The assumptions here concern density-to-parameter geometry; the additional conditions governing selection by the variational objective enter in Section~\ref{sec:likgeom}.

\subsection{Mixture model and notation}

Let $\Theta\subset\R^d$ be compact and convex, and keep the fitted component budget $k$ fixed as $n\to\infty$. Write
\[
\cO_k(\Theta)=\left\{G=\sum_{j=1}^m\pi_j\delta_{\theta_j}:
1\le m\le k,\ \pi_j>0,\ \sum_{j=1}^m\pi_j=1,\ \theta_j\in\Theta\right\}.
\]
Although label permutations leave a mixing measure unchanged, compactness arguments are more convenient in a representation with exactly $k$ labels, obtained by adding zero-weight labels as needed. For a density kernel $f(\cdot\mid\theta)$ relative to a fixed dominating measure on the observation space, the induced density is
\[
p_G(x)=\int_\Theta f(x\mid\theta)\,dG(\theta).
\]
The data are generated from $G_*=\sum_{i=1}^{k_*}\pi_i^*\delta_{\theta_i^*}$ with $k_*<k$, distinct atoms, and positive weights. Let $P_*$ have density $p_{G_*}$, also abbreviated $p_*$, and let $X^n=(X_1,\ldots,X_n)$ be independent observations from $P_*$. For an integrable function $g$, write $P_*g=\int g\,dP_*$, $P_ng=n^{-1}\sum_{r=1}^ng(X_r)$, and $\mathbb G_ng=\sqrt n(P_n-P_*)g$. Define $\ell_n(G)=\sum_{r=1}^n\log p_G(X_r)$. All sampling statements are under $P_*^{\otimes n}$.

A labeled $k$-component representation uses $w\in\Delta_{k-1}:=\{w\in[0,1]^k:\sum_jw_j=1\}$ and $\vartheta=(\vartheta_1,\ldots,\vartheta_k)\in\Theta^k$. Zero-weight labels are omitted from the support of the induced measure, and coincident atoms are combined. We introduce latent allocations $Z^n=(Z_1,\ldots,Z_n)$, with $Z_r\in\{1,\ldots,k\}$, so that
\[
Z_r\mid w\sim\operatorname{Categorical}(w),\qquad
X_r\mid Z_r=j,\vartheta_j\sim f(\cdot\mid\vartheta_j).
\]
The mixing measure corresponding to $(w,\vartheta)$ is $G(w,\vartheta)=\sum_{j=1}^k w_j\delta_{\vartheta_j}$.

\subsection{Prior and variational family}

For this latent-variable model, we use the symmetric Dirichlet prior with fixed parameter $\phi_0$
\[
w\sim\operatorname{Dir}_k(\phi_0,\ldots,\phi_0),\qquad \phi_0>0,
\]
and independent component priors $\vartheta_j\sim\Pi_\Theta$. Throughout the general theory, $\Pi_\Theta$ has a density $\pi_\Theta$ that is continuous and strictly positive on $\Theta$ and continuously differentiable on neighborhoods of the true support. Compactness then gives $0<\inf_{\Theta}\pi_\Theta\le \sup_{\Theta}\pi_\Theta<\infty$, a bound used in the uniform comparisons of factor means and modes, factor stability and critical nonlocal recovery. With these priors, we use the mean-field family
\[
\Q_k=\left\{q(w,\vartheta,z^n)=q_w(w)\prod_{j=1}^k q_j(\vartheta_j)\prod_{r=1}^n q_r(z_r)\right\}.
\]
For $q\in\Q_k$, the evidence lower bound is
\[
\operatorname{ELBO}_n(q)=\E_q\log p(X^n,Z^n,w,\vartheta)-\E_q\log q(Z^n,w,\vartheta).
\]
We assume that the ELBO has a measurable global maximizer $\widehat q_n$ over $\Q_k$; for the exponential-family mixtures of Section~\ref{sec:ef-verify}, Lemma~\ref{lem:efa-reduction} proves existence by reducing the optimization to responsibility vectors. This reduction optimizes the weight and component factors for fixed allocation factors, a procedure we call profiling. Unless stated otherwise, an approximate optimizer has these global factors exactly profiled and a total ELBO deficit $\varepsilon_n=o_P(1)$, measured before division by $n$. Under the comparison and profile hypotheses, Proposition~\ref{prop:general-approx} transfers the general-kernel conclusions to such fits; Proposition~\ref{prop:profiling-stability} additionally permits approximately optimized global factors in exponential-family mixtures.

\paragraph{Three mixing-measure summaries.}
Because retaining parameter means, averaging the measure itself and drawing its parameters can give different transportation laws, we distinguish the three mixing-measure summaries of a variational distribution before studying their asymptotics.

For any mean-field distribution $q$, write
\[
\bar w_j(q)=\E_qw_j,\qquad \bar\vartheta_j(q)=\E_q\vartheta_j,
\qquad
\bar G(q)=\sum_{j=1}^k\bar w_j(q)\delta_{\bar\vartheta_j(q)}.
\]
For the global optimizer we abbreviate $\bar w_{nj}=\bar w_j(\widehat q_n)$ and $\bar\vartheta_{nj}=\bar\vartheta_j(\widehat q_n)$ and define the plug-in mixing measure
\[
\widehat G_n^{\rm VI}=\bar G(\widehat q_n)=\sum_{j=1}^k\bar w_{nj}\delta_{\bar\vartheta_{nj}}.
\]
This statistic is supported on at most $k$ atoms, and its sampling error is the subject of Sections~\ref{sec:likgeom}--\ref{sec:explicit}. Averaging over each location factor instead gives the posterior mean measure:
\[
G^{\rm av}(q)=\E_qG=\sum_{j=1}^k\bar w_j(q)q_j,
\qquad \widehat G_n^{\rm av}=G^{\rm av}(\widehat q_n).
\]
Weight--location independence under the mean-field family gives this identity and makes $p_{\widehat G_n^{\rm av}}=\E_{\widehat q_n}p_G$ the variational posterior predictive density. The measure $\widehat G_n^{\rm av}$ may have continuous support, whereas retaining the conditional randomness of both weights and locations gives a law of random mixing measures,
\[
\widehat{\mathsf Q}_n^G=\widehat q_n\circ G(w,\vartheta)^{-1},
\]
a data-dependent probability law on mixing measures. As the comparison in Section~\ref{sec:posterior} will show, even agreement of the first-order densities of the two point summaries does not imply agreement of their finer transportation errors.

For the local allocation factors, let
\[
r_{rj}:=\widehat q_n(Z_r=j),\qquad N_{nj}:=\sum_{r=1}^n r_{rj}
\]
be the effective variational count of component $j$. With the allocation factors fixed, the coordinate-optimal weight factor is Dirichlet with parameters $\phi_0+N_{n1},\ldots,\phi_0+N_{nk}$. For a global maximizer or an approximation with this factor exactly profiled,
\[
\bar w_{nj}=\frac{\phi_0+N_{nj}}{k\phi_0+n}.
\]
We will use this identity to translate effective counts into the component weights that determine the local density tangent.

\subsection{Kernel assumptions and local distances}

We impose the following conditions on the kernel family and the true mixing measure so that second-order density perturbations determine the local mixing-measure geometry.

\begin{assumption}[Compact parameter space and interior truth]\label{ass:geom}
The set $\Theta$ is compact and convex, with pairwise distinct true support points in $\operatorname{int}(\Theta)$ and $\pi_{\min}:=\min_i\pi_i^*>0$.
\end{assumption}

The interior condition allows local splits on both sides of each true atom, whereas at a boundary point the attainable second moments would depend on the geometry of $\Theta$.

\begin{assumption}[Relative smoothness and an integrable envelope]\label{ass:smooth}
For almost every $x$, $\theta\mapsto f(x\mid\theta)$ is three times continuously differentiable on a neighborhood of $\Theta$, and $f(x\mid\theta)>0$ for every $\theta\in\Theta$. There exist $\varpi>0$ and $F\in L^{2+\varpi}(P_*)$ such that, for $r=0,1,2,3$,
\[
\sup_{\theta\in\Theta}\frac{\norm{\nabla_\theta^r f(x\mid\theta)}}{p_{G_*}(x)}\le F(x).
\]
\end{assumption}

Whereas derivatives through second order determine the local density expansion, the third derivative controls its remainder; the common relative envelope makes both controls uniform in $L^2(P_*)$ without requiring density ratios to be bounded as functions of the observations.

\begin{assumption}[Ordinary identifiability and uniform likelihood convergence]\label{ass:id}
The finite-mixture model is identifiable on $\cO_k(\Theta)$, its population log likelihood is uniquely maximized at $G_*$, and its log-likelihood class is $P_*$-Glivenko--Cantelli with an integrable envelope.
\end{assumption}

Uniform convergence of the empirical average log likelihood, together with identifiability, separates $G_*$ from every closed set of alternatives a positive distance away. This is the consistency step in localization; obtaining the local rate additionally requires the strong identifiability condition below.

\begin{assumption}[Second-order strong identifiability]\label{ass:strongid}
For pairwise distinct $\xi_1,\ldots,\xi_m\in\Theta$, $m\le2k$, the identity
\[
\sum_{\ell=1}^m\left\{a_\ell f_{\xi_\ell}+b_\ell^\top\nabla f_{\xi_\ell}+\frac12\tr(C_\ell\nabla^2f_{\xi_\ell})\right\}=0
\]
almost everywhere, with symmetric $C_\ell$, implies $a_\ell=0$, $b_\ell=0$, and $C_\ell=0$ for every $\ell$.
\end{assumption}

By ruling out cancellations among kernels, gradients and Hessians at distinct locations, this condition identifies the coefficients of local perturbations. The bound $2k$ accommodates comparisons of two fitted representations, and the condition holds for Gaussian location kernels with known covariance as well as the exponential-family kernels of Section~\ref{sec:ef-verify}.

Unsubscripted vector norms are Euclidean; matrix and derivative-tensor norms are Frobenius norms. Write $\mathbb S_+^d$ for the symmetric positive-semidefinite $d\times d$ matrices, $\mathbb S^{d-1}$ for the Euclidean unit sphere, and $I_m$ for the $m\times m$ identity matrix. The notation $A\preceq B$ means $B-A\in\mathbb S_+^d$. For a real number $z$, put $z_+=\max(z,0)$ and $z_-=\max(-z,0)$; also, $\R_+=[0,\infty)$.

Define $\norm{g}_*^2=P_*g^2$, $\ip{g}{h}=P_*(gh)$, and $L_0^2(P_*)=\{g\in L^2(P_*):P_*g=0\}$. Distance to a set is the infimum of distances in the stated ambient norm; in particular, tangent-set distances use $\norm{\cdot}_*$. The relative-density distance from the truth is
\[
\rho(G)=\norm{\frac{p_G-p_{G_*}}{p_{G_*}}}_*.
\]
For two mixing measures $G,H$, we also write
\[
\rho_*(G,H)=\norm{\frac{p_G-p_H}{p_{G_*}}}_*,
\]
so that $\rho(G)=\rho_*(G,G_*)$. Its square is the Pearson chi-square divergence between the fitted and true observation laws, making $\rho$ the local norm for the likelihood expansion. To measure error in the latent mixing measure itself, we use Wasserstein distance.

We write $f_\theta=f(\cdot\mid\theta)$ and use $\nabla f_\theta$ and $\nabla^2f_\theta$ for derivatives with respect to the component parameter. Although tangent-space limits use the norm of $L^2(P_*)$, error between probability measures $G$ and $H$ on $\Theta$ is measured by the quadratic Wasserstein distance,
\[
W_2^2(G,H)=\inf_{\Gamma\in\Pi(G,H)}\int_{\Theta\times\Theta}\|\theta-\eta\|^2\,d\Gamma(\theta,\eta),
\]
where $\Pi(G,H)$ is the set of couplings with marginals $G$ and $H$. For probability measures $P,Q$, define
\[
\KL(P\|Q)=\int\log\!\left(\frac{dP}{dQ}\right)dP
\]
when $P\ll Q$, and $+\infty$ otherwise. We use $d_{\TV}(P,Q)=\sup_A|P(A)-Q(A)|$. On a metric space $(E,d)$, bounded-Lipschitz distance means
\[
d_{\BL}(P,Q)=\sup_{\substack{\|f\|_\infty\le1\\|f(x)-f(y)|\le d(x,y)}}|Pf-Qf|.
\]
Product spaces use the sum of their component metrics. Write $\cP(E)$ for the probability measures on $E$, equipped with the weak topology, and $\cL(Y)$ for the law of $Y$. A pushforward $P\circ F^{-1}$ is the law of $F(Y)$ when $Y\sim P$. The symbol $\weakto$ denotes weak convergence, including convergence in distribution of random elements of $\cP(E)$. Unqualified convergence in probability is under repeated sampling. For a random element in a normed space, $o_P(1)$ and $O_P(1)$ refer to convergence to zero and tightness of its norm. For a data-dependent conditional variational law $q_n$, write $R_n=o_{q_n}(1)$ if $q_n(\|R_n\|>\epsilon\mid X^n)\to_P0$ for every $\epsilon>0$; $q$ abbreviates the relevant conditional law. The norm is that of the stated ambient space. Constants denoted by $C$ may change between displays; their dependence is stated when uniformity matters. The symbols $a_n\lesssim b_n$ and $a_n\asymp b_n$ denote, respectively, an upper bound and two-sided bounds up to positive constants independent of $n$. For deterministic sequences of mixing measures, $G_m\Rightarrow G$ denotes weak convergence on the compact parameter space $\Theta$.

\section{Density geometry and variational weak limits}\label{sec:likgeom}

The assumptions of Section~\ref{sec:model} allow us to characterize the density directions attainable with a fixed component budget. Which of these directions a variational estimator selects depends on two further comparisons: occupancy costs at order $\log n$ and the residual ELBO profile at order one. Once this selection is understood, Section~\ref{sec:wass} will translate it into transportation loss.

\subsection{Attainable density directions and localization}

We first describe the kernel geometry independently of the variational objective, and then localize estimators to the scale on which those directions appear.

A function $h\in L^2(P_*)$ is an attainable density direction if, for some $t_m\downarrow0$ and $G_m\in\cO_k(\Theta)$,
\[
\frac{p_{G_m}-p_{G_*}}{t_m p_{G_*}}\longrightarrow h
\quad\text{in }L^2(P_*).
\]
Although $t_m$ is arbitrary in this definition, the estimator will use $t_m=n^{-1/2}$. To describe the possible directions at that scale, write $\gamma=(\alpha,\beta,C,\nu)$: near $\theta_i^*$, the coordinates $\alpha_i\in\R$, $\beta_i\in\R^d$ and $C_i\in\mathbb S_+^d$ record, respectively, the mass change, weighted first displacement and scaled second moment. The remaining coordinate represents vanishing mass away from the true support:
\[
\nu=\sum_{\ell=1}^q c_\ell\delta_{\eta_\ell},\qquad
c_\ell>0,\quad \eta_\ell\in\Theta\setminus\{\theta_1^*,\ldots,\theta_{k_*}^*\}.
\]
The integer $q$ counts the distinct locations $\eta_\ell$, with $q=0$ meaning $\nu=0$; outside this tangent representation, $q$ denotes a variational law. A configuration is admissible when
\begin{equation}\label{eq:massbudget}
\sum_{i=1}^{k_*}\alpha_i+\nu(\Theta)=0
\end{equation}
and
\begin{equation}\label{eq:compbudget}
q+\sum_{i=1}^{k_*}\rank(C_i)\le k-k_*.
\end{equation}
The corresponding relative-density tangent is
\begin{equation}\label{eq:tangent}
\begin{split}
h_\gamma(x)=\frac{1}{p_{G_*}(x)}\Bigg[
&\sum_{i=1}^{k_*}\left\{\alpha_i f_{\theta_i^*}(x)
+\beta_i^\top\nabla f_{\theta_i^*}(x)
+\frac12\tr\!\left(C_i\nabla^2f_{\theta_i^*}(x)\right)\right\}\\
&+\int_\Theta f(x\mid\theta)\,d\nu(\theta)\Bigg].
\end{split}
\end{equation}
Let $\T_k$ be the collection of $0$ and all $h_\gamma$ satisfying Equations~\eqref{eq:massbudget}--\eqref{eq:compbudget}. To see that every such tangent belongs to $L_0^2(P_*)$, note that the envelope in Assumption~\ref{ass:smooth} permits differentiation under the integral of $f_\theta$, so the integrated gradient and Hessian vanish; the remaining integral is zero by Equation~\eqref{eq:massbudget}.

The next proposition shows that the mass and component constraints give all attainable first-order density limits.

\begin{proposition}[Exact attainable tangent set]\label{prop:tangent}
Under Assumptions~\ref{ass:geom}--\ref{ass:strongid}, $h\in\T_k$ if and only if there exist $t_m\downarrow0$ and $G_m\in\cO_k(\Theta)$ such that
\[
\norm{\frac{p_{G_m}-p_{G_*}}{t_m p_{G_*}}-h}_*\longrightarrow0.
\]
The canonical representation $h=h_\gamma$ is unique up to permutation of the atoms of $\nu$. Every closed and norm-bounded section of $\T_k$ is compact in $L^2(P_*)$.
\end{proposition}

A local cluster containing $r+1$ atoms can realize a centered second moment of rank at most $r$. Conversely, a centered simplex with $r+1$ vertices realizes every positive-semidefinite matrix of rank $r$ after a linear transformation. Since each positive nonlocal atom uses one further label, the component constraint records a genuine restriction on attainable directions; replacing it by separate unrestricted covariance cones would enlarge the fitted model.

\begin{figure}[t]
\centering
\includegraphics[width=\linewidth]{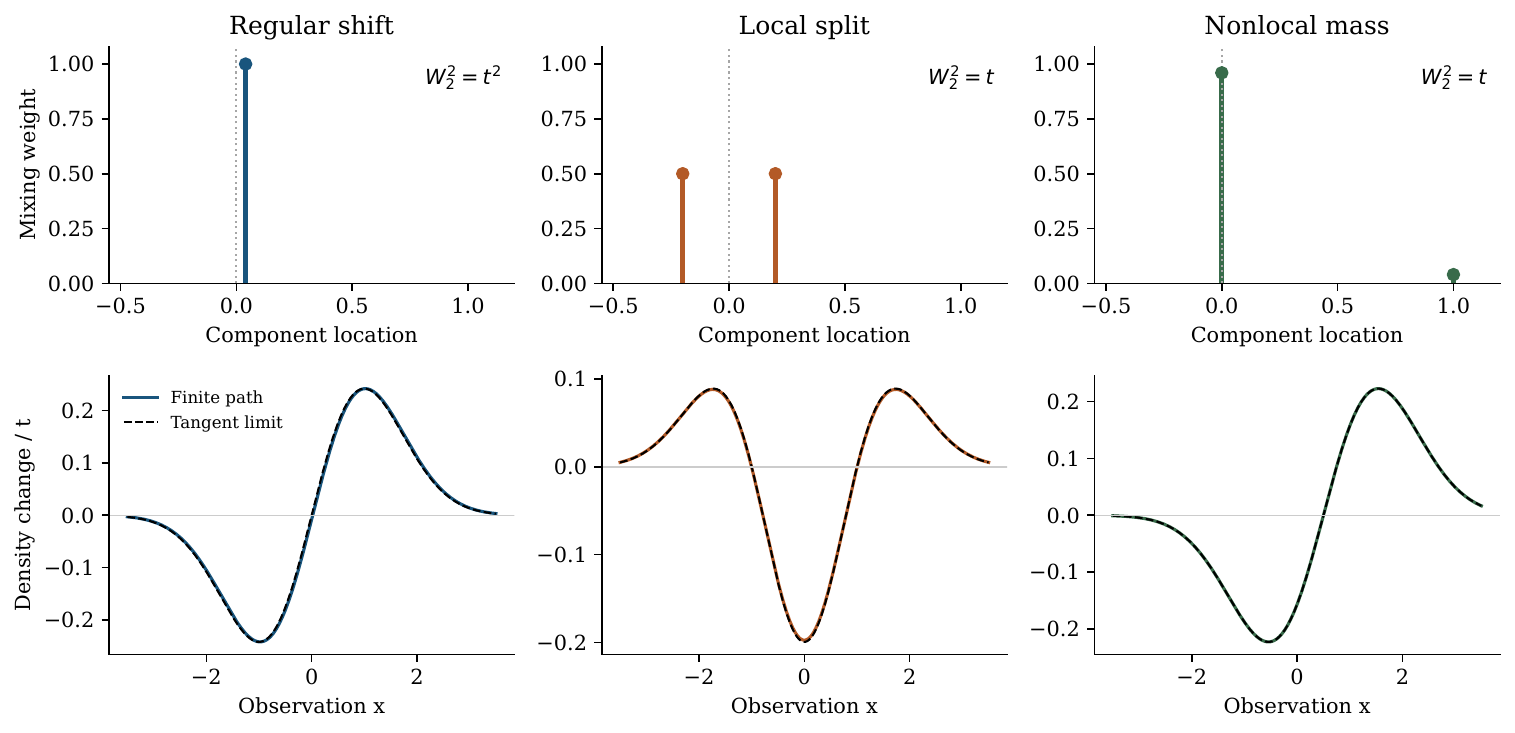}
\caption{Gaussian recovery paths from $G_*=\delta_0$, with $f_a$ the $N(a,1)$ density. Left to right, the upper panels show $G_t=\delta_t$, $G_t=\frac12\delta_{-\sqrt t}+\frac12\delta_{\sqrt t}$ and $G_t=(1-t)\delta_0+t\delta_1$ at $t=0.04$; the dotted line marks the true location. Below, solid curves show $(p_{G_t}-f_0)/t$ and dashed curves its limits $xf_0$, $(x^2-1)f_0/2$ and $f_1-f_0$, respectively. Dividing these limits by $f_0$ gives the relative-density tangents used in the text. The squared transportation losses are exactly $t^2$, $t$ and $t$: taking $t=n^{-1/2}$ gives the same root-$n$ density scale but Wasserstein scales $n^{-1/2}$ for the shift and $n^{-1/4}$ for the split and nonlocal mass.}
\label{fig:tangent-paths}
\end{figure}

For two scalar Gaussian labels around one true atom, the attainable directions consist of regular shifts together with either a local split or nonlocal vanishing mass, as illustrated in Figure~\ref{fig:tangent-paths}. The single redundant label cannot support both singular mechanisms with positive amplitude, because their combined rank/label cost would exceed one.

Figure~\ref{fig:tangent-paths} shows why a density rate alone does not identify the behavior of the fitted components: a regular shift, a local split and vanishing nonlocal mass can all perturb the density at the root-$n$ scale. The occupancy comparison and order-one ELBO profile developed below determine which of these attainable directions the variational estimator selects; their different transportation costs explain why selection matters for mixing-measure error.

To use this geometric description for an estimator, we must first bring the estimator into a local neighborhood of the truth; the next proposition shows that an $O_P(1)$ likelihood comparison suffices.

\begin{proposition}[Localization from a bounded likelihood deficit]\label{prop:nearlik}
Under Assumptions~\ref{ass:geom}--\ref{ass:strongid}, let $\widetilde G_n\in\cO_k(\Theta)$ be any random mixing measure satisfying
\begin{equation}\label{eq:nearlik}
\ell_n(\widetilde G_n)\ge \ell_n(G_*)-O_P(1).
\end{equation}
Then
\[
\rho(\widetilde G_n)=O_P(n^{-1/2}).
\]
\end{proposition}

The bounded likelihood comparison yields root-$n$ density localization, providing the link from a global ELBO bound to local geometry.

For the estimator, the coordinates $\alpha$ and $\beta$ arise from root-$n$ mass changes and weighted first displacements. The singular coordinates arise differently: an order-one-weight split at separation $n^{-1/4}$ produces $C$, whereas mass of order $n^{-1/2}$ at a fixed distance from the support produces $\nu$. These different component scales give density directions of the same order, whose availability to the variational estimator is decided by the occupancy comparison below.

\subsection{Variational occupancy and tangent domains}\label{sec:phase}

The effective number of observations assigned to a redundant component determines its leading variational cost. Although a componentwise expansion suggests the threshold, identifying the global optimizer requires a comparison uniform over configurations. We formulate that comparison as an assumption for general kernels and obtain the required bounds directly from the finite-sample ELBO for exponential-family mixtures in Section~\ref{sec:ef-verify}.

\paragraph{Effective counts and labels.}

For a mean-field configuration $q$ whose weight factor is coordinate-optimal, write
\[
N_j(q)=\sum_{r=1}^nq_r(Z_r=j),\qquad
\bar w_j(q)=\frac{\phi_0+N_j(q)}{n+k\phi_0},
\]
and define
\[
a_{nj}(q)=\frac{\log\{1+N_j(q)\}}{\log n}\in[0,1+o(1)].
\]
Let
\[
\kappa=\frac{d+1}{2}.
\]
The value $\kappa$ combines the $d/2$ component-parameter Laplace cost with the $1/2$ weight cost of an occupied redundant component.

Suppose $\bar G(q)$ lies in a fixed root-$n$ density neighborhood of $G_*$. The inverse comparison of Lemma~A.2 in the appendix then gives $\bar G(q)\Rightarrow G_*$ as $n\to\infty$, uniformly over such $q$. Assign each label to its nearest true atom whenever its mean lies in a fixed small neighborhood of the true support; labels outside these neighborhoods are called nonlocal. Because the total mass in the $i$th local cluster converges to $\pi_i^*$ and $k$ is fixed, each cluster contains at least one label of order-one weight. Choose one label of maximal weight in each cluster as an anchor, breaking ties by a fixed measurable rule. Let $\mathcal A_n(q)$ be the set of these $k_*$ anchors and $\mathcal R_n(q)$ its complement among the $k$ labels, whose members we call redundant. At the selected variational law we abbreviate these sets by $\mathcal A_n$ and $\mathcal R_n$. The choice among tied anchors does not affect the occupancy comparison.

\paragraph{Limiting domains.}

To distinguish which perturbations remain after the occupancy comparison, define the regular tangent space
\begin{equation}\label{eq:Treg}
\T_{\rm reg}=\{h_{\alpha,\beta,0,0}:\textstyle\sum_i\alpha_i=0\}.
\end{equation}
This finite-dimensional linear subspace of $L^2(P_*)$ retains mass changes and first displacements; allowing local second moments as well gives the merging tangent set
\begin{equation}\label{eq:Tmerge}
\T_{\rm merge}=\left\{h_{\alpha,\beta,C,0}:\sum_i\alpha_i=0,\ C_i\succeq0,\ \sum_i\rank(C_i)\le k-k_*\right\}.
\end{equation}
At criticality the domain is the full $\T_k$; the following assumption compares the localized variational objective uniformly across the configurations needed to identify these domains.

A recovery configuration is a sequence of variational laws whose scaled plug-in density approaches a specified direction while its objective attains the proposed asymptotic bound. Such sequences supply the lower comparison needed for a global-maximizer theorem: an upper bound can exclude directions, but only recovery shows that the retained ones are attainable at the stated cost.

\begin{assumption}[Uniform comparison across occupancy scales]\label{ass:occupancy}
For each fixed $M<\infty$, there is a localized comparison class $\mathcal C_{n,M}\subset\Q_k$ satisfying the following properties.
\begin{enumerate}[label=(\alph*)]
\item \textup{Uniform comparison.} With probability tending to one, $\mathcal C_{n,M}$ contains the global maximizer whenever $\sqrt n\,\rho(\widehat G_n^{\rm VI})\le M$, and it contains the recovery configurations described below. The event $\{\widehat q_n\in\mathcal C_{n,M}\}$ is measurable. After the anchored relabeling, uniformly for $q\in\mathcal C_{n,M}$,
\begin{equation}\label{eq:uniformoccupancy}
\operatorname{ELBO}_n(q)
=C_{n,M}+B_{n,M}(q)
-(\kappa-\phi_0)\log n\sum_{j\in\mathcal R_n(q)}a_{nj}(q),
\end{equation}
where $C_{n,M}$ is independent of the redundant occupancy exponents and
\[
\sup_{q,q'\in\mathcal C_{n,M}}|B_{n,M}(q)-B_{n,M}(q')|=o_P(\log n).
\]

\item \textup{Recovery sequences.} Every $h\in\T_{\rm reg}$ with $\norm h_*<M$ has a localized recovery sequence in $\mathcal C_{n,M}$ with all redundant exponents tending to $0$; every $h\in\T_{\rm merge}$ with $\norm h_*<M$ has one with all redundant exponents tending to $1$ (unused redundant labels may coincide with an anchor and hence add no tangent displacement); and, when $\phi_0=\kappa$, every $h\in\T_k$ with $\norm h_*<M$ has a recovery sequence in $\mathcal C_{n,M}$ in which each nonlocal atom of its canonical representation is carried by a redundant label with $N\asymp\sqrt n$, that is, exponent $\frac12$, and each local splitting is carried by redundant labels with $N\asymp n^a$, $a\in(\frac12,1]$, and displacement of order $n^{-(a-1/2)/2}$.\end{enumerate}
\end{assumption}

Theorem~\ref{thm:ef-main} proves the exponential-family occupancy conclusions directly from the uniform envelope and recovery competitors.

\begin{table}[t]
\centering
\caption{Occupancy limits and accessible tangent directions under the general variational assumptions. Here $\kappa=(d+1)/2$ and $a=\log(1+N)/\log n$ for a redundant effective count $N$. The last row gives the likelihood tangent domain for comparison.}
\label{tab:phase}
\begin{tabular}{>{\raggedright\arraybackslash}p{0.18\textwidth}>{\raggedright\arraybackslash}p{0.18\textwidth}>{\raggedright\arraybackslash}p{0.22\textwidth}>{\raggedright\arraybackslash}p{0.27\textwidth}}
\toprule
Regime & Redundant occupancy & Density tangent & First-order $\sqrt n W_2^2$ mechanisms\\
\midrule
$\phi_0<\kappa$ & $a\to0$ & $(\alpha,\beta,0,0)$ & mass transport only\\
$\phi_0>\kappa$ & $a\to1$ & $(\alpha,\beta,C,0)$ & local splitting + mass transport\\
$\phi_0=\kappa$ & $a\in[0,1]$ & $(\alpha,\beta,C,\nu)$ & local splitting + mass transport + nonlocal vanishing mass\\
Likelihood & unrestricted & $(\alpha,\beta,C,\nu)$ & all mechanisms\\
\bottomrule
\end{tabular}
\end{table}

\begin{theorem}[Occupancy regimes and their attainable directions]\label{thm:phase}
Suppose Assumptions~\ref{ass:geom}--\ref{ass:strongid} and Assumption~\ref{ass:occupancy} hold. Suppose also that the measurable global maximizer $\widehat q_n$ of Section~\ref{sec:model}, assumed to exist, is root-$n$ localized in relative density, namely
\begin{equation}\label{eq:rootndensity}
\rho(\widehat G_n^{\rm VI})=O_P(n^{-1/2}).
\end{equation}
Let
\[
\widehat h_n^{\rm VI}=\sqrt n\frac{p_{\widehat G_n^{\rm VI}}-p_{G_*}}{p_{G_*}}.
\]
Then:
\begin{enumerate}[label=(\roman*)]
\item If $\phi_0<\kappa$, after anchored relabeling exactly $k_*$ labels have order-one weights and every redundant exponent satisfies $a_{nj}\to0$ in probability. Consequently
\[
\dist(\widehat h_n^{\rm VI},\T_{\rm reg})\xrightarrow{P}0.
\]
\item If $\phi_0>\kappa$, every redundant exponent satisfies $a_{nj}\to1$ in probability. Root-$n$ density localization forces all such labels to merge into the true support, and
\[
\dist(\widehat h_n^{\rm VI},\T_{\rm merge})\xrightarrow{P}0.
\]
\item If $\phi_0=\kappa$, the logarithmic occupancy term is neutral, and
\[
\dist(\widehat h_n^{\rm VI},\T_k)\xrightarrow{P}0.
\]
\end{enumerate}
\end{theorem}

\phantomsection\label{rem:attainability}
Attainability uses the recovery clause of Assumption~\ref{ass:occupancy}(b): it supplies every bounded merging tangent above the threshold and every bounded attainable tangent at equality at the same leading logarithmic complexity. Nonlocal root-$n$ mass uses exponent $1/2$, while local splitting uses an exponent greater than $1/2$.

The sign of $\kappa-\phi_0$ determines which occupancy scale is favored, while the component budget determines the resulting tangent domain. 

Theorem~\ref{thm:phase} determines the accessible tangent domains under Assumption~\ref{ass:occupancy}, with a sparse conclusion consistent with the stronger emptying bounds of \citet{WangYang2026}. Its dense conclusion requires a distinction between exponents and weights: $a_{nj}\to1$ still permits weights that vanish more slowly than every fixed power of $n$. For exponential-family mixtures, the direct comparison in Theorem~\ref{thm:ef-main}(d) strengthens this to counts of order $n$ for every label.

\subsection{Weak limits from the profiled variational objective}\label{sec:weak}

Having determined the domain through occupancy, we now retain the order-one ELBO terms that select a direction within it. This requires profiling over all variational representations of each density direction, since counts alone do not determine allocation entropy or classification loss. The resulting penalty can have downward jumps, as it does at the regular direction of the critical Gaussian model when the gap $\Delta$ of Section~\ref{sec:ef-critical} is positive.

Theorem~\ref{thm:vilimit} is a general profile-to-estimator transfer theorem. Sections~\ref{sec:ef-verify}--\ref{sec:explicit} establish the exponential-family laws through verified profiles or direct optimizer comparisons, without requiring Assumption~\ref{ass:occupancy}.

Let $\W$ be the isonormal Gaussian process on the closed span of $\T_k$ in $L_0^2(P_*)$,
\[
\E\{\W(h)\W(g)\}=\ip{h}{g}.
\]
The mean-zero property makes this covariance equal to the empirical-process covariance $P_*(hg)-P_*h\,P_*g$.
For $r\in\{<,>,=\}$, let $\T_r$ denote $\T_{\rm reg}$, $\T_{\rm merge}$, and $\T_k$, respectively. Call a deterministic sequence $\epsilon_n\downarrow0$ admissible if $\epsilon_n\log n\to\infty$; bounded counts have exponents $O(1/\log n)$ and counts of order $n$ have exponents $1-O(1/\log n)$, so for an admissible sequence both lie in the sparse and dense occupancy windows, respectively. For fixed $M$, restrict throughout to configurations with coordinate-optimal weight factors. Let $\Q_{n,<}(M)$ consist of root-$n$ localized configurations with every redundant exponent at most $\epsilon_n$, let $\Q_{n,>}(M)$ consist of root-$n$ localized configurations with every redundant exponent at least $1-\epsilon_n$, and let $\Q_{n,=}(M)$ contain all root-$n$ localized configurations. In every case $\sqrt n\rho\{\bar G(q)\}\le M$. Put
\[
\Hh_{n,r}(M)=\left\{h_n(q):=\sqrt n\frac{p_{\bar G(q)}-p_{G_*}}{p_{G_*}}:q\in\Q_{n,r}(M)\right\}.
\]
For $h\in\Hh_{n,r}(M)$ define the profiled objective
\begin{equation}\label{eq:defPELBO}
\operatorname{PELBO}_{n,r,M}(h)
=\sup\{\operatorname{ELBO}_n(q):q\in\Q_{n,r}(M),\ h_n(q)=h\}.
\end{equation}
With the convention that the supremum is $-\infty$ when no variational law realizes $h$, Equation~\eqref{eq:defPELBO} jointly optimizes over the representations and component counts of each density direction.

The next assumption separates approximation of the finite-sample objective from convergence of its penalty. The centered objective must first be uniformly approximated by the local likelihood criterion minus a residual penalty; a sequential lower bound and matching recovery sequences then describe the penalty's limit. The sequential formulation allows feasible configurations to approach a limiting direction even when that direction is not exactly feasible at finite $n$; it also retains downward jumps in the penalty that can change the selected branch.

\begin{assumption}[Joint local profile convergence]\label{ass:profile}
For each integer $M\ge1$, let $K_M$ be a deterministic compact metric closure of the localized secant quotient, with its continuous density map into $L^2(P_*)$. Use nested sections and a separable continuous version of the empirical process on each quotient. There are scalar centerings $c_{n,r}$ independent of $M$. On the feasible section put $\widetilde F_{n,r,M}=-\operatorname{PELBO}_{n,r,M}+c_{n,r}$ and extend it by $+\infty$ to $K_M$. Let $F_{n,r,M}$ be its lower-semicontinuous envelope. Equip $K_M$ with a bounded compatible metric and $[-\infty,\infty]$ with the metric induced by $t\mapsto\arctan(t)/\pi$. Closed epigraphs include the slice $K_M\times\{+\infty\}$ and carry the Hausdorff metric on this compact product.

For every admissible occupancy window, the maps $\omega\mapsto\operatorname{epi}F_{n,r,M}$ are Borel measurable random closed sets, and jointly with the empirical process and $Z_{\tau,n}\in\R^a$ they converge in distribution to the epigraph of
\begin{equation}\label{eq:elboexp}
 F_r(h)=-\W(h)+\tfrac12\norm h_*^2+\mathfrak P_r(h)
 +\tfrac12(\mathsf Lh-Z_\tau)^\top\Xi_c^{-1}(\mathsf Lh-Z_\tau)
\end{equation}
extended by $+\infty$ off $\T_r\cap\{\norm h_*\le M\}$. Here $\mathfrak P_r:\T_r\to[0,\infty]$ is deterministic lower semicontinuous with $\mathfrak P_r(0)<\infty$, $\mathsf L$ is continuous linear and $\Xi_c\succ0$. The convergence has the sequential epigraph meaning: on a joint representation, a lower bound holds for every convergent sequence and recovery holds for every limiting point, on one event common to all points and sequences. The global criterion and centering are the same at all radii, and the global minimizer $H_r^\dagger$ exists, is measurable and is almost surely unique. The selected estimators and the limiting minimizer satisfy
\[
 \lim_{M\to\infty}\limsup_n\Pp\{\norm{\widehat h_n^{\rm VI}}_*>M\}=0,
 \qquad \lim_{M\to\infty}\Pp\{\norm{H_r^\dagger}_*>M\}=0.
\]
The count term is absent when $a=0$, as in the one-atom profiles, where $\mathsf L=0$ and $Z_\tau$ is void.
\end{assumption}
Because epigraph closure preserves the infimum and every exact or approximate minimizing point, we may use the closed profile for selection. Proposition~\ref{prop:random-penalty} establishes uniqueness for the count-cancellation structure, after which Theorem~\ref{thm:vilimit} connects the joint profile to the global estimator.

For a finite-dimensional subspace $E$ of the indexing space of $\W$ and any orthonormal basis $e_1,\ldots,e_{\dim E}$, define
\[
 \Pi_E\W=\sum_{j=1}^{\dim E}\W(e_j)e_j.
\]
The coordinates $\W(e_j)$ are independent standard normals. This definition is basis-independent; $\W$ is an isonormal process, not an ambient $L^2(P_*)$-valued Gaussian vector.

\begin{proposition}[Count-penalty cancellation]\label{prop:random-penalty}
Let $E=\T_{\rm reg}$ and $X=\Pi_E\W$. Suppose the domain is invariant under translations by $E$, the deterministic penalty is constant on these translations, $\mathsf L=\mathsf L\Pi_E$, and $Z_\tau=\mathsf L X$. The maximizer in Assumption~\ref{ass:profile} equals the maximizer obtained by dropping the count penalty and is therefore almost surely unique under the deterministic Gaussian argmax lemma. In the sparse exponential-family profile, $\mathfrak P_<\equiv0$ and this maximizer is $X$.
\end{proposition}
Under these cancellation conditions, optimizing the regular coordinate makes the count penalty zero. Count matching therefore leaves the selection over singular coordinates unchanged, despite its presence in the full profile.
For a general correlated penalty, uniqueness remains an explicit hypothesis, as the counterexample in Appendix~\ref{app:correlated-penalty} shows.

A full-profile comparison in~\eqref{eq:defPELBO} is stronger than a count comparison, since configurations at the same count scale can have order-$n$ classification losses. The direct exponential-family arguments avoid requiring full-profile recovery at every deterministic regular coordinate by matching the upper bound with recovery at the selected coordinate.

With $F_r$ as in~\eqref{eq:elboexp}, define
\begin{equation}\label{eq:Hphi}
H_r^\dagger=\argmin_{h\in\T_r}F_r(h),
\end{equation}
The normalized-secant bounds give continuous Gaussian paths on compact tangent sections. Uniqueness is assumed for a general correlated penalty; Proposition~\ref{prop:random-penalty} establishes it for the sparse count structure and the one-atom merging structure.

\begin{theorem}[Weak limit of the variational density estimator]\label{thm:vilimit}
Suppose Assumptions~\ref{ass:geom}--\ref{ass:strongid} hold, the measurable global maximizer of Section~\ref{sec:model} exists and satisfies the root-$n$ localization condition in Equation~\eqref{eq:rootndensity}, the occupancy and tangent-domain conclusions of Theorem~\ref{thm:phase} hold in regime $r$, and Assumption~\ref{ass:profile} holds. Then
\[
\widehat h_n^{\rm VI}=\sqrt n\frac{p_{\widehat G_n^{\rm VI}}-p_{G_*}}{p_{G_*}}
\weakto H_r^\dagger
\qquad\text{in }L^2(P_*).
\]
\end{theorem}

The limiting direction combines the occupancy-dependent tangent domain with the order-one profiled ELBO criterion. The next two corollaries describe this selection on regular and singular domains; Proposition~\ref{prop:general-approx} then gives the objective accuracy sufficient for approximate optimizers.

The limiting criterion simplifies in the sparse regime when its profile is flat: selection then reduces to an ordinary Gaussian projection onto the regular tangent space.

\begin{corollary}[Gaussian limit under a flat regular profile]\label{cor:gauss}
Suppose $\phi_0<\kappa$ and the hypotheses of Theorem~\ref{thm:vilimit} hold with $\mathfrak P_<\equiv0$, and suppose either the count map is absent or $\mathsf L=\mathsf L\Pi_{\T_{\rm reg}}$ and $Z_\tau=\mathsf L\Pi_{\T_{\rm reg}}\W$. Then
\[
H_<^\dagger=\Pi_{\T_{\rm reg}}\W,
\]
where the projection is defined above and $\dim\T_{\rm reg}=r_0=k_*(d+1)-1$.
\end{corollary}

In the dense and critical regimes, singular directions remain available, so the corresponding maximization generally retains a nonlinear domain and a nonconstant profile.

\begin{corollary}[Dense and critical density limits]\label{cor:densecrit}
Under Theorem~\ref{thm:vilimit}, $H_>^\dagger$ minimizes $F_>$ over $\T_{\rm merge}$ when $\phi_0>\kappa$, and $H_=^\dagger$ minimizes $F_=$ over $\T_k$ when $\phi_0=\kappa$, with the count term retained unless Proposition~\ref{prop:random-penalty} applies. These laws are generally non-Gaussian because their domains need not be linear spaces and the profile may select among singular mechanisms.
\end{corollary}

The exact-optimum laws also apply to sufficiently accurate fits under the same
localized comparison hypotheses. The tolerance below is the total objective
deficit, so occupancy and distributional selection require different scales.

\begin{proposition}[Approximate maximizers for general kernels]\label{prop:general-approx}
Suppose Assumptions~\ref{ass:geom}--\ref{ass:strongid} and~\ref{ass:occupancy} hold. Let $\widetilde q_n$ be measurable, with its weight factor exactly profiled and total deficit
$\delta_n=\sup_{q\in\Q_k}\operatorname{ELBO}_n(q)-\operatorname{ELBO}_n(\widetilde q_n)\ge0$.
Suppose $\widetilde h_n=\sqrt n(p_{\bar G(\widetilde q_n)}-p_*)/p_*$ is tight on the localized secant sections, and for every fixed sufficiently large $M$,
\begin{equation}\label{eq:approx-classmembership}
 \Pr\{\widetilde q_n\notin\mathcal C_{n,M},\ \norm{\widetilde h_n}_*\le M\}\longrightarrow0.
\end{equation}
If $\delta_n=o_P(\log n)$, all occupancy and tangent-domain conclusions of Theorem~\ref{thm:phase} hold for $\widetilde q_n$. If $\delta_n=o_P(1)$ and the same localized profiles satisfy Assumption~\ref{ass:profile}, then
$\widetilde h_n\weakto H_r^\dagger$ and the joint first-order transportation conclusions of Theorem~\ref{thm:joint} and its regime corollaries hold. The profile must include $\widetilde q_n$ in its admissible occupancy window. These assertions require no exponential-family representation of the kernel.
\end{proposition}

\section{Sequential expansion and weak convergence of Wasserstein error}\label{sec:wass}

The selected direction describes the fitted density, but our loss compares mixing measures. To connect them, we establish a sequential expansion under which every sequence with the same relative-density direction has the same leading squared transportation cost. Since this statement is geometric, it applies independently of how the estimator is obtained.

\subsection{The first-order transportation cost}

For a tangent $h_\gamma$ with coordinates $(\alpha,\beta,C,\nu)$, moving each local fitted cluster to its true center contributes the leading cost $\sum_i\tr(C_i)$. What remains is a finite transport problem: cluster-mass imbalances must be corrected and the nonlocal mass sent to the true support.

For distinct true atoms set $d_{ir}^2=\norm{\theta_i^*-\theta_r^*}^2$. For $\gamma=(\alpha,\beta,C,\nu)$ with $\nu=\sum_{\ell=1}^q c_\ell\delta_{\eta_\ell}$, let $M_*(\alpha,\nu)$ be the optimal value of
\begin{equation}\label{eq:LP}
\min_{x_{ir},y_{\ell i}\ge0}\left\{\sum_{i\neq r}d_{ir}^2x_{ir}+\sum_{\ell=1}^q\sum_{i=1}^{k_*}\norm{\eta_\ell-\theta_i^*}^2y_{\ell i}\right\}
\end{equation}
subject to
\[
\sum_{i=1}^{k_*} y_{\ell i}=c_\ell,\qquad
\sum_{r\neq i}(x_{ir}-x_{ri})=\alpha_i+\sum_{\ell=1}^q y_{\ell i}.
\]
Here $x_{ir}$ records the scaled mass sent from true atom $i$ to true atom $r$, while $y_{\ell i}$ records that sent from nonlocal location $\eta_\ell$ to atom $i$. The first constraint distributes all nonlocal mass; the second balances each true atom's initial surplus and incoming nonlocal mass against its net outgoing flow. Bounded flows are feasible at sufficiently small perturbation scales because every true weight is positive.

Define
\begin{equation}\label{eq:Omega}
\Omega(h_\gamma)=\sum_{i=1}^{k_*}\tr(C_i)+M_*(\alpha,\nu),\qquad \Omega(0)=0.
\end{equation}

\begin{proposition}[Sequential expansion of squared Wasserstein loss]\label{prop:wassdir}
Under Assumptions~\ref{ass:geom}--\ref{ass:strongid}, if $t_m\downarrow0$, $G_m\in\cO_k(\Theta)$, and
\[
\frac{p_{G_m}-p_{G_*}}{t_m p_{G_*}}\longrightarrow h\in\T_k\quad\text{in }L^2(P_*),
\]
then
\[
\frac{W_2^2(G_m,G_*)}{t_m}\longrightarrow\Omega(h).
\]
Moreover, $\Omega$ is continuous on $\T_k$ in the $L^2(P_*)$ topology.
\end{proposition}

The same $\Omega(h)$ applies to every sequence converging to a given density direction, allowing weak convergence to transfer even when microscopic component arrangements change.

The first-order cost combines local splitting with transport of mass between locations. The first-displacement coordinate $\beta$ does not appear because its squared transportation cost is of order $n^{-1}$.

The flows in Equation~\eqref{eq:LP} allow a true atom to receive and send mass even when its net imbalance is zero. Because squared Euclidean distances do not satisfy the triangle inequality, these compensating transfers can lower the cost, as the following representation makes explicit.

\begin{proposition}[Dual representation and transport between true atoms]\label{prop:transport-dual}
For distinct true atoms, let
\[
\mathcal U_*=
\left\{u\in\R^{k_*}:u_1=0,\quad u_i-u_r\le d_{ir}^2\text{ for all }i\ne r\right\}.
\]
For every nonnegative measure $\nu$ with finite support away from the true atoms and every $\alpha\in\R^{k_*}$ satisfying $\sum_i\alpha_i+\nu(\Theta)=0$, the program in Equation~\eqref{eq:LP} has the dual representation
\begin{equation}\label{eq:transport-dual}
M_*(\alpha,\nu)=\max_{u\in\mathcal U_*}
\left\{\sum_{i=1}^{k_*}\alpha_i u_i+
\int_\Theta\min_{1\le i\le k_*}\bigl(u_i+\norm{\eta-\theta_i^*}^2\bigr)\,d\nu(\eta)\right\}.
\end{equation}
When $\nu=0$, define $c_*(i,i)=0$ and, for $i\ne j$,
\begin{equation}\label{eq:shortest-path-cost}
c_*(i,j)=\min_{i=i_0,\ldots,i_s=j}
\sum_{\ell=0}^{s-1}d_{i_\ell i_{\ell+1}}^2,
\end{equation}
where the minimum is over paths with no repeated vertex. With $\alpha_i^+=\max(\alpha_i,0)$ and $\alpha_i^-=\max(-\alpha_i,0)$,
\begin{equation}\label{eq:mass-path-transport}
M_*(\alpha,0)=
\min_{\substack{\zeta_{ij}\ge0:\ \sum_j\zeta_{ij}=\alpha_i^+\ (1\le i\le k_*)\\
                              \sum_i\zeta_{ij}=\alpha_j^-\ (1\le j\le k_*)}}
\sum_{i,j=1}^{k_*} c_*(i,j)\zeta_{ij}.
\end{equation}
If $k_*\ge2$, $M_*(\cdot,0)$ is a norm on $\{\alpha:\sum_i\alpha_i=0\}$, and
\begin{equation}\label{eq:mass-cost-bounds}
\frac{s_*^2}{2}\norm\alpha_1
\le M_*(\alpha,0)\le
\frac{D_*^2}{2}\norm\alpha_1,
\end{equation}
where $s_* =\min_{i\ne j}d_{ij}>0$, $D_* =\max_{i,j}d_{ij}$, and $\norm\alpha_1=\sum_i|\alpha_i|$.
\end{proposition}

Only $k_*-1$ potentials are free in the dual, but the resulting cost depends on the entire support. Equation~\eqref{eq:mass-path-transport} permits compensating transfers through intermediate true atoms, whose positive weights make those transfers feasible at small perturbation scales; direct transport from excess to deficit locations can therefore overestimate $M_*$. The two- and three-atom examples below illustrate the resulting costs.

The norm property also controls the effect of perturbing mass coordinates, which will be needed when transferring the posterior approximation to transportation loss. For zero-sum vectors $\alpha,\widetilde\alpha\in\R^{k_*}$,
\begin{equation}\label{eq:mass-cost-lipschitz}
|M_*(\alpha,0)-M_*(\widetilde\alpha,0)|
\le M_*(\alpha-\widetilde\alpha,0)
\le\frac{D_*^2}{2}\|\alpha-\widetilde\alpha\|_1.
\end{equation}
For $k_*=1$, the zero-sum space contains only zero and the bound holds with $D_*=0$. Thus perturbing the mass coordinates changes the first-order transportation cost by at most a fixed multiple of their $\ell^1$ error, providing the control used for the conditional transportation law in Section~\ref{sec:posterior}.

\subsection{Joint weak convergence and the role of the true order}

The sequential derivative in Proposition~\ref{prop:wassdir} turns the VI-selected density direction into a mixing-measure loss.

\begin{theorem}[Joint density and Wasserstein weak limit]\label{thm:joint}
Under the assumptions of Theorem~\ref{thm:vilimit},
\[
\left(
\sqrt n\frac{p_{\widehat G_n^{\rm VI}}-p_{G_*}}{p_{G_*}},
\sqrt n\,W_2^2(\widehat G_n^{\rm VI},G_*)
\right)
\weakto
\left(H_r^\dagger,\Omega(H_r^\dagger)\right).
\]
Consequently,
\[
n^{1/4}W_2(\widehat G_n^{\rm VI},G_*)\weakto\{\Omega(H_r^\dagger)\}^{1/2}.
\]
\end{theorem}

Both coordinates are driven by the direction $H_r^\dagger$ selected by the variational objective, with $\Omega$ evaluating its leading transportation cost. An inverse inequality gives the fourth-root rate, whereas this sequential expansion identifies the distribution at that rate. If $\Omega(H_r^\dagger)=0$ almost surely, the limit degenerates and a finer expansion is needed.

Substituting the three tangent domains into $\Omega$ gives the following consequences.

\begin{corollary}[Transportation laws by occupancy regime]\label{cor:sparseW}\label{cor:denseW}\label{cor:critW}
Under Theorem~\ref{thm:joint}, the three occupancy regimes give:
\begin{enumerate}[label=(\roman*)]
\item In the regime $\phi_0<\kappa$, write $H_<^\dagger=h_{A,B,0,0}$. Then
\[
\sqrt n\,W_2^2(\widehat G_n^{\rm VI},G_*)\weakto M_*(A,0).
\]
Although neither local splitting nor nonlocal redundant mass contributes at first order, root-$n$ fluctuations of the active component weights drive a nondegenerate fourth-root $W_2$ law when $k_*\ge2$.
\item In the regime $\phi_0>\kappa$, write $H_>^\dagger=h_{A,B,C,0}$. Then
\[
\sqrt n\,W_2^2(\widehat G_n^{\rm VI},G_*)\weakto
\sum_{i=1}^{k_*}\tr(C_i)+M_*(A,0).
\]
The dense regime retains local splitting uncertainty but excludes first-order nonlocal redundant mass.
\item In the regime $\phi_0=\kappa$, write $H_=^\dagger=h_{A,B,C,\nu}$. Then
\[
\sqrt n\,W_2^2(\widehat G_n^{\rm VI},G_*)\weakto
\sum_{i=1}^{k_*}\tr(C_i)+M_*(A,\nu).
\]
Hence both singular mechanisms can reappear at the threshold.
\end{enumerate}
\end{corollary}

Under Corollary~\ref{cor:gauss}'s flat-profile hypothesis, or Theorem~\ref{thm:ef-sparse-law}, the mass marginal $A$ is Gaussian and nonsingular on the zero-sum subspace. For $k_*\ge2$, the norm bounds~\eqref{eq:mass-cost-bounds} and Gaussian support give $M_*(A,0)>0$ almost surely, with positive probability arbitrarily near zero and arbitrarily far from it. Thus regular mass uncertainty alone yields a nondegenerate fourth-root Wasserstein law.

\paragraph{A one-component truth.}

For $k_*=1$, the mass constraint forces $A_1=0$ on the sparse tangent space; together with $C=\nu=0$, this makes Corollary~\ref{cor:sparseW} reduce to
\[
n^{1/4}W_2(\widehat G_n^{\rm VI},G_*)\xrightarrow{P}0.
\]
The correct next scale depends on how rapidly redundant variational weights empty.

\begin{proposition}[The finer scale for a one-component truth]\label{prop:onecomp}
Let $G_*=\delta_{\theta_*}$ and suppose $\phi_0<\kappa$. After relabeling, assume
\[
\sqrt n(\bar\vartheta_{n1}-\theta_*)\weakto Z,
\qquad
n\bar w_{nj}\weakto R_j,\quad
\bar\vartheta_{nj}\weakto\eta_j^\circ,\quad j=2,\ldots,k,
\]
jointly, with $\sum_{j\ge2}R_j<\infty$ almost surely. Then
\[
nW_2^2(\widehat G_n^{\rm VI},G_*)\weakto
\norm{Z}^2+\sum_{j=2}^kR_j\norm{\eta_j^\circ-\theta_*}^2,
\]
and therefore
\[
\sqrt n\,W_2(\widehat G_n^{\rm VI},G_*)\weakto
\left\{\norm{Z}^2+\sum_{j=2}^kR_j\norm{\eta_j^\circ-\theta_*}^2\right\}^{1/2}.
\]
\end{proposition}

The exact transport identity separates the active location error from the contributions of the redundant labels. Proposition~\ref{prop:onecomp} identifies the faster scale left by a vanishing first-order transportation derivative. This distinguishes sparse VI from likelihood fitting even in the canonical one-atom, two-component setting: likelihood can select an $n^{-1/4}$ split, whereas sparse VI in the compact Gaussian model eliminates that direction and moves the plug-in measure to the second-order scale (Theorem~\ref{thm:explicitsparse} in Section~\ref{sec:explicit}). For exponential-family mixtures, Theorem~\ref{thm:ef-main}(c) supplies the required bound $n\bar w_{nj}=O_P(1)$, and Theorem~\ref{thm:ef-sparse-finer} identifies the limits.

\paragraph{Mass fluctuations between separated components.}\label{sec:mass-examples}
For two true atoms at $-1/2$ and $1/2$ with positive weights, a sparse mass direction $(A,-A)$ has cost $M_*((A,-A),0)=|A|$, the cost scaling with the squared separation of the atoms. Thus the sparse transportation law retains regular mass uncertainty, with nondegenerate Gaussian $A$ under the flat-profile or verified exponential-family hypotheses. With positive masses at $-1,0,1$, an intermediate atom can reduce that cost: for $\alpha=(a,0,-a)$, $a>0$, the flow $x_{12}=x_{23}=a$ gives
\begin{equation}\label{eq:three-atom-flow}
 M_*((a,0,-a),0)=2a,
\end{equation}
whereas direct transfer from $-1$ to $1$ costs $4a$. The middle atom receives and sends equal mass, illustrating the compensating transfers allowed by Proposition~\ref{prop:transport-dual}.

\providecommand{\cN}{\mathcal N}
\providecommand{\pen}{\operatorname{pen}}

\section{Exponential-family mixtures: localization and regular limits}\label{sec:ef-verify}

For natural exponential families, we first establish localization, occupancy and the efficient regular sparse law from an exact ELBO decomposition. Section~\ref{sec:explicit} then identifies the redundant-factor and singular configurations selected within these regimes. We distinguish full-profile verification from direct optimizer comparisons, since the several-truth dense and critical laws use the latter route.

\subsection{Setting}\label{sec:ef-setting}

Let
\[
f(x\mid\theta)=h(x)\exp\{\theta^\top T(x)-A(\theta)\},\qquad\theta\in\cN,
\]
be a natural exponential family with respect to a $\sigma$-finite measure restricted to $\{h>0\}$, where $T$ takes values in $\R^d$, the natural parameter space $\cN\subset\R^d$ is open, and the family is minimal, so that $A$ is analytic on $\cN$ with $\nabla^2A$ positive definite. The true mixing measure, the number $k>k_*$ of labels, the symmetric Dirichlet$(\phi_0)$ weight prior, the component prior $\Pi_\Theta$ and the mean-field family are those of Section~\ref{sec:model}.

\begin{assumption}[Parameter set]\label{ass:ef-param}
$\Theta\subset\cN$ is compact and convex with nonempty interior. The atoms $\theta_1^*,\ldots,\theta_{k_*}^*$ are pairwise distinct and lie in the interior of $\Theta$, and $\pi_{\min}>0$.
\end{assumption}

\begin{assumption}[Moments]\label{ass:ef-moments}
(a) There are $\epsilon>0$ and a finite set $\mathcal V\subset\R^d$ with $\Theta\subset\operatorname{conv}\mathcal V$ such that $\theta_i^*+(2+2\epsilon)(v-\theta_1^*)\in\cN$ for every $v\in\mathcal V$ and every $i\le k_*$. (b) $\E_{\theta_i^*}|\log h(X)|<\infty$ for every $i\le k_*$.
\end{assumption}

\begin{assumption}[Support]\label{ass:ef-grid}
The support of the law of $T(X)$ contains a product set $S_1\times\cdots\times S_d$ with $|S_r|\ge6k$ for every $r\le d$.
\end{assumption}

The parameter condition in Assumption~\ref{ass:ef-param} is precisely Assumption~\ref{ass:geom}; the remaining conditions provide the analytic controls needed for the general theory. In particular, Assumption~\ref{ass:ef-moments}(a) makes the relative envelope in Assumption~\ref{ass:smooth} square-integrable with a margin, and holds automatically when $\cN=\R^d$, as for Gaussian kernels with known covariance and products of Poisson kernels. Assumption~\ref{ass:ef-grid} supplies second-order strong identifiability through a coordinatewise zero bound for exponential polynomials. It holds when the law of $T(X)$ has a density positive on an open subset of $\R^d$, as well as for products of Poisson or negative binomial kernels.

Put
\[
a_\pi(\theta)=\log\pi(\theta)+\frac d2\log(2\pi)-\frac12\log\det\nabla^2A(\theta),
\]
the order-one term of the normalizer of a label with a large count and interior mode $\theta$.

\phantomsection\label{sec:ef-kernel}

\begin{lemma}[Kernel assumptions]\label{lem:ef-kernelass}
Under Assumptions~\ref{ass:ef-param}--\ref{ass:ef-grid}, the kernel and $G_*$ satisfy Assumptions~\ref{ass:geom}--\ref{ass:strongid}.
\end{lemma}

\subsection{Localization and occupancy}\label{sec:ef-occupancy}

With the kernel geometry verified, the remaining localization and occupancy conclusions follow from comparing the profiled ELBO across count configurations.

For responsibilities $r_{ij}=q_{z_i}(Z_i=j)$ write $N_j=\sum_ir_{ij}$ and $U_j=\sum_ir_{ij}T(X_i)$. After the weight and location factors are optimized, the ELBO $\cL_n(r)$ is an explicit function of the counts and scores $(N_j,U_j)$. Let $\eta_j$ be the maximizer of $\theta^\top U_j-N_jA(\theta)$ over $\Theta$ and $G_r^\circ=\sum_j(N_j/n)\delta_{\eta_j}$. Then
\[
\cL_n(r)=\ell_n(G_r^\circ)-\cK_n(r)+D_{w,n}(N)+\sum_{j=1}^kD_\pi(N_j,U_j),
\]
with a nonnegative classification gap $\cK_n$, a Dirichlet term $D_{w,n}$ and one normalizer $D_\pi$ for each label. Strong concavity of $\theta\mapsto\theta^\top U-NA(\theta)$ gives $D_\pi(N,U)\le C-\frac d2\log(1+N)$, and Stirling's formula evaluates $D_{w,n}$ up to bounded terms. Hence, for every $r$ and every data set,
\begin{equation}\label{eq:ef-envelope}
\cL_n(r)\le\ell_n(G_r^\circ)-\Bigl(k\phi_0-\frac12\Bigr)\log n-(\kappa-\phi_0)\sum_{j=1}^k\log(1+N_j)+C .
\end{equation}
Thus the coefficient $\kappa-\phi_0$ from Assumption~\ref{ass:occupancy} appears in a bound valid for every label and configuration. To compare it with attainable ELBO values, we use two configurations that achieve the bound up to bounded terms: placing the true posterior class probabilities on $k_*$ labels gives
\begin{equation}\label{eq:ef-sparsecomp}
\cL_n(r^{\rm s})\ge\ell_n(G_*)-\Bigl\{(k-k_*)\phi_0+k_*\kappa-\frac12\Bigr\}\log n-O_P(1),
\end{equation}
and sharing them among all $k$ labels gives
\begin{equation}\label{eq:ef-densecomp}
\cL_n(r^{\rm d})\ge\ell_n(G_*)-\Bigl(k\kappa-\frac12\Bigr)\log n-O_P(1).
\end{equation}
The displayed leading lower bounds coincide at $\phi_0=\kappa$; their logarithmic penalty terms otherwise differ by $(k-k_*)|\kappa-\phi_0|\log n$.

Let $\widehat q_n$ be a measurable global maximizer, with counts $\widehat N_j$ ordered as $\widehat N_{(1)}\ge\cdots\ge\widehat N_{(k)}$, and let $G_n^\circ=G^\circ_{\widehat r_n}$.

\begin{theorem}[Global localization and occupancy]\label{thm:ef-main}
Under Assumptions~\ref{ass:ef-param}--\ref{ass:ef-grid}, for every $\phi_0>0$:
\begin{enumerate}[label=(\alph*)]
\item $\ell_n(G^\circ_n)-\ell_n(G_*)=O_P(1)$, $\rho(G^\circ_n)=O_P(n^{-1/2})$ and $\rho(\widehat G_n^{\rm VI})=O_P(n^{-1/2})$; in particular,~\eqref{eq:rootndensity} holds;
\item with probability tending to one, $\widehat N_{(l)}\ge n\pi_{\min}/(2k)$ for $l\le k_*$;
\item if $\phi_0<\kappa$, then $\sum_{l>k_*}\widehat N_{(l)}=O_P(1)$;
\item if $\phi_0>\kappa$, then $\log\{n/(1+\min_j\widehat N_j)\}=O_P(1)$.
\end{enumerate}
\end{theorem}

The count bounds give more than localization: translated into weights and tangent directions, they establish the general occupancy regimes directly for exponential-family mixtures.

\begin{corollary}[Occupancy regimes]\label{cor:ef-phase}
Under Assumptions~\ref{ass:ef-param}--\ref{ass:ef-grid}, conclusions (i)--(iii) of Theorem~\ref{thm:phase} hold for every $d\ge1$, $k_*\ge1$ and $k>k_*$, without Assumption~\ref{ass:occupancy} and without the hypothesis~\eqref{eq:rootndensity}. For $\phi_0<\kappa$ the redundant counts are $O_P(1)$; for $\phi_0>\kappa$ every count is of order $n$ and every fitted location is within $O_P(n^{-1/4})$ of the true support.
\end{corollary}

The competing occupancy costs in~\eqref{eq:ef-envelope}--\eqref{eq:ef-densecomp} select the sparse or dense regime according to the sign of $\kappa-\phi_0$.

These bounds sharpen Theorem~\ref{thm:phase}: redundant counts are bounded in probability, while dense counts are of order $n$, rather than satisfying only the corresponding exponent limits.

\subsection{The regular sparse law and scope of profile verification}\label{sec:ef-weak}

Once occupancy has restricted the optimizer to the sparse tangent domain of Corollary~\ref{cor:ef-phase}, the remaining task is to identify its regular coordinates. Write $f_i=f_{\theta_i^*}$, and let
\[
\psi=\Bigl(\frac{f_1-f_{k_*}}{p_{G_*}},\ldots,\frac{f_{k_*-1}-f_{k_*}}{p_{G_*}},\frac{\nabla f_1^\top}{p_{G_*}},\ldots,\frac{\nabla f_{k_*}^\top}{p_{G_*}}\Bigr)^\top,\qquad J=P_*\psi\psi^\top,
\]
with the mass block omitted when $k_*=1$ and $J\succ0$ by strong identifiability.

\begin{theorem}[Sparse weak law]\label{thm:ef-sparse-law}
Under Assumptions~\ref{ass:ef-param}--\ref{ass:ef-grid}, let $\phi_0<\kappa$. Then
\[
\widehat h_n^{\rm VI}=\psi^\top J^{-1}\mathbb G_n\psi+o_P(1)\quad\text{in }L^2(P_*),\qquad\widehat h_n^{\rm VI}\weakto\psi^\top J^{-1}Z,\quad Z\sim N(0,J).
\]
The limit is the orthogonal projection of $\W$ onto $\T_{\rm reg}$, with coordinates
\[
(\alpha_1,\ldots,\alpha_{k_*-1},\beta_1,\ldots,\beta_{k_*})=J^{-1}Z,\qquad\alpha_{k_*}=-\sum_{i<k_*}\alpha_i.
\] If $k_*\ge2$, jointly with the density limit,
\[
\sqrt n\,W_2^2(\widehat G_n^{\rm VI},G_*)\weakto M_*(\alpha,0),\qquad n^{1/4}W_2(\widehat G_n^{\rm VI},G_*)\weakto\sqrt{M_*(\alpha,0)},
\]
with $M_*$ the transport program of Proposition~\ref{prop:transport-dual}. If $k_*=1$, both first-order limits are zero and $\sqrt n\,W_2(\widehat G_n^{\rm VI},\delta_{\theta_1^*})=O_P(1)$.
\end{theorem}

The count-matching cost vanishes at the efficient regular direction, leaving regular mass uncertainty to determine the several-atom transportation law. With one true atom that mass coordinate disappears, so the first-order law gives way to the finer result in Section~\ref{sec:ef-sparse}. The cancellation and profile arguments are proved in Appendix~\ref{app:ef}, specifically Proposition~\ref{prop:sd-countcost} and Theorem~\ref{thm:sd-fullsparse}.

To move beyond the sparse regime, the order-one profile must distinguish local splitting from bounded-count and nonlocal configurations. For one true atom, Proposition~\ref{prop:ef-dense-profile} verifies Assumption~\ref{ass:profile} with zero dense penalty; Theorem~\ref{thm:ef-dense-law} also follows as the single-allocation case of Theorem~\ref{thm:ef-dense-multi}. The critical penalty in Theorem~\ref{thm:ef-critical-law} verifies Assumption~\ref{ass:profile}; the finer sparse law is described in Section~\ref{sec:ef-sparse}. With several true atoms, we obtain the dense and critical optimizer laws by direct ELBO upper bounds and matching recovery instead; Proposition~\ref{prop:wassdir} then supplies their transportation conclusions without requiring full-profile verification for these models.

\phantomsection\label{sec:ef-scope}

\begin{remark}[Reparameterizations]\label{rem:ef-scope}
Theorem~\ref{thm:ef-main}, Corollary~\ref{cor:ef-phase} and the density and first-order transportation conclusions of Theorems~\ref{thm:ef-sparse-law}, \ref{thm:ef-dense-law}, \ref{thm:ef-dense-multi}, \ref{next:thm:criticalmulti} and~\ref{thm:ef-critical-law} hold under a $C^3$ diffeomorphic change of coordinates between neighborhoods of compact convex parameter sets, with the prior transformed by its Jacobian and the standing prior conditions retained. Proposition~\ref{prop:efa-reparam} proves ELBO and count invariance and an $O(n^{-1})$ comparison between the two fitted densities; factor means themselves need not commute with a nonlinear chart. Thus these results can be used in familiar model coordinates rather than only in natural parameters, with transport evaluated in the chosen coordinates. Examples include Gaussian means, Poisson means and binomial success probabilities. For a binomial model with $m$ trials, the sufficient condition $m\ge6k-1$ gives the $m+1\ge6k$ support points required by Assumption~\ref{ass:ef-grid}.
\end{remark}

\section{Regime-specific limits for exponential-family mixtures}\label{sec:explicit}\label{sec:gaussian}

The localization and occupancy results of Section~\ref{sec:ef-verify} reduce the problem to selection at order one. Under the standing assumptions and with dimensions and orders fixed, we resolve this remaining problem through the bounded-count profile below the threshold, allocation-dependent Gaussian maximization above it, and a prior-dependent penalty at equality.

\subsection{Sparse regime: redundant counts, factors and the finer law}\label{sec:ef-sparse}

When $\phi_0<\kappa$, the efficient regular projection already determines the density limit (Theorem~\ref{thm:ef-sparse-law}), but the redundant labels retain bounded counts. Identifying their count and factor limits is necessary to describe the finer transportation error.

For $m\ge0$ and a probability law $Q$ on $\Theta$, let
\[
F(m,Q)=\log\Gamma(\phi_0+m)-m\log m+m-\KL(Q\Vert\Pi_\Theta)-m\bigl\{\E_QA(\theta)-A(\E_Q\theta)\bigr\},
\]
$\Psi_{\phi_0}(m)=\sup_QF(m,Q)$, $B_<=\max_{m\ge0}\Psi_{\phi_0}(m)$, $\mathcal M=\argmax\Psi_{\phi_0}$ and $\mathcal Q^*=\{(m,Q):F(m,Q)=B_<\}$. With the Bregman divergence $D_A(\theta,a)=A(\theta)-A(a)-\nabla A(a)^\top(\theta-a)$,
\[
\Psi_{\phi_0}(m)=\log\Gamma(\phi_0+m)-m\log m+m+\max_{a\in\Theta}\log\int_\Theta e^{-mD_A(\theta,a)}\pi(\theta)\,d\theta .
\]
For $\phi_0<\kappa$, $\mathcal M$ is a nonempty compact subset of $(0,\infty)$ and $\mathcal Q^*$ is nonempty and compact in the product of the count and the weak topology.

\begin{theorem}[Sparse counts and redundant factors]\label{thm:ef-sparse-counts}
Under Assumptions~\ref{ass:ef-param}--\ref{ass:ef-grid}, let $\phi_0<\kappa$ and $r=k-k_*$. With probability tending to one there are exactly $r$ redundant labels, and
\[
\max_{j\in\mathcal R_n}\dist(\widehat N_j,\mathcal M)\xrightarrow{P}0,\qquad\max_{j\in\mathcal R_n}\dist\bigl((\widehat N_j,\widehat q_j),\mathcal Q^*\bigr)\xrightarrow{P}0 .
\]
Moreover, with a scalar centering $c_n^0$ independent of the data beyond $\ell_n(G_*)$,
\[
\sup_q\operatorname{ELBO}_n(q)-c_n^0=\tfrac12\norm{\Pi_{\T_{\rm reg}}\mathbb G_n}_*^2+rB_<+o_P(1).
\]
\end{theorem}

The bounded-count profile determines the limiting redundant factors, but their locations can still contribute to transportation at the finer scale. The next result combines those factors with the active component when the truth has one atom.

For $H\succ0$, write
\[
 \|v\|_H^2=v^\top Hv,\qquad
 W_{2,H}^2(G,F)=\inf_{\Gamma\in\Pi(G,F)}
 \int_{\Theta\times\Theta}(\theta-\eta)^\top H(\theta-\eta)\,d\Gamma(\theta,\eta).
\]
In particular, $W_{2,I_d}=W_2$.

\begin{theorem}[Finer sparse law for one true atom]\label{thm:ef-sparse-finer}
In addition to Theorem~\ref{thm:ef-sparse-counts}, let $k_*=1$, $G_*=\delta_{\theta_0}$ and $I=\nabla^2A(\theta_0)$, and fix $H\succ0$. Every subsequence has a further joint subsequence on which
\[
 nW_{2,H}^2(\widehat G_n^{\rm VI},\delta_{\theta_0})\ \rightsquigarrow\
 Z^\top I^{-1/2}HI^{-1/2}Z+\sum_{j=1}^{k-1}(\phi_0+M_j)\norm{E_{Q_j}\theta-\theta_0}_H^2,
\]
where $Z\sim N_d(0,\operatorname{Id})$ and $(M_j,Q_j)\in\mathcal Q^*$ almost surely. Although selections may depend on $Z$ and on one another, the redundant pairs concentrate on $\mathcal Q^*$ along the full sequence. In the scalar Gaussian model with a component prior symmetric and log-concave about the truth, all selected redundant means equal the truth and the plug-in law is the full-sequence Gaussian quadratic law, including tied counts.
\end{theorem}

The observed-factor posterior approximations in Section~\ref{sec:posterior} hold along the full sequence, while random limiting kernels retain the joint-selection qualifications above.

\subsection{Dense regime: weights, allocations, constants and closed forms}\label{sec:ef-dense}

Above the occupancy threshold, bounded redundant factors give way to local splitting. The order-one criterion then selects the split geometry and the allocation of occupied labels.

Let $k_*=1$, $G_*=\delta_{\theta_0}$, $S=T-\nabla A(\theta_0)$, $I=\nabla^2A(\theta_0)$ and $H_2=SS^\top-I$. Then
\[
\T_{\rm merge}=\Bigl\{b^\top S+\tfrac12\tr(CH_2):b\in\R^d,\ C\succeq0,\ \rank C\le\min(d,k-1)\Bigr\},
\]
a closed cone that need not be convex. Nevertheless, every split of rank $r\le k-1$ can be realized with $k$ equally weighted labels at at most $r+1$ distinct locations. The weight term $(\phi_0-\kappa)\sum_j\log s_j$ can therefore attain its maximum in every cone direction, leaving a flat dense penalty.

\begin{theorem}[Dense weak law for one true atom]\label{thm:ef-dense-law}
Under Assumptions~\ref{ass:ef-param}--\ref{ass:ef-grid}, let $k_*=1$, $k\ge2$ and $\phi_0>\kappa$. Then
\[
\widehat h_n^{\rm VI}\weakto H_>=\argmax_{h\in\T_{\rm merge}}\Bigl\{\W(h)-\frac12\norm h_*^2\Bigr\},\qquad\max_j\Bigl|\bar w_{nj}-\frac1k\Bigr|\xrightarrow{P}0 .
\]
The maximizer is almost surely unique; it is the metric projection onto $\T_{\rm merge}$ of the standard Gaussian vector on the span of the cone. Writing $C(H_>)$ for its second-moment coordinate, for Euclidean transport in the natural parameter,
\[
\sqrt n\,W_2^2(\widehat G_n^{\rm VI},\delta_{\theta_0})\weakto\tr C(H_>),\qquad n^{1/4}W_2(\widehat G_n^{\rm VI},\delta_{\theta_0})\weakto\{\tr C(H_>)\}^{1/2}.
\]
\end{theorem}

For Gaussian location mixtures, the geometry of the merging cone reduces the selected split to a positive-eigenvalue truncation, giving an explicit version of this law.

\begin{corollary}[Gaussian closed form]\label{cor:ef-dense-gauss}
For $N_d(\mu_0,\Sigma)$ data with known $\Sigma\succ0$, write $y=\Sigma^{-1/2}(x-\mu_0)$ and $q=\min(d,k-1)$, and let $Z\sim N_d(0,I_d)$ and an independent symmetric Gaussian matrix $\mathcal W$ with $\operatorname{Cov}(\mathcal W_{ab},\mathcal W_{cd})=\delta_{ac}\delta_{bd}+\delta_{ad}\delta_{bc}$. Let $B^*$ retain the $q$ largest positive eigenvalues of $\mathcal W$, with their eigenvectors. Then
\[
\widehat h_n^{\rm VI}\weakto Z^\top y+\tfrac12\{y^\top B^*y-\tr B^*\},
\]
and $\sqrt n\,W_2^2(\widehat G_n^{\rm VI},\delta_{\mu_0})$ converges to $\tr(\Sigma B^*)$ for Euclidean cost on the means and to $\tr B^*$ for Mahalanobis cost. For $d=1$ these are $Z_1y+\frac12(Z_2)_+(y^2-1)$ and $\sigma^2(Z_2)_+$.
\end{corollary}

The proof in Appendix~\ref{app:ef} is complemented by fitted transportation laws and split-eigenvalue comparisons in Figure~\ref{fig:ext-dense-rank} and Table~\ref{tab:ext-dense-d2} of Appendix~\ref{app:ef-numerics}.

\paragraph{Dense regime with several true atoms.} For $k_*\ge2$ the dense limit depends on how the labels are allocated to the atoms. For an allocation $m=(m_1,\ldots,m_{k_*})$ with $m_i\ge1$ and $\sum_im_i=k$, the split at atom $i$ has rank at most $m_i-1$, and the order-one constant at equal within-cluster weights $\pi_i^*/m_i$ is
\[
C(m)=\log\Gamma(k\phi_0)-k\log\Gamma(\phi_0)+\tfrac{k-1}2\log(2\pi)+\sum_i\bigl\{m_ia_\pi(\theta_i^*)+(\phi_0-\kappa)m_i\log(\pi_i^*/m_i)\bigr\}.
\]
Let $\mathcal A=\{m\in\mathbb N^{k_*}:m_i\ge1,\ \sum_im_i=k\}$, $\T_m=\{h\in\T_{\rm merge}:\rank C_i(h)\le m_i-1\}$, $C^*(h)=\max\{C(m):h\in\T_m\}$ and $\mathfrak P_>(h)=\max_{m\in\mathcal A}C(m)-C^*(h)$. Each $\T_m$ is closed, so $C^*$ is upper semicontinuous and $\mathfrak P_>$ is nonnegative and lower semicontinuous.

\begin{theorem}[Dense allocation limit]\label{thm:ef-dense-multi}
Under Assumptions~\ref{ass:ef-param}--\ref{ass:ef-grid}, let $\phi_0>\kappa$, with $d$ and $k>k_*\ge1$ fixed. Then
\[
\widehat h_n^{\rm VI}\weakto H_>=\argmax_{h\in\T_{\rm merge}}\Bigl\{\W(h)-\frac12\norm h_*^2-\mathfrak P_>(h)\Bigr\},
\]
and the maximizing density is almost surely unique. If $m_n$ is the observed allocation and $J_i$ its clusters, then $\max_i\max_{j\in J_i}|\bar w_{nj}-\pi_i^*/m_{n,i}|\to0$ in probability. Every joint subsequential limit $m$ of the allocations satisfies $H_>\in\T_m$ and $C(m)=C^*(H_>)$ almost surely; in particular, if the maximizing allocation is almost surely unique, $m_n$ converges to it in distribution. Jointly,
\[
\sqrt n\,W_2^2(\widehat G_n^{\rm VI},G_*)\weakto\sum_i\tr C_i(H_>)+M_*\bigl(\alpha(H_>),0\bigr),
\]
and the optimal ELBO minus $\ell_n(G_*)-(k\kappa-\frac12)\log n+\max_{m\in\mathcal A}C(m)$ converges jointly to the maximum of the criterion.
\end{theorem}

With $k_*=1$ there is only one allocation, so Theorem~\ref{thm:ef-dense-multi} reduces to Theorem~\ref{thm:ef-dense-law}. For several true atoms, direct comparison uses count cancellation at the optimized regular coordinate; in the Gaussian case, this optimization retains the full Gram metric coupling directions at distinct truths. The resulting law therefore differs from separate eigenvalue truncations at the individual atoms.

\subsection{Critical regime}

At the threshold, the leading logarithmic cost no longer separates redundant occupancy scales. The comparison must therefore retain both the bounded-count baseline and the order-one cost of using labels for singular directions, leading to the following penalty.

\begin{theorem}[Critical limit with several true atoms]\label{next:thm:criticalmulti}
Under Assumptions~\ref{ass:ef-param}--\ref{ass:ef-grid}, for every fixed $d\ge1$ and $k>k_*\ge1$ at $\phi_0=\kappa$, put $B_{\rm crit}=\sup_m\Psi_\kappa(m)$, using the bounded-count profile of Section~\ref{sec:ef-sparse} and $\mathfrak d_\pi(\eta)=\log(2\pi)/2+a_\pi(\eta)$. Define on canonical tangents
\[
 \mathfrak P_{\rm crit}(h)=\sum_i\rank C_i\{B_{\rm crit}-\mathfrak d_\pi(\theta_i^*)\}
              +\sum_{l=1}^q\{B_{\rm crit}-\mathfrak d_\pi(\eta_l)\},
 \qquad q+\sum_i\rank C_i\le k-k_*.
\]
Then the density estimator converges to the almost-sure unique maximizer of $\W(h)-\|h\|_*^2/2-\mathfrak P_{\rm crit}(h)$ on $\mathcal T_k$. Jointly its first-order transport converges to the transportation functional $\Omega(H)$, and its optimal ELBO minus
\begin{align*}
 c_n={}&\ell_n(G_*)-(k\kappa-\tfrac12)\log n
 +\log\Gamma(k\kappa)-k\log\Gamma(\kappa)\\
 &+\tfrac{k_*-1}{2}\log(2\pi)+\sum_i a_\pi(\theta_i^*)+(k-k_*)B_{\rm crit}
\end{align*}
converges to the maximum criterion. 
\end{theorem}

The critical penalty determines which singular directions are selected, while fluctuations of the true-component masses also contribute to transportation. The next proposition shows that, with several true atoms, this regular mass uncertainty prevents a zero-loss atom.

\begin{proposition}[Zero-loss event with several true atoms]\label{prop:next-split}
With several true atoms and nonsingular regular information, the critical first-order transportation law of Theorem~\ref{next:thm:criticalmulti} has no atom at zero.
\end{proposition}

\paragraph{One true atom.}\label{sec:ef-critical}

For a single true atom there is no mass transfer between true components, and the first-order loss depends entirely on the selected singular directions. The general critical criterion then takes a more explicit form, which also reveals when its transportation law has an atom at zero.

Let $k_*=1$, $G_*=\delta_{\theta_0}$ and $\phi_0=\kappa$, so that the count-dependent logarithms cancel. With $R(m)=\sup_Q\{-\KL(Q\Vert\Pi_\Theta)-m[\E_QA(\theta)-A(\E_Q\theta)]\}$, put
\begin{gather*}
B_{\rm crit}=\sup_{m\ge0}\bigl\{\log\Gamma(\kappa+m)-m\log m+m+R(m)\bigr\},\\
\Delta=B_{\rm crit}-\tfrac12\log(2\pi)-a_\pi(\theta_0),\qquad\pen(\eta)=a_\pi(\theta_0)-a_\pi(\eta).
\end{gather*}
The large-count limit of the bounded-count profile is $\frac12\log(2\pi)+\max_\Theta a_\pi$, so $\Delta\ge0$ and $\Delta+\pen(\eta)\ge0$ on $\Theta$; the supremum $B_{\rm crit}$ need not be attained at a finite count. For $h\in\T_k$ with canonical local second moment $C$ and nonlocal part $\sum_{l=1}^qc_l\delta_{\eta_l}$, $c_l>0$, $q+\rank C\le k-1$, define
\[
\mathfrak P_=(h)=\rank(C)\,\Delta+\sum_{l=1}^q\{\Delta+\pen(\eta_l)\}.
\]
The penalty charges $\Delta$ for each label carrying a singular direction, together with $\pen(\eta_l)$ when that label is nonlocal; these charges depend on the labels used rather than their amplitudes. The resulting penalty vanishes on $\T_{\rm reg}$ and is nonnegative and lower semicontinuous, including where an amplitude vanishes.

\begin{theorem}[Critical limit with one true atom]\label{thm:ef-critical-law}
Under Assumptions~\ref{ass:ef-param}--\ref{ass:ef-grid}, let $k_*=1$ and $\phi_0=\kappa$, with $d$ and $k\ge2$ fixed. Assumption~\ref{ass:profile} holds in the critical regime with the penalty $\mathfrak P_=$ and the centering below. Consequently, jointly,
\begin{gather*}
\widehat h_n^{\rm VI}\weakto H_==\argmax_{h\in\T_k}\Bigl\{\W(h)-\frac12\norm h_*^2-\mathfrak P_=(h)\Bigr\},\\
\sqrt n\,W_2^2(\widehat G_n^{\rm VI},\delta_{\theta_0})\weakto\tr C(H_=)+\sum_lc_l(H_=)\norm{\eta_l(H_=)-\theta_0}^2,
\end{gather*}
with an almost surely unique maximizer (Theorem~\ref{thm:vilimit} and Lemma~\ref{lem:gaussian-argmax}), and the optimal ELBO minus
\[
\ell_n(G_*)-\Bigl(k\kappa-\frac12\Bigr)\log n+\log\Gamma(k\kappa)-k\log\Gamma(\kappa)+a_\pi(\theta_0)+(k-1)B_{\rm crit}
\]
converges jointly to the maximum of the criterion. For every natural exponential family satisfying the standing assumptions, the limiting transportation loss has positive probability at zero and positive probability above zero. A positive pure local split is selected with probability zero for every fixed fitted order (Theorems~\ref{thm:atom} and~\ref{thm:nosplit}).
\end{theorem}

Thus, at criticality, the number of true atoms changes the behavior near zero: regular mass fluctuations eliminate a zero-loss atom with several truths, while one truth allows both zero and positive loss.

\subsection{Closed forms for the two-component Gaussian model}\label{sec:ef-explicit}
To make the three selection laws explicit, consider $X_i\sim N(\theta_0,\sigma^2)$ with known $\sigma>0$, fitted by two Gaussian location components on a compact interval containing the truth, with a symmetric $\operatorname{Beta}(\phi_0,\phi_0)$ weight prior and one common component prior. Standardizing both observations and locations reduces the calculation to $\theta_0=0$ and $\sigma=1$; a factor $\sigma$ restores Wasserstein distances in the original coordinates, and the occupancy threshold is $\phi_0=1$.

Let $Z_1\sim N(0,1)$ and $Z_2\sim N(0,2)$ be independent. In the sparse regime, a unique selected count and redundant factor mean $(m_*,t_*)$ give
\[
 nW_2^2(\widehat G_n^{\rm VI},\delta_0)\weakto Z_1^2+(\phi_0+m_*)t_*^2.
\]
If the prior is log-concave and symmetric about the truth, every selected redundant mean vanishes, reducing the transportation law to $Z_1^2$ even when maximizing counts are tied; the density limit is $Z_1x$. Proposition~\ref{prop:sparse-count} and Theorem~\ref{thm:explicitsparse} in Appendix~\ref{app:gaussian-specialization} give the count profile and the precise selection qualifications.

In the dense regime, the weights converge to equal shares and the selected split coordinate is $(Z_2)_+$. The density and transportation limits are
\[
 Z_1x+\frac{(Z_2)_+}{2}(x^2-1),\qquad
 \sqrt nW_2^2(\widehat G_n^{\rm VI},\delta_0)\weakto(Z_2)_+.
\]
The dense limiting transportation loss has an atom at zero of probability $1/2$, since $Z_2$ is centered Gaussian. These dense limits are unaffected by the component prior, which enters the optimized objective only through an additive constant. For the optimization-deficit analysis below, Theorem~\ref{thm:explicitdense} strengthens this conclusion to a uniform profile expansion.

At criticality, the competition between regular shifts and nonlocal mass is governed by the singular-score process $Y(\eta)=\W(u_\eta)$, where
\[
 u_\eta=\frac{e^{\eta x-\eta^2/2}-1-\eta x}
 {\sqrt{e^{\eta^2}-1-\eta^2}},\qquad\eta\ne0,
 \qquad u_0=\frac{x^2-1}{\sqrt2}.
\]
Here the prior contributes $\pen(\eta)=\log\{\pi(0)/\pi(\eta)\}$, while the gap $\Delta=K_{\rm bd}-K_\infty$ sets the bounded-count baseline against which the optimized singular score competes. The selected transportation loss has an atom at zero and a positive tail, independently of the regular coordinate $Z_1$; a positive pure local split is selected with probability zero. The complete criterion and law appear in Theorem~\ref{thm:explicitcritical}, Corollary~\ref{cor:critical-atom} and \hyperref[rem:no-split]{the no-split argument}. For the centered truncated Gaussian prior $\pi_{\tau,M}$, the penalty simplifies to $\eta^2/(2\tau^2)$.

\subsection{Accuracy of the variational optimization}\label{sec:optimization-error}

To determine how closely an optimization procedure must approach the global maximum for these limits to apply, consider a measurable responsibility vector $\widetilde r_n$ with exactly profiled factors $\widetilde q_n$, and define its deficit by
\begin{equation}\label{eq:optimization-deficit}
\delta_n=\max_r\cL_n(r)-\cL_n(\widetilde r_n)\ge0,
\end{equation}
and $\widetilde G_n^{\rm VI}=\bar G(\widetilde q_n)$.

In the standardized two-component Gaussian model, write $s_n=N_1/n$, $\mu_{jn}^{\circ}=\sum_l r_{lj}X_l/N_j$ and
$C_n^{\circ}=\sqrt n\,s_n(1-s_n)(\mu_{1n}^{\circ}-\mu_{2n}^{\circ})^2$ whenever both counts are positive. These responsibility coordinates give the explicit quadratic deficit below.

\begin{proposition}[Effect of the global optimization deficit]\label{prop:optimization-error}
Under Assumptions~\ref{ass:ef-param}--\ref{ass:ef-grid}:
\begin{enumerate}[label=(\roman*)]
\item If $\delta_n=O_P(1)$, the conclusions (a)--(d) of Theorem~\ref{thm:ef-main} hold for $\widetilde q_n$, for every $k_*$.
\item If $k_*=1$, $\phi_0>\kappa$ and $\delta_n=O_P(1)$, then, with $\widetilde s_{nj}=\widetilde N_j/n$ and $\widetilde h_n$ the tangent of $\widetilde G_n^{\rm VI}$,
\begin{equation}\label{eq:dense-optimization-general}
-(\phi_0-\kappa)\sum_j\log(k\widetilde s_{nj})+\sup_{h\in\T_{\rm merge}}Q_n(h)-Q_n(\widetilde h_n)\le\delta_n+o_P(1),\qquad Q_n(h)=\mathbb G_nh-\tfrac12\norm h_*^2 .
\end{equation}
In the model of Section~\ref{sec:ef-explicit}, with the responsibility coordinates just defined, this becomes
\begin{equation}\label{eq:dense-optimization-gap}
-(\phi_0-1)\log\{4\widetilde s_n(1-\widetilde s_n)\}+\frac14\bigl\{\widetilde C_n^\circ-(Z_{2n})_+\bigr\}^2+\frac12(Z_{2n})_-\widetilde C_n^\circ\le\delta_n+o_P(1).
\end{equation}
In particular,
\begin{equation}\label{eq:dense-optimization-distance}
4(\phi_0-1)\bigl(\widetilde s_n-\tfrac12\bigr)^2+\frac14\bigl\{\widetilde C_n^\circ-(Z_{2n})_+\bigr\}^2\le\delta_n+o_P(1).
\end{equation}
\item If $\delta_n\to0$ in probability, Theorems~\ref{thm:ef-sparse-law}, \ref{thm:ef-sparse-counts}, \ref{thm:ef-sparse-finer}, \ref{thm:ef-dense-law}, \ref{thm:ef-dense-multi}, \ref{thm:ef-critical-law}, \ref{next:thm:criticalmulti} and~\ref{s7:thm:nonsparse}, Corollary~\ref{cor:ef-dense-gauss} and the point-estimator conclusions of Section~\ref{sec:ef-explicit} hold with $\widetilde q_n$ in place of the global maximizer; under Assumptions~\ref{ass:ef-param}--\ref{ass:ef-grid} so do the posterior conclusions of Section~\ref{sec:posterior}.
\end{enumerate}
\end{proposition}

The distinction between tight and vanishing deficits is essential for count and factor concentration: an $O_P(1)$ deficit preserves rates and occupancy, but may leave a fixed gap in the profile. On the dense branch of the two-component Gaussian model, this can change the limit itself. Indeed, the recovery construction with $s_n=\frac12$ and $C_n=(Z_{2n})_++a\mathbf1\{Z_{2n}>0\}$, $a>0$, gives
\begin{equation}\label{eq:fixed-error-example}
\delta_n=\frac{a^2}4\mathbf1\{Z_{2n}>0\}+o_P(1),\qquad\sqrt n\,W_2^2(\widetilde G_n^{\rm VI},\delta_0)\weakto(Z_2+a)\mathbf1\{Z_2>0\}.
\end{equation}

For every fixed dimension and component order in the exponential-family model,
Proposition~\ref{prop:ef-grid-certificate} reduces global responsibility
optimization to a compact softmax family with $(k-1)(d+1)$ parameters.
Its deterministic bound~\eqref{eq:ef-grid-deficit} gives vanishing-total-deficit
fits when the grid and evaluation errors vanish. The certificate is a global
search guarantee: with spacing $n^{-2}$, its rectangular grid has
$O\{n^{2(k-1)(d+1)}(\log n)^{k-1}\}$ points for fixed parameter ranges. Appendix~\ref{app:gaussian-grid}
gives sharper constants for two Gaussian components.

The preceding bounds use exactly profiled weight and location factors. To cover general mean-field iterates, we next compare them with their profiled counterparts at the same responsibilities.

\begin{proposition}[Stability under approximate variational factors]\label{prop:profiling-stability}
Under Assumptions~\ref{ass:ef-param}--\ref{ass:ef-grid}, let $q$ be a mean-field law with responsibilities $r$, and let $q^{\rm prof}=q(r)$ replace its weight and location factors by their coordinate optima. Put $D(q)=\KL(q_w\|q_w^{\rm prof})+\sum_j\KL(q_j\|q_j^{\rm prof})$, $\varepsilon(q)=\max_u\cL_n(u)-\operatorname{ELBO}_n(q)$ and $\delta(r)=\max_u\cL_n(u)-\cL_n(r)$. Then
\begin{equation}\label{eq:profiling-gap}
\varepsilon(q)=\delta(r)+D(q),\qquad d_{\TV}(q,q^{\rm prof})\le\sqrt{D(q)/2},
\end{equation}
\begin{equation}\label{eq:unprofiled-plugin-comparison}
\rho_*\{\bar G(q),\bar G(q^{\rm prof})\}\le C\Bigl\{\sqrt{\frac{D(q)}n}+\frac{D(q)}n\Bigr\},
\end{equation}
for every data vector, with $C$ depending on the fixed kernel, truth, parameter set, prior, dimension and component order; for one true atom the same bound holds for the difference of the squared quadratic transport losses, which controls that difference at the first-order scale $\sqrt n\,W_2^2$. In the model of Section~\ref{sec:ef-explicit} with the prior $\pi_{\tau,M}$, write $D_w(q)=\KL(q_w\|q_w^{\rm prof})$, $D_j(q)=\KL(q_j\|q_j^{\rm prof})$, $a_j=N_j+\phi_0$, $a_+=n+2\phi_0$ and $\lambda=\tau^{-2}$; then, for $j=1,2$,
\begin{align}
\Bigl|\E_qw_j-\frac{a_j}{a_+}\Bigr|&\le\frac{\sqrt{2a_jD_w(q)}+D_w(q)}{a_+},\label{eq:unprofiled-weight-mean}\\
\bigl|\E_q\mu_j-\E_{q^{\rm prof}}\mu_j\bigr|&\le\sqrt{\frac{2D_j(q)}{N_j+\lambda}}.\label{eq:unprofiled-location-mean}
\end{align}
If $\varepsilon(\widetilde q_n)\to0$ in probability, the density and transport conclusions of Theorems~\ref{thm:ef-sparse-law}, \ref{thm:ef-sparse-counts}, \ref{thm:ef-sparse-finer}, \ref{thm:ef-dense-law}, \ref{thm:ef-dense-multi}, \ref{thm:ef-critical-law}, \ref{next:thm:criticalmulti} and~\ref{s7:thm:nonsparse}, Corollary~\ref{cor:ef-dense-gauss} and the point-estimator conclusions of Section~\ref{sec:ef-explicit} hold for $\bar G(\widetilde q_n)$. The conditional posterior conclusions of Theorem~\ref{s7:thm:nonsparse} hold for $\widetilde q_n$.
\end{proposition}

The decomposition separates responsibility optimization error $\delta$ from the error $D$ left by unfinished weight and location updates. Both must vanish for the total deficit to vanish; the bounds quantify how the latter error changes the plug-in estimator.

The location-factor part of~\eqref{eq:unprofiled-plugin-comparison} uses that each location factor is sub-Gaussian with variance proxy $c_\pi(N_j+1)^{-1}I_d$. For $N_j\ge1$ this follows from the convex-domain variance bound for the factor without the prior \citep[Proposition~2.1]{BobkovLedoux2000}, the bounded density ratio of the prior, and the fact that every exponential tilt of a location factor is again a location factor; for $N_j<1$ it is Hoeffding's lemma. No smoothness of the prior beyond Section~\ref{sec:model} is used.

\section{Variational posterior asymptotics}\label{sec:posterior}

Alongside the point estimator's variation across datasets studied above, a variational posterior carries conditional randomness for a fixed dataset, which we now study as a random probability measure. We begin with a regular sparse approximation, assumed for general kernels and proved for the standing exponential-family class, before retaining the redundant weights and factor dispersion needed at the finer sparse scale. The dense and critical analyses then return to first-order posterior transportation.

\subsection{Regular coordinates on the sparse tangent space}

On the sparse event, relabeling leaves one active component near each true atom, so the active weights and locations form a regular coordinate vector. A posterior draw nevertheless assigns some mass to redundant components; to isolate the regular coordinates, we normalize its active weights:
\[
\widetilde w_i=w_i\Big/\sum_{j\in\mathcal A_n}w_j.
\]
Let $\xi\in\R^r$, with $r=k_*(d+1)-1$, contain $k_*-1$ free normalized weights and all $k_*$ active locations. Define $\widehat\xi_n^{\rm VI}$ from the normalized active mean weights and location means, let $\widehat q_n^{\rm act}$ be the induced coordinate law, and denote the true vector by $\xi_*$. For
$u=(a_1,\ldots,a_{k_*-1},v_1,\ldots,v_{k_*})$, set $a_{k_*}=-\sum_{i<k_*}a_i$ and $b_i=\pi_i^*v_i$. The density derivative is
\[
\mathcal Du=\frac1{p_{G_*}}\sum_{i=1}^{k_*}
\left\{a_i f_{\theta_i^*}+b_i^\top\nabla f_{\theta_i^*}\right\}.
\]
This derivative maps the regular coordinates onto $\T_{\rm reg}$, with the factors $\pi_i^*$ converting the chart's ordinary location displacements into the tangent's weighted first moments.

Let $s(x)=\nabla_\xi\log p_{G(\xi)}(x)|_{\xi=\xi_*}$ and $I=P_*\{s(X)s(X)^\top\}$ be the regular score and Fisher information, with $I$ positive definite by strong identifiability. The covariance $V_{\rm MF}$ in a regular mean-field Bernstein--von Mises theorem depends on the chosen factorization: for a reverse-KL product approximation to a Gaussian law, the marginal precisions are the corresponding diagonal blocks of the target precision.

Separating parameters from latent allocations can impose a further restriction: under the regularity conditions and scalar-coordinate factorization of \citet[Theorem~1]{HanYang2019}, for example, the limiting parameter covariance is $\{\diag(I_c)\}^{-1}$, where $I_c$ is the complete-data information matrix. Our exponential-family latent-mixture factorization gives $V_{\rm MF}=I_c^{-1}\preceq I_{\rm obs}^{-1}$. Because the abstract theorem also permits other covariance structures, we retain $V_{\rm MF}$ there and state coverage direction by direction.

\begin{assumption}[Regular variational posterior approximation]\label{ass:vbBvM}
Conditionally on the data, after relabeling the active components,
\[
d_{\rm TV}\left(
\widehat q_n^{\rm act}\circ[\sqrt n(\xi-\widehat\xi_n^{\rm VI})]^{-1},
N_r(0,V_{\rm MF})
\right)\xrightarrow{P}0,
\]
and
\[
\sqrt n(\widehat\xi_n^{\rm VI}-\xi_*)
=I^{-1}\frac1{\sqrt n}\sum_{r=1}^n s(X_r)+o_P(1).
\]
In addition, for every $\varepsilon>0$,
\[
\widehat q_n\!\left(\sqrt n\sum_{j\in\mathcal R_n}w_j>\varepsilon\right)\xrightarrow{P}0,
\qquad
\sqrt n\sum_{j\in\mathcal R_n}\bar w_{nj}\xrightarrow{P}0,
\]
where $\mathcal R_n$ is the set of redundant labels after sparse-regime relabeling.
\end{assumption}

Theorem~\ref{s7:thm:regular} verifies Assumption~\ref{ass:vbBvM} for the standing exponential-family class, providing the active-coordinate Gaussian approximation and efficient-center expansion; \citet{HanYang2019,ZhangYang2024} give regular-model comparisons. The redundant-weight conditions already follow from sparse occupancy in Theorem~\ref{thm:phase}, since the mean-weight bound implies conditional negligibility by Markov's inequality.

We say that the sparse-regime relabeling is valid if, for fixed balls $B_i$ around $\theta_i^*$ and some $c>0$, with probability tending to one each $B_i$ contains exactly one label with mean weight at least $c$, and the remaining labels have total mean weight $o_P(n^{-1/2})$. Under Assumption~\ref{ass:occupancy} and~\eqref{eq:rootndensity}, this follows from Theorem~\ref{thm:phase}(i).

For $G\sim\widehat{\mathsf Q}_n^G$, define the random tangent
\[
\mathfrak h_n(G)=\sqrt n\frac{p_G-p_{G_*}}{p_{G_*}}.
\]
Let $\mathcal D^*$ be the Hilbert-space adjoint of $\mathcal D$, defined by $\ip{\mathcal Du}{h}=u^\top \mathcal D^*h$. Then $\Sigma_{\rm MF}=\mathcal DV_{\rm MF}\mathcal D^*$ is the induced covariance operator on $\T_{\rm reg}$. We write $\mathcal N_{\T_{\rm reg}}(m,\Sigma)$ for a Gaussian law supported on this finite-dimensional space, with mean $m$ and covariance operator $\Sigma$. Put
\[
\widehat h_{n,\rm reg}=\mathcal D\sqrt n(\widehat\xi_n^{\rm VI}-\xi_*).
\]
Under the assumptions below, the regular tangent $\widehat h_{n,\rm reg}$ approximates the exact finite-sample density difference in the sense that $\|\widehat h_n^{\rm VI}-\widehat h_{n,\rm reg}\|_*=o_P(1)$, while belonging to $\T_{\rm reg}$ itself.

\begin{theorem}[Conditional density and transportation laws]\label{thm:fullvb}
Suppose Assumptions~\ref{ass:geom}--\ref{ass:strongid} hold, $\phi_0<\kappa$, the sparse-regime relabeling is valid with probability tending to one, and Assumption~\ref{ass:vbBvM} holds. Then, in bounded-Lipschitz distance on probability measures over $L^2(P_*)$,
\[
d_{\BL}\left(
\widehat{\mathsf Q}_n^G\circ\mathfrak h_n^{-1},
\mathcal N_{\T_{\rm reg}}(\widehat h_{n,\rm reg},\Sigma_{\rm MF})
\right)\xrightarrow{P}0.
\]
As a random probability measure,
\[
\widehat{\mathsf Q}_n^G\circ\mathfrak h_n^{-1}
\weakto
\mathcal N_{\T_{\rm reg}}(H_{\rm reg},\Sigma_{\rm MF}),
\]
where the center $H_{\rm reg}=\Pi_{\T_{\rm reg}}\W$ is itself random under repeated sampling.
\label{cor:fullW}
For transportation, let $\widehat A_n$ be the mass coordinate of $\widehat h_{n,\rm reg}$, and let $Z_A$ be the mass-coordinate projection of an auxiliary Gaussian element with covariance $\Sigma_{\rm MF}$, independent of the data. Then
\[
d_{\BL}\left(
\widehat{\mathsf Q}_n^G\circ[\sqrt n W_2^2(\cdot,G_*)]^{-1},
\cL\{M_*(\widehat A_n+Z_A,0)\mid X^n\}
\right)\xrightarrow{P}0.
\]
Consequently, as random probability measures, these conditional laws converge in distribution to
\[
\cL\{M_*(A_<+Z_A,0)\mid A_<\},
\]
where $A_<$ is the mass coordinate of $H_{\rm reg}$ and $Z_A$ is independent of the limiting sampling process. The finite-sample approximation is convergence in probability; the random-limit statement is convergence in distribution.

\end{theorem}

For natural exponential families satisfying the standing assumptions, Theorem~\ref{thm:sd-fullsparse} verifies the sparse joint profile and Proposition~\ref{prop:random-penalty} gives $H_<^\dagger=\Pi_{\T_{\rm reg}}\W=H_{\rm reg}$ almost surely. Thus the posterior center and the point-estimator limit are the same efficient regular Gaussian element.

The center in this result varies across datasets and has the efficient sampling covariance under Assumption~\ref{ass:vbBvM}; for a fixed dataset, $\Sigma_{\rm MF}$ instead describes the fitted law's spread around that center. These covariances need not coincide after sparse reduction, and their directional variance ratio determines the credible-interval coverage studied in Section~\ref{subsec:coverage}.

For a one-component truth, the vanishing mass coordinate makes this first-order transportation limit degenerate. To obtain the finer law, we first make the active covariance and redundant factor limits explicit for the exponential-family class.

\paragraph{Exponential-family factor limits.}
The abstract covariance above becomes explicit after specializing the factors to the exponential-family model.
Put $p_i=\pi_i^*$, $I_i=\nabla^2A(\theta_i^*)$, and
$M=\diag(p_1,\ldots,p_{k_*-1})-p_{1:k_*-1}p_{1:k_*-1}^\top$.
Using the ordinary-location chart map $\mathcal D$ defined above, with observed information $I_{\rm obs}=I$, the mean-field covariance takes the form
\begin{equation}
 V_o=\operatorname{blockdiag}\{M,(p_i I_i)^{-1}_{i\le k_*}\}.        \label{eq:s7-1}
\end{equation}
For the mass-scaled local chart $b_i=p_i v_i$, put
$J_{\rm chart}=\operatorname{blockdiag}(\operatorname{Id}_{k_*-1},p_1\operatorname{Id}_d,\ldots,p_{k_*}\operatorname{Id}_d)$.
Then
\begin{equation}
 V_b=J_{\rm chart}V_oJ_{\rm chart}^\top=\operatorname{blockdiag}\{M,(p_i I_i^{-1})_{i\le k_*}\},
 \quad I_b=J_{\rm chart}^{-\top}I_{\rm obs}J_{\rm chart}^{-1},\quad\mathcal D_b=\mathcal D J_{\rm chart}^{-1}.  \label{eq:s7-2}
\end{equation}
Thus the induced covariance $\Sigma=\mathcal D V_o\mathcal D^*$ is identical in the two charts. When $k_*=1$ omit the mass block.

Appendix~\ref{app:posterior-tools} combines the active Gaussian limit with redundant Gamma weights and the actual redundant location laws in a joint total-variation approximation. Uniformity over bounded redundant counts and interior active modes, together with stability under a vanishing total deficit, supplies the explicit regular posterior law below.

The factor approximation now supplies the regular posterior law without an additional assumption. When there is one true atom, its degenerate first-order transportation law leads to the finer result that follows.

\begin{theorem}[Sparse exponential-family posterior and regular covariance]\label{s7:thm:regular}
For global sparse exponential-family optima, every fixed $d,k,k_*$, Assumption~\ref{ass:vbBvM} holds with \eqref{eq:s7-1} in the ordinary-location chart, or \eqref{eq:s7-2} in its mass-scaled chart. The conditional density law and several-atom mass-flow law in Theorem~\ref{thm:fullvb} therefore hold without that additional posterior assumption in this exponential-family class, including for any mean-field fit with vanishing total ELBO deficit.
\end{theorem}

\subsection{Finer sparse laws and posterior summaries}

For one true atom, the regular density law does not capture the redundant components' contribution to transportation. Retaining their weights and locations yields the following joint approximation at the finer scale.

\begin{theorem}[Finer sparse posterior law for one true atom]\label{s7:thm:finer}
Let $k_*=1$, $I=\nabla^2A(\theta_0)$, $S=T-\nabla A(\theta_0)$ and $z_n=\sqrt n(\mu_{\rm act}-\theta_0)$. Conditional on the observed redundant counts and location factors $(m_{nj},Q_{nj})$, take independent
\[
 V_n\sim N_d(z_n,I^{-1}),\quad R_{nj}\sim\operatorname{Gamma}(\phi_0+m_{nj},1),
 \quad U_{nj}\sim Q_{nj}.
\]
For global optima or vanishing-total-deficit fits, the joint conditional law of the density tangent and $nW_{2,H}^2$ is within $o_P(1)$ bounded-Lipschitz distance of
\begin{equation}
 \mathcal K_n=\mathcal L\left(V_n^\top S,
 \|V_n\|_H^2+\sum_{j\,\rm red}R_{nj}\|U_{nj}-\theta_0\|_H^2\right). \label{eq:s7-3}
\end{equation}
The observed-factor approximation holds along the full sequence, whereas its random limiting kernels are obtained along joint subsequences of the maximizing pairs and the sampling center; selections may depend on that center and on one another.
\end{theorem}

The conditional law describes random mixing measures drawn from the variational posterior. A different summary averages those measures first; the next proposition compares that posterior mean measure with the plug-in estimator and gives its finer loss for one true atom.

\begin{proposition}[Posterior mean measure]\label{s7:prop:mean}
For exactly profiled factors at any responsibilities the relative predictive-versus-plug-in density norm and $W_2^2(G^{\rm av},\bar G)$ are at most $C/n$. For arbitrary factors their bounds become $C(1+D)^2/n$, with $D$ their total global-factor profiling KL. For one truth the squared-loss difference is nonnegative and has the same bound. For sparse vanishing-deficit fits,
\begin{equation}
 nW_{2,H}^2(G_n^{\rm av},\delta_{\theta_0})=
 \|z_n\|_H^2+\tr(HI^{-1})+
 \sum_{j\,\rm red}(\phi_0+m_{nj})E_{Q_{nj}}\|U-\theta_0\|_H^2+o_P(1). \label{eq:s7-5}
\end{equation}
The mean measure and plug-in have agreeing relative densities at root-$n$ scale in every established regime and, for several truths, the same first-order mass-flow limit.
\end{proposition}

The sparse one-atom Gaussian model makes the distinction among the three summaries explicit. Table~\ref{tab:posterior-summaries} collects their density and finer transportation laws at a unique selected count.

\begin{table}[t]\centering
\caption{Centered Gaussian sparse posterior summaries at a unique selected count.}\label{tab:posterior-summaries}
\begin{tabular}{lll}\toprule Summary & Density & Finer squared loss\\\midrule
Plug-in & $Z_1x$ & $Z_1^2$\\
Mean measure & $Z_1x$ & $Z_1^2+1+(\phi_0+m_*)EU_{m_*}^2$\\
Posterior draw & $(Z_1+Z)x$ & $(Z_1+Z)^2+R_{m_*}U_{m_*}^2$\\\bottomrule\end{tabular}\end{table}

In this comparison, averaging retains factor variances, whereas a posterior draw retains both regular Gaussian and redundant-factor randomness. Its observed-count approximation remains valid at ties; convergence to a uniquely selected limiting kernel is conditional on count uniqueness.

These sparse results isolate the uncertainty of active coordinates after redundant weights empty. In the other regimes, the fitted center can also retain splitting or nonlocal mass, which changes the transportation calculation.

Allocation draws retain a different source of uncertainty: bounded redundant
expected counts produce rare categorical events across observations.
Their conditional law is determined by the observed counts even at ties. Thus a redundant label can retain a nondegenerate random allocation count even though its weight vanishes; when its expected count tends to $m>0$, its conditional count law approaches $\operatorname{Pois}(m)$.

\begin{proposition}[Poisson redundant counts]\label{s7:prop:poisson}
For sparse exponential-family fits with any fixed $d,k,k_*$ and vanishing total
ELBO deficit, let $K_{nj}=\sum_l\mathbf1\{Z_l=j\}$ and
$m_{nj}=\sum_lr_{lj}$ for each redundant label. Conditionally on the data,
\[
 d_{\TV}\left(\mathcal L_q((K_{nj})_{j\,\rm red}),
              \bigotimes_{j\,\rm red}\operatorname{Pois}(m_{nj})\right)\xrightarrow{P}0.
\]
The allocation vector and global parameter draws are conditionally independent
under the mean-field law. Along every subsequence on which the observed mean
vector converges in distribution, the corresponding product-Poisson random
kernels converge in distribution jointly with that vector.
\end{proposition}

\subsection{Dense and critical posterior laws}

Outside the sparse regime, singular directions remain in the selected center. The conditional fluctuation is nevertheless regular at first order, so transportation requires retaining that center's singular coordinates.

\begin{theorem}[First-order conditional posterior around a selected tangent]\label{s7:thm:nonsparse}
For global exponential-family optima in the dense and critical regimes with any fixed true order, the conditional density law satisfies
\begin{equation}
 d_{\rm BL}\left(\mathcal L_q\{\sqrt n(p_G-p_*)/p_*\},
             \mathcal N(\widehat h_n,\Sigma)\right)\to0
 \quad\hbox{in sampling probability},                    \label{eq:s7-8}
\end{equation}
where $\Sigma=\mathcal D V_o\mathcal D^*$ on the regular space and $\widehat h_n$ is the selected plug-in tangent, possibly outside that space. The Gaussian fluctuation is regular, while singular coordinates remain conditionally fixed at this first order. In the dense several-atom regime its posterior first-order transport kernel is
\begin{equation}
 \mathcal L\{\sum_i\tr\widehat C_{ni}+M_*(\widehat\alpha_n+Z_A,0)\mid X^n\}, \label{eq:s7-9}
\end{equation}
using asymptotically equivalent measurable merging coordinates and the mass block of the auxiliary Gaussian. For one truth, dense or critical, the posterior $\sqrt nW_2^2$ law is conditionally degenerate at the plug-in first-order loss, up to $o_P(1)$ bounded-Lipschitz distance. These assertions transfer to vanishing-total-deficit laws via global-factor KL and Propositions~\ref{prop:optimization-error} and~\ref{prop:profiling-stability}.
\label{cor:critical-posterior}
At criticality, let $\widetilde h_n\in\T_k$ be a measurable canonical tangent equivalent to that plug-in tangent in $L^2$ up to $o_P(1)$. If $Z_{\rm reg}\sim N_{\T_{\rm reg}}(0,\Sigma)$ is auxiliary and independent of the data, then
\[
 d_{\rm BL}\left(\mathcal L_q\{\sqrt n W_2^2(G,G_*)\},
 \mathcal L\{\Omega(\widetilde h_n+Z_{\rm reg})\mid X^n\}\right)\longrightarrow0
\]
in sampling probability, with the same conclusion for vanishing-total-deficit fits. 

\end{theorem}

\subsection{Coverage and observable-mean calibration}\label{subsec:coverage}

For active parameters, interval coverage depends on the conditional spread relative to the sampling covariance of the center. The information comparison makes this relationship explicit.

\begin{proposition}[Missing-information covariance order]\label{s7:prop:order}
In either chart \eqref{eq:s7-1} or \eqref{eq:s7-2}, $V_{\rm MF}=I_c^{-1}\preceq I_{\rm obs}^{-1}$, with equality for one true atom and with $I_c=\operatorname{blockdiag}\{M^{-1},(p_i I_i)_i\}$ in ordinary coordinates. 
\end{proposition}

Their directional variance ratio gives the following coverage formula.

\begin{corollary}[Coverage of regular credible intervals]\label{s7:cor:coverage}
Under Assumption~\ref{ass:vbBvM}, let $\ell$ be a nonzero regular chart functional, $v_q=\ell^\top V_{\rm MF}\ell>0$ and $v_f=\ell^\top I^{-1}\ell>0$. For $0<\alpha<1$, the central equal-tailed variational interval $\mathrm{CI}_n(\ell)$ has endpoints
\[
 \ell^\top\widehat\xi_n^{\rm VI}\ \pm\ z_{1-\alpha/2}\sqrt{v_q/n}+o_P(n^{-1/2}),
\]
and frequentist coverage
\begin{equation}\label{eq:coverage}
 \Pp\{\ell^\top\xi_*\in\mathrm{CI}_n(\ell)\}\longrightarrow
 2\Phi\{z_{1-\alpha/2}\sqrt{v_q/v_f}\}-1.
\end{equation}
For sparse exponential-family fits satisfying the standing assumptions the posterior approximation holds by Theorem~\ref{s7:thm:regular}, $v_q\le v_f$, and equality holds for one true atom.
\end{corollary}

\paragraph{The overall Gaussian mixture mean.}\label{sec:gaussian-mean-coverage}

The preceding intervals concern active coordinates. In a Gaussian location mixture, the overall mixture mean is also the mean of the observable distribution; its uncertainty can be calibrated even when the fitted mixing measure has a singular limit. Write $\mu(G)=\int u\,dG(u)$ and $\widehat\mu_n=E_{\widehat q_n}\mu(G)=\mu(\bar G(\widehat q_n))$.

\begin{proposition}[Overall mean in all Gaussian regimes]\label{prop:gaussian-mixture-mean}
Let $X_i\stackrel{\rm iid}{\sim}N(0,1)$, fit two unit-variance Gaussian location components on $[-M,M]$, and use the symmetric $\operatorname{Beta}(\phi_0,\phi_0)$ weight prior and centered truncated Gaussian component prior of scale $\tau$, with $M,\tau,\phi_0>0$ fixed. Suppose either the weight and location factors are exactly profiled and the total ELBO deficit is $O_P(1)$, or the total deficit is $o_P(1)$ with arbitrary mean-field factors. Then, in each occupancy regime,
\[
 \sqrt n(\widehat\mu_n-\bar X_n)\xrightarrow{P}0,\qquad
 d_{\rm BL}\bigl(\mathcal L_{\widehat q_n}\{\sqrt n(\mu(G)-\widehat\mu_n)\},N(0,1)\bigr)\xrightarrow{P}0.
\]
For every fixed $0<\alpha<1$, the central equal-tailed variational credible interval has endpoints $\widehat\mu_n\pm z_{1-\alpha/2}/\sqrt n+o_P(n^{-1/2})$ and frequentist coverage tending to $1-\alpha$.
\end{proposition}

The result concerns the observable mean: its first-order behavior remains regular while transportation of the latent mixing measure can have a non-Gaussian limit. Calibration holds across all three occupancy regimes, with a bounded objective deficit for profiled factors and a vanishing total deficit for general mean-field factors.

\section{Numerical experiments}\label{sec:experiments}
The preceding theorems establish transportation laws across occupancy regimes and numbers of true atoms, and distinguish variational uncertainty from sampling variation. We examine their finite-sample approximation in Gaussian and Poisson mixtures under the symmetric-weight, common-prior model, moving from one-atom regime comparisons to several-atom selection and finally to posterior coverage. The appendices provide the complete designs and reported grids, together with the reference calculations used to compare finite-sample behavior with the limiting laws.

\subsection{Occupancy regimes and prior dependence}

We begin with the one-atom setting, where changes of occupancy regime and component prior can be compared without between-atom mass transfer.

\paragraph{Setup.} The regime comparison fits two unit-variance Gaussian components to $N(0,1)$ data with symmetric Dirichlet parameters $\phi_0=0.5,1,1.5$. The common component prior is the centered truncated Gaussian on $[-3,3]$ with scale one. The sparse-prior comparison keeps the kernel variance fixed and changes the common prior, with truth $\theta_0=0.7$ and $\phi_0=0.5$. For each fit we select the best of 30 initializations, using the regime grids and replication counts given in Appendix~\ref{sec:app-regimes}; Appendix~\ref{app:ef-numerics} specifies the prior densities and the variance, dimension and order comparisons.

\begin{figure}[t]\centering
\includegraphics[width=\linewidth]{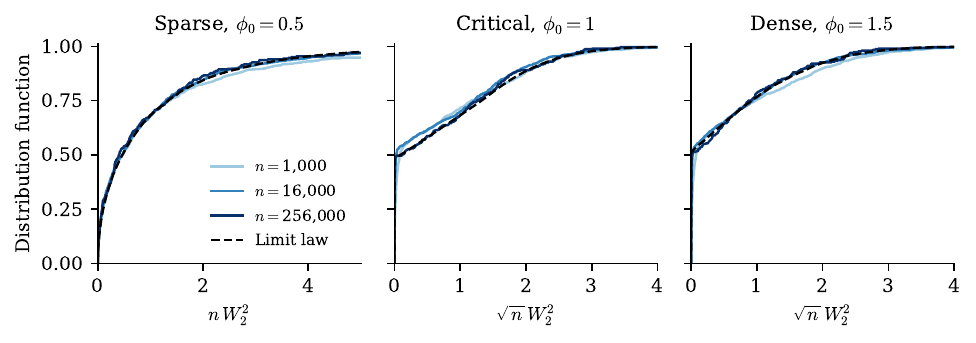}
\caption{Transportation distributions in the sparse, critical and dense Gaussian regimes. The sparse panel uses $nW_2^2$; the critical and dense panels use $\sqrt nW_2^2$. Solid curves correspond to the sample sizes in the legend and dashed curves to the limiting distributions; jumps at the origin represent the limiting mass at zero. The critical reference uses 200,000 Gaussian draws; Appendix~\ref{sec:app-critical} reports its atom estimate and branch diagnostics.}\label{fig:estimator-laws}
\end{figure}

Figure~\ref{fig:estimator-laws} compares fitted transportation distributions with Theorems~\ref{thm:explicitsparse}, \ref{thm:explicitcritical} and~\ref{thm:explicitdense}, using the root-$n$ Wasserstein scale for sparse fits and the fourth-root scale for critical and dense fits. The comparison examines both the change of transportation scale across regimes and the distribution selected within each regime. In the critical and dense regimes, separate branch diagnostics assess the zero atom. Table~\ref{tab:app-laws} reports transportation quantiles and CDF distances.

\begin{figure}[t]\centering
\includegraphics[width=\linewidth]{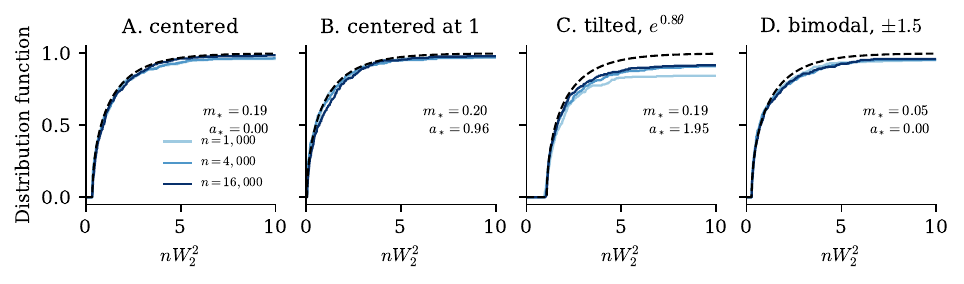}
\caption{Sparse $nW_2^2$ distributions for truth $\theta_0=0.7$ under common component priors A--D: Gaussian centered at zero, Gaussian centered at one, exponential tilt and symmetric bimodal. Solid curves give the fitted distributions and dashed curves the predicted laws; $(m_*,a_*)$ is the reference count and redundant mean. All fits retain symmetric Dirichlet weights.}\label{fig:ext-sparse-prior}
\end{figure}

Within the sparse regime, changing the common prior changes the maximizing redundant count and factor mean, and thus their contribution to the finer transportation law. Figure~\ref{fig:ext-sparse-prior} compares centered, shifted, tilted and bimodal component priors, with profile targets and fitted diagnostics in Table~\ref{tab:ext-sparse-prior}. Critical Gaussian references use 200,000 draws; their atom estimates and separate finite-sample branch diagnostics are given in Appendix~\ref{sec:app-critical}. At $n=16{,}000$, fitted critical branches agree with their finite-sample score targets in $96$--$98\%$ of datasets (Table~\ref{tab:app-critical}).

\subsection{Several true atoms}

After the one-atom comparisons, the next studies introduce regular mass fluctuations and coupling between splits at distinct true atoms.

\paragraph{Setup.} The critical Poisson experiment fits $k=3$ labels to an equal-weight mixture with component means $2$ and $8$, using $\phi_0=1$ and a common Jeffreys prior on $[1,12]$. The dense Gaussian experiment fits $k=4$ labels in dimension two to equal-weight components with means $(-s/2,0)$ and $(s/2,0)$, with $s=1.5$, $\phi_0=3$ and a common centered Gaussian component prior. Each reported cell uses 300 datasets, with both reference constructions and the additional Gaussian separation specified in Appendix~\ref{sec:app-atoms}.

\begin{figure}[t]\centering
\begin{minipage}[t]{.49\linewidth}\centering
\textbf{A. Critical Poisson mixture}\par\smallskip
\includegraphics[width=\linewidth]{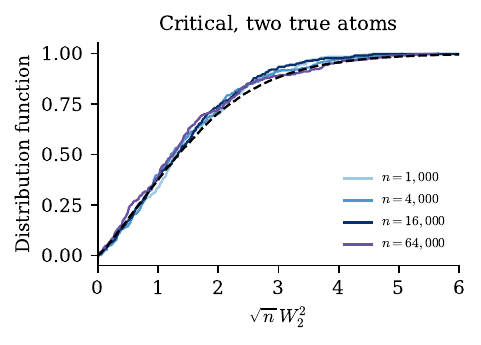}
\end{minipage}\hfill
\begin{minipage}[t]{.49\linewidth}\centering
\textbf{B. Dense Gaussian mixture}\par\smallskip
\includegraphics[width=\linewidth]{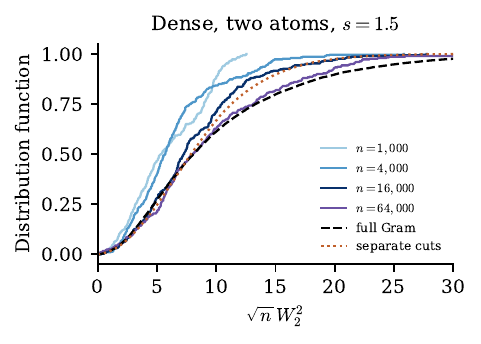}
\end{minipage}
\caption{Transportation distributions with several true atoms. Left: fitted critical losses and the penalized Gaussian reference. Right: fitted dense losses, the full-Gram reference and the comparison obtained from separate eigenvalue cuts.}\label{fig:multiatom-limits}
\end{figure}

Moving to several true atoms changes both reference laws in Figure~\ref{fig:multiatom-limits}. At criticality, regular mass fluctuations remove the zero atom by Theorem~\ref{next:thm:criticalmulti}; in the dense regime, the full Gram matrix couples regular fluctuations and splits across atoms, a dependence omitted by separate eigenvalue cuts. At separation $s=1.5$, the median reaches $8.04$ against reference $8.05$, and the full-Gram gap falls from $0.300$ to $0.063$. At $s=1$, convergence is slower: the gap falls from $0.630$ to $0.189$; both reference constructions are compared in Appendix~\ref{sec:app-atoms}. The two-atom critical Poisson gaps stay within the sampling bound. Appendices~\ref{sec:app-atoms} and~\ref{sec:app-starts} report all settings, including both separations and both reference laws.

\subsection{Posterior covariance and coverage}

The distributional comparisons above concern point estimates. We now compare conditional uncertainty with repeated-sampling variation through the directional coverage predictions.

\paragraph{Setup.} The sparse overfitted coverage experiment uses equal-weight Poisson components with means $(2,8)$ and Gaussian components with means $\pm1.5$. Both fits use $k=3$, $\phi_0=0.5$ and a common uniform component prior. For each cell, 1000 datasets at $n\in\{1000,4000,16{,}000\}$ are used to assess one active weight and the active natural locations, with interval constructions and the correctly specified baseline given in Appendix~\ref{sec:app-posterior}.

\begin{figure}[t]\centering
\includegraphics[width=\linewidth]{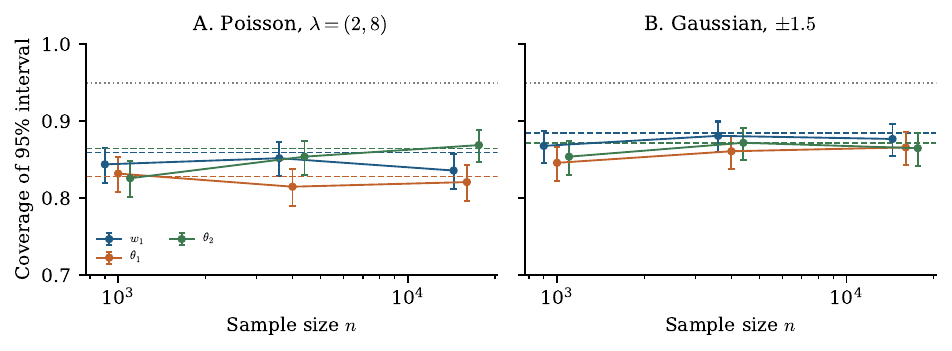}
\caption{Directional coverage of variational credible intervals in sparse overfitted mixtures. A: Poisson components. B: Gaussian components. Colored reference lines give the directional limiting coverages; the dotted line marks nominal coverage.}\label{fig:coverage}
\end{figure}

For uncertainty quantification, the relevant comparison is between conditional and sampling variance: their directional ratio determines limiting credible-interval coverage in Corollary~\ref{s7:cor:coverage}. Figure~\ref{fig:coverage} compares fitted coverage with these predictions. Tables~\ref{tab:fu-coverage-baseline} and~\ref{tab:fu-coverage-overfit} report conditional and sampling variances. At $n=16{,}000$, five of six overfitted coverage intervals contain the theoretical limit. In the separate one-atom study, all five Wilson intervals excluding nominal coverage occur at $n\le4{,}000$; both intervals at $n=16{,}000$ contain nominal coverage (Table~\ref{tab:app-sparsecov}).

The experimental appendix also covers conditional transportation kernels, posterior-mean corrections and directional coverage, with critical prior comparisons in Appendix~\ref{sec:app-critical-prior-profiles} and optimization diagnostics in Appendix~\ref{sec:app-optimization}.

\FloatBarrier

\section{Discussion}\label{sec:implications}

Beyond emptying and merging rates, the weak limits identify the selected configurations and their transportation laws: root-$n$ Wasserstein behavior for one sparse truth, and fourth-root behavior with several truths.

For posterior inference, Equation~\eqref{eq:coverage} quantifies the directional effect of $I_c^{-1}\preceq I_{\rm obs}^{-1}$, with equality for one true atom. Even then, redundant-factor dispersion contributes at order $n^{-1}$ to transportation; factor means hide the dispersion retained by posterior mean measures and draws (Table~\ref{tab:posterior-summaries}). Proposition~\ref{s7:prop:poisson} gives the allocation-count limit at unique selection and an observed-count approximation at ties, where smaller-order terms govern selection. Linear response, sandwich corrections and variational weighted likelihood bootstrap methods address calibration under their respective assumptions \citep{GiordanoBroderickJordan2018,WestlingMcCormick2019,HanYang2019}; applying them here requires analysis of the actual latent-variable variational family.

Optimization accuracy is measured by total ELBO deficit: tightness preserves the stated exponential-family localization and occupancy bounds, while a vanishing deficit preserves the sharper laws, including for unprofiled factors. Equation~\eqref{eq:dense-optimization-general} quantifies this distinction, and~\eqref{eq:fixed-error-example} shows how a fixed tolerance changes the transportation limit. The softmax grid certificate of Proposition~\ref{prop:ef-grid-certificate} is a global guarantee. Coordinate-ascent VI can have different local fixed points \citep{PlummerEtAl2025}; Appendix~\ref{sec:app-starts} compares initializations.

Extensions to varying dimension, orders or priors, and to truths approaching the boundary or merging with $n$, require uniform analysis. Approaching the occupancy threshold likewise requires uniform objective control. Boundary truths restrict tangents; location--scale mixtures can violate second-order strong identifiability through derivative cancellations \citep{HoNguyen2016b,HoNguyen2019}, requiring higher-order geometry. Growing orders change component budgets and secant entropy; structured variational families can change occupancy costs and residual profiles.

The support-wide program allows transfers through atoms with unchanged net mass (Proposition~\ref{prop:transport-dual}). Together, variational selection and sequential transportation identify the joint density and mixing-measure limits in all three regimes.

\clearpage
\def\MainPaperCompilation{1}
\ifdefined\MainPaperCompilation
\else
\documentclass[11pt]{article}
\usepackage[margin=1in]{geometry}
\usepackage{amsmath,amssymb,amsthm,mathtools,bm}
\usepackage{booktabs,array,multirow}
\usepackage{titletoc}
\usepackage{enumitem}
\usepackage{xr-hyper}
\usepackage{hyperref}
\usepackage{graphicx}
\usepackage{needspace}
\usepackage{tikz}
\usetikzlibrary{positioning,arrows.meta}
\usepackage{xcolor}
\usepackage[authoryear,round]{natbib}
\usepackage[T1]{fontenc}
\usepackage{lmodern}

\hypersetup{colorlinks=true,citecolor=blue,linkcolor=black,urlcolor=blue,
  pdftitle={Weak Limits for Variational Inference in Overfitted Mixture Models},
  pdfauthor={Nhat Ho}}
\setlength{\emergencystretch}{3em}
\setlength{\parindent}{1.5em}
\setlength{\parskip}{0.15em}

\newtheorem{theorem}{Theorem}[section]
\newtheorem{proposition}[theorem]{Proposition}
\newtheorem{lemma}[theorem]{Lemma}
\newtheorem{corollary}[theorem]{Corollary}
\newtheorem{assumption}[theorem]{Assumption}
\newtheorem{definition}[theorem]{Definition}
\theoremstyle{remark}
\newtheorem{example}[theorem]{Example}
\newtheorem{remark}[theorem]{Remark}

\newcommand{\Pstar}{P_*}
\newcommand{\pstar}{p_{G_*}}
\newcommand{\Gstar}{G_*}
\newcommand{\E}{\mathbb E}
\newcommand{\Pp}{\mathbb P}
\newcommand{\R}{\mathbb R}
\newcommand{\T}{\mathcal T}
\newcommand{\Q}{\mathcal Q}
\newcommand{\Hh}{\mathcal H}
\newcommand{\W}{\mathbb W}
\newcommand{\V}{\mathcal V}
\newcommand{\cO}{\mathcal O}
\newcommand{\cP}{\mathcal P}
\newcommand{\cL}{\mathcal L}
\newcommand{\cM}{\mathcal M}
\newcommand{\cK}{\mathcal K}
\newcommand{\norm}[1]{\left\lVert #1\right\rVert}
\newcommand{\ip}[2]{\left\langle #1,#2\right\rangle_*}
\newcommand{\tr}{\operatorname{tr}}
\newcommand{\rank}{\operatorname{rank}}
\newcommand{\diag}{\operatorname{diag}}
\newcommand{\KL}{\operatorname{KL}}
\newcommand{\TV}{\operatorname{TV}}
\newcommand{\BL}{\operatorname{BL}}
\newcommand{\argmax}{\operatorname*{arg\,max}}
\newcommand{\argmin}{\operatorname*{arg\,min}}
\newcommand{\dist}{\operatorname{dist}}
\newcommand{\supp}{\operatorname{supp}}
\newcommand{\weakto}{\rightsquigarrow}

\IfFileExists{main.aux}{\externaldocument{main}}{\externaldocument{build/main}}

\begin{document}
\fi
\newenvironment{restated}[2]{\par\medskip\noindent\textbf{#1} (#2)\textbf{.}\ \itshape\ignorespaces}{\par\medskip}

\providecommand{\cN}{\mathcal N}
\providecommand{\cZ}{\mathcal Z}
\providecommand{\cB}{\mathcal B}
\providecommand{\G}{\mathbb G}
\providecommand{\vol}{\operatorname{vol}}
\providecommand{\Cov}{\operatorname{Cov}}
\providecommand{\pen}{\operatorname{pen}}
\providecommand{\step}[1]{\par\medskip\noindent\textit{#1}\enspace}

\makeatletter
\newcommand{\appendixtoolheading}[1]{\subsection*{#1}\protected@edef\@currentlabel{\thesection}}
\makeatother

\appendix
\startcontents[appendices]
\section*{\centering Appendices}
\pdfbookmark[0]{Appendices}{appendix-contents}
The proofs follow the order of the main results. Appendices~\ref{app:prelim}--\ref{app:transport} develop the general theory; Appendix~\ref{app:ef} gives the exponential-family proofs; Appendices~\ref{app:explicit} and~\ref{app:fullvb} treat Gaussian specializations and posterior laws. Appendix~\ref{app:auxiliary} collects auxiliary results, and Appendix~\ref{app:experiments} contains the numerical experiments.

\begingroup
\footnotesize
\setlength{\parskip}{0pt}
\linespread{1}\selectfont
\titlecontents{section}[1.8em]{\Needspace{12\baselineskip}\addvspace{.6ex}\bfseries}{\contentslabel{1.8em}}{}{\hfill\contentspage}
\titlecontents{subsection}[4.2em]{}{\contentslabel{2.8em}}{}{\titlerule*[.5pc]{.}\contentspage}
\printcontents[appendices]{}{1}{\setcounter{tocdepth}{2}}
\endgroup
\clearpage

\section{Preliminary likelihood and empirical-process lemmas}\label{app:prelim}

This appendix collects the likelihood and empirical-process lemmas used in Appendices~\ref{app:proofs}--\ref{app:explicit}. They follow the companion MLE analysis of \citet{LePhamRinaldoHo2026}: Lemmas~\ref{lem:exact-secant}, \ref{lem:inverse}, and~\ref{lem:secantdonsker} correspond to their Lemmas~A.2, A.3, and~A.5, and Lemma~\ref{lem:laq} to their Lemma~B.2.

The companion notation $p$ for the true order is $k_*$ here. Our compact convex parameter set, interior distinct truths and positive weights agree with theirs; Assumptions~\ref{ass:smooth}, \ref{ass:id} and~\ref{ass:strongid} imply their Assumptions~2.1--2.3, respectively. In particular, the relative $L^{2+\varpi}$ derivative envelope and the order-$2k$ strong-identifiability condition coincide. We cite the common results below and give the additional bounds used by the variational analysis.

These mixture-model lemmas do not use the prior or variational factorization. Put $R_\Theta:=\operatorname{diam}(\Theta)$ and represent $G\in\cO_k(\Theta)$ by $k$ labels, $G=\sum_{j=1}^k\pi_j\delta_{\theta_j}$, $\pi_j\ge0$, $\sum_{j=1}^k\pi_j=1$,
where zero weights are allowed. Fix a measurable nearest-true-atom map $\iota:\Theta\to\{1,\ldots,k_*\}$ with a deterministic tie-breaking rule, and put
\[
i_j=\iota(\theta_j),\qquad e_j=\theta_j-\theta_{i_j}^*,\qquad r_j=\norm{e_j},\qquad
u_j=\begin{cases}e_j/r_j,&r_j>0,\\ \text{any fixed unit vector},&r_j=0.\end{cases}
\]
The cluster mass and first-moment discrepancies are
\begin{equation}\label{eq:abdef}
a_i(G)=\sum_{j:i_j=i}\pi_j-\pi_i^*,\qquad
b_i(G)=\sum_{j:i_j=i}\pi_je_j,\qquad i=1,\ldots,k_*,
\end{equation}
and the local discrepancy is
\begin{equation}\label{eq:Ddef}
D(G)=\sum_{i=1}^{k_*}|a_i(G)|+\sum_{i=1}^{k_*}\norm{b_i(G)}+\sum_{j=1}^k\pi_jr_j^2.
\end{equation}
For $i\le k_*$ let $\mathcal R_i=\{(r,u)\in[0,R_\Theta]\times\mathbb S^{d-1}:\theta_i^*+ru\in\Theta\}$, a compact set, and for $(r,u)\in\mathcal R_i$ with $r>0$ define the second-order secant
\[
Q_{i,r,u}=\frac{f_{\theta_i^*+ru}-f_{\theta_i^*}-r\,u^\top\nabla f_{\theta_i^*}}{r^2},
\qquad
Q_{i,0,u}=\frac12u^\top\nabla^2f_{\theta_i^*}u .
\]

\begin{lemma}[Exact second-order secant decomposition]\label{lem:exact-secant}
Under Assumptions~\ref{ass:geom} and~\ref{ass:smooth}, the following hold for every $i\le k_*$.
\begin{enumerate}[label=(\roman*)]
\item For every $(r,u)\in\mathcal R_i$,
\begin{equation}\label{eq:Qintegral}
Q_{i,r,u}=\int_0^1(1-s)\,u^\top\nabla^2 f_{\theta_i^*+sru}\,u\,ds .
\end{equation}
\item For every $G\in\cO_k(\Theta)$,
\begin{equation}\label{eq:secantapp}
p_G-p_{G_*}=\sum_{i=1}^{k_*}a_i(G)f_{\theta_i^*}+\sum_{i=1}^{k_*}b_i(G)^\top\nabla f_{\theta_i^*}+\sum_{j=1}^k\pi_jr_j^2\,Q_{i_j,r_j,u_j}.
\end{equation}
\item With $C_Q:=1+R_\Theta$, pointwise in $x$ and for all $(r,u),(r',u')\in\mathcal R_i$,
\begin{align}
\left|\frac{Q_{i,r,u}}{p_{G_*}}\right|&\le\frac F2,\label{eq:Qbound}\\
\left|\frac{Q_{i,r,u}-Q_{i,r',u'}}{p_{G_*}}\right|&\le C_QF\bigl\{|r-r'|+\norm{u-u'}\bigr\}.\label{eq:Qlip}
\end{align}
\item For every $\Delta$ with $\theta_i^*+\Delta\in\Theta$,
\begin{equation}\label{eq:taylor3}
\left|\frac{f_{\theta_i^*+\Delta}-f_{\theta_i^*}-\Delta^\top\nabla f_{\theta_i^*}-\frac12\Delta^\top\nabla^2f_{\theta_i^*}\Delta}{p_{G_*}}\right|
\le\frac F6\norm{\Delta}^3 .
\end{equation}
\end{enumerate}
\end{lemma}

\begin{proof}
The decomposition is \citet[Lemma~A.2]{LePhamRinaldoHo2026}; its integral representation~\eqref{eq:Qintegral} and Assumption~\ref{ass:smooth} give the envelope and continuity estimates
\begin{align*}
 |Q_{i,r,u}|/p_{G_*}&\le F\int_0^1(1-s)\,ds=F/2,\\
 |Q_{i,r,u}-Q_{i,r',u'}|/p_{G_*}
 &\le F\int_0^1(1-s)\{s|r-r'|+(sR_\Theta+2)\|u-u'\|\}\,ds\\
 &=F\{|r-r'|/6+(1+R_\Theta/6)\|u-u'\|\}.
\end{align*}
The third-order remainder satisfies
\[
 R_3(\Delta)=\frac12\int_0^1(1-s)^2
 \nabla^3f_{\theta_i^*+s\Delta}[\Delta,\Delta,\Delta]\,ds,
 \qquad \frac{|R_3(\Delta)|}{p_{G_*}}\le\frac{F\|\Delta\|^3}{6}.
\]
\end{proof}

Since $F\in L^2(P_*)$, \eqref{eq:Qlip} implies that $(r,u)\mapsto Q_{i,r,u}/p_{G_*}$ is Lipschitz from $\mathcal R_i$ into $L^2(P_*)$, with constant $C_Q\norm F_*$.

\begin{lemma}[Local inverse comparison]\label{lem:inverse}
Under Assumptions~\ref{ass:geom}--\ref{ass:strongid}, there are a weak neighborhood $U$ of $G_*$ and constants $0<c<C<\infty$ such that
\begin{equation}\label{eq:inverse}
cD(G)\le \rho(G)\le CD(G),\qquad G\in U.
\end{equation}
For every weak neighborhood $V$ of $G_*$ there is $\epsilon_V>0$
such that $\{G\in\cO_k(\Theta):\rho(G)<\epsilon_V\}\subset V$.
In particular, $\rho(G_m)\to0$ implies $G_m\Rightarrow G_*$.
\end{lemma}

\begin{proof}
The local equivalence~\eqref{eq:inverse} is \citet[Lemma~A.3]{LePhamRinaldoHo2026}. For the additional neighborhood inclusion, Cauchy--Schwarz gives
\begin{equation}\label{eq:L1bound}
 \int|p_G-p_*|\,d\mu\le\rho(G).
\end{equation}
If $\rho(G_m)\to0$, compactness supplies a weakly convergent extraction from every subsequence. Kernel continuity and~\eqref{eq:L1bound} identify its limit:
\[
 G_{m_j}\Rightarrow G,\quad p_{G_{m_j}}\to p_G\text{ pointwise},\quad
 \|p_{G_{m_j}}-p_*\|_1\to0
 \quad\Longrightarrow\quad p_G=p_*\ \mu\text{-a.e.}\quad\Longrightarrow\quad G=G_*.
\]
Thus $G_m\Rightarrow G_*$. Failure of the neighborhood assertion would give $G_m\notin V$ with $\rho(G_m)<1/m$, contradicting this convergence.
\end{proof}

The next lemma controls the empirical process uniformly over normalized relative-density differences. For a class $\mathcal F$ of functions, $N_{[]}(\varepsilon,\mathcal F,L^r(P_*))$ denotes the minimal number of brackets $[l,u]=\{g:l\le g\le u\}$ with $\norm{u-l}_{L^r(P_*)}\le\varepsilon$ needed to cover $\mathcal F$.

\begin{lemma}[Empirical-process control of normalized density differences]\label{lem:secantdonsker}
Let $U$ and $c$ be as in Lemma~\ref{lem:inverse}, and put $\mathcal S=\left\{s_G:=\frac{p_G-p_{G_*}}{\rho(G)\,p_{G_*}}:G\in U,\ G\ne G_*\right\}$.
Under Assumptions~\ref{ass:geom}--\ref{ass:strongid}:
\begin{enumerate}[label=(\roman*)]
\item there is a constant $C_0<\infty$ such that $|s_G|\le F_0:=C_0F$ for every $s_G\in\mathcal S$; in particular $F_0\in L^{2+\varpi}(P_*)$;
\item $\mathcal S$ is totally bounded in $L^2(P_*)$, and for all sufficiently small $\varepsilon>0$, $\log N_{[]}\{\varepsilon,\mathcal S,L^2(P_*)\}\le C\log(1/\varepsilon)$;
\item $\mathcal S$ is $P_*$-Donsker, and for every fixed $K>0$ the classes $\mathcal S^2=\{s^2:s\in\mathcal S\}$ and $\{s^2\mathbf1\{F_0\le K\}:s\in\mathcal S\}$ are $P_*$-Glivenko--Cantelli.
\end{enumerate}
\end{lemma}

\begin{proof}
The entropy, Donsker and squared-class Glivenko--Cantelli conclusions follow from \citet[Lemma~A.5]{LePhamRinaldoHo2026}. To retain the explicit envelope, divide~\eqref{eq:secantapp} by $\rho(G)p_{G_*}$:
\begin{equation}\label{eq:sGexpansion}
 s_G=\sum_i\frac{a_i(G)}{\rho(G)}\frac{f_{\theta_i^*}}{p_{G_*}}
 +\sum_i\frac{b_i(G)^\top}{\rho(G)}\frac{\nabla f_{\theta_i^*}}{p_{G_*}}
 +\sum_j\frac{\pi_jr_j^2}{\rho(G)}\frac{Q_{i_j,r_j,u_j}}{p_{G_*}}.
\end{equation}
The inverse comparison and Equation~\eqref{eq:Qbound} give $\frac{D(G)}{\rho(G)}\le c^{-1}$, $|s_G|\le C_0F$ and $C_0=c^{-1}(2k_*+k/2)$.
For $\mathbf i=(i_1,\ldots,i_k)$, define the realized parameter set
\[
 \mathcal P_{\mathbf i}=\left\{
 \left((a_i(G)/\rho(G))_i,(b_i(G)/\rho(G))_i,
 (\pi_jr_j^2/\rho(G),r_j,u_j)_j\right):
 G\in U\setminus\{G_*\},\ (i_j(G))_j=\mathbf i\right\}.
\]
The inverse bound controls the coefficients, while $(r_j,u_j)$ ranges over the compact set $\mathcal R_{i_j}$. The resulting finite parameterization is
\[
 \mathcal S\subseteq\bigcup_{(i_1,\ldots,i_k)\in\{1,\ldots,k_*\}^k}
 \{s(\alpha,\beta,\lambda,r,u):(\alpha,\beta,\lambda,r,u)\in\mathcal P_{i_1,\ldots,i_k}\},
\]
where $s$ denotes the right side of~\eqref{eq:sGexpansion}. The continuity estimate~\eqref{eq:Qlip} makes this map pointwise continuous on each bounded parameter set, so countable dense subsets of the realized sets give pointwise-measurable versions. Lemma~\ref{lem:inverse} and the Donsker property therefore yield
\begin{equation}\label{eq:Znbound}
 Z_n:=\sup_{s\in\mathcal S}|\mathbb G_ns|=O_P(1),
\end{equation}
and
\begin{equation}\label{eq:GCsquare}
 \sup_{s\in\mathcal S}|(P_n-P_*)s^2|\to0,\qquad
 \sup_{s\in\mathcal S}|(P_n-P_*)\{s^2\mathbf1(F_0\le K)\}|\to0
 \quad\text{in probability}.
\end{equation}
\end{proof}

\begin{lemma}[Uniform local quadratic likelihood expansion]\label{lem:laq}
For every fixed $R<\infty$, put $h_{n,G}=\sqrt n(p_G-p_{G_*})/p_{G_*}$. Under Assumptions~\ref{ass:geom}--\ref{ass:strongid},
\begin{equation}\label{eq:laq}
\sup_{\sqrt n\rho(G)\le R}
\left|\ell_n(G)-\ell_n(G_*)-\mathbb G_nh_{n,G}
       +\frac12\norm{h_{n,G}}_*^2\right|\xrightarrow{P}0.
\end{equation}
Moreover, the empirical process indexed by
$\mathcal K_R=\{a s:0\le a\le R,\ s\in\overline{\mathcal S}\}$, where the closure is in $L^2(P_*)$, converges in $\ell^\infty(\mathcal K_R)$
to a centered Gaussian process with covariance $(g,h)\mapsto P_*(gh)$ and uniformly
$L^2(P_*)$-continuous paths. For all sufficiently large $n$, $\{h_{n,G}:\sqrt n\rho(G)\le R\}\subset\mathcal K_R$.
\end{lemma}

\begin{proof}
Equation~\eqref{eq:laq} is \citet[Lemma~B.2]{LePhamRinaldoHo2026}. The separable Donsker process of Lemma~\ref{lem:secantdonsker} extends by equicontinuity to $\overline{\mathcal S}$. For $s_m\in\mathcal S$ converging to $s$ in $L^2(P_*)$,
\[
 s_m\to s\text{ in }L^2(P_*),\quad P_*s_m=0
 \quad\Longrightarrow\quad |P_*s|\le\|s-s_m\|_*\to0.
\]
Scaling its paths gives
\[
 \mathbb G_n(as)=a\mathbb G_ns,\qquad
 \mathbb G_n\Rightarrow\mathbb W\quad\text{in }\ell^\infty(\mathcal K_R),\qquad
 \operatorname{Cov}\{\mathbb W(g),\mathbb W(h)\}=P_*(gh).
\]
By Lemma~\ref{lem:inverse}, there is $\epsilon_U>0$ such that $\rho(G)<\epsilon_U$ implies $G\in U$. Consequently, once $R/\sqrt n<\epsilon_U$,
\[
 h_{n,G}=\{\sqrt n\rho(G)\}s_G\in\mathcal K_R
 \quad(\sqrt n\rho(G)\le R)
\]
for all sufficiently large $n$, with $h_{n,G_*}=0$.
\end{proof}

\section{Proofs for the tangent set and likelihood localization}\label{app:proofs}\label{app:tangent}\label{app:occupancy}\label{app:profile}

This appendix proves the results of Section~\ref{sec:likgeom}: Propositions~\ref{prop:tangent} and~\ref{prop:nearlik}, Theorems~\ref{thm:phase} and~\ref{thm:vilimit}, and Corollaries~\ref{cor:gauss} and~\ref{cor:densecrit}. Lemma~\ref{lem:near-consistency} is the standard compactness argument for consistency. The occupancy and weak-limit arguments in Appendices~\ref{app:proof-phase} and~\ref{app:proof-vilimit} are specific to the variational objective.

\subsection{Proof of Proposition~\ref{prop:tangent}}
The characterization and canonical uniqueness are \citet[Proposition~3.1 and Appendix~B.1]{LePhamRinaldoHo2026}, under the hypothesis and notation correspondence in Appendix~\ref{app:prelim}. Compactness is supplied by Lemma~\ref{lem:tangent-compact} below.

\begin{lemma}[Compactness of bounded tangent sections]\label{lem:tangent-compact}
Under Assumptions~\ref{ass:geom}--\ref{ass:strongid}, the tangent set $\T_k$ is closed in $L^2(P_*)$, and
$\T_k\cap\{h:\norm h_*\le R\}$ is compact for each finite $R\ge0$.
\end{lemma}

Bounded-section compactness is \citet[Lemma~B.1]{LePhamRinaldoHo2026}. Closedness follows because every convergent sequence lies in a bounded section.

\subsection{Proof of Proposition~\ref{prop:nearlik}}\label{app:proof-nearlik}

Consistency under a sublinear likelihood deficit supplies the neighborhood in which the bounded deficit of Proposition~\ref{prop:nearlik} can be compared with local quadratic curvature.

\begin{lemma}[Consistency under a sublinear likelihood deficit]\label{lem:near-consistency}
Under Assumptions~\ref{ass:geom}--\ref{ass:id}, if $\ell_n(\widetilde G_n)\ge\ell_n(G_*)-R_n$ for a nonnegative
$R_n=o_P(n)$, then $\rho(\widetilde G_n)\to0$ in probability.
\end{lemma}

\begin{proof}
Put $\mathbb M(G)=P_*\log p_G$, $\mathbb M_n(G)=\ell_n(G)/n$ and $\Delta_n=\sup_G|\mathbb M_n(G)-\mathbb M(G)|=o_P(1)$.
The relative envelope and dominated convergence make $\rho$ continuous under weak convergence; the integrable log-likelihood envelope does the same for $\mathbb M$.
For fixed $\epsilon>0$, the set $\mathcal K_\epsilon=\{G:\rho(G)\ge\epsilon\}$ is compact. If it is nonempty, uniqueness of the population maximum gives
\[
 b_\epsilon=\mathbb M(G_*)-\sup_{G\in\mathcal K_\epsilon}\mathbb M(G)>0,\qquad
 \sup_{G\in\mathcal K_\epsilon}\{\ell_n(G)-\ell_n(G_*)\}
 \le-nb_\epsilon+2n\Delta_n\le-nb_\epsilon/2
\]
on $\{\Delta_n\le b_\epsilon/4\}$. Consequently,
\[
 \Pr\{\rho(\widetilde G_n)\ge\epsilon\}
 \le\Pr\{\Delta_n>b_\epsilon/4\}+\Pr\{R_n\ge nb_\epsilon/2\}\to0,
\]
since $R_n=o_P(n)$. An empty $\mathcal K_\epsilon$ is immediate.
\end{proof}

The uniform quadratic bound in \citet[Lemma~A.6, Step~1]{LePhamRinaldoHo2026} applies before any likelihood maximizer is selected. We retain its constants and the bounded-deficit extension.
\begin{proof}
Choose $K$ with $P_*(F_0^2\mathbf1_{F_0>K})<1/4$. The truncated squared-class law in~\eqref{eq:GCsquare} gives
\begin{equation}\label{eq:truncatedmass}
 \inf_{s\in\mathcal S}P_*(s^2\mathbf1_{F_0\le K})\ge3/4,
 \qquad E_n=\{\inf_{s\in\mathcal S}P_n(s^2\mathbf1_{F_0\le K})\ge1/2\},
 \qquad\Pr(E_n)\to1.
\end{equation}
For $U'=U\cap\{\rho<1/(2K)\}$, the cited inequality is, uniformly on $E_n$,
\begin{equation}\label{eq:quadupper}
 \ell_n(G)-\ell_n(G_*)\le\sqrt n\,\rho(G)Z_n-\tfrac n8\rho(G)^2,
 \qquad G\in U',\quad Z_n=\sup_{s\in\mathcal S}|\G_ns|=O_P(1).
\end{equation}
Write the likelihood deficit as a nonnegative $R_n=O_P(1)$. Lemmas~\ref{lem:near-consistency} and~\ref{lem:inverse} put $\widetilde G_n$ in $U'$ with probability tending to one. For $x_n=\sqrt n\rho(\widetilde G_n)$,
\[
 -R_n\le x_nZ_n-x_n^2/8
 \quad\Longrightarrow\quad
 x_n\le4Z_n+\sqrt{16Z_n^2+8R_n}=O_P(1).
\]
This is the required extension of the companion result from exact likelihood maximizers to every candidate with bounded likelihood deficit.
\end{proof}

\subsection{Proof of Theorem~\ref{thm:phase}}\label{app:proof-phase}

With localization available, we use occupancy costs to restrict the attainable density directions.
\begin{proof}
Let $\widehat q_n$ be the global maximizer, with its coordinate-optimal weight factor, and write
\[
 \widehat G_n=\widehat G_n^{\rm VI}=\sum_j\bar w_{nj}\delta_{\bar\vartheta_{nj}},
 \qquad \widehat h_n=\widehat h_n^{\rm VI}.
\]
The definition~\eqref{eq:Ddef} gives $w_j\,\dist(\theta_j,\supp G_*)^2\le D(G)$. The attainability assertions following Theorem~\ref{thm:phase} are the recovery clause of Assumption~\ref{ass:occupancy}(b).

\step{Step 1: Localization, clusters, and anchors.}
Let $E_n(M)=\{\sqrt n\,\rho(\widehat G_n)\le M\}$. By~\eqref{eq:rootndensity}, for every $\varepsilon_0>0$ one can choose $M_{\varepsilon_0}$ such that
 $\Pp\{E_n(M)^c\}\le\varepsilon_0$ for $M\ge M_{\varepsilon_0}$ and all sufficiently large $n$.
Assumption~\ref{ass:occupancy}(a) gives $\Pp\{E_n(M)\cap\{\widehat q_n\notin\mathcal C_{n,M}\}\}=o(1)$ and hence
\begin{equation}\label{eq:classmembership}
\Pp\{\widehat q_n\notin\mathcal C_{n,M}\}\le\varepsilon_0+o(1)\qquad(M\ge M_{\varepsilon_0}).
\end{equation}
In the contradiction arguments below, $M$ is chosen only after the violation probability is fixed. Let $r_0=s_*/4$ if $k_*\ge2$, and let $r_0>0$ be arbitrary if $k_*=1$; put $B_i=\{\theta:\norm{\theta-\theta_i^*}<r_0\}$. Since $\rho(\widehat G_n)\to0$ in probability, Lemma~\ref{lem:inverse} gives $\widehat G_n\Rightarrow G_*$ in probability, so
\[
\widehat G_n(B_i)\xrightarrow{P}\pi_i^*\quad(i\le k_*),\qquad \widehat G_n\Bigl(\Theta\setminus\bigcup_iB_i\Bigr)\xrightarrow{P}0 .
\]
Choose the maximal-weight label $j_i$ in $B_i$. With probability tending to one,
 $\bar w_{nj_i}\ge\widehat G_n(B_i)/k\ge\pi_{\min}/(2k)$ and $\iota(\bar\vartheta_{nj_i})=i$.
The second identity follows from $r_0<s_*/2$ for $k_*\ge2$ and is automatic for one truth. Set
\[
 j_i\in\arg\max_{j:\bar\vartheta_{nj}\in B_i}\bar w_{nj},\qquad
 \Delta_{nj}=\bar\vartheta_{nj}-\theta^*_{\iota(\bar\vartheta_{nj})},
 \qquad\Delta_{ni}^{\mathcal A}=\Delta_{nj_i}.
\]

Use the main text's measurable tie rule for every configuration, including recoveries. Accordingly, $\mathcal R_n(q)$ and each exponent sum always refer to that configuration's own redundant labels. Finally, since $N_{nj}\le n$,
\begin{equation}\label{eq:aupper}
a_{nj}=\frac{\log(1+N_{nj})}{\log n}\le\frac{\log(1+n)}{\log n}=1+o(1).
\end{equation}

\step{Step 2: Sparse occupancy, $\phi_0<\kappa$.}
Suppose that $\max_{j\in\mathcal R_n}a_{nj}\to0$ fails. Then there are $\varepsilon,\delta>0$ and a subsequence along which $\Pp\bigl(\max_{j\in\mathcal R_n}a_{nj}\ge\varepsilon\bigr)\ge\delta$.
Choose $M\ge M_{\delta/4}$ after fixing $\delta$. By~\eqref{eq:classmembership}, along this subsequence,
\[
 V_n=\left\{\max_{j\in\mathcal R_n}a_{nj}\ge\varepsilon\right\}
       \cap\{\widehat q_n\in\mathcal C_{n,M}\},\qquad
 \Pp(V_n)\ge\delta/2
\]
for all large $n$. Assumption~\ref{ass:occupancy}(b) supplies a recovery $q_n^{(0)}\in\mathcal C_{n,M}$ for $h=0\in\T_{\rm reg}$. Put $A_n(q)=\sum_{j\in\mathcal R_n(q)}a_{nj}(q)$, using each configuration's own redundant labels. Then
 $A_n(q_n^{(0)})=o_P(1)$ and $B_{n,M}(\widehat q_n)-B_{n,M}(q_n^{(0)})=o_P(\log n)$.
Equation~\eqref{eq:uniformoccupancy} gives, on $V_n$,
\begin{align*}
 \operatorname{ELBO}_n(\widehat q_n)-\operatorname{ELBO}_n(q_n^{(0)})
 &=B_{n,M}(\widehat q_n)-B_{n,M}(q_n^{(0)})
   -(\kappa-\phi_0)\log n\{A_n(\widehat q_n)-A_n(q_n^{(0)})\}\\
 &\le-(\kappa-\phi_0)\varepsilon\log n+o_P(\log n).
\end{align*}
For all large $n$ on the subsequence, the preceding bound and $\Pp(V_n)\ge\delta/2$ imply
 $\Pp\{\operatorname{ELBO}_n(\widehat q_n)<\operatorname{ELBO}_n(q_n^{(0)})\}\ge\delta/4$,
contrary to global optimality. Thus $\max_{j\in\mathcal R_n}a_{nj}\to0$ in probability. Using $N_{nj}=n^{a_{nj}}-1$,
\begin{equation}\label{eq:sparseweights}
\bar w_{nj}=\frac{\phi_0+N_{nj}}{n+k\phi_0}\le\frac{\phi_0+n^{a_{nj}}}{n}=n^{-1+o_P(1)},\qquad
\sqrt n\sum_{j\in\mathcal R_n}\bar w_{nj}\xrightarrow{P}0 .
\end{equation}
Together with Step~1, exactly the $k_*$ anchors have order-one weights.

We now identify the tangent. Since $\rho(\widehat G_n)\to0$ in probability, Lemma~\ref{lem:inverse} applies with probability tending to one and gives
\begin{equation}\label{eq:sparseD}
|a_i(\widehat G_n)|+\norm{b_i(\widehat G_n)}\le D(\widehat G_n)\le c^{-1}\rho(\widehat G_n)=O_P(n^{-1/2}).
\end{equation}
By~\eqref{eq:abdef} and since $\norm{\Delta_{nj}}\le R_\Theta$,
\[
\bar w_{nj_i}\Delta_{ni}^{\mathcal A}=b_i(\widehat G_n)-\sum_{j\in\mathcal R_n:\,\iota(\bar\vartheta_{nj})=i}\bar w_{nj}\Delta_{nj},
\qquad
\bar w_{nj_i}-\pi_i^*=a_i(\widehat G_n)-\sum_{j\in\mathcal R_n:\,\iota(\bar\vartheta_{nj})=i}\bar w_{nj}.
\]
With~\eqref{eq:sparseweights}, \eqref{eq:sparseD}, and $\bar w_{nj_i}\ge\pi_{\min}/(2k)$, this gives
\begin{equation}\label{eq:anchorrates}
\alpha_{ni}:=\bar w_{nj_i}-\pi_i^*=O_P(n^{-1/2}),\qquad
\beta_{ni}:=\bar w_{nj_i}\Delta_{ni}^{\mathcal A}=O_P(n^{-1/2}),\qquad
\norm{\Delta_{ni}^{\mathcal A}}=O_P(n^{-1/2}).
\end{equation}
With
$Q_{ni}=\bar w_{nj_i}\Delta_{ni}^{\mathcal A\top}\nabla^2f_{\theta_i^*}
\Delta_{ni}^{\mathcal A}/2$, Equation~\eqref{eq:taylor3} gives
\begin{align*}
 p_{\widehat G_n}-p_{G_*}
 &=\sum_i\{\alpha_{ni}f_{\theta_i^*}+\beta_{ni}^\top\nabla f_{\theta_i^*}
                  +Q_{ni}+\mathcal E_{ni}\}
   +\sum_{j\in\mathcal R_n}\bar w_{nj}f_{\bar\vartheta_{nj}},\\
 |\mathcal E_{ni}|/p_{G_*}&\le F\|\Delta_{ni}^{\mathcal A}\|^3/6.
\end{align*}
 Equations~\eqref{eq:sparseweights} and~\eqref{eq:anchorrates} give
\begin{align*}
 \left\|\frac{\bar w_{nj_i}\Delta_{ni}^{\mathcal A\top}\nabla^2f_{\theta_i^*}\Delta_{ni}^{\mathcal A}/2+\mathcal E_{ni}}{p_{G_*}}\right\|_*
 &\le\norm F_*\left(\tfrac12\norm{\Delta_{ni}^{\mathcal A}}^2+\tfrac16\norm{\Delta_{ni}^{\mathcal A}}^3\right)=O_P(n^{-1}),\\
 \left\|\sum_{j\in\mathcal R_n}\bar w_{nj}\frac{f_{\bar\vartheta_{nj}}}{p_{G_*}}\right\|_*
 &\le\norm F_*\sum_{j\in\mathcal R_n}\bar w_{nj}=o_P(n^{-1/2}).
\end{align*}
The mass constraint gives $\sum_i\alpha_{ni}=-\sum_{j\in\mathcal R_n}\bar w_{nj}$. Therefore, with $\widetilde\alpha_{ni}=\alpha_{ni}-k_*^{-1}\sum_l\alpha_{nl}$,
\[
 \sum_i\widetilde\alpha_{ni}=0,\qquad
 \sqrt n|\widetilde\alpha_{ni}-\alpha_{ni}|
 =\frac{\sqrt n}{k_*}\sum_{j\in\mathcal R_n}\bar w_{nj}=o_P(1).
\]
Hence
\[
\widetilde h_n:=\sqrt n\sum_{i=1}^{k_*}\Bigl\{\widetilde\alpha_{ni}\frac{f_{\theta_i^*}}{p_{G_*}}+\beta_{ni}^\top\frac{\nabla f_{\theta_i^*}}{p_{G_*}}\Bigr\}\in\T_{\rm reg},
\qquad
\norm{\widehat h_n-\widetilde h_n}_*=o_P(1),
\]
which gives $\dist(\widehat h_n,\T_{\rm reg})\to0$ in probability.

\step{Step 3: Dense occupancy, $\phi_0>\kappa$.}
If $\min_{j\in\mathcal R_n}a_{nj}\to1$ fails,~\eqref{eq:aupper} gives a subsequence and $\varepsilon,\delta>0$ with $\Pr\{\min_{j\in\mathcal R_n}a_{nj}\le1-\varepsilon\}\ge\delta$.
Choose $M\ge M_{\delta/4}$. By~\eqref{eq:classmembership}, the event
\[
 V_n^{\rm d}=\{\min_{j\in\mathcal R_n}a_{nj}\le1-\varepsilon\}
        \cap\{\widehat q_n\in\mathcal C_{n,M}\}
 \quad\text{satisfies}\quad\Pr(V_n^{\rm d})\ge\delta/2.
\]
Take the recovery $q_n^{(1)}$ for $h=0\in\T_{\rm merge}$ from Assumption~\ref{ass:occupancy}(b). Its redundant exponents tend to one; unused labels may coincide with an anchor and contribute no tangent displacement.

In the notation of Step~2, recovery and~\eqref{eq:aupper} give, on the event above,
 $A_n(q_n^{(1)})=k-k_*+o_P(1)$ and $A_n(\widehat q_n)\le k-k_*-\varepsilon+o(1)$.
Since $\phi_0-\kappa>0$, Equation~\eqref{eq:uniformoccupancy} yields
\[
\operatorname{ELBO}_n(\widehat q_n)-\operatorname{ELBO}_n(q_n^{(1)})\le-(\phi_0-\kappa)\varepsilon\log n+o_P(\log n)
\]
on $V_n^{\rm d}$. Since $\Pp(V_n^{\rm d})\ge\delta/2$, the right side is negative with probability at least $\delta/4$ for all large $n$ on the subsequence, contradicting optimality. Thus $\min_{j\in\mathcal R_n}a_{nj}\to1$ in probability. For every $\varepsilon>0$, with probability tending to one,
\[
 N_{nj}\ge n^{1-\varepsilon}-1,\qquad
 \bar w_{nj}\ge\frac{\phi_0+n^{1-\varepsilon}-1}{n+k\phi_0}
 \quad(j\in\mathcal R_n).
\]
The anchors have weights bounded below, so
\begin{equation}\label{eq:denseweights}
\Pp\Bigl(\min_{1\le j\le k}\bar w_{nj}\ge n^{-2\varepsilon}\Bigr)\longrightarrow1 .
\end{equation}
Since $\rho(\widehat G_n)\to0$ in probability, Lemma~\ref{lem:inverse} gives, with probability tending to one and for every label $j$,
\[
\bar w_{nj}\,\dist\bigl(\bar\vartheta_{nj},\supp G_*\bigr)^2\le D(\widehat G_n)\le c^{-1}\rho(\widehat G_n)=O_P(n^{-1/2}),
\]
so~\eqref{eq:denseweights} yields
\begin{equation}\label{eq:denselocal}
\max_{1\le j\le k}\dist\bigl(\bar\vartheta_{nj},\supp G_*\bigr)=O_P\bigl(n^{-1/4+\varepsilon}\bigr)\xrightarrow{P}0\qquad(\varepsilon<1/4).
\end{equation}
Thus every label, including every redundant label, merges into the true support.

To identify the tangent domain, fix $\varepsilon_0>0$ and $M\ge M_{\varepsilon_0}$, and use the following deterministic statement. Let $\eta_n\downarrow0$, and let
\[
\mathcal S_n=\Bigl\{G\in\cO_k(\Theta):\sqrt n\,\rho(G)\le M,\ \max_{j:\,w_j>0}\dist(\theta_j,\supp G_*)\le\eta_n\Bigr\},
\]
 and set $d_n=\sup_{G\in\mathcal S_n}\dist\bigl(h_{n,G},\T_{\rm merge}\bigr)$.
We claim $d_n\to0$. Otherwise, for some $\varepsilon'>0$ there are a subsequence and $G_n\in\mathcal S_n$ such that
 $\operatorname{dist}(h_{n,G_n},\T_{\rm merge})\ge\varepsilon'$ and $h_{n,G_n}\in\mathcal K_M$.
Compactness of $\mathcal K_M$ gives a further subsequence along which $h_{n,G_n}\to h$. Passing further, fix the retained labels and their nearest-truth indices. Write $w_j,e_j,r_j,u_j$ for the weights, displacements, distances and directions of $G_n$ relative to the nearest truths $i_j$, discard zero-weight labels, and put
\[
 C_{ni}=\sqrt n\sum_{j:i_j=i}w_je_je_j^\top .
\]
Since $\sqrt n\,D(G_n)=O(1)$ and $\max_jr_j\le\eta_n\to0$, Equations~\eqref{eq:secantapp} and~\eqref{eq:Qlip} give
\[
 h_{n,G_n}=\frac1{p_{G_*}}\sum_i\Bigl\{\sqrt n\,a_i(G_n)f_{\theta_i^*}+\sqrt n\,b_i(G_n)^\top\nabla f_{\theta_i^*}
 +\tfrac12\tr\bigl(C_{ni}\nabla^2f_{\theta_i^*}\bigr)\Bigr\}+o_{L^2}(1).
\]
All coefficients are bounded and $\sum_ia_i(G_n)=0$, so along a further subsequence $h=h_{\alpha,\beta,C,0}$ with $\sum_i\alpha_i=0$ and $C_i=\lim C_{ni}$. Let $m_i$ be the number of labels with $i_j=i$ and $S_{ni}$ their total weight; then $S_{ni}\to\pi_i^*>0$, so $m_i\ge1$. With $\bar e_{ni}=b_i(G_n)/S_{ni}=O(n^{-1/2})$,
\[
 C_{ni}=\sqrt n\sum_{j:i_j=i}w_j(e_j-\bar e_{ni})(e_j-\bar e_{ni})^\top+\underbrace{\sqrt n\,S_{ni}\bar e_{ni}\bar e_{ni}^\top}_{O(n^{-1/2})}.
\]
The vectors $w_j(e_j-\bar e_{ni})$ sum to zero, so the first term has rank at most $m_i-1$. Hence
\[
 \rank C_i\le m_i-1,\qquad\sum_i\rank C_i\le k-k_*,\qquad h\in\T_{\rm merge}.
\]
Thus

\[
 \varepsilon'\le\operatorname{dist}(h_{n,G_n},\T_{\rm merge})
 \le\norm{h_{n,G_n}-h}_*\longrightarrow0,
\]
a contradiction.

By~\eqref{eq:denselocal}, choose $\eta_n\downarrow0$ slowly enough that $\Pp\{\max_j\dist(\bar\vartheta_{nj},\supp G_*)>\eta_n\}\to0$. Then, for every $\varepsilon'>0$,
\[
\Pp\bigl\{\dist(\widehat h_n,\T_{\rm merge})>\varepsilon'\bigr\}\le\Pp\{E_n(M)^c\}+\Pp\Bigl\{\max_j\dist(\bar\vartheta_{nj},\supp G_*)>\eta_n\Bigr\}+\mathbf1\{d_n>\varepsilon'\},
\]
and therefore
 $\limsup_n\Pp\{\dist(\widehat h_n,\T_{\rm merge})>\varepsilon'\}\le\varepsilon_0$.
Letting $\varepsilon_0\downarrow0$ proves the dense tangent conclusion.

\step{Step 4: Critical occupancy, $\phi_0=\kappa$.}
The occupancy term in~\eqref{eq:uniformoccupancy} vanishes, so no order-$\log n$ comparison restricts the redundant exponents. For each fixed $M$, define the unrestricted distance supremum
 $d^{\rm crit}_{n,M}=\sup_{\sqrt n\rho(G)\le M}\operatorname{dist}(h_{n,G},\T_k)$.
The compactness argument above applies without the locality restriction. For every sequence with $\sqrt n\rho(G_n)\le M$, Proposition~\ref{prop:tangent} gives, along a further subsequence,
 $h_{n,G_n}\to h\in\T_k$ and $\operatorname{dist}(h_{n,G_n},\T_k)\le\norm{h_{n,G_n}-h}_*\to0$.
Thus $d^{\rm crit}_{n,M}\to0$. For every $\epsilon>0$,
\[
 \mathbb P\{\operatorname{dist}(\widehat h_n,\T_k)>\epsilon\}
 \le\mathbb P\{\norm{\widehat h_n}_*>M\}
   +\mathbf1\{d^{\rm crit}_{n,M}>\epsilon\}.
\]
Taking $n\to\infty$ and then $M\to\infty$, tightness gives
\[
 \limsup_n\Pp\{\dist(\widehat h_n,\T_k)>\epsilon\}
 \le\lim_{M\to\infty}\limsup_n\Pp\{\norm{\widehat h_n}_*>M\}=0.
\]

For the recovery scales stated after Theorem~\ref{thm:phase}, a nonlocal atom $c\delta_\eta$ satisfies
 $w_n=cn^{-1/2}$, $N_n\asymp c\sqrt n$ and $a_n=\log(1+N_n)/\log n=\tfrac12+O(1/\log n)$.
A local split with $N\asymp n^a$, $a>1/2$, has weight $w\asymp n^{a-1}$, and its contribution $\sqrt n\,w\delta_n^2$ to the scaled second moment is of order one exactly when
 $\delta_n\asymp n^{-(a-1/2)/2}$, since $\sqrt n\cdot n^{a-1}\cdot n^{-(a-1/2)}=1$,
and $\delta_n\to0$ because $a>1/2$.
\end{proof}

\appendixtoolheading{Compact epigraph selection}

The weak-limit proof requires joint convergence of the selected density, the objective value, and the driving process. The following selection theorem retains these coordinates, including the event on which a radius-restricted fit minimizes the profile.
\begin{theorem}[Joint compact epigraph selection]\label{thm:epi}
Let $K$ be compact metric and let $Y_n$ take values in a Polish space $\mathcal Y$. Equip $\overline{\mathbb R}=[-\infty,\infty]$ with the arctangent metric and the nonempty closed subsets of $K\times\overline{\mathbb R}$ with the Hausdorff metric. Epigraphs include $K\times\{+\infty\}$. Let $F_n$ be measurable extended objectives with Borel measurable closed epigraphs after taking their lower-semicontinuous envelopes $\overline F_n$. Suppose $(\operatorname{epi}\overline F_n,Y_n)$ converges jointly in distribution to $(\operatorname{epi}F,Y)$, where $F$ is proper lower semicontinuous and has a unique finite minimizer $x_*$. If measurable $x_n\in K$ satisfy $F_n(x_n)\le\inf_KF_n+o_P(1)$, then $(x_n,\inf_KF_n,Y_n)$ converges to $(x_*,F(x_*),Y)$. If a discrete event indicator is included in the joint representation and the minimizing inequality holds on its indicator-one event, every subsequential limit equals $x_*$ on the limiting indicator-one event wherever the limiting criterion is proper and has a unique finite minimizer. In this conditional assertion, those properties of the limiting criterion are needed only on that event.
\end{theorem}
\begin{proof}
For a closed epigraph $A$, put $f_A(x)=\inf\{t:(x,t)\in A\}$ and $m(A)=\inf_K f_A$. For finite $t$,
\[
 \{(A,x):f_A(x)\le t\}=\{(A,x):(x,t)\in A\},\qquad
 \{A:m(A)\le t\}=\{A:A\cap(K\times[-\infty,t])\ne\varnothing\}.
\]
These are closed incidence and compact hitting sets, so evaluation and minimum are Borel. The relation
$\{(A,x,e,i):i=0\ \text{or}\ f_A(x)\le m(A)+e\}$ is therefore Borel as well.

Write $A_n=\operatorname{epi}\overline F_n$ and $m_n=\inf_KF_n$. Closure preserves the infimum and the minimizing inequality:
\[
 \inf_K\overline F_n=m_n,\qquad
 I_n=1\ \Longrightarrow\ \overline F_n(x_n)\le F_n(x_n)\le m_n+e_n,
 \qquad e_n\ge0,\quad e_n=o_P(1).
\]
Take $I_n=1$ in the unconditional case. Along any subsequence, tightness and compactness give a further joint representation
\[
 (A_n,Y_n,x_n,m_n,e_n,I_n)\longrightarrow(A,Y,x,m,0,I)
 \quad\text{a.s.},
\]
using the compactified line for $m_n$. Equality of joint laws preserves the Borel minimizing relation, and $I_n=I$ eventually. On the event where $I=1$ and $F$ has its unique finite minimizer $x_*$, the epigraph lower comparison at $x_n\to x$ and recovery at $x_*$ give
\[
 F(x_*)\le F(x)\le\liminf_n\overline F_n(x_n)
 \le\liminf_n(m_n+e_n)\le\limsup_n m_n\le F(x_*).
\]
Thus $m=F(x_*)$ is finite and $x=x_*$. This identifies every joint subsequential limit, with the asserted event restriction in the indicator version.
\end{proof}

The radius argument used with this theorem is pathwise. On a closed domain with compact bounded sections, a lower-semicontinuous criterion satisfying
$J(h)\ge\frac12\|h\|_*^2-Z\|h\|_*$, $Z<\infty$, and $J(0)<\infty$ obeys
\begin{equation}\label{eq:profile-coercivity-radius}
 J(h)\le J(0)\ \Longrightarrow\
 \|h\|_*\le R_J:=Z+\sqrt{Z^2+2J(0)},\qquad
 \inf J=\min_{\|h\|_*\le R_J}J.
\end{equation}
Compactness gives attainment; the Borel epigraph operations above give a measurable selector when the minimizer is unique.

\begin{lemma}[Uniform comparisons imply the joint profile]\label{lem:profile-assembly}
Fix a compact metric section $K_M$, a closed domain $T_M\subset K_M$ containing $0$, and a deterministic lower-semicontinuous $P:T_M\to[0,\infty]$ with $P(0)<\infty$. Extend $P$ by $+\infty$ off $T_M$. Subtract from the centered negative objective the continuous term
\[
 C_n(h)=-\mathbb G_nh+\tfrac12\norm h_*^2
       +\tfrac12\norm{\mathsf Lh-Z_{\tau,n}}_{\Xi_c^{-1}}^2
\]
and call the residual $R_n$, extended by $+\infty$ off its feasible set. For every finite $b$ and $\eta>0$, suppose that, with probability tending to one:
\begin{enumerate}
\item each feasible $h$ with $R_n(h)\le b$ admits $x\in T_M$ with $d(h,x)\le\eta$ and $P(x)\le R_n(h)+\eta$;
\item each $x\in T_M$ with $P(x)\le b$ admits feasible $h$ with $d(h,x)\le\eta$ and $R_n(h)\le P(x)+\eta$.
\end{enumerate}
Assume the closed residual epigraphs are Borel measurable and the process and count vector converge jointly in their separable continuous-function and Euclidean spaces. Then the closed full-objective epigraphs converge jointly with these variables to $\operatorname{epi}(P+C)$, with both sequential comparisons valid on one event on a joint representation.

For the corresponding clauses of Assumption~\ref{ass:profile}, take its compact secant sections $K_M$ and $T_M=\T_r\cap\{\norm h_*\le M\}$ under the standing geometric and empirical-process assumptions. Require the hypotheses above on every integer-radius section and every admissible window, using restrictions of one $P$, one process and count map, and centerings independent of $M$. Require also tight selected densities. If the resulting global criterion has an almost surely unique minimizer, all clauses of that assumption hold.
\end{lemma}
\begin{proof}
\step{Step 1: A common event for the residual.}
For integers $j,l\ge1$, let $E_n(j,l)$ be the event that both comparisons hold with $b=j$ and $\eta=1/l$. Along any subsequence choose further indices $n_q$ so that $\mathbb P\big\{\bigcap_{j,l\le q}E_{n_q}(j,l)\big\}\ge1-2^{-q}$.
By Borel--Cantelli, the extracted subsequence satisfies
\[
 \Pp(\Omega_0)=1,\qquad
 \Omega_0:=\bigcap_{j,l\ge1}\bigcup_{Q\ge1}\bigcap_{q\ge Q}E_{n_q}(j,l).
\]
\step{Step 2: Sequential lower comparison.}
Each $E_n(j,l)$ quantifies over all points, so on $\Omega_0$ the
comparisons also hold for sequences chosen afterward. Let $h_q\to h$ and set
$L=\liminf_qR_{n_q}(h_q)$. If $L=+\infty$ the lower bound is automatic.
Otherwise take the subsequence attaining $L$, choose an integer $j$
eventually above its residual values, and let $l_q\uparrow\infty$ sufficiently slowly.
The first comparison gives
\[
 d(x_q,h_q)\le l_q^{-1}\to0,\qquad
 0\le P(x_q)\le R_{n_q}(h_q)+l_q^{-1}.
\]
This excludes $L=-\infty$. For finite $L$, closedness and lower semicontinuity give
\[
 L\ge0,\qquad x_q\to h,\qquad h\in T_M,\qquad
 P(h)\le\liminf_qP(x_q)\le L.
\]
On $E_{n_q}(1,l)$, residuals at most $1$ are at least $-1/l$,
and residuals above $1$ already satisfy this bound, so $\inf R_{n_q}\ge-1/l$.

\step{Step 3: Recovery and closed epigraphs.}
For $P(h)<\infty$, choose an integer $j>P(h)$. The second comparison gives $d(h_q,h)\le l_q^{-1}\to0, R_{n_q}(h_q)\le P(h)+l_q^{-1}$.
At $h=0$ this uses $P(0)$ itself. For $P(h)=+\infty$ the recovery inequality is vacuous.

Put $A_q=\operatorname{epi}R_{n_q}$. For a convergent finite-height
sequence $(h_q,t_q)\in\overline A_q$, choose $(h'_q,t'_q)\in A_q$
within product distance $1/q$. The lower comparison gives
\[
 h'_q\to h,\quad t'_q\to t,\quad R_{n_q}(h'_q)\le t'_q
 \quad\Longrightarrow\quad P(h)\le t.
\]
Recovery sequences and their higher epigraph points give the reverse inclusion.
The top height $+\infty$ is handled by the epigraph convention.
The sequential characterization in the compactified product therefore gives $d_H\{\operatorname{epi}\overline R_n,\operatorname{epi}P\}\to_P0$,
since every subsequence admits the further almost-sure subsequence just constructed.

\step{Step 4: Continuous terms and radii.}
Write $Y_n$ for the jointly convergent process and count vector. Since the residual epigraph limit is deterministic, Slutsky's theorem gives
\[
 (\operatorname{epi}\overline R_n,Y_n)\Rightarrow(\operatorname{epi}P,Y).
\]
On a joint representation, continuity of the criterion map gives $\sup_{h\in K_M}|C_n(h)-C(h)|\to0$.
For $h_n\to h$, continuity gives $C_n(h_n)\to C(h)$. Thus
\[
 \liminf_n\{R_n(h_n)+C_n(h_n)\}\ge P(h)+C(h),\qquad \limsup_n\{R_n(\widetilde h_n)+C_n(\widetilde h_n)\}\le P(h)+C(h)
\]
for each residual recovery sequence $\widetilde h_n\to h$. Continuity also gives $\overline{R_n+C_n}=\overline R_n+C_n$.

For integer-radius sections, the same countable-product construction gives one representation of the compatible restrictions. Their common global criterion $J=P+C$ satisfies the bound in~\eqref{eq:profile-coercivity-radius} with
$Z=Z_T=\sup_{h\in\T_k,\|h\|_*\le1}|\W(h)|<\infty$.
Its minimum is attained on a finite random radius, with a measurable minimizer under uniqueness. The two exhaustion inputs are the assumed tightness
$\lim_{M\to\infty}\limsup_n\Pr(\|\widehat h_n\|_*>M)=0$
and $\Pr(R_J>M)\to0$. Compatible restrictions and radius-independent centerings then give the remaining section clauses of Assumption~\ref{ass:profile}.
\end{proof}

\emph{Measurability of the exponential-family profiles.}
Here the abstract measurability hypothesis can be verified before taking any asymptotic limit. Write $Q=(Q_1,\ldots,Q_k)$, $r\in(\Delta_{k-1})^n$, $N_j=\sum_i r_{ij}$ and $U_j=\sum_i r_{ij}T(X_i)$. After profiling only the weight factor, the finite-sample objective is
\[
 L_n(r,Q)=\sum_i\log h(X_i)+H(r)
 +\log\frac{B(\phi_0\mathbf1+N)}{B(\phi_0\mathbf1)}
 +\sum_j\left\{U_j^\top E_{Q_j}\theta-N_jE_{Q_j}A(\theta)
                      -\KL(Q_j\Vert\Pi_\Theta)\right\}.
\]
All terms other than the KL terms are continuous in $r$ and the weak factor laws, for each fixed sample. The beta ratio is $E_{\mathrm{Dir}(\phi_0\mathbf1)}\prod_jw_j^{N_j}\le1$, and $H(r)\le n\log k$. Hence
\[
 L_n(r,Q)\le B_n-\sum_j\KL(Q_j\Vert\Pi_\Theta),\qquad
 B_n=\sum_i\sup_{\theta\in\Theta}\log f_\theta(X_i)+n\log k<\infty.
\]
Thus the superlevel
\[
 \{(r,Q):L_n(r,Q)\ge a\}
 \subset\{(r,Q):\textstyle\sum_j\KL(Q_j\Vert\Pi_\Theta)\le B_n-a\}
\]
is compact: the objective is upper semicontinuous on the compact allocation
and weak factor-law space. The map
\[
 h_n(r,Q)=\sqrt n\left\{
 \frac{\sum_j(N_j+\phi_0)f_{E_{Q_j}\theta}}{(n+k\phi_0)p_*}-1\right\}
\]
is continuous in $L^2(P_*)$ by the kernel envelope.

Choose nested finite rational-box partitions
$\mathcal P_l=\{C_{la}\}_a$ generating $\mathcal B(\Theta)$ modulo
$\Pi_\Theta$-null sets; discard null cells. For $dQ=f\,d\Pi_\Theta$
with finite KL, define
\[
 f_l=\sum_a\frac{Q(C_{la})}{\Pi_\Theta(C_{la})}\mathbf1_{C_{la}},
 \qquad dQ_l=f_l\,d\Pi_\Theta,
\]
and the countable families
\[
 \mathcal D_l=\left\{\sum_aq_a\Pi_\Theta(\cdot\mid C_{la}):
 q_a\in\mathbb Q_+,\ \sum_aq_a=1\right\},\qquad
 \mathcal D=\bigcup_l\mathcal D_l.
\]
Conditional-expectation approximation gives
\[
 f_l\to f\text{ in }L^1(\Pi_\Theta),\qquad
 \int f_l\log f_l\,d\Pi_\Theta\longrightarrow
 \int f\log f\,d\Pi_\Theta.
\]
Martingale convergence gives the $L^1$ limit. Jensen's inequality and lower semicontinuity give
\[
 \int f\log f\,d\Pi_\Theta
 \le\liminf_l\int f_l\log f_l\,d\Pi_\Theta
 \le\limsup_l\int f_l\log f_l\,d\Pi_\Theta
 \le\int f\log f\,d\Pi_\Theta.
\]
On a fixed partition,
\[
 \KL\left(\sum_aq_a\Pi_\Theta(\cdot\mid C_{la})\,\middle\Vert\,
               \Pi_\Theta\right)
 =\sum_aq_a\log\frac{q_a}{\Pi_\Theta(C_{la})},
 \qquad0\log0=0.
\]
This expression and bounded continuous moments are continuous in the cell masses.
Let
\[
 \mathcal R_n^{\mathbb Q}=(\Delta_{k-1}\cap\mathbb Q^k)^n,\qquad
 \mathcal D_n=\mathcal R_n^{\mathbb Q}\times\mathcal D^k.
\]
A diagonal rational approximation in this countable family gives
\[
 r_l\to r,\quad Q_{jl}\Rightarrow Q_j,\quad
 E_{Q_{jl}}b\to E_{Q_j}b\quad(b\text{ bounded continuous}),\qquad
 L_n(r_l,Q_l)\to L_n(r,Q).
\]

The constraints depend on $z=(r,(E_{Q_j}\theta)_j)$. Within each nonempty
cluster label set $J_i(z)$, the prescribed anchor rule is
\[
 \mathcal A_i(z)=\arg\max_{j\in J_i(z)}N_j(r),\qquad
 j_i(z)=\min\mathcal A_i(z),\qquad
 N_j(r)=N_{j_i(z)}(r)\quad(j\in\mathcal A_i(z)).
\]
Since $a_{nj}=\log(1+N_j)/\log n$, exchanging tied anchors preserves the
redundant-count exponents and occupancy-window membership.

For each of the finitely many cluster/anchor patterns $\lambda$, let
$\mathcal C$ be the compact allocation/mean-coordinate space with the closed
radius and count constraints imposed. Write its pattern constraints as
$f_{\lambda a}\ge0$ and $g_{\lambda b}>0$, where these functions are continuous.
Then
\[
 F_{\lambda,s}=\{z\in\mathcal C:
 f_{\lambda a}(z)\ge0\ (a),\quad g_{\lambda b}(z)\ge s^{-1}\ (b)\},
 \qquad
 \mathcal F_n=\bigcup_\lambda\bigcup_{s\ge1}F_{\lambda,s}.
\]
Enumerate this countable collection as $(F_s)_{s\ge1}$; the pattern constraints retain the prescribed assignment of every strict cell boundary.

Let $B$ be a closed metric ball in the compact density section and $L\in\mathbb N$. Set $J_n=c_n-L_n$ and let $v_{s,L,B}$ be its infimum subject to
\[
 (r,E_Q\theta)\in F_s,\qquad h_n(r,Q)\in B,\qquad
 \sum_j\KL(Q_j\Vert\Pi_\Theta)\le L.
\]
For $l\ge1$, define $v^{(l)}_{s,L,B}$ as the infimum over $\mathcal D_n$ subject instead to
\[
 d\{(r,E_Q\theta),F_s\}\le l^{-1},\quad
 d\{h_n(r,Q),B\}\le l^{-1},\quad
 \sum_j\KL(Q_j\Vert\Pi_\Theta)\le L+l^{-1}.
\]
The relaxed sets decrease, and entropy-preserving approximation gives
$v^{(l)}_{s,L,B}\le v_{s,L,B}$. If
$v_\infty=\lim_l v^{(l)}_{s,L,B}<\infty$, choose $z_l\in\mathcal D_n, J_n(z_l)\le v^{(l)}_{s,L,B}+l^{-1}$.
Compactness gives a subsequence $z_{l_q}\Rightarrow z$ satisfying the closed
constraints, with $\sum_j\KL(Q_j\Vert\Pi_\Theta)\le L$.
Lower semicontinuity gives $v_{s,L,B}\le J_n(z)\le\liminf_qJ_n(z_{l_q})\le v_\infty\le v_{s,L,B}$.
The same compactness excludes $v_\infty<\infty$ when the limiting feasible set is empty. Hence $v^{(l)}_{s,L,B}\uparrow v_{s,L,B}$.
Each approximating value is a countable infimum of Borel sample functions, so every $v_{s,L,B}$ is Borel.

Take a countable basis of open density sets $U$, and closed balls $B$ with rational radii and centers in a fixed dense set whose interiors cover $U$ and which are contained in $U$. For rational $a<b$, the closed profile epigraph satisfies
\[
 \{\operatorname{epi}F_{n,r,M}\cap[U\times(a,b)]\ne\varnothing\}
 =\bigcup_{s,L}\ \bigcup_{B\subset U}\{v_{s,L,B}<b\}.
\]
Indeed an epigraph point in this open rectangle can be approximated by raw feasible epigraph points there, and conversely a feasible value below $b$ gives such a point. Finite-objective laws have finite KL and hence occur for some $L$. The slice at $+\infty$ is deterministic; the lower bound $J_n\ge c_n-B_n$ excludes $-\infty$ at fixed sample. These hitting events prove Borel measurability of the closed profile epigraph. Subtracting a random continuous term preserves it, completing the model-specific verification.

\subsection{Proof of Proposition~\ref{prop:random-penalty}}\label{app:proof-random-penalty}
\begin{proof}
Write $h=v+t$, $v\in E$, $t\perp E$. Translation invariance of the domain and penalty makes $v$ unrestricted for each feasible $t$. Since $\mathsf Lt=0$ and $Z_\tau=\mathsf LX$, the difference between the negative objective at $v+t$ and at $X+t$ is $\frac12\|v-X\|_*^2+\frac12\|\mathsf L(v-X)\|_{\Xi_c^{-1}}^2 \ge0$.
The count term vanishes at $v=X$, so
\[
 \arg\min_{v\in E}F(v+t)=\{X\},\qquad
 F(X+t)=-\tfrac12\|X\|_*^2+F_{\rm sing}(t),\qquad
 F_{\rm sing}(t)=\tfrac12\|t\|_*^2-\W(t)+\mathfrak P_r(t).
\]
The deterministic singular penalty $\mathfrak P_r$ permits application of
Lemma~\ref{lem:gaussian-argmax} to the singular problem. In the sparse
specialization $t=0$, so $h=X$.
\end{proof}

\Needspace{10\baselineskip}
\subsection{Proof of Theorem~\ref{thm:vilimit}}\label{app:proof-vilimit}

We now combine the occupancy restriction, epigraph selection and regular-coordinate cancellation to identify the limiting optimizer.
\begin{proof}
\step{Step 1: Occupancy window and exact minimization.}
In the sparse regime put $b_n=\max_{j\in\mathcal R_n}a_{nj}$, and in the dense regime put $b_n=\max_{j\in\mathcal R_n}|a_{nj}-1|$. By Theorem~\ref{thm:phase}, choose deterministic $u_n\downarrow0$ such that $\Pp(b_n>u_n)\to0$. Then
\[
 \varepsilon_n=\max\{u_n,(\log n)^{-1/2}\}\downarrow0,
 \qquad \varepsilon_n\log n\ge\sqrt{\log n}\to\infty,
 \qquad \Pp(b_n>\varepsilon_n)\to0.
\]
This window is admissible. At criticality there is no occupancy restriction. Let $I_{n,M}$ indicate window membership and $\norm{\widehat h_n}_*\le M$. Then
\[
 \mathbb P(I_{n,M}=0)\le\mathbb P(b_n>\varepsilon_n)
 +\mathbb P(\norm{\widehat h_n}_*>M),
\]
with the first term omitted at criticality. Thus its limit superior is bounded by that of the radius-failure probability.
On $I_{n,M}=1$, global optimality and the definition of the profile give, for every feasible $h$,
\[
 \operatorname{PELBO}_{n,r,M}(h)\le\operatorname{ELBO}_n(\widehat q_n)
 \le\operatorname{PELBO}_{n,r,M}(\widehat h_n).
\]
At $h=\widehat h_n$ both bounds coincide. With the raw objective $\widetilde F_{n,r,M}$ and its lower-semicontinuous envelope $F_{n,r,M}$ as defined in Assumption~\ref{ass:profile},
\[
 \inf F_{n,r,M}\le F_{n,r,M}(\widehat h_n)
 \le\widetilde F_{n,r,M}(\widehat h_n)
 =\inf\widetilde F_{n,r,M}=\inf F_{n,r,M}.
\]
Thus the same point minimizes both objectives.
\step{Step 2: Joint selection on a section.}
The global negative criterion $F_r$ satisfies~\eqref{eq:profile-coercivity-radius} with $Z=Z_T$ from Lemma~\ref{lem:gaussian-argmax}. Hence its unique minimizer $H_r^\dagger$ has finite norm. On
$G_M=\{\|H_r^\dagger\|_*<M-1\}$, it is also the unique section minimizer, and recovery stays inside the radius-$M$ section.

Cap the selected point by $X_{n,M}=0$ off $\{I_{n,M}=1\}$, and otherwise set $X_{n,M}=\widehat h_n$. Include the section process/count vector $Y_{n,M}$ and the indicator in the representation of Theorem~\ref{thm:epi}. Step~1 supplies exact minimization; Assumption~\ref{ass:profile} supplies the jointly convergent epigraphs. The conditional conclusion of that theorem gives
\[
 X_M=H_r^\dagger\quad\text{on }\{I_M=1\}\cap G_M,\qquad
 \Pr(X_M\ne H_r^\dagger)
 \le\limsup_n\Pr(I_{n,M}=0)+\Pr(\|H_r^\dagger\|_*\ge M-1).
\]
Only uniqueness on this good event is required. The common centering $c_{n,r}$ makes the section criteria agree on overlaps.
\step{Step 3: Exhaustion.}
For a bounded Lipschitz $f$ with $\norm f_\infty\le1$, the original and capped points agree on $\{I_{n,M}=1\}$. The joint representation and Step~2 give
\begin{align*}
 \limsup_n|Ef(\widehat h_n)-Ef(H_r^\dagger)|
 &\le2\limsup_n\mathbb P(I_{n,M}=0)+2\mathbb P(X_M\ne H_r^\dagger)\\
 &\le4\limsup_n\mathbb P(I_{n,M}=0)
     +2\mathbb P(\norm{H_r^\dagger}_*\ge M-1).
\end{align*}
Using the window bound of Step~1, then taking $M\to\infty$, yields
\begin{equation}\label{eq:selection-exhaustion}
 \limsup_n|Ef(\widehat h_n)-Ef(H_r^\dagger)|
 \le4\limsup_n\mathbb P(\norm{\widehat h_n}_*>M)
   +2\mathbb P(\norm{H_r^\dagger}_*\ge M-1)\longrightarrow0.
\end{equation}
This argument applies along every initial subsequence, with the sample limit taken before the radius limit. For joint convergence take bounded Lipschitz $f(h,y)$ on the selected-point
and process/count product in this same representation. Capping changes
$f(\widehat h_n,Y_n)$ only on $\{I_{n,M}=0\}$, and replacing
$(X_M,Y_M)$ by $(H_r^\dagger,Y_M)$ changes it only on
$\{X_M\ne H_r^\dagger\}$. The same two probability bounds therefore
give joint convergence, in the sample-then-radius order. The transportation application is stated in Theorem~\ref{thm:joint} using the sequential expansion of Proposition~\ref{prop:wassdir}.
\end{proof}
\begin{proof}[Proof of Corollaries~\ref{cor:gauss} and~\ref{cor:densecrit}]
Put $E=\T_{\rm reg}$ and $X=\Pi_E\W$. Under the flat sparse profile, $Z_\tau=\mathsf LX$ gives, for $h\in E$,
\[
 \W(h)-\tfrac12\|h\|_*^2
 -\tfrac12\|\mathsf Lh-Z_\tau\|_{\Xi_c^{-1}}^2
 =\tfrac12\|X\|_*^2-\tfrac12\|h-X\|_*^2
 -\tfrac12\|\mathsf L(h-X)\|_{\Xi_c^{-1}}^2.
\]
The right side is maximized uniquely at $h=X$, with or without the count term. For an orthonormal basis $(e_j)_{j\le r_0}$ of $E$,
\[
 X=\sum_{j=1}^{r_0}\W(e_j)e_j,
 \qquad (\W(e_j))_{j\le r_0}\sim N_{r_0}(0,I_{r_0}).
\]
In Theorem~\ref{thm:vilimit}, retain the count penalty and substitute
\[
 \T_r=\begin{cases}\T_{\rm merge},&r=>,\\\T_k,&r={=}.\end{cases}
\]
\end{proof}

\subsection{Proof of Proposition~\ref{prop:general-approx}}

The same comparisons extend to approximate maximizers when their objective deficit is retained.
\begin{proof}
\step{Step 1: Occupancy and tangent domain.}
On $A_{n,M}=\{\|\widetilde h_n\|_*\le M,\ \widetilde q_n\in\mathcal C_{n,M}\}$,
the total deficit and the sparse/dense zero-direction competitors of
Assumption~\ref{ass:occupancy} give, on the corresponding exponent-violation event,
\begin{align*}
 -\delta_n&\le\operatorname{ELBO}_n(\widetilde q_n)
               -\operatorname{ELBO}_n(q_n^{(0)})
 \le-(\kappa-\phi_0)\epsilon\log n+o_P(\log n),&&\phi_0<\kappa,\\
 -\delta_n&\le\operatorname{ELBO}_n(\widetilde q_n)
               -\operatorname{ELBO}_n(q_n^{(1)})
 \le-(\phi_0-\kappa)\epsilon\log n+o_P(\log n),&&\phi_0>\kappa.
\end{align*}
Write $V_n$ for $\{\max_{j\in\widetilde{\mathcal R}_n}a_{nj}\ge\epsilon\}$
in the sparse regime and $\{\min_{j\in\widetilde{\mathcal R}_n}a_{nj}\le1-\epsilon\}$
in the dense regime. The uniform comparison error $u_{n,M}=o_P(1)$ satisfies
\[
 \Pr(V_n)\le\Pr(A_{n,M}^c)
 +\Pr\{\delta_n/\log n+|u_{n,M}|\ge|\kappa-\phi_0|\epsilon\}.
\]
First let $n\to\infty$ with $\delta_n=o_P(\log n)$, then $M\to\infty$.
The assumed class membership and tightness make both terms vanish.

For the fit's own anchors, Lemma~\ref{lem:inverse}, exact weight profiling
and the deterministic estimates in the proof of Theorem~\ref{thm:phase} give
\[
 D(\bar G(\widetilde q_n))=O_P(n^{-1/2}),\qquad
 \widetilde w_{nj}=(N_{nj}+\phi_0)/(n+k\phi_0),\qquad
 \min_i\widetilde w_{nj_i}\ge\pi_{\min}/(2k)
\]
with probability tending to one. In the sparse regime, the total redundant mass
$W_n=n^{-1+o_P(1)}$ and the anchor coefficients satisfy
\[
 \max_i\{|\alpha_{ni}|+\|\beta_{ni}\|+\|\Delta_{ni}^{\mathcal A}\|\}
 \le C\{D(\bar G(\widetilde q_n))+W_n\}=O_P(n^{-1/2}).
\]
Center $\alpha_{ni}$ to sum to zero and form the regular tangent $v_n$ as in
the calculation following~\eqref{eq:anchorrates}. Its Taylor bound is
\[
 \|\widetilde h_n-v_n\|_*
 \le C\sqrt n\{\textstyle\sum_i\|\Delta_{ni}^{\mathcal A}\|^2+W_n\}=o_P(1).
\]
In the dense regime, for every fixed $0<\epsilon<1/4$,
\[
 \Pr\{\min_j\widetilde w_{nj}\ge n^{-2\epsilon}\}\to1,\qquad
 \max_j\operatorname{dist}(\widetilde\theta_{nj},\operatorname{supp}G_*)^2
 \le\frac{D(\bar G(\widetilde q_n))}{\min_j\widetilde w_{nj}}
 =O_P(n^{-1/2+2\epsilon}).
\]
The deterministic dense and critical compactness arguments in Steps~3--4
of that proof now give the corresponding tangent domains; they require
these geometric bounds, not exact maximality.

\step{Step 2: Joint selection and transportation.}
Choose an admissible deterministic window containing the approximate fit
with probability tending to one, as in Step~1 of Theorem~\ref{thm:vilimit}.
On its radius-$M$ event, the raw negative profile and its closed envelope satisfy
\[
 \inf F_{n,r,M}\le F_{n,r,M}(\widetilde h_n)
 \le\widetilde F_{n,r,M}(\widetilde h_n)
 \le c_{n,r}-\operatorname{ELBO}_n(\widetilde q_n)
 \le\inf F_{n,r,M}+\delta_n.
\]
The last inequality uses the section supremum being bounded by the global
supremum, and closure preserving the section infimum.
For $\delta_n=o_P(1)$, Theorem~\ref{thm:epi} applies with minimizing error
$0\le e_{n,M}\le\delta_n$ and the same radius/window indicator as in
Theorem~\ref{thm:vilimit}. Its conditional conclusion identifies the limit
with $H_r^\dagger$ on the indicator-one event and
$\{\|H_r^\dagger\|_*<M-1\}$. The joint exhaustion argument~\eqref{eq:selection-exhaustion}
therefore gives $\widetilde h_n\weakto H_r^\dagger$, jointly with the process/count coordinates.
The arbitrary-mixing-measure transfer at the start of the proof of
Theorem~\ref{thm:joint} and the continuous square-root map then yield
\[
 (\widetilde h_n,\sqrt nW_2^2(\bar G(\widetilde q_n),G_*),
             n^{1/4}W_2(\bar G(\widetilde q_n),G_*))
 \Rightarrow(H_r^\dagger,\Omega(H_r^\dagger),\sqrt{\Omega(H_r^\dagger)}).
\]
\end{proof}

\section{Proofs for the Wasserstein limits}\label{app:transport}

The general stochastic transfer, VI regime consequences, dual/shortest-path representation and finer one-component identity are proved below.

\appendixtoolheading{The transportation functional}

For distinct true atoms put $d_{ir}=\norm{\theta_i^*-\theta_r^*}$, and let $s_*=\min_{i\ne r}d_{ir}>0, (k_*\ge2), D_*=\max_{i,r}d_{ir}$.
Write $\Psi^{\rm LP}(x,y)$ for the objective in Equation~\eqref{eq:LP}, minimized over the polyhedron
\begin{equation}\label{eq:LPconstraints}
\mathcal P(\alpha,c)=\Bigl\{(x,y)\ge0:\ \sum_{i=1}^{k_*}y_{\ell i}=c_\ell\ (\ell\le q),\ \ \sum_{r\ne i}(x_{ir}-x_{ri})=\alpha_i+\sum_{\ell=1}^qy_{\ell i}\ (i\le k_*)\Bigr\}.
\end{equation}
Rows with $c_\ell=0$ force $y_{\ell\cdot}=0$. For a group $J$ of coincident locations, merge its rows by $y_i=\sum_{\ell\in J}y_{\ell i}$ and put $c=\sum_{\ell\in J}c_\ell$. If $c>0$, the reverse split is
\[
 y_{\ell i}=\frac{c_\ell}{c}y_i,\qquad
 \sum_i y_{\ell i}=c_\ell,\qquad \sum_{\ell\in J}y_{\ell i}=y_i.
\]
Thus the row and balance constraints and the cost at the common location are preserved. If $c=0$, all constituent masses and feasible row entries are zero, so the reverse split assigns zero to every entry. The optimal value therefore depends only on $\alpha$ and the measure $\nu=\sum_\ell c_\ell\delta_{\eta_\ell}$. Its value is $M_*(\alpha,\nu)$, and $\Omega$ is defined by Equation~\eqref{eq:Omega}. This row invariance makes the cited sequential expansion and the stochastic transfer below independent of the chosen representation of $\nu$.

\subsection{Proof of Proposition~\ref{prop:wassdir}}\label{app:proof-wassdir}
The deterministic expansion is \citet[Proposition~4.1]{LePhamRinaldoHo2026}, with the same mass-balance program~\eqref{eq:LPconstraints}. Their Remark~4.2 explicitly permits arbitrary deterministic sequences, independently of the estimator. Continuity of $\Omega$ is their Lemma~C.4, restated below for subsequent stochastic transfer.

\begin{lemma}[Continuity of the transportation functional]\label{lem:Omega-continuity}
Under Assumptions~\ref{ass:geom}--\ref{ass:strongid}, $\Omega$ is continuous on $\T_k$ in $L^2(P_*)$.
\end{lemma}
This is \citet[Lemma~C.4]{LePhamRinaldoHo2026}, under the hypothesis correspondence in Appendix~\ref{app:prelim}.

\subsection{Proof of Theorem~\ref{thm:joint} and Corollary~\ref{cor:sparseW}}

\begin{proof}
We prove the transfer for any random $\widetilde G_n\in\cO_k(\Theta)$ with
$\widetilde h_n=\sqrt n(p_{\widetilde G_n}-p_{G_*})/p_{G_*}\weakto H$ in $L^2(P_*)$, $H\in\T_k$ almost surely, under Assumptions~\ref{ass:geom}--\ref{ass:strongid}. The main statement is its VI specialization.

Let $\mathcal L$ be the closed linear span in $L^2(P_*)$ of the images of
$f_\theta/p_{G_*}$, $\nabla f_\theta/p_{G_*}$ and $\nabla^2f_\theta/p_{G_*}$.
The relative envelope and dominated convergence make these maps continuous
on compact $\Theta$, so $\mathcal L$ is separable. Finite mixtures and
Equation~\eqref{eq:tangent} place the following domains in $\mathcal L$:
\[
 \mathcal H_n=g_n(\cO_k(\Theta)),\qquad
 g_n(G)=\sqrt n\,\frac{p_G-p_{G_*}}{p_{G_*}},\qquad
 \mathcal H_n\cup\T_k\subset\mathcal L.
\]

For $G_m\Rightarrow G$, kernel continuity and the common relative
envelope give, by dominated convergence,
\[
 \|g_n(G_m)-g_n(G)\|_*
 =\sqrt n\left\|\frac{p_{G_m}-p_G}{p_{G_*}}\right\|_*\longrightarrow0.
\]
Assumption~\ref{ass:id} gives injectivity, so the compact-to-Hausdorff
homeomorphism theorem gives
\[
 g_n\text{ injective},\quad\cO_k(\Theta)\text{ compact}
 \quad\Longrightarrow\quad
 g_n^{-1}:\mathcal H_n\to\cO_k(\Theta)\text{ continuous}.
\]
The weak and $W_2$ topologies agree on the compact parameter space.
Consequently $F_n:\mathcal H_n\to\mathcal L\times\R$, $F_n(h)=\bigl(h,\sqrt n\,W_2^2(g_n^{-1}(h),G_*)\bigr)$
is continuous on a Borel domain, and $F_n(\widetilde h_n)$ is measurable.

Put $F(h)=(h,\Omega(h))$ on $\T_k$. This domain is closed in $\mathcal L$
by compactness of bounded tangent sections, and $F$ is continuous by
Lemma~\ref{lem:Omega-continuity}. For any subsequence $n_j$ and
$h_j=g_{n_j}(G_j)\to h\in\T_k$, put $t_j=n_j^{-1/2}$. Proposition~\ref{prop:wassdir}
gives
\[
 \frac{p_{G_j}-p_{G_*}}{t_jp_{G_*}}=h_j\longrightarrow h,
 \qquad
 \frac{W_2^2(G_j,G_*)}{t_j}\longrightarrow\Omega(h).
\]
These two limits give $F_{n_j}(h_j)\to F(h)$, the sequential condition
of the extended continuous mapping theorem
\citep[Theorem~1.11.1]{VanderVaartWellner1996}. Since $H\in\T_k$ almost surely,
\[
 F_n(\widetilde h_n)\weakto F(H)=(H,\Omega(H)).
\]
The map $(h,w)\mapsto\sqrt w$ is continuous for $w\ge0$, so
$n^{1/4}W_2(\widetilde G_n,G_*)\weakto\sqrt{\Omega(H)}$.
\end{proof}

\begin{proof}[Proof of Corollary~\ref{cor:sparseW}]
Apply the general transfer just proved and Equation~\eqref{eq:Omega}, setting $C=\nu=0$ in the regular domain and $\nu=0$ in the merging domain.

For the Gaussian conclusion, take $H=\Pi_{\T_{\rm reg}}\W$ and $k_*\ge2$, and define the linear coordinate map
$\Phi(h_{\alpha,\beta,0,0})=(\alpha_1,\ldots,\alpha_{k_*-1},\beta)$.
Assumption~\ref{ass:strongid} gives injectivity, and both spaces have dimension
$r_0=k_*(d+1)-1$. For an orthonormal basis $(e_j)_{j=1}^{r_0}$ of $\T_{\rm reg}$,
\[
 \Phi(H)=\sum_{j=1}^{r_0}\W(e_j)\Phi(e_j)\sim N(0,\Sigma_\Phi),
 \qquad
 \Sigma_\Phi=\sum_{j=1}^{r_0}\Phi(e_j)\Phi(e_j)^\top\succ0,
\]
since the $\Phi(e_j)$ span the coordinate space. The free mass vector
$(A_1,\ldots,A_{k_*-1})$ therefore has a positive Gaussian density everywhere,
with $A_{k_*}=-\sum_{i<k_*}A_i$.

Proposition~\ref{prop:transport-dual} bounds $M_*(A,0)$ between
$s_*^2\norm A_1/2$ and $D_*^2\norm A_1/2$. For $\epsilon>0$ and $K>0$,
\begin{align*}
 \Pp\{M_*(A,0)=0\}&=\Pp\{A=0\}=0,\\
 \Pp\{M_*(A,0)\le\epsilon\}
 &\ge\Pp\{\norm A_1\le2\epsilon/D_*^2\}>0,\\
 \Pp\{M_*(A,0)>K\}
 &\ge\Pp\{\norm A_1>2K/s_*^2\}>0.
\end{align*}
\end{proof}

\begin{lemma}[Conditional density-to-transport transfer]\label{lem:conditional-transport}
Under Assumptions~\ref{ass:geom}--\ref{ass:strongid}, let $Q_n$ be a measurable random law on $\cO_k(\Theta)$, and set
$\mathfrak h_n(G)=\sqrt n(p_G-p_{G_*})/p_{G_*}$ and $\Psi_n(G)=\sqrt nW_2^2(G,G_*)$.
Let $\mu_n$ and $\Lambda_n$ be its induced density and joint density/loss laws. Suppose $\nu_n$ is a random law on $\T_k$ with $d_{\rm BL}(\mu_n,\nu_n)\to_P0$, and, for every $\epsilon>0$,
\[
 \lim_{R\to\infty}\limsup_n\Pr\{\mu_n(\|h\|_*>R)+\nu_n(\|h\|_*>R)>\epsilon\}=0.
\]
Then, with $\Gamma(h)=(h,\Omega(h))$,
$d_{\rm BL}(\Lambda_n,\Gamma_\#\nu_n)\to_P0$.
\end{lemma}
\begin{proof}
Let $K_R$ be the compact secant section of Lemma~\ref{lem:laq}, and put $T_R=\T_k\cap\{\|h\|_*\le R\}$, a closed subset of $K_R$ because the secants of Lemma~\ref{lem:secantdonsker} have unit $L^2(P_*)$ norm. Continuity and Tietze's theorem give a bounded continuous extension $\Omega_R$ of $\Omega|_{T_R}$ to $K_R$. The deterministic expansion is uniform on this section:
\begin{equation}\label{eq:uniform-transport-transfer}
 \delta_{n,R}:=\sup_{\sqrt n\rho(G)\le R}
 |\Psi_n(G)-\Omega_R\{\mathfrak h_n(G)\}|\longrightarrow0.
\end{equation}
Indeed, a violating sequence has a subsequence with $\mathfrak h_n(G_n)\to h\in T_R$ by compactness and Proposition~\ref{prop:tangent}. Proposition~\ref{prop:wassdir} gives $\Psi_n(G_n)\to\Omega(h)$, while continuity gives $\Omega_R\{\mathfrak h_n(G_n)\}\to\Omega(h)$, a contradiction.

For the bounded unit-Lipschitz functions $f$ on the density/loss product, the class $h\mapsto f(h,\Omega_R(h))$ is uniformly bounded and equicontinuous on $K_R$. A finite uniform $\eta/2$-net, followed by Lipschitz approximation, McShane extension and truncation at $\pm1$, gives a common $L_{\eta,R}<\infty$ such that
\begin{align*}
 d_{\rm BL}(\Lambda_n,\Gamma_\#\nu_n)
 &\le\delta_{n,R}+2\eta+L_{\eta,R}d_{\rm BL}(\mu_n,\nu_n)\\
 &\quad+2\mu_n(\|h\|_*>R)+2\nu_n(\|h\|_*>R).
\end{align*}
For fixed $R,\eta$, take $n\to\infty$, then $\eta\downarrow0$ and $R\to\infty$. The assumed tightness removes the tails in sampling probability.
\end{proof}

\subsection{Proof of Proposition~\ref{prop:transport-dual}}

We use the potentials $\mathcal U_*$ and shortest-path costs $c_*(i,j)$ defined in Proposition~\ref{prop:transport-dual}.

\begin{proof}
Write $\nu=\sum_{\ell=1}^qc_\ell\delta_{\eta_\ell}$ with $c_\ell>0$, and put $e_{\ell i}=\norm{\eta_\ell-\theta_i^*}^2$.

\par\medskip\noindent\textit{Primal attainment.}\enspace
Set $y_{\ell i}=c_\ell\mathbf1\{i=1\}$ and $b_i=\alpha_i+\sum_\ell y_{\ell i}$.
Mass conservation gives $B:=\sum_i b_i^+=\sum_i b_i^-$. A feasible flow is $x_{ir}=b_i^+b_r^-/B$ ($B>0$, $i\ne r$) and $\sum_{r\ne i}(x_{ir}-x_{ri})=b_i$,
with $x=0$ if $B=0$. On the feasible cost sublevel $\Psi^{\rm LP}\le C$ through
this competitor, for $k_*\ge2$, $\sum_{i\ne r}x_{ir}\le C/s_*^2$ and $\sum_{\ell,i}y_{\ell i}=\nu(\Theta)$.
These bounds make the closed sublevel compact and hence give attainment. For $k_*=1$ the row constraints already determine the flow. When $\|\alpha\|_1+\nu(\Theta)$ is bounded and the locations lie in compact $\Theta$,
the competitor has bounded cost; the same bounds on $x$ and $y$ therefore hold uniformly for all minimizers.

\step{Step 1: Duality.}
Attach multipliers $u_i$ to the balance constraints and $v_\ell$ to the row constraints. The Lagrangian is
\begin{align*}
\mathcal L(x,y;u,v)
&=\Psi^{\rm LP}(x,y)+\sum_iu_i\Bigl\{\alpha_i+\sum_\ell y_{\ell i}-\sum_{r\ne i}(x_{ir}-x_{ri})\Bigr\}+\sum_\ell v_\ell\Bigl(c_\ell-\sum_iy_{\ell i}\Bigr)\\
&=\sum_i\alpha_iu_i+\sum_\ell c_\ell v_\ell\\
&\quad+\sum_{i\ne r}\bigl(d_{ir}^2-u_i+u_r\bigr)x_{ir}
       +\sum_{\ell,i}\bigl(e_{\ell i}+u_i-v_\ell\bigr)y_{\ell i}.
\end{align*}
Its infimum over $(x,y)\ge0$ is finite exactly when
\begin{equation}\label{eq:dualfeasible}
u_i-u_r\le d_{ir}^2\quad(i\ne r),\qquad v_\ell\le u_i+e_{\ell i}\quad(\ell,i),
\end{equation}
and then equals $\sum_i\alpha_iu_i+\sum_\ell c_\ell v_\ell$. The primal is feasible with a finite optimum. Finite-dimensional linear-programming duality therefore gives
\[
M_*(\alpha,\nu)=\max\Bigl\{\sum_i\alpha_iu_i+\sum_\ell c_\ell v_\ell:\ (u,v)\ \text{satisfies}~\eqref{eq:dualfeasible}\Bigr\},
\]
with the maximum attained. Because $c_\ell>0$, take
$v_\ell=\min_i(u_i+e_{\ell i})$ for each fixed $u$. A common shift
$(u,v)\mapsto(u+\lambda\mathbf1,v+\lambda\mathbf1)$ preserves
Equation~\eqref{eq:dualfeasible}, with
\[
 \Delta\mathrm{objective}=\lambda\{\sum_i\alpha_i+\nu(\Theta)\}=0,
 \qquad\lambda=-u_1.
\]
This normalization gives Equation~\eqref{eq:transport-dual}. For $k_*=1$, $\mathcal U_*=\{0\}$
and there are no $x$ variables.

\step{Step 2: Path representation.}
Let $\nu=0$, and let $W(\alpha)$ denote the right-hand side of~\eqref{eq:mass-path-transport}. For the upper bound, fix a feasible $\zeta$ and, for each pair $(i,j)$, a path $\mathsf P_{ij}$ from $i$ to $j$ attaining $c_*(i,j)$. Put $x_{ab}=\sum_{i,j}\zeta_{ij}\mathbf1\{(a,b)\in\mathsf P_{ij}\}$ ($a\ne b$).
Each path contributes to net outflow only at its endpoints. Therefore
\begin{align*}
 \sum_{b\ne a}(x_{ab}-x_{ba})
 &=\sum_j\zeta_{aj}-\sum_i\zeta_{ia}=\alpha_a,\\
 M_*(\alpha,0)&\le\Psi^{\rm LP}(x,0)
 =\sum_{i,j}\zeta_{ij}\sum_{(a,b)\in\mathsf P_{ij}}d_{ab}^2
 =\sum_{i,j}c_*(i,j)\zeta_{ij}.
\end{align*}
Minimizing over $\zeta$ gives $M_*(\alpha,0)\le W(\alpha)$.

For the lower bound, let $x$ be an optimal flow. Add a source $\mathsf s$ with arcs $(\mathsf s,i)$ carrying $\alpha_i^+$ and a sink $\mathsf t$ with arcs $(j,\mathsf t)$ carrying $\alpha_j^-$. The augmented flow is conserved at every true vertex. Repeatedly choose either an $\mathsf s$--$\mathsf t$ path or a cycle in the support of the remaining flow, and subtract the minimum flow along it. Each subtraction removes at least one arc from the support, so the procedure ends after finitely many steps and gives
\[
x=\sum_{\mathsf P}f_{\mathsf P}\mathbf1_{\mathsf P}+\sum_{\mathsf C}g_{\mathsf C}\mathbf1_{\mathsf C},\qquad f_{\mathsf P},g_{\mathsf C}\ge0,
\]
where each $\mathsf P$ is a path without repeated vertices from some $i$ with $\alpha_i>0$ to some $j$ with $\alpha_j<0$, and each $\mathsf C$ is a cycle. With $\zeta_{ij}=\sum_{\mathsf P:i\to j}f_{\mathsf P}$, the saturated
source and sink arcs give $\sum_j\zeta_{ij}=\alpha_i^+$ and
$\sum_i\zeta_{ij}=\alpha_j^-$. Cycles have nonnegative cost, and each path costs at least $c_*(i,j)$, so
\[
M_*(\alpha,0)=\Psi^{\rm LP}(x,0)\ge\sum_{\mathsf P}f_{\mathsf P}\,\mathrm{cost}(\mathsf P)\ge\sum_{i,j}c_*(i,j)\zeta_{ij}\ge W(\alpha).
\]
This proves~\eqref{eq:mass-path-transport}.

\step{Step 3: Bounds and the norm property.}
Let $k_*\ge2$ and put $\mathcal Z_0=\{\alpha\in\R^{k_*}:\sum_i\alpha_i=0\}$; take $\alpha\in\mathcal Z_0$. Any feasible $\zeta$ in~\eqref{eq:mass-path-transport} has total mass $\sum_{i,j}\zeta_{ij}=\sum_i\alpha_i^+=\norm\alpha_1/2$, and it vanishes on the diagonal because $\alpha_i^+\alpha_i^-=0$. Every path between distinct vertices contains an arc, so $s_*^2\le c_*(i,j)\le d_{ij}^2\le D_*^2$ for $i\ne j$. Hence
\[
\frac{s_*^2}{2}\norm\alpha_1\le M_*(\alpha,0)\le\frac{D_*^2}{2}\norm\alpha_1 .
\]
For the norm property, let $\widetilde{\mathcal U}=\{u:u_i-u_r\le d_{ir}^2\ \forall i\ne r\}=\mathcal U_*+\R\mathbf1$. By~\eqref{eq:transport-dual} with $\nu=0$ and $\alpha\in\mathcal Z_0$,
\[
M_*(\alpha,0)=\sigma(\alpha):=\max_{u\in\widetilde{\mathcal U}}\alpha^\top u .
\]
Both orientations of the constraints give $\widetilde{\mathcal U}=-\widetilde{\mathcal U}$.
Consequently
\[
 \sigma(t\alpha)=|t|\sigma(\alpha),\qquad
 \sigma(\alpha+\widetilde\alpha)
 \le\max_u\alpha^\top u+\max_u\widetilde\alpha^\top u
 =\sigma(\alpha)+\sigma(\widetilde\alpha).
\]
The lower bound gives positivity off zero, so $\sigma$ is a norm on $\mathcal Z_0$. Thus
\[
|M_*(\alpha,0)-M_*(\widetilde\alpha,0)|\le M_*(\alpha-\widetilde\alpha,0)\le\frac{D_*^2}2\norm{\alpha-\widetilde\alpha}_1 .
\]
\end{proof}

\subsection{Proof of Proposition~\ref{prop:onecomp}}

For one true atom the first-order mass flow vanishes; the exact coupling identity gives the finer scale.

\begin{proof}
Write $\widehat G_n=\sum_j\bar w_{nj}\delta_{\bar\vartheta_{nj}}$; the argument uses only the stated joint limits, so it applies to any random mixing measures with those limits. Every coupling with a point mass is the product coupling, so
\begin{equation}\label{eq:onepointW}
nW_2^2(\widehat G_n,\delta_{\theta_*})=\bar w_{n1}\norm{\sqrt n(\bar\vartheta_{n1}-\theta_*)}^2+\sum_{j=2}^kn\bar w_{nj}\norm{\bar\vartheta_{nj}-\theta_*}^2 .
\end{equation}
Tightness and fixed $k$ give
\[
 1-\bar w_{n1}=\sum_{j\ge2}\bar w_{nj}=O_P(n^{-1}),\qquad
 \left(\sqrt n(\bar\vartheta_{n1}-\theta_*),
 (n\bar w_{nj},\bar\vartheta_{nj})_{j\ge2},\bar w_{n1}\right)
 \Rightarrow\left(Z,(R_j,\eta_j^\circ)_{j\ge2},1\right),
\]
where Slutsky's lemma appends the constant coordinate to the assumed joint limit. Applying the continuous expression in Equation~\eqref{eq:onepointW}
to that joint limit gives
\[
 nW_2^2(\widehat G_n,\delta_{\theta_*})
 \weakto \|Z\|^2+\sum_{j=2}^kR_j\|\eta_j^\circ-\theta_*\|^2.
\]

For the auxiliary rate bound, assume $\sqrt n(\bar\vartheta_{n1}-\theta_*)=O_P(1)$ and $\max_{j\ge2}n\bar w_{nj}=O_P(\ell_n)$ for deterministic $\ell_n\ge1$. Equation~\eqref{eq:onepointW} and $\norm{\bar\vartheta_{nj}-\theta_*}\le R_\Theta$ give
\[
nW_2^2(\widehat G_n,\delta_{\theta_*})\le\norm{\sqrt n(\bar\vartheta_{n1}-\theta_*)}^2+(k-1)R_\Theta^2\max_{j\ge2}n\bar w_{nj}=O_P(\ell_n).
\]
\end{proof}

\section{Proofs for exponential-family mixtures}\label{app:ef}\label{app:ef-limits}
This appendix proves the exponential-family results of Sections~\ref{sec:ef-verify} and~\ref{sec:explicit}.

We write $\pi$ for the density of $\Pi_\Theta$, $\pi_{\max}=\max_\Theta\pi$, $\pi^\Theta_{\min}=\min_\Theta\pi$, $\varrho_\pi=\pi_{\max}/\pi^\Theta_{\min}$,
\[
\underline a=\min_{\theta\in\Theta}\lambda_{\min}\{\nabla^2A(\theta)\},\qquad\bar a=\max_{\theta\in\Theta}\lambda_{\max}\{\nabla^2A(\theta)\},
\]
and $f_\theta=f(\cdot\mid\theta)$. By convexity of $\cN$ and Assumption~\ref{ass:ef-moments}(a), $\E_{\theta_i^*}e^{s\norm T}<\infty$ for small $s>0$, so $T$ has moments of every order under $P_*$.

\appendixtoolheading{Profiling, envelope and localization}\label{app:ef-local}

Exact factor optimization gives an allocation objective whose finite-sample envelope can be compared with explicit sparse and dense competitors. This comparison establishes the localization and occupancy assertions of Theorem~\ref{thm:ef-main}.

\appendixtoolheading{Exact profiling}\label{sec:efa-profiling}

For responsibilities $r=(r_{ij})\in(\Delta_{k-1})^n$, where $r_{ij}=q_{z_i}(Z_i=j)$ and $\Delta_{k-1}$ is the $k$-coordinate probability simplex defined in Section~\ref{sec:model}, write
\[
N_j=\sum_{i=1}^nr_{ij},\qquad U_j=\sum_{i=1}^nr_{ij}T(X_i)\in\R^d,\qquad H(r_i)=-\sum_{j=1}^kr_{ij}\log r_{ij},
\]
and, for $N\ge0$ and $U\in\R^d$,
\begin{equation}\label{eq:efa-Z}
\cZ(N,U)=\int_\Theta e^{\varphi_{N,U}(\theta)}\pi(\theta)\,d\theta,\qquad
\varphi_{N,U}(\theta)=\theta^\top U-NA(\theta).
\end{equation}
For a probability vector $N/n$, put $\mathrm{Beta}(\alpha)=\prod_j\Gamma(\alpha_j)/\Gamma(\sum_j\alpha_j)$ and
\[
D_{w,n}(N)=\log\frac{\mathrm{Beta}(\phi_0\mathbf 1+N)}{\mathrm{Beta}(\phi_0\mathbf 1)}-\sum_{j=1}^kN_j\log\frac{N_j}n,
\]
with $0\log0=0$.

\begin{lemma}[Exact profiled objective]\label{lem:efa-reduction}
After the weight and location factors are optimized for fixed allocation factors, the ELBO equals
\begin{equation}\label{eq:efa-PELBO}
\cL_n(r)=\sum_{i=1}^n\log h(X_i)+\sum_{i=1}^nH(r_i)+\log\frac{\mathrm{Beta}(\phi_0\mathbf 1+N)}{\mathrm{Beta}(\phi_0\mathbf 1)}+\sum_{j=1}^k\log\cZ(N_j,U_j).
\end{equation}
The map $r\mapsto\cL_n(r)$ is continuous on $(\Delta_{k-1})^n$ and jointly measurable in the observations and $r$. It attains its maximum, and a measurable maximizer exists.
\end{lemma}

\begin{proof}
For any reference probability $\Pi$ and integrable normalizer, the Gibbs identity is
\[
 E_Qv-\KL(Q\Vert\Pi)
 =\log\int e^v\,d\Pi-\KL(Q\Vert Q_v),\qquad
 dQ_v=\frac{e^v\,d\Pi}{\int e^v\,d\Pi}.
\]
Applying it to weights and locations gives the optimizers
\[
 q_w=\operatorname{Dirichlet}(\phi_0\mathbf1+N),\qquad
 dq_j=\cZ(N_j,U_j)^{-1}e^{\varphi_{N_j,U_j}}\,d\Pi_\Theta.
\]
The remaining terms are
\begin{align*}
 \sum_{i,j}r_{ij}\log h(X_i)&=\sum_i\log h(X_i),\\
 \int_{\Delta_{k-1}}\prod_jw_j^{N_j}\,d\operatorname{Dir}_{\phi_0\mathbf1}(w)
 &=\frac{\mathrm{Beta}(\phi_0\mathbf1+N)}{\mathrm{Beta}(\phi_0\mathbf1)},\\
 -\sum_{i,j}r_{ij}\log r_{ij}&=\sum_iH(r_i).
\end{align*}
Substitution gives Equation~\eqref{eq:efa-PELBO}; feasibility gives
\[
 N_j=0\quad\Longrightarrow\quad r_{ij}=0\ (i\le n)
 \quad\Longrightarrow\quad U_j=0,\qquad\cZ(0,0)=1.
\]

For fixed data, continuity on compact $K\times\Theta$, $K=(\Delta_{k-1})^n$, gives
\[
 \sup_{r\in K,\theta\in\Theta}
 e^{\theta^\top U_j(r)-N_j(r)A(\theta)}<\infty.
\]
Dominated convergence and positivity therefore give
\[
 r_l\to r\quad\Longrightarrow\quad
 \cZ\{N_j(r_l),U_j(r_l)\}\to\cZ\{N_j(r),U_j(r)\}>0,
 \qquad \cL_n(r_l)\to\cL_n(r).
\]
The objective is Carath\'eodory. For the countable dense set
$D=(\Delta_{k-1}\cap\mathbb Q^k)^n\subset K$, the measurable maximum theorem applies to
\[
 V_n(X):=\max_{r\in K}\cL_n(X,r)=\sup_{r\in D}\cL_n(X,r),\qquad
 A_n(X):=\{r\in K:\cL_n(X,r)=V_n(X)\}\ne\varnothing.
\]
A measurable selector $\widehat r_n(X)\in A_n(X)$ gives
\[
 \widehat N_j(X)=\sum_i\widehat r_{ij}(X),\qquad
 \widehat U_j(X)=\sum_i\widehat r_{ij}(X)T(X_i).
\]
Substitution of these measurable statistics into the displayed Gibbs kernels
gives measurable factors.
\end{proof}

For $N>0$ the function $\varphi_{N,U}$ is strictly concave on $\Theta$, with $\nabla^2\varphi_{N,U}\preceq-N\underline aI_d$. Let
\[
Q(N,U)=\max_{\theta\in\Theta}\varphi_{N,U}(\theta),\qquad\eta(N,U)=\argmax_{\theta\in\Theta}\varphi_{N,U}(\theta),
\]
and put $Q(0,0)=0$ and $\eta(0,0)=\theta_1^*$. If $U/N\in\nabla A(\operatorname{int}\Theta)$, then $\eta(N,U)=(\nabla A)^{-1}(U/N)$ is the unconstrained maximizer over $\cN$. Let $\eta_j=\eta(N_j,U_j)$, $w_j^\circ=N_j/n$ and $G_r^\circ=\sum_{j=1}^kw_j^\circ\delta_{\eta_j}\in\cO_k(\Theta)$.

\paragraph{Classification decomposition.}
For every $r\in(\Delta_{k-1})^n$,
\begin{equation}\label{eq:efa-decomp}
\cL_n(r)=\ell_n(G_r^\circ)-\cK_n(r)+D_{w,n}(N)+\sum_{j=1}^kD_\pi(N_j,U_j),
\end{equation}
where $\cK_n(r)=\sum_i\KL\{q_{z_i}\|P_{G_r^\circ}(Z_i\in\cdot\mid X_i)\}\ge0$ and $D_\pi(N,U)=\log\cZ(N,U)-Q(N,U)$. Moreover,
\begin{equation}\label{eq:efa-classmax}
\ell_n(G_r^\circ)-\cK_n(r)=\max_{w\in\Delta_{k-1},\ \theta\in\Theta^k}\sum_{i=1}^n\sum_{j=1}^kr_{ij}\log\frac{w_jf_{\theta_j}(X_i)}{r_{ij}}.
\end{equation}
By the definition of $\cK_n$,
\[
\ell_n(G_r^\circ)-\cK_n(r)=\sum_{i,j}r_{ij}\log\frac{w_j^\circ f_{\eta_j}(X_i)}{r_{ij}}
=\sum_i\log h(X_i)+\sum_iH(r_i)+\sum_jN_j\log w_j^\circ+\sum_jQ(N_j,U_j).
\]
The maximizing terms separate:
\begin{align*}
 \sum_jN_j\log w_j
 &=\sum_jN_j\log w_j^\circ-n\KL(w^\circ\Vert w)
 \le\sum_jN_j\log w_j^\circ,\\
 \sum_j\varphi_{N_j,U_j}(\theta_j)&\le\sum_jQ(N_j,U_j).
\end{align*}
Equality holds at $(w^\circ,\eta)$, proving~\eqref{eq:efa-classmax}. Subtracting this value from~\eqref{eq:efa-PELBO} yields~\eqref{eq:efa-decomp}; zero counts use $U_j=0$, $\cZ(0,0)=1$ and $Q(0,0)=0$.

\begin{lemma}[Normalizer bounds]\label{lem:efa-normalizers}
\begin{enumerate}[label=(\alph*)]
\item For all feasible $(N,U)$, $D_\pi(N,U)\le0$. For $N>0$,
\[
D_\pi(N,U)\le\log\pi_{\max}+\frac d2\log\frac{2\pi}{\underline a}-\frac d2\log N .
\]
Consequently $D_\pi(N,U)\le C_\pi-\frac d2\log(1+N)$, with $C_\pi$ depending only on $\pi$, $\underline a$ and $d$.
\item If $\delta>0$, $N\ge\delta^{-2}$ and the ball of radius $\delta$ about $\eta(N,U)$ lies in $\Theta$, then
\[
D_\pi(N,U)\ge\log\pi^\Theta_{\min}+\log\vol(B_1)-\frac{\bar a}2-\frac d2\log N,
\]
where $B_1$ is the Euclidean unit ball of $\R^d$.
\item There is $C_w<\infty$, depending only on $k$ and $\phi_0$, such that for all $N\in[0,n]^k$ with $\sum_jN_j=n$,
\[
\Bigl|D_{w,n}(N)-\Bigl(\phi_0-\frac12\Bigr)\sum_{j=1}^k\log(1+N_j)+\Bigl(k\phi_0-\frac12\Bigr)\log n\Bigr|\le C_w .
\]
\item If every $N_j\ge1$, with $s_j=N_j/n$,
\[
 D_{w,n}(N)=-\frac{k-1}{2}\log n+(\phi_0-\tfrac12)\sum_j\log s_j
 +\frac{k-1}{2}\log(2\pi)-\log\mathrm{Beta}(\phi_0\mathbf1)
 +O\Bigl(\sum_jN_j^{-1}\Bigr),
\]
with a constant depending only on fixed $k,\phi_0$.
\end{enumerate}
\end{lemma}

\begin{proof}
\step{Step 1: Uniform normalizer bounds.}
(a) Write $\varphi=\varphi_{N,U}$ and $\eta=\eta(N,U)$. By constrained optimality on the convex set $\Theta$, $\nabla\varphi(\eta)^\top(\theta-\eta)\le0$, and $\nabla^2\varphi\preceq-N\underline aI_d$, so
\begin{equation}\label{eq:efa-quadratic}
\varphi(\theta)\le Q(N,U)-\frac{N\underline a}2\norm{\theta-\eta}^2,\qquad\theta\in\Theta .
\end{equation}
Prior normalization and the Gaussian integral give
\[
 \cZ(N,U)e^{-Q(N,U)}\le1,\qquad
 \cZ(N,U)e^{-Q(N,U)}
 \le\pi_{\max}\int_{\R^d}e^{-N\underline a\|u\|^2/2}\,du
 =\pi_{\max}\left(\frac{2\pi}{N\underline a}\right)^{d/2}.
\]
Taking logarithms, with $C_0=\log\pi_{\max}+\frac d2\log(2\pi/\underline a)$,
\[
 D_\pi(N,U)+\tfrac d2\log(1+N)
 \le\begin{cases}
 \tfrac d2\log 2,&0\le N\le1,\\
 C_0+\tfrac d2\log 2,&N>1.
 \end{cases}
\]

\step{Step 2: Interior lower bound.}
Since $\nabla\varphi(\eta)=0$ and $\nabla^2\varphi\succeq-N\bar aI_d$,
\begin{align*}
 \varphi(\theta)-Q
 &\ge-\tfrac{N\bar a}{2}\norm{\theta-\eta}^2
 \ge-\bar a/2\quad\text{on }B(\eta,N^{-1/2})\subset\Theta,\\
 e^{-Q}\cZ
 &\ge\pi_{\min}^\Theta\int_{B(\eta,N^{-1/2})}e^{-\bar a/2}\,d\theta
 =\pi_{\min}^\Theta e^{-\bar a/2}\vol(B_1)N^{-d/2}.
\end{align*}
Taking logarithms proves (b).

\step{Step 3: Uniform weight bound.}
Put
\[
 g_\alpha(x)=\log\Gamma(\alpha+x)-x\log x+x
 -(\alpha-\tfrac12)\log(1+x)-\tfrac12\log(2\pi).
\]
With $0\log0=0$, continuity at zero and Stirling's formula give
\[
 g_\alpha(0)=\log\Gamma(\alpha)-\tfrac12\log(2\pi),\qquad
 g_\alpha(x)=(\alpha-\tfrac12)\log\frac{x}{1+x}+O_\alpha(x^{-1})\to0,
 \qquad\|g_\alpha\|_\infty<\infty.
\]
Using $\sum_jN_j\log N_j-\sum_jN_j\log(N_j/n)=n\log n$ in the beta ratio gives
\begin{align*}
 D_{w,n}(N)
 &=(\phi_0-\tfrac12)\sum_j\log(1+N_j)
 -(k\phi_0-\tfrac12)\log(1+n)\\
 &\quad+\tfrac{k-1}{2}\log(2\pi)
 -\log\mathrm{Beta}(\phi_0\mathbf1)
 +\sum_jg_{\phi_0}(N_j)-g_{k\phi_0}(n).
\end{align*}
For $n\ge1$ the absolute remainder in (c) is at most
\[
 \tfrac{k-1}{2}|\log(2\pi)|+|\log\mathrm{Beta}(\phi_0\mathbf1)|
 +k\|g_{\phi_0}\|_\infty+\|g_{k\phi_0}\|_\infty
 +|k\phi_0-\tfrac12|\log2 .
\]
This bound includes fractional and zero counts.

\step{Step 4: The large-count remainder.}
Stirling's formula with $0<R(z)<1/(12z)$ and Taylor's formula for $\log(1+\alpha/x)$ give, for fixed $\alpha>0$ and every $x\ge1$,
\[
 \log\Gamma(x+\alpha)=(x+\alpha-\tfrac12)\log x-x
                       +\tfrac12\log(2\pi)+O_\alpha(x^{-1}).
\]
For $\min_jN_j\ge1$, substitute the expansions into the beta ratio,
using $\sum_jN_j=n$ and $N_j=ns_j$:
\begin{align*}
 D_{w,n}(N)
 &=(\phi_0-\tfrac12)\sum_j\log N_j-(k\phi_0-\tfrac12)\log n\\
 &\quad+\tfrac{k-1}{2}\log(2\pi)-\log\mathrm{Beta}(\phi_0\mathbf1)+R_n\\
 &=-\tfrac{k-1}{2}\log n+(\phi_0-\tfrac12)\sum_j\log s_j\\
 &\quad+\tfrac{k-1}{2}\log(2\pi)-\log\mathrm{Beta}(\phi_0\mathbf1)+R_n,\\
 |R_n|&\le C\left(\sum_jN_j^{-1}+n^{-1}\right)\le2C\sum_jN_j^{-1}.
\end{align*}
This proves (d).
\end{proof}

\appendixtoolheading{Kernel assumptions}\label{sec:efa-kernel}

The next lemma verifies the hypotheses needed to apply the likelihood and tangent results of Appendices~\ref{app:prelim} and~\ref{app:proofs} to the exponential family.

\subsection{Proof of Lemma~\ref{lem:ef-kernelass}}
\begin{proof}
\step{Step 1: Geometry.} This is Assumption~\ref{ass:ef-param}.

\step{Step 2: Smoothness.} For $r\le3$, $\nabla^r_\theta f_\theta=P_r(T;\theta)f_\theta$, where $P_r$ is a tensor-valued polynomial of degree $r$ in $T$ whose coefficients are continuous in $\theta\in\cN$. Since $p_{G_*}\ge\pi_1^*f_{\theta_1^*}$,
\[
\frac{\norm{\nabla_\theta^rf_\theta}}{p_{G_*}}\le\frac{C}{\pi_1^*}(1+\norm T)^3\exp\{(\theta-\theta_1^*)^\top T\},\qquad\theta\in\Theta ,
\]
with $C$ depending on $\max_\Theta|A|$ and on the coefficients of $P_r$ over $\Theta$. 

Put $p=2+\epsilon$ and
\[
 F=\frac{C}{\pi_1^*}(1+\norm T)^3
       \sum_{v\in\mathcal V}e^{(v-\theta_1^*)^\top T}.
\]
For $\theta=\sum_{v\in\mathcal V}\lambda_vv$, $\lambda_v\ge0$ and
$\sum_v\lambda_v=1$, convexity gives
\[
 e^{(\theta-\theta_1^*)^\top T}
 \le\sum_v\lambda_ve^{(v-\theta_1^*)^\top T}
 \le\sum_ve^{(v-\theta_1^*)^\top T}.
\]
Assumption~\ref{ass:ef-moments}(a) and openness provide $\delta>0$ such that
\[
 z_{iv}=\theta_i^*+p(v-\theta_1^*),\qquad
 z_{iv}+\delta\sigma\in\cN
 \quad(i\le k_*,\ v\in\mathcal V,\ \sigma\in\{-1,1\}^d).
\]
Polynomial absorption gives
\[
 (1+\|t\|)^{3p}\le C_\delta\sum_{\sigma\in\{-1,1\}^d}
 e^{\delta\sigma^\top t}.
\]
Consequently
\begin{align*}
 E_*F^p
 &\le C\sum_{i,v,\sigma}\pi_i^*
 E_{\theta_i^*}e^{\{p(v-\theta_1^*)+\delta\sigma\}^\top T}\\
 &=C\sum_{i,v,\sigma}\pi_i^*
 e^{A(z_{iv}+\delta\sigma)-A(\theta_i^*)}<\infty.
\end{align*}
Thus $F\in L^{2+\epsilon}(P_*)$; positivity holds on the stipulated support $\{h>0\}$.

\emph{Exponential-polynomial claim.} Let $\xi_1,\ldots,\xi_m\in\R^d$ be pairwise distinct, let $p_1,\ldots,p_m$ be real polynomials on $\R^d$ of degree at most $2$, and put $g(t)=\sum_{\ell=1}^mp_\ell(t)e^{\xi_\ell^\top t}$. If $g$ vanishes on $S_1\times\cdots\times S_d$ with $|S_r|\ge3m$ for every $r$, then $p_\ell\equiv0$ for every $\ell$.

We argue by induction on $d$.

\emph{Base case.} A real exponential polynomial with distinct real exponents and polynomial coefficients, not all zero, has at most $\sum_\ell(\deg p_\ell+1)-1\le3m-1$ real zeros \citep[Part~V, Problem~75]{PolyaSzego1976}. Since $|S_1|\ge3m$, every $p_\ell$ vanishes.

\emph{Induction step.}
For $d\ge2$, write $t=(t_1,t')$ and $\xi_\ell=(\xi_{\ell1},\xi'_\ell)$.
Define
\[
 \mathcal U=\{\xi_{\ell1}:\ell\le m\},\qquad
 I_u=\{\ell:\xi_{\ell1}=u\},\qquad
 p_\ell(t)=\sum_{e=0}^2t_1^ep_{\ell e}(t'),\quad\deg p_{\ell e}\le2-e.
\]
For $t'\in S'=S_2\times\cdots\times S_d$,
\[
 g(t_1,t')=\sum_{u\in\mathcal U}e^{ut_1}\sum_{e=0}^2t_1^ec_{ue}(t'),
 \qquad c_{ue}(t')=\sum_{\ell\in I_u}p_{\ell e}(t')e^{\xi_\ell'^\top t'}.
\]
The one-dimensional zero bound gives
\[
 |\mathcal U|\le m,\quad |S_1|\ge3m\ge3|\mathcal U|,\quad
 g(\cdot,t')|_{S_1}=0
 \quad\Longrightarrow\quad c_{ue}(t')=0\quad(u,e).
\]
Within each group, distinctness of the original exponents gives
\[
 \ell,r\in I_u,\ \ell\ne r\quad\Longrightarrow\quad\xi'_\ell\ne\xi'_r,
 \qquad |S_j|\ge3m\ge3|I_u|\quad(j\ge2).
\]
Induction in dimension $d-1$ applied to each $c_{ue}|_{S'}=0$ yields
$p_{\ell e}\equiv0$, and hence $p_\ell\equiv0$.

\step{Step 3: Strong identifiability.} Since $\nabla f_\xi=\{T-\nabla A(\xi)\}f_\xi$ and $\nabla^2f_\xi=[\{T-\nabla A(\xi)\}\{T-\nabla A(\xi)\}^\top-\nabla^2A(\xi)]f_\xi$, the identity of Assumption~\ref{ass:strongid} reads $h(x)g(T(x))=0$ almost everywhere, where $g(t)=\sum_\ell p_\ell(t)e^{\xi_\ell^\top t}$ and
\[
p_\ell(t)=e^{-A(\xi_\ell)}\Bigl[a_\ell+b_\ell^\top\{t-\nabla A(\xi_\ell)\}+\tfrac12\tr\bigl(C_\ell[\{t-\nabla A(\xi_\ell)\}\{t-\nabla A(\xi_\ell)\}^\top-\nabla^2A(\xi_\ell)]\bigr)\Bigr].
\]

The identity on the common support $\{h>0\}$ gives $g(T)=0$ almost
surely. By continuity, $g$ vanishes on the support of $T$ and hence on
the stipulated grid, where $|S_r|\ge6k\ge3m$. The claim gives $p_\ell\equiv0$.
Successive polynomial coefficients give
\[
 \nabla_t^2p_\ell=e^{-A(\xi_\ell)}C_\ell=0\ \Longrightarrow\ C_\ell=0,
 \qquad
 \nabla_tp_\ell=e^{-A(\xi_\ell)}b_\ell=0\ \Longrightarrow\ b_\ell=0,
\]
and then $p_\ell=e^{-A(\xi_\ell)}a_\ell=0$.

\step{Step 4: Identifiability.} Two mixing measures in $\cO_k(\Theta)$ with equal densities give an identity of the form of Assumption~\ref{ass:strongid} with $b_\ell=0$, $C_\ell=0$ and at most $2k$ locations, so the mixture is identifiable. Consequently,
\[
 P_*\log p_G-P_*\log p_{G_*}=-\KL(P_*\Vert P_G)\le0,
 \qquad \KL(P_*\Vert P_G)=0\ \Longleftrightarrow\ G=G_*.
\]

For each $G$, at least one label has weight at least $1/k$. This lower
bound and the upper bound by the largest kernel give
\[
 |\log p_G|\le M:=|\log h|+\max_{\Theta}\|\theta\|\,\|T\|
                      +\max_{\Theta}|A|+\log k,
 \qquad P_*M<\infty
\]
by Assumption~\ref{ass:ef-moments}(b). Let $d_w$ metrize weak convergence
on $\cO_k(\Theta)$. For the modulus $\omega_\delta(x)=\sup_{d_w(G,H)\le\delta}|\log p_G(x)-\log p_H(x)|$,
compactness and pointwise continuity give $\omega_\delta\downarrow0$.
Since $0\le\omega_\delta\le2M$, dominated convergence gives
$P_*\omega_\delta\to0$. For a finite $\delta$-net $G_1,\ldots,G_L$,
\begin{align*}
 \sup_G|(P_n-P_*)\log p_G|
 &\le\max_{l\le L}|(P_n-P_*)\log p_{G_l}|
       +P_n\omega_\delta+P_*\omega_\delta,\\
 \limsup_n\sup_G|(P_n-P_*)\log p_G|
 &\le2P_*\omega_\delta\longrightarrow0\quad(\delta\downarrow0)
 \qquad\text{almost surely}.
\end{align*}
The suprema are measurable by separability and continuity; use countably many net radii for the simultaneous strong laws.
\end{proof}

\appendixtoolheading{Envelope and competitors}\label{sec:efa-envelope}

Combining the classification decomposition with Lemma~\ref{lem:efa-normalizers}(a),(c), uniformly over all data and responsibilities, gives
\begin{align}
 \cL_n(r)&\le\ell_n(G_r^\circ)-\cK_n(r)
 -(k\phi_0-\tfrac12)\log n
 +(\phi_0-\tfrac12-\tfrac d2)\sum_j\log(1+N_j)+C\notag\\
 &=\ell_n(G_r^\circ)-\cK_n(r)
 -(k\phi_0-\tfrac12)\log n
 -(\kappa-\phi_0)\sum_j\log(1+N_j)+C .\label{eq:efa-envelope}
\end{align}
The coefficient $\kappa-\phi_0$ in~\eqref{eq:efa-envelope} is the coefficient of Assumption~\ref{ass:occupancy}, now as a finite-sample inequality that holds for every label and every configuration, not only for redundant labels near the localized supremum. Two configurations show that it is attained up to bounded terms. Let
\[
\gamma_i(x)=\frac{\pi_i^*f_{\theta_i^*}(x)}{p_{G_*}(x)},\qquad i\le k_*,
\]
be the true posterior class probabilities. For $l\le n$, define
\[
 r^{\rm s}_{lj}=
 \begin{cases}\gamma_j(X_l),&j\le k_*,\\0,&j>k_*,\end{cases}
 \qquad
 \{1,\ldots,k\}=\bigsqcup_{i=1}^{k_*}J_i,\quad m_i=|J_i|\ge1,
\]
\[
 r^{\rm d}_{lj}=\frac{\gamma_i(X_l)}{m_i}\quad(j\in J_i).
\]
The partition specifies the dense competitor; the sparse competitor has one
occupied label per truth.

\begin{lemma}[Explicit competitors]\label{lem:efa-competitors}
For every $\phi_0>0$,
\begin{align}
\cL_n(r^{\rm s})&\ge\ell_n(G_*)-\Bigl\{(k-k_*)\phi_0+k_*\kappa-\frac12\Bigr\}\log n-O_P(1),\label{eq:efa-sparsecomp}\\
\cL_n(r^{\rm d})&\ge\ell_n(G_*)-\Bigl(k\kappa-\frac12\Bigr)\log n-O_P(1).\label{eq:efa-densecomp}
\end{align}
\end{lemma}

\begin{proof}
\step{Step 1: The classification term.}
Use $m_i=1$ for the sparse competitor and the prescribed multiplicities for the dense competitor. On each occupied label $j\in J_i$, set
\[
 w_j=\pi_i^*/m_i,\qquad \theta_j=\theta_i^*,\qquad
 r_{lj}=\gamma_i(X_l)/m_i.
\]
Empty labels contribute zero. For either competitor,~\eqref{eq:efa-classmax} gives
\begin{align*}
 \ell_n(G_r^\circ)-\cK_n(r)
 &\ge\sum_l\sum_i\sum_{j\in J_i}r_{lj}
          \log\frac{(\pi_i^*/m_i)f_{\theta_i^*}(X_l)}{\gamma_i(X_l)/m_i}\\
 &=\sum_l\left(\sum_jr_{lj}\right)\log p_{G_*}(X_l)
 =\ell_n(G_*).
\end{align*}

\step{Step 2: Counts and modes.} For an occupied label $j$ of either competitor, attached to the atom $i$, the strong law of large numbers gives
\[
\frac{N_j}n\to\frac{\pi_i^*}{m_i},\qquad\frac{U_j}{N_j}\to\frac{\E_{P_*}\{\gamma_i(X)T(X)\}}{\E_{P_*}\gamma_i(X)}=\E_{\theta_i^*}T=\nabla A(\theta_i^*)
\]
almost surely, with $m_i=1$ for $r^{\rm s}$.
Choose $\delta>0$ with $B(\theta_i^*,3\delta)\subset\Theta$ for all $i$.
Continuity of the inverse mean map on its open image gives
\[
 \eta_j=(\nabla A)^{-1}(U_j/N_j)\to\theta_i^*,\qquad
 N_j\ge\delta^{-2},\quad B(\eta_j,\delta)\subset\Theta
 \quad\text{eventually almost surely}.
\]

\step{Step 3: Normalizers.}
Let $m$ be the number of occupied labels. The mode and count limits
above ensure the interior-ball condition of Lemma~\ref{lem:efa-normalizers}(b)
with probability tending to one. Empty labels contribute zero. Parts
(b) and (c) give
\[
\begin{gathered}
 \sum_jD_\pi(N_j,U_j)\ge-\tfrac{md}{2}\log n-O_P(1),\\
 D_{w,n}(N)=\{m(\phi_0-\tfrac12)-k\phi_0+\tfrac12\}\log n+O_P(1).
\end{gathered}
\]
Inserting these bounds and the classification inequality into
Equation~\eqref{eq:efa-decomp} gives
\[
 \cL_n(r)\ge \ell_n(G_*)-\{(k-m)\phi_0+m\kappa-\tfrac12\}\log n-O_P(1).
\]
The penalty coefficient specializes to
\[
 (k-m)\phi_0+m\kappa-\tfrac12=
 \begin{cases}
 (k-k_*)\phi_0+k_*\kappa-\tfrac12,&m=k_*\quad(r^{\rm s}),\\
 k\kappa-\tfrac12,&m=k\quad(r^{\rm d}).
 \end{cases}\qedhere
\]
\end{proof}

At $\phi_0=\kappa$ the two leading lower bounds coincide. For $\phi_0<\kappa$ the sparse lower bound exceeds the dense lower bound by $(k-k_*)(\kappa-\phi_0)\log n$, and for $\phi_0>\kappa$ their order is reversed. These are comparisons of the leading lower bounds, rather than the exact competitor ELBOs; they exhibit the threshold comparison postulated by Assumption~\ref{ass:occupancy}.

\appendixtoolheading{Localization and occupancy}\label{sec:efa-localization}

The envelope controls the measure built from factor modes, whereas the variational density estimator uses factor means. The following uniform bound transfers root-$n$ density localization between these representations.

\begin{lemma}[Uniform comparison of factor means and modes]\label{lem:efa-bridge}
For $r\in(\Delta_{k-1})^n$, let $q(r)$ have coordinate-optimal weight and location factors, let $a(N,U)$ be the mean of the location factor with count $N$ and score $U$, and let $\bar G(q(r))=\sum_j\bar w_j\delta_{a(N_j,U_j)}$ with $\bar w_j=(\phi_0+N_j)/(n+k\phi_0)$. Then:
\begin{enumerate}[label=(\alph*)]
\item for every feasible $(N,U)$ with $N>0$,
\begin{equation}\label{eq:efa-secondmoment}
\E_{q_{N,U}}\norm{\theta-\eta(N,U)}^2\le\frac{d\varrho_\pi}{N\underline a};
\end{equation}
\item there is $C<\infty$ such that, for every $n$, every $r$ and every data vector,
\begin{equation}\label{eq:efa-bridge}
\rho_*\bigl\{\bar G(q(r)),G_r^\circ\bigr\}\le Cn^{-1/2}.
\end{equation}
\end{enumerate}
\end{lemma}

\begin{proof}
\step{Step 1: Part (a).}
Put $\varphi=\varphi_{N,U}$ and $\eta=\eta(N,U)$. For $\theta\in\Theta$,
\[
 q^0(\theta)=\frac{e^{\varphi(\theta)}}{\int_\Theta e^\varphi},
 \qquad
 \frac{q_{N,U}(\theta)}{q^0(\theta)}
 =\frac{\pi(\theta)\int_\Theta e^\varphi}
        {\int_\Theta\pi e^\varphi}
 \le\frac{\pi_{\max}}{\pi_{\min}^\Theta}=\varrho_\pi.
\]
Since $\Theta$ is a convex body, the divergence theorem gives
\[
\E^0\{(\theta-\eta)^\top\nabla\varphi(\theta)\}=\int_\Theta(\theta-\eta)^\top\nabla q^0(\theta)\,d\theta=\int_{\partial\Theta}q^0\,(\theta-\eta)^\top\mathbf n(\theta)\,dS(\theta)-d\ge-d,
\]
because $(\theta-\eta)^\top\mathbf n(\theta)\ge0$ for $\eta\in\Theta$ and almost every boundary point $\theta$ with outer normal $\mathbf n(\theta)$. 

Constrained optimality and strong concavity give, for $\theta\in\Theta$,
\[
 (\theta-\eta)^\top\nabla\varphi(\eta)\le0,\qquad (\theta-\eta)^\top\{\nabla\varphi(\theta)-\nabla\varphi(\eta)\} \le-N\underline a\|\theta-\eta\|^2.
\]
Consequently
\[
 -d\le E^0\{(\theta-\eta)^\top\nabla\varphi(\theta)\}
 \le-N\underline a E^0\|\theta-\eta\|^2,
 \qquad
 E_{q_{N,U}}\|\theta-\eta\|^2
 \le\varrho_\pi E^0\|\theta-\eta\|^2
 \le\frac{d\varrho_\pi}{N\underline a}.
\]
This proves~\eqref{eq:efa-secondmoment} without an interior-mode assumption.

\step{Step 2: Part (b).}
Convexity gives $a(N,U)\in\Theta$. Jensen's inequality and (a) give
\[
 \|a(N,U)-\eta(N,U)\|^2\le
 \begin{cases}
 \min\{(\operatorname{diam}\Theta)^2,d\varrho_\pi/(N\underline a)\},
       &N>0,\\
 (\operatorname{diam}\Theta)^2,&N=0,
 \end{cases}
\]
so $\|a(N,U)-\eta(N,U)\|\le C_1(1+N)^{-1/2}$.
Cauchy--Schwarz gives
\[
 \sum_j\frac{N_j}{\sqrt{1+N_j}}
 \le\sum_j\sqrt{N_j}\le\sqrt{k\sum_jN_j}=\sqrt{kn}.
\]

The kernel bounds in Assumption~\ref{ass:smooth} hold by
Lemma~\ref{lem:ef-kernelass}. Using them and the weight difference gives
\begin{align*}
 |\bar w_j-w_j^\circ|&=\frac{\phi_0|n-kN_j|}{n(n+k\phi_0)}
 \le\frac{k\phi_0}{n},\\
 \rho_*\{\bar G(q(r)),G_r^\circ\}
 &\le\|F\|_*\sum_j\bigl(|\bar w_j-w_j^\circ|
             +w_j^\circ\|a(N_j,U_j)-\eta_j\|\bigr)\\
 &\le\|F\|_*\left(\frac{k^2\phi_0}{n}
                  +\frac{C_1}{n}\sum_j\frac{N_j}{\sqrt{1+N_j}}\right)
 \le\|F\|_*\left(\frac{k^2\phi_0}{n}+C_1\sqrt{\frac{k}{n}}\right).
\end{align*}

\end{proof}

Theorem~\ref{thm:phase} needs only the root-$n$ rate in~\eqref{eq:efa-bridge}. The sharper rate $n^{-3/4}$ of Lemma~\ref{lem:ee-bridge} uses, in addition, that labels with large counts have interior modes.

Let $\widehat q_n$ be a measurable global maximizer of the ELBO, which exists by Lemma~\ref{lem:efa-reduction}, with responsibilities $\widehat r_n$, counts $\widehat N_j$, $G^\circ=G^\circ_{\widehat r_n}$ and $\widehat G_n=\widehat G_n^{\rm VI}=\bar G(\widehat q_n)$. Order the counts as $\widehat N_{(1)}\ge\cdots\ge\widehat N_{(k)}$.

\subsection{Proof of Theorem~\ref{thm:ef-main}}\label{app:proof-ef-main}

\begin{proof}
\step{Step 1: Consistency.} By global optimality and Lemma~\ref{lem:efa-competitors}, $\cL_n(\widehat r_n)\ge\cL_n(r^{\rm s})\ge\ell_n(G_*)-C\log n-O_P(1)$. In~\eqref{eq:efa-envelope}, $\cK_n\ge0$ and $|\sum_j(\kappa-\phi_0)\log(1+\widehat N_j)|\le k|\kappa-\phi_0|\log(1+n)$, so
\[
\frac1n\bigl\{\ell_n(G^\circ)-\ell_n(G_*)\bigr\}\ge-\frac{C\log n}n-O_P\Bigl(\frac1n\Bigr).
\]
Lemma~\ref{lem:ef-kernelass} verifies the kernel hypotheses. Lemma~\ref{lem:near-consistency}
and then Lemma~\ref{lem:inverse} give
\[
 \begin{aligned}
 \rho(G^\circ)&\to_P0
       &&\text{by Lemma~\ref{lem:near-consistency}},\\
 G^\circ&\Rightarrow G_*\text{ in probability}
       &&\text{by Lemma~\ref{lem:inverse}}.
 \end{aligned}
\]

\step{Step 2: Anchors of the profiled measure.}
Choose $r_0=s_*/4$ for $k_*\ge2$; for $k_*=1$, choose
$B(\theta_1^*,r_0)\subset\Theta$. Define
\[
 B_i=\{\theta:\|\theta-\theta_i^*\|<r_0\},\qquad
 j_i\in\arg\max_{j:\eta_j\in B_i}\widehat N_j.
\]
The balls are disjoint continuity sets for $G_*$. Portmanteau gives
\[
 G^\circ(B_i)\to_P\pi_i^*,\qquad
 \widehat N_{j_i}/n\ge G^\circ(B_i)/k,\qquad
 E_n=\bigcap_{i\le k_*}\{G^\circ(B_i)\ge\pi_i^*/2\},\quad\Pr(E_n)\to1.
\]
On $E_n$ the labels $j_i$ are distinct and
$\widehat N_{j_i}\ge n\pi_{\min}/(2k)$, proving (b). Thus

\begin{equation}\label{eq:efa-anchorsum}
 \sum_j\log(1+\widehat N_j)-k_*\log n
 \ge\sum_{l>k_*}\log(1+\widehat N_{(l)})-C.
\end{equation}

\step{Step 3: A bounded likelihood deficit.} Combine~\eqref{eq:efa-envelope} at $\widehat r_n$ with $\cL_n(\widehat r_n)\ge\cL_n(r^{\rm s})$ and~\eqref{eq:efa-sparsecomp}. The terms in $\log n$ collect to $k_*(\phi_0-\kappa)\log n$, so
\begin{equation}\label{eq:efa-sparsegap}
\ell_n(G^\circ)-\ell_n(G_*)\ge\cK_n(\widehat r_n)+(\kappa-\phi_0)\Bigl\{\sum_{j=1}^k\log(1+\widehat N_j)-k_*\log n\Bigr\}-O_P(1).
\end{equation}
Combining instead with $\cL_n(\widehat r_n)\ge\cL_n(r^{\rm d})$ and~\eqref{eq:efa-densecomp}, the terms in $\log n$ collect to $k(\phi_0-\kappa)\log n$, so
\begin{equation}\label{eq:efa-densegap}
\ell_n(G^\circ)-\ell_n(G_*)\ge\cK_n(\widehat r_n)+(\phi_0-\kappa)\sum_{j=1}^k\log\frac n{1+\widehat N_j}-O_P(1).
\end{equation}
Writing $L_n=\ell_n(G^\circ)-\ell_n(G_*)$, the two comparisons give
\[
 L_n\ge
 \begin{cases}
 -O_P(1),&\phi_0\le\kappa\quad\text{on }E_n
       \text{ by Equation~\eqref{eq:efa-anchorsum}},\\
 -k|\phi_0-\kappa|\log2-O_P(1),&\phi_0\ge\kappa,
 \end{cases}
\]
where the second bound uses $\widehat N_j\le n$. Thus $L_n\ge-O_P(1)$.

\step{Step 4: Localization.}
Proposition~\ref{prop:nearlik}, applicable by Lemma~\ref{lem:ef-kernelass}, gives $\sqrt n\rho(G^\circ)=O_P(1)$. For fixed $R$, LAQ yields
\[
 L_n\le Z_{n,R}+o_P(1),\qquad
 Z_{n,R}:=\sup_{h\in\mathcal K_R}\G_nh=O_P(1)
 \quad\text{on }\{\sqrt n\rho(G^\circ)\le R\}.
\]
For each fixed $R$, the displayed upper bound gives
\[
 \limsup_n\Pr(L_n>K)
 \le\limsup_n\Pr\{\sqrt n\rho(G^\circ)>R\}
   +\limsup_n\Pr(Z_{n,R}+o_P(1)>K).
\]
First let $K\to\infty$, then $R\to\infty$. Both terms vanish, and
Step~3 supplies the lower bound, so $L_n=O_P(1)$. Finally, Lemma~\ref{lem:efa-bridge}(b) gives
\[
 \rho(\widehat G_n)
 \le\rho(G^\circ)+\rho_*(\widehat G_n,G^\circ)
 =O_P(n^{-1/2}),
\]
proving (a).

\step{Step 5: Occupancy.} Let $\phi_0<\kappa$. By Step~4, the left side of~\eqref{eq:efa-sparsegap} is $O_P(1)$; with $\cK_n\ge0$ and~\eqref{eq:efa-anchorsum},
\[
 \sum_{l>k_*}\log(1+\widehat N_{(l)})=O_P(1),\qquad
 \sum_{l>k_*}\widehat N_{(l)}
 \le(k-k_*)\left[\exp\left\{\sum_{l>k_*}\log(1+\widehat N_{(l)})\right\}-1\right]
 =O_P(1).
\] 

For $\phi_0>\kappa$,~\eqref{eq:efa-densegap} gives
\[
 0\le\max_j\log\frac{2n}{1+\widehat N_j}
 \le\sum_j\log\frac{2n}{1+\widehat N_j}=O_P(1),
\]
since $\widehat N_j\le n$. This proves (d).
\end{proof}

\subsection{Proof of Corollary~\ref{cor:ef-phase}}\label{app:proof-ef-phase}

\begin{proof}
\step{Step 1: Verified inputs and anchors.}
The inputs from Lemma~\ref{lem:ef-kernelass} and
Theorem~\ref{thm:ef-main} are the verified kernel assumptions and
\[
 \sqrt n\rho(\widehat G_n)=O_P(1),\qquad
 \bar w_{nj}=\frac{\phi_0+\widehat N_j}{n+k\phi_0},
 \qquad
 \begin{cases}
 \sum_{l>k_*}\widehat N_{(l)}=O_P(1),&\phi_0<\kappa,\\
 \log\{n/(1+\min_j\widehat N_j)\}=O_P(1),&\phi_0>\kappa.
 \end{cases}
\]
Use the cluster anchors of Step~1 of Theorem~\ref{thm:phase}:
their weights are at least $\pi_{\min}/(2k)$ on an event tending to one.
\step{Step 2: Part (i).}
For $\phi_0<\kappa$, the anchor lower bound and the bounded redundant counts identify the $k_*$ anchors with the largest-count labels with probability tending to one. Theorem~\ref{thm:ef-main}(c) gives
\[
\begin{gathered}
 \max_{j\in\mathcal R_n}\widehat N_j=O_P(1),\qquad \max_{j\in\mathcal R_n}\bar w_{nj} =\max_{j\in\mathcal R_n}\frac{\phi_0+\widehat N_j}{n+k\phi_0} =O_P(n^{-1}),\\
 \max_{j\in\mathcal R_n}a_{nj}=O_P(1/\log n)\longrightarrow0.
\end{gathered}
\]
Since $k$ is fixed, the weight bound also controls the total redundant weight and gives Equation~\eqref{eq:sparseweights}.

\step{Step 3: Part (ii).}
For $\phi_0>\kappa$, Theorem~\ref{thm:ef-main}(d) yields
\[
 \max_j\log\frac{n}{1+\widehat N_j}=O_P(1),\qquad
 \min_ja_{nj}\ge1-O_P(1/\log n).
\]
For each $\varepsilon>0$, tightness gives $K_\varepsilon<\infty$ with
\[
 \liminf_n\Pr\left\{\log\frac{n}{1+\min_j\widehat N_j}
                  \le K_\varepsilon\right\}\ge1-\varepsilon.
\]
On that event, for all sufficiently large $n$,
\[
 \min_j\bar w_{nj}
 \ge\frac{ne^{-K_\varepsilon}-1+\phi_0}{n+k\phi_0}
 \ge\tfrac12e^{-K_\varepsilon}=:c_\varepsilon>0.
\]
On this event the inverse bound implies
\[
 \max_j\dist(\bar\vartheta_{nj},\supp G_*)^2
 \le c_\varepsilon^{-1}\sum_j\bar w_{nj}
             \dist(\bar\vartheta_{nj},\supp G_*)^2
 =O_P(n^{-1/2}).
\]
Letting $\varepsilon\downarrow0$ gives the fourth-root location rate.

The verified exponents and localization now permit the deterministic
geometry in Steps~2, 3 and 4, respectively, of Theorem~\ref{thm:phase}:
\[
 \dist(\widehat h_n^{\rm VI},\T_r)\to_P0,\qquad
 \T_r=
 \begin{cases}
 \T_{\rm reg},&\phi_0<\kappa,\\
 \T_{\rm merge},&\phi_0>\kappa,\\
 \T_k,&\phi_0=\kappa.
 \end{cases}
\]
The critical case uses root-$n$ localization and Proposition~\ref{prop:tangent}.
\end{proof}

\begin{remark}[What the envelope adds to Assumption~\ref{ass:occupancy}]\label{rem:efa-occupancy}
Inequality~\eqref{eq:efa-envelope} holds for every configuration, so no class $\mathcal C_{n,M}$ and no uniformity over near-optimal representations is needed: the global maximizer is compared directly with the two explicit competitors of Lemma~\ref{lem:efa-competitors}. The conclusions are also quantitatively sharper than those of Theorem~\ref{thm:phase}: bounded redundant counts for $\phi_0<\kappa$ instead of $a_{nj}\to0$, and counts of order $n$ for $\phi_0>\kappa$ instead of $a_{nj}\to1$.
\end{remark}

\appendixtoolheading{Reparameterization invariance}\label{app:ef-ext}

\paragraph{Other parameterizations}\label{sec:efa-reparam}

Let $\Psi\subset\R^d$ be compact and convex with nonempty interior.
For open sets $U\supset\Psi$ and $V\subset\cN$, let
$g:U\to V$ be a $C^3$ diffeomorphism. Define
\[
 \Theta=g(\Psi),\qquad
 f(\cdot\mid\psi)=f_{g(\psi)},\qquad
 \psi_i^*=g^{-1}(\theta_i^*).
\]
The component prior has density $\pi_\Psi$ on $\Psi$ satisfying
Section~\ref{sec:model}. In dimension one, continuity and injectivity give
\[
 \Psi=[a,b]\quad\Longrightarrow\quad
 \Theta=[\min\{g(a),g(b)\},\max\{g(a),g(b)\}].
\]
For $d>1$, assume additionally that $\Theta$ is convex. This holds for
invertible affine $g$ and for coordinatewise monotone maps of boxes:
\[
 \Psi=\prod_{r=1}^d[a_r,b_r],\qquad g(\psi)=(g_r(\psi_r))_{r=1}^d
 \quad\Longrightarrow\quad
 \Theta=\prod_{r=1}^d
 [\min\{g_r(a_r),g_r(b_r)\},\max\{g_r(a_r),g_r(b_r)\}].
\]

The following scalar charts give the stated examples:
\begin{align*}
 \text{Poisson:}\quad
 \Psi&=[\lambda_-,\lambda_+]\subset(0,\infty),
 &g(\lambda)&=\log\lambda,
 &\Theta&=[\log\lambda_-,\log\lambda_+],\\
 \text{Binomial:}\quad
 \Psi&=[p_-,p_+]\subset(0,1),
 &g(p)&=\log\frac{p}{1-p},
 &m&\ge6k-1.
\end{align*}
The Poisson chart permits a truncated gamma prior, and the binomial chart
permits a truncated beta prior. For the latter, the statistic support
$\{0,\ldots,m\}$ has $m+1\ge6k$ points, as required by
Assumption~\ref{ass:ef-grid}.

\begin{proposition}[Reparameterized kernels]\label{prop:efa-reparam}
Let $g:U\to V$ be a $C^3$ diffeomorphism as above, with $\Psi$ and $\Theta=g(\Psi)$ compact and convex, and suppose Assumptions~\ref{ass:ef-param}--\ref{ass:ef-grid} hold for $\Theta$ and the atoms $\theta_i^*$. Then the kernel $\psi\mapsto f\{\cdot\mid g(\psi)\}$ satisfies Assumptions~\ref{ass:geom}--\ref{ass:strongid} on $\Psi$, and Theorem~\ref{thm:ef-main} and Corollary~\ref{cor:ef-phase} hold with $\widehat G_n^{\rm VI}=\sum_j\bar w_{nj}\delta_{\E_{\widehat q}\psi_j}$ and with the sets $\T_{\rm reg}$, $\T_{\rm merge}$ and $\T_k$ defined through $\psi$-derivatives. These sets coincide, as subsets of $L^2(P_*)$, with those defined through $\theta$-derivatives. The density and first-order transportation conclusions of Theorems~\ref{thm:ef-sparse-law}, \ref{thm:ef-dense-law}, \ref{thm:ef-dense-multi}, \ref{next:thm:criticalmulti} and~\ref{thm:ef-critical-law} transfer, with transportation evaluated in the $\psi$ coordinates.
\end{proposition}

\begin{proof}
\step{Step 1: The ELBO.}
For $q_\theta=g_\#q_\psi$ and $\Pi_\Theta=g_\#\Pi_\Psi$, change of variables gives
\[
\begin{gathered}
 E_{q_\psi}\log f(X\mid\psi)=E_{q_\theta}\log f_\theta(X),\qquad \KL(q_\psi\Vert\Pi_\Psi)=\KL(q_\theta\Vert\Pi_\Theta),\\
 \pi(\theta)=\pi_\Psi\{g^{-1}(\theta)\}|\det Dg^{-1}(\theta)|.
\end{gathered}
\]
The transformed prior is positive and continuous on $\Theta$, and $C^1$ near the atoms. Componentwise pushforward is a bijection of the mean-field classes, leaving allocation and weight factors unchanged. Hence
\[
 \operatorname{ELBO}^{\psi}_n(q)
 =\operatorname{ELBO}^{\theta}_n(g_\#q),\qquad
 \argmax_r\cL_n^{\psi}(r)=\argmax_r\cL_n^{\theta}(r).
\]
Theorem~\ref{thm:ef-main}(b)--(d) and its localization of $G^\circ$ therefore transfer with the same counts.

\step{Step 2: Kernel assumptions.} Assumption~\ref{ass:geom} holds on $\Psi$, and Assumption~\ref{ass:id} concerns densities only. By the chain rule,
\[
\nabla_\psi f=Dg^\top\nabla_\theta f,\qquad\nabla_\psi^2f=Dg^\top\nabla_\theta^2f\,Dg+\sum_{r=1}^d\nabla^2g_r\,\partial_{\theta_r}f.
\]
For directions $u,v,w$, the third derivative is
\begin{align*}
 D^3(f\circ g)[u,v,w]
 &=D^3f[Ju,Jv,Jw]+Df\{D^3g[u,v,w]\}\\
 &\quad+D^2f[D^2g[u,v],Jw]
       +D^2f[D^2g[u,w],Jv]\\
 &\quad+D^2f[D^2g[v,w],Ju],\qquad J=Dg.
\end{align*}
Bounded derivatives of $g$ on $\Psi$ thus give
\[
 \sup_{\psi\in\Psi}\max_{0\le r\le3}
 \frac{\norm{D_\psi^rf(\cdot\mid\psi)}}{p_{G_*}}\le CF,
 \qquad E_*F^{2+\epsilon}<\infty.
\]
This proves Assumption~\ref{ass:smooth}. For Assumption~\ref{ass:strongid}, the $\psi$-identity with coefficients $(a_\ell,b_\ell,C_\ell)$ at $\psi_\ell$ is the $\theta$-identity at $\theta_\ell=g(\psi_\ell)$ with coefficients
\begin{equation}\label{eq:efa-coefmap}
a_\ell,\qquad b'_\ell=Dg\,b_\ell+\tfrac12\bigl(\tr(C_\ell\nabla^2g_r)\bigr)_{r\le d},\qquad C'_\ell=Dg\,C_\ell\,Dg^\top,
\end{equation}
with $Dg$ and $\nabla^2g_r$ evaluated at $\psi_\ell$. By Lemma~\ref{lem:ef-kernelass}, $a_\ell=0$, $b'_\ell=0$ and $C'_\ell=0$. Writing $J=Dg(\psi_\ell)$, invertibility gives
\begin{gather*}
 C'_\ell=JC_\ell J^\top=0
 \quad\Longrightarrow\quad C_\ell=J^{-1}C'_\ell J^{-\top}=0,\\
 b'_\ell=Jb_\ell+\tfrac12\bigl(\tr(C_\ell\nabla^2g_r)\bigr)_{r\le d}=0
 \quad\Longrightarrow\quad b_\ell=J^{-1}b'_\ell=0.
\end{gather*}

\step{Step 3: Mean measures and localization.}
Let $L_g$ be a Lipschitz constant of $g^{-1}$ on convex $\Theta$.
For each profiled component, write
$\mu_j^\theta=E\theta_j$, $\mu_j^\psi=E\psi_j$ and $V_j=\psi_j-\mu_j^\psi$.
Convexity puts these means in their respective domains, and
Lemma~\ref{lem:efa-bridge}(a), with bounded diameter for $N_j<1$, gives
\[
 E\|V_j\|^2\le E\|\psi_j-g^{-1}(\eta_j)\|^2
 \le L_g^2E\|\theta_j-\eta_j\|^2\le C/(1+N_j).
\]
Taylor's formula on convex $\Psi$ gives
\[
 \mu_j^\theta-g(\mu_j^\psi)
 =E\int_0^1(1-t)D^2g(\mu_j^\psi+tV_j)[V_j,V_j]\,dt,
 \qquad EV_j=0.
\]
The bounded second derivative, Lipschitz inverse and
Equation~\eqref{eq:efa-secondmoment}, with bounded diameter for $N_j=0$, give
\[
 \|g(\mu_j^\psi)-\mu_j^\theta\|
 \le C E\|V_j\|^2\le\frac{C}{1+N_j}.
\]
The same profiled weight is used in both charts. Since $(N_j+\phi_0)/(1+N_j)$ is bounded uniformly,
\[
 \rho_*\!\left(g_\#\sum_j\bar w_j\delta_{\mu_j^\psi},
                 \sum_j\bar w_j\delta_{\mu_j^\theta}\right)
 \le\frac{C}{n+k\phi_0}\sum_j\frac{N_j+\phi_0}{1+N_j}
 =O(n^{-1}).
\]
Theorem~\ref{thm:ef-main}(a) and this $O(n^{-1})$ comparison give root-$n$ density localization in the new chart; the two root-$n$ density directions differ by $o(1)$. Transportation costs are evaluated in the chosen chart.

\step{Step 4: Tangent sets.}
At a true atom write $J_i=Dg(\psi_i^*)$ and
$B_i(C)=(\tr\{C\nabla^2g_r(\psi_i^*)\})_{r\le d}$. The coefficient map and its inverse are
\[
\begin{gathered}
 C'_i=J_iC_iJ_i^\top,\qquad  \beta'_i=J_i\beta_i+\tfrac12B_i(C_i),\\
 C_i=J_i^{-1}C'_iJ_i^{-\top},\qquad  \beta_i=J_i^{-1}\{\beta'_i-\tfrac12B_i(C_i)\}.
\end{gathered}
\]
Congruence preserves $C_i\succeq0$ and $\rank C_i$. Therefore
\[
 h^{\psi}_{\alpha,\beta,C,0}=h^{\theta}_{\alpha,\beta',C',0},\qquad
 \T_{\rm reg}^{\psi}=\T_{\rm reg}^{\theta},\qquad
 \T_{\rm merge}^{\psi}=\T_{\rm merge}^{\theta}.
\]
For the nonlocal part, change of variables gives
\[
 \int_\Psi f(\cdot\mid\psi)\,d\nu(\psi)
 =\int_\Theta f_\theta\,d(g_\#\nu)(\theta).
\]
The bijection preserves the nonlocal atom count, so it preserves the full component budget and gives $\T_k^\psi=\T_k^\theta$. The proof of Corollary~\ref{cor:ef-phase} now applies in $\psi$-coordinates.

For any established optimizer density limit $H$, Step~3 gives
\[
 \|\widehat h_n^\psi-\widehat h_n^\theta\|_*=O(n^{-1/2}),\qquad
 \widehat h_n^\theta\Rightarrow H\ \Longrightarrow\ 
 (\widehat h_n^\psi,\sqrt nW_{2,\psi}^2)
 \Rightarrow(H,\Omega_\psi(H)),
\]
by Proposition~\ref{prop:wassdir} in the $\psi$ chart and the sequential mapping argument of Theorem~\ref{thm:joint}. This applies to sparse, dense and critical selection; it does not assert invariance of the finer $nW_2^2$ law under nonlinear means. For $g(\psi)=L\psi+b$, means commute exactly and the transformed cost is
$\|\psi-\psi'\|^2=(\theta-\theta')^\top L^{-\top}L^{-1}(\theta-\theta')$.
 For one truth in the sparse regime, put $\theta_0=\theta_1^*$, $\psi_0=g^{-1}(\theta_0)$ and $\bar G^\psi=\sum_j\bar w_j\delta_{\mu_j^\psi}$. The active natural-coordinate mean is $O_P(n^{-1/2})$ from its truth. For its count $N_{\rm act}\asymp n$, Step~3 and the Lipschitz inverse give $\mu_{\rm act}^\psi-\psi_0=O_P(n^{-1/2})$. The redundant weights have total order $O_P(n^{-1})$. Consequently,
\[
 W_2^2(\bar G^\psi,\delta_{\psi_0})
 =\bar w_{\rm act}\|\mu_{\rm act}^\psi-\psi_0\|^2
  +\sum_{j\,\rm red}\bar w_j\|\mu_j^\psi-\psi_0\|^2
 =O_P(n^{-1}),
\]
where the active squared displacement and total redundant weight are
both $O_P(n^{-1})$, and compactness bounds the redundant locations.
\end{proof}

\appendixtoolheading{Common local tools}\label{app:ef-tools}

Local factor asymptotics and exact moment matching separate the factor and allocation costs in the regime-specific profiles. The bounds below retain uniformity on the compact sets used in those profiles.

Put $I(\eta)=\nabla^2A(\eta)$ and $J_N(Q,\eta)=-\KL(Q\Vert\Pi_\Theta)-NE_QD_A(\theta,\eta)$.

\begin{lemma}[Local factor bounds and recovery]\label{lem:app-laplace}
\begin{enumerate}[label=(\alph*)]
\item Let $\bar K$ be a compact subset of the interior of $\Theta$. Uniformly over $\eta\in \bar K$,
\[
\log\int_\Theta e^{-ND_A(\theta,\eta)}\pi(\theta)\,d\theta=-\frac d2\log N+a_\pi(\eta)+o(1)\qquad(N\to\infty),
\]
where $D_A(\theta,\eta)=A(\theta)-A(\eta)-\nabla A(\eta)^\top(\theta-\eta)$ and $a_\pi(\eta)=\log\pi(\eta)+\frac d2\log(2\pi)-\frac12\log\det\nabla^2A(\eta)$. Consequently $D_\pi(N,U)=-\frac d2\log N+a_\pi(\eta(N,U))+o(1)$ uniformly over $(N,U)$ with $\eta(N,U)\in \bar K$.
For the normalized factor proportional to $e^{-ND_A(\theta,\eta)}\pi(\theta)$,
the law of $\sqrt N(\theta-E\theta)$ converges uniformly in total variation to
$N_d(0,I(\eta)^{-1})$. For this factor, $N\operatorname{Cov}(\theta)\to I(\eta)^{-1}$ uniformly;
for some $c>0$, the centered rescaled norm also has
uniformly bounded moment $E\exp\{cN\|\theta-E\theta\|^2\}$ for all sufficiently large $N$.
\item On the same compact interior sets,

\[
 \sup_{Q:E_Q\theta=\eta} J_N(Q,\eta)
       =-\frac d2\log N+a_\pi(\eta)+o(1),\qquad N\longrightarrow\infty.
\]
For arbitrary $Q$ with mean $\eta$, the right side is an upper bound with a uniform $o(1)$. There are measurably chosen factors of exact mean $\eta$ attaining it.
\item Let $\bar K$ be a compact subset of the interior of $\Theta$ on a neighborhood of which $\pi$ is continuously differentiable, and let $q_{N,U}\propto\pi e^{\varphi_{N,U}}$ be the location factor with count $N$ and score $U$, with mean $\mu$ and mode $\eta=\eta(N,U)$. There are $C,N_0<\infty$ such that, for every $N\ge N_0$ and every $U$ with $\eta\in \bar K$,
\[
 \norm{U-N\nabla A(\mu)}\le C,\qquad\norm{\mu-\eta}\le\frac CN,\qquad\E_{q_{N,U}}A(\theta)-A(\mu)\le\frac CN .
\]
\item Let $s_j=N_j/n$, $\eta_j=E_{Q_j}\theta$, $G^\mu=\sum_js_j\delta_{\eta_j}$, and $p_{lj}=s_jf_{\eta_j}(X_l)/p_{G^\mu}(X_l)$. For assignments of counts $N_j$,
\begin{equation}\label{eq:ka-sep}
 \operatorname{ELBO}_n=\ell_n(G^\mu)+D_{w,n}(N)
 -\sum_l\KL(r_l\Vert p_l)+\sum_jJ_{N_j}(Q_j,\eta_j),
\end{equation}
where $J_N(Q,\eta)=-\KL(Q\Vert\Pi_\Theta)-N\{\E_QA-A(\eta)\}$ for $\E_Q\theta=\eta$.
For a scalar count threshold $\bar K$, uniformly in $\eta\in\Theta$, $J_N\le-d\log N/2+a_\pi(\eta)+e(\bar K)$ for $N\ge \bar K$, with $e(\bar K)\to0$. On fixed compact interior sets, exact-mean factors attain this expression up to $o(1)$. For bounded counts retain $R(N)$ exactly.
\end{enumerate}
\end{lemma}
\begin{proof}
\smallskip
\noindent\emph{(a) Interior normalizer and factor limit.}
For an interior mode, $U=N\nabla A(\eta)$ and
$\varphi_{N,U}(\theta)-Q(N,U)=-ND_A(\theta,\eta)$.
Set $z=\sqrt N(\theta-\eta)$ and
\[
 g_{N,\eta}(z)=\pi(\eta+z/\sqrt N)
 e^{-ND_A(\eta+z/\sqrt N,\eta)}\mathbf1_\Theta(\eta+z/\sqrt N),
 \qquad g_\eta(z)=\pi(\eta)e^{-z^\top I(\eta)z/2}.
\]
On a compact interior mode set $K$, Taylor expansion and prior continuity give,
for each fixed $L<\infty$,
\begin{align*}
 ND_A(\eta+z/\sqrt N,\eta)
 &=\tfrac12z^\top I(\eta)z+O_L(N^{-1/2}),\\
 \sup_{\eta\in K,\|z\|\le L}|g_{N,\eta}(z)-g_\eta(z)|&\longrightarrow0,
 \qquad g_{N,\eta}(z)\le\pi_{\max}e^{-\underline a\|z\|^2/2}.
\end{align*}
The interior margin puts the unit $z$ ball in the support for all large $N$,
so $c_N(\eta):=\int g_{N,\eta}\ge c_0>0$ uniformly.
For $j=0,1,2$, splitting at $L$ yields
\[
 \sup_{\eta\in K}\int\|z\|^j|g_{N,\eta}-g_\eta|\,dz
 \le \int_{\|z\|\le L}\|z\|^j\,dz\,
       \sup_{\eta\in K,\|z\|\le L}|g_{N,\eta}-g_\eta|
       +C\int_{\|z\|>L}\|z\|^je^{-\underline a\|z\|^2/2}\,dz.
\]
Take $N\to\infty$ before $L\to\infty$. In particular,
\begin{align*}
 c_N(\eta)&=\pi(\eta)(2\pi)^{d/2}\det I(\eta)^{-1/2}+o(1),\\
 \log\int_\Theta e^{-ND_A(\theta,\eta)}\pi(\theta)\,d\theta
 &=-\tfrac d2\log N+a_\pi(\eta)+o(1),\\
 \sup_{\eta\in K}\int\|z\|^j
 \left|g_{N,\eta}(z)/c_N(\eta)-\varphi_\eta(z)\right|\,dz
 &\longrightarrow0\qquad(j=0,1,2),
\end{align*}
where $\varphi_\eta$ is the $N_d(0,I(\eta)^{-1})$ density.
Writing $m_{N,\eta}=Ez$ under the normalized factor, these bounds give
\[
 m_{N,\eta}\to0,\qquad
 N\operatorname{Cov}(\theta)=Ezz^\top-m_{N,\eta}m_{N,\eta}^\top
 \longrightarrow I(\eta)^{-1}
\]
uniformly. Translation of total variation and the Gaussian shift bound give
\[
 d_{\rm TV}\{\mathcal L(z-m_{N,\eta}),N_d(0,I(\eta)^{-1})\}
 \le d_{\rm TV}\{\mathcal L(z),N_d(0,I(\eta)^{-1})\}
       +C\|m_{N,\eta}\|\longrightarrow0.
\]
Gaussian domination and bounded $m_{N,\eta}$ also imply, for
$c=\underline a/8$,
\[
 E e^{c\|z-m_{N,\eta}\|^2}
 \le Ce^{2c\|m_{N,\eta}\|^2}
       \int_{\mathbb R^d}e^{-\underline a\|z\|^2/4}\,dz\le C'.
\]
The complementary-tail estimate used below is valid for every $\eta\in\Theta$:
\[
 \int_{\Theta\setminus B(\eta,\delta_N)}e^{-ND_A(\theta,\eta)}\pi(\theta)\,d\theta
 \le\pi_{\max}\operatorname{vol}(\Theta)e^{-\underline aN^{1/5}/2}
 =o(N^{-d/2}),\qquad \delta_N=N^{-2/5}.
\]

\smallskip
\noindent\emph{(b) Exact-mean recovery.} The Gibbs inequality gives
\[
 J_N(Q,\eta)\le\log\int_\Theta e^{-ND_A(\theta,\eta)}\pi(\theta)\,d\theta.
\]
\begin{samepage}
Part (a) gives this expansion uniformly on the compact interior set.

\end{samepage}

For fixed $\eta$, define
\[
 Z_{N,c,\eta}=\int_\Theta
 e^{-N(\theta-c)^\top I(\eta)(\theta-c)/2}\,d\theta,\qquad
 \frac{dQ_{N,c,\eta}}{d\theta}
 =\frac{e^{-N(\theta-c)^\top I(\eta)(\theta-c)/2}\mathbf1_\Theta(\theta)}
        {Z_{N,c,\eta}},
\]
and set $m_{N,\eta}(c)=E_{Q_{N,c,\eta}}\theta$.
Choose a fixed neighborhood of the compact mode set whose closure is interior. Gaussian tail integration, uniformly for $c$ there, gives
\[
 m_{N,\eta}(c)-c=O(e^{-c_0N}),\qquad
 D_cm_{N,\eta}(c)=N\operatorname{Cov}_{Q_{N,c,\eta}}(\theta)I(\eta)
 =\operatorname{Id}+O(e^{-c_0N}).
\]
Absorb polynomial tail factors by decreasing $c_0>0$, and define $T_{N,\eta}(c)=\eta-\{m_{N,\eta}(c)-c\}$ and $B_{N,\eta}=\overline B(\eta,Ce^{-c_0N})$.
For sufficiently large $C,N$, the two preceding estimates give
\[
 T_{N,\eta}(B_{N,\eta})\subset B_{N,\eta},\qquad
 \sup_{c\in B_{N,\eta}}\|D_cT_{N,\eta}(c)\|
 =O(e^{-c_0N})<1.
\]
The contraction fixed point satisfies
\[
 c_N(\eta)=T_{N,\eta}\{c_N(\eta)\},\qquad
 m_{N,\eta}\{c_N(\eta)\}=\eta,\qquad
 c_N(\eta)-\eta=O(e^{-c_0N}).
\]
The unique fixed point depends continuously on $(N,\eta)$, so the recovered factors are measurable. Their Gaussian tails and covariance give, uniformly,
\begin{align*}
 H(Q)&=\tfrac d2\log(2\pi e/N)-\tfrac12\log\det I(\eta)+o(1),\\
 E_Q\log\pi(\theta)&=\log\pi(\eta)+o(1),\\
 NE_QD_A(\theta,\eta)
 &=\tfrac N2\operatorname{tr}\{I(\eta)\operatorname{Cov}_Q(\theta)\}
       +O(NE_Q\|\theta-\eta\|^3)
 =\tfrac d2+O(N^{-1/2}).
\end{align*}
\[
 J_N(Q,\eta)=H(Q)+E_Q\log\pi-NE_QD_A
 =-\tfrac d2\log N+a_\pi(\eta)+\tfrac d2-\tfrac d2+o(1).
\]

\smallskip
\noindent\emph{(c) Interior mean bias.}
Choose $\delta>0$ such that the $3\delta$-neighborhood of $\bar K$ lies in
$\operatorname{int}\Theta$ and $\pi$ is $C^1$ there. Take
\[
 \chi_\eta\in C_c^\infty(B(\eta,2\delta)),\quad
 0\le\chi_\eta\le1,\quad\chi_\eta|_{B(\eta,\delta)}=1,\quad
 \|\nabla\chi_\eta\|_\infty\le2/\delta,
\]
and abbreviate $\chi=\chi_\eta$. Equation~\eqref{eq:efa-quadratic} and
Lemma~\ref{lem:efa-normalizers}(b) give $q_{N,U}\{\|\theta-\eta\|\ge\delta\}\le C'N^{d/2}e^{-N\underline a\delta^2/2}$.

Since $\nabla e^{\varphi_{N,U}}=(U-N\nabla A)e^{\varphi_{N,U}}$ and $\chi\pi$ vanishes near the boundary of its support,
\[
 \E_{q_{N,U}}\{\chi(\theta)(U-N\nabla A(\theta))\}=-\E_{q_{N,U}}\{\nabla\chi(\theta)+\chi(\theta)\nabla\log\pi(\theta)\}.
\]
The prior score is bounded on the retained neighborhood.
Since $U=N\nabla A(\eta)$, removal of the cutoff costs at most
\[
 \left\|E\{(1-\chi)(U-N\nabla A(\theta))\}\right\|
 \le CNq_{N,U}\{\|\theta-\eta\|\ge\delta\}
 \le C'N^{1+d/2}e^{-N\underline a\delta^2/2}=o(1).
\]
Thus, uniformly on the retained interior compact, $U-N\E_{q_{N,U}}\nabla A(\theta)=O(1)$.

By Lemma~\ref{lem:efa-bridge}(a), $\E_{q_{N,U}}\norm{\theta-\eta}^2\le d\varrho_\pi/(N\underline a)$, so $\E\norm{\theta-\mu}^2\le C/N$. The linear term of the Taylor expansion vanishes because $E(\theta-\mu)=0$, so
\[
 N\|E\nabla A(\theta)-\nabla A(\mu)\|
 \le CN E\|\theta-\mu\|^2=O(1),\qquad
 U-N\nabla A(\mu)=O(1).
\]
Using $U=N\nabla A(\eta)$ and $\underline a I_d\preceq\nabla^2A\preceq\bar a I_d$,
\begin{align*}
 \underline a\norm{\mu-\eta}
 &\le\norm{\nabla A(\mu)-\nabla A(\eta)}
   =N^{-1}\norm{N\nabla A(\mu)-U}\le C/N,\\
 E A(\theta)-A(\mu)
 &\le\tfrac{\bar a}{2}E\norm{\theta-\mu}^2\le C/N.
\end{align*}

\smallskip
\noindent\emph{(d) Separation at factor means.} The identities $E_Q\log f_\theta(x)=\log f_\eta(x)-\{E_QA-A(\eta)\}$ and $E_QD_A(\theta,\eta)=E_QA-A(\eta)$, together with categorical entropy, give~\eqref{eq:ka-sep}. This is the Gibbs argument of \citet[Appendix~F.1]{WangYang2026} at fixed means.

For any factor of mean $\eta\in\Theta$, Gibbs' inequality gives
\[
 J_N(Q,\eta)\le\log\int_\Theta e^{-ND_A(\theta,\eta)}\pi(\theta)\,d\theta
 \le-\tfrac d2\log N+a_\pi(\eta)+e(\bar K),\qquad N\ge\bar K.
\]
For the second inequality put $\delta_N=N^{-2/5}$ and let $\omega_\pi$ be the uniform modulus of continuity of $\pi$ on $\Theta$. Uniform third derivatives give, for $\|u\|\le\delta_N$ and $\eta,\eta+u\in\Theta$,
\[
 ND_A(\eta+u,\eta)\ge\tfrac N2u^\top I(\eta)u-CN^{-1/5},\qquad
 \pi(\eta+u)\le\pi(\eta)\{1+\omega_\pi(\delta_N)/\pi_{\min}^\Theta\}.
\]
Integrating over $\Theta\cap B(\eta,\delta_N)$ and enlarging only this upper-bound domain to $\mathbb R^d$ gives
\[
 \int_\Theta e^{-ND_A(\theta,\eta)}\pi(\theta)\,d\theta
 \le N^{-d/2}e^{a_\pi(\eta)}
       \{1+\omega_\pi(\delta_N)/\pi_{\min}^\Theta\}e^{CN^{-1/5}}
       +o(N^{-d/2}),
\]
where (a)'s tail bound makes the last term uniform in all $\eta\in\Theta$.
The leading constants are bounded away from zero. Taking logarithms therefore yields $e(\bar K)\to0$ uniformly for $N\ge\bar K$, without an interior-distance condition. Attainment below is asserted only on fixed compact interior sets.
On each fixed compact interior set, (b) supplies measurable exact-mean factors with $J_N(Q_{N,\eta},\eta) =-\tfrac d2\log N+a_\pi(\eta)+o(1)$.
Bounded counts retain their exact variational contribution $R(N)$.
\end{proof}

\begin{lemma}[Multinomial information projection]\label{lem:sd-multitilt}
Let $p_{ij}>0$, $\sum_jp_{ij}=1$, and $v_i=(1,T(X_i)^\top)^\top$. Use label $k$ as a reference and define
\[
 F(\delta)=\sum_{i=1}^n\log\left(p_{ik}+\sum_{j<k}p_{ij}e^{\delta_j^\top v_i}\right),
 \quad g=t-\nabla F(0).
\]
Suppose $can\operatorname{Id}\preceq\nabla^2F(\delta)\preceq Can\operatorname{Id}$ on $\norm\delta\le r$, and $\norm g\le canr/4$, for fixed $a,c,C>0$. Then an interior exact-moment solution exists, satisfies
\[
 \norm{\widehat\delta}\le\frac{2\norm g}{can},\qquad
 \sum_i\KL(r_i\Vert p_i)\le \frac{C\norm g^2}{2c^2an},
\]
and is the unique minimum-KL assignment with those moments. The solution is Borel measurable on this feasible full-rank event, with a fixed measurable fallback elsewhere.
\end{lemma}
\begin{proof}
\step{Step 1: Existence and rate.}
Minimize $F(\delta)-t^\top\delta$ on the closed radius-$r$ ball. On $\|\delta\|=r$, its radial derivative satisfies
\[
 \delta^\top\{\nabla F(\delta)-t\}
 \ge canr^2-r\|g\|\ge\tfrac34canr^2>0.
\]
Thus the minimizer is interior and unique, with $\nabla F(\widehat\delta)=t$. Strong monotonicity gives the sharper bound needed below:
\[
 can\|\widehat\delta\|^2
 \le\widehat\delta^\top\{\nabla F(\widehat\delta)-\nabla F(0)\}
 =\widehat\delta^\top g\le\|\widehat\delta\|\|g\|,
 \qquad \|\widehat\delta\|\le\frac{\|g\|}{can}.
\]

\step{Step 2: KL identity.}
Set
\[
 Z_i=p_{ik}+\sum_{j<k}p_{ij}e^{\widehat\delta_j^\top v_i},\qquad
 r_{ij}=\frac{p_{ij}e^{\widehat\delta_j^\top v_i}}{Z_i}\ (j<k),
 \qquad r_{ik}=\frac{p_{ik}}{Z_i}.
\]
Taylor's integral identity gives
\[
 \sum_i\KL(r_i\Vert p_i)
 =\widehat\delta^\top\nabla F(\widehat\delta)-F(\widehat\delta)+F(0)
 =\int_0^1s\,\widehat\delta^\top\nabla^2F(s\widehat\delta)
                         \widehat\delta\,ds
 \le \tfrac12Can\norm{\widehat\delta}^2
 \le\frac{C\|g\|^2}{2c^2an}.
\]
For any other feasible $u$,
\[
 \sum_i\KL(u_i\Vert p_i)
 =\sum_i\KL(u_i\Vert r_i)+\sum_i\KL(r_i\Vert p_i).
\]
The Pythagorean identity gives the unique feasible KL minimizer
\citep[Theorem~3.1]{Csiszar1975}.
The positive-definite dual Jacobian gives continuous dependence by the implicit
function theorem, extended measurably by the stated fallback.
\end{proof}

\paragraph{One-atom intercept recovery.}
On a fixed compact localized stratum with one true atom $\theta_*$, write
\[
 G_n=\sum_js_{nj}\delta_{\eta_{nj}},\qquad N_{nj}=ns_{nj}>0,\qquad
 \inf_ns_{n,\mathrm{anchor}}>0.
\]
Use the partition of Lemma~\ref{next:lem:mixeddual}:
\[
\begin{gathered}
 \inf_{n,j\in J_+}s_{nj}\ge c>0,\qquad \eta_{nj}\to\theta_*\quad(j\in J_+),\\
 \inf_{n,j\in J_0}N_{nj}\ge c_0>0,\qquad \max_{j\in J_0}s_{nj}\to0,\qquad \sup_n\sqrt n\,\rho(G_n)\le R.
\end{gathered}
\]
Retain fixed positive bounded counts and their fixed locations on each stratum;
divergent counts stay bounded away from zero. The cluster-contrast space is $\mathbb R^{k_*-1}=\mathbb R^0, \tfrac12d_n^\top\Xi_c^{-1}d_n=0$,
so the lemma gives $\inf_{r:\sum_l r_{lj}=N_{nj}}\sum_l\KL(r_l\Vert p_l)=o_P(1)$.
The lemma supplies measurable exact-count assignments uniformly on the stratum,
with its stated fallback.

\appendixtoolheading{The sparse regime}\label{app:ef-sparse}

This subsection proves Theorems~\ref{thm:ef-sparse-law}, \ref{thm:ef-sparse-counts} and~\ref{thm:ef-sparse-finer}, and the profile with the random count penalty of Proposition~\ref{prop:random-penalty}. Throughout, $\phi=\phi_0<\kappa$ and $r=k-k_*$.

\appendixtoolheading{Bounded-count constants}

For $m\ge0$ put
\begin{align*}
 R(m)&=\sup_Q\{-\KL(Q\Vert\Pi_\Theta)-m[\E_QA(\theta)-A(\E_Q\theta)]\},\\
 \Psi_\phi(m)&=\log\Gamma(\phi+m)-m\log m+m+R(m),\qquad 0\log0=0.
\end{align*}
Then
\begin{equation}\label{eq:bounded-count-constant}
 R(m)=\max_{a\in\Theta}\log\int_\Theta e^{-mD_A(\theta,a)}\pi(\theta)\,d\theta .
\end{equation}
The function $R$ does not depend on a regular tangent $h$ or on $G_*$. If $\phi<\kappa$, $\Psi_\phi$ has a nonempty compact maximizing set contained in $(0,\infty)$.

For $b=E_Q\theta\in\Theta$, the Bregman identity gives
\[
 E_QD_A(\theta,a)=E_QA-A(b)+D_A(b,a),
 \qquad\inf_{a\in\Theta}E_QD_A(\theta,a)=E_QA-A(b).
\]
Consequently, by the Gibbs identity,
\begin{align*}
 R(m)&=\sup_Q\sup_{a\in\Theta}
 \{-\KL(Q\Vert\Pi_\Theta)-mE_QD_A(\theta,a)\}\\
 &=\sup_{a\in\Theta}\log\int_\Theta e^{-mD_A(\theta,a)}\,d\Pi_\Theta(\theta).
\end{align*}
For $Z(m,a)=\int_\Theta e^{-mD_A(\theta,a)}\,d\Pi_\Theta(\theta)$,
dominated convergence gives continuity in $(m,a)$. Compactness yields
\[
 \varnothing\ne\arg\max_{a\in\Theta}Z(m,a),\qquad
 R(m)=\max_{a\in\Theta}\log Z(m,a).
\]

Strong convexity and the Gaussian integral bound imply
\[
 R(m)\le C-\tfrac d2\log m,\qquad
 \Psi_\phi(m)\le(\phi-\kappa)\log m+C\longrightarrow-\infty
 \quad(m\to\infty),
\]
where the second inequality uses Stirling's formula. For small $m>0$,
boundedness of $D_A$ on $\Theta^2$ gives
\[
 -Cm\le R(m)\le0,\qquad
 \Psi_\phi(m)-\Psi_\phi(0)\ge-m\log m-C'm>0
 \quad(m\text{ sufficiently small}).
\]
Continuity, the strict improvement over $m=0$, and the negative tail therefore give
\[
 \varnothing\ne\arg\max_{m\ge0}\Psi_\phi(m)
 \subset[\epsilon,M]\subset(0,\infty)
\]
for some $0<\epsilon<M<\infty$.

\begin{proposition}[The regular count-matching cost]\label{prop:sd-countcost}
Let $m=k_*\ge2$. In the regular $m$-atom submodel write $\tau_i(x)=\pi_i^*f_i(x)/p_{G_*}(x)$ for $i<m$, and $\Xi_c=P_*\{\diag(\tau)-\tau\tau^\top\}$. For a bounded regular local point $h=h_{\alpha,\beta,0,0}$, let $p_{li}^{(h)}$ be its posterior class probabilities, with target counts $n\pi_i^*+\sqrt n\alpha_i+O(1)$. Uniformly on bounded regular coordinate sets, the minimum classification divergence subject to these counts is
\[
 \frac12 d_n(h)^\top \Xi_c^{-1}d_n(h)+o_P(1),\qquad d_{n,i}(h)=\ip{\tau_i}{h}-\G_n\tau_i .
\]
Its leading quadratic vanishes at the empirical regular projection.
\end{proposition}
\begin{proof}
Apply Lemma~\ref{next:lem:mixeddual} to the regular point mixture with one positive-fraction label in each true cluster and $J_0=\varnothing$. Its count-discrepancy identity, with $d_{n,i}(h)=\langle\tau_i,h\rangle_*-\mathbb G_n\tau_i$, gives
\[
 N_i-\sum_lp_{li}^{(h)}=\sqrt n\,d_{n,i}(h)+o_P(\sqrt n),\qquad
 \inf_r\sum_l\KL(r_l\Vert p_l^{(h)})
 =\tfrac12d_n(h)^\top\Xi_c^{-1}d_n(h)+o_P(1).
\]
A bounded target-count adjustment contributes $O(1)/\sqrt n=o(1)$
to $d_n(h)$; the lemma gives uniformity on compact strata.
For the empirical regular projection $H_n$,
\[
 \tau_i-\pi_i^*\in\T_{\rm reg}
 \quad\Longrightarrow\quad
 \langle\tau_i-\pi_i^*,H_n\rangle_*
 =\mathbb G_n(\tau_i-\pi_i^*)=\mathbb G_n\tau_i,
 \qquad d_n(H_n)=0.
\]
\end{proof}

\subsection{Proof of Theorem~\ref{thm:ef-sparse-law}}

Let $f_i=f_{\theta_i^*}$ and let $\psi$ and $J$ be as in Section~\ref{sec:ef-weak}. Strong identifiability gives $J\succ0$.

\begin{proof}
\step{Step 1: Reduction to the active labels.}
Theorem~\ref{thm:ef-main}(a)--(c) gives one order-$n$ label per truth and $W_{R,n}:=\sum_{j\,\rm red}\bar w_j=O_P(n^{-1})$.
Let $G_n^A=(1-W_{R,n})^{-1}\sum_{j\,\rm act}\bar w_j\delta_{\mu_j}$ be the normalized active measure. The kernel envelope gives
\[
 \sqrt n\rho_*(\widehat G_n^{\rm VI},G_n^A)
 \le2\sqrt n\|F\|_*W_{R,n}=O_P(n^{-1/2}).
\]
Lemma~\ref{lem:inverse} then gives root-$n$ tightness of its active parameters. Work on a fixed compact parameter event and exhaust it at the end.

\step{Step 2: Stationarity.}
At a global optimum every block is coordinate optimal. Put $\mu_j=\E_{q_j}\theta$, and let $R_l$ be the total redundant responsibility of observation $l$. For an anchor, Lemma~\ref{lem:app-laplace}(c) gives
\[
 U_j-N_j\nabla A(\mu_j)=O_P(1),\qquad\E_{q_j}A-A(\mu_j)=O_P(n^{-1}),\qquad\E\log w_j=\log(N_j/n)+O_P(n^{-1}).
\]
Let $p_{lj}^A$ be the point-mixture posterior after normalizing the active mean weights, and put $r_{lj}^A=r_{lj}/(1-R_l)$. For a fixed active reference label $a$, define $d_j=E_{q_j}A-A(\mu_j), b_j=E_q\log w_j-\log\bar w_j-d_j$.
The exponential-family identity and the preceding anchor bounds give, uniformly in $l$ and active $j$,
\[
 \log\frac{r_{lj}^A}{r_{la}^A}-\log\frac{p_{lj}^A}{p_{la}^A}
 =b_j-b_a=O_P(n^{-1}),\qquad
 |r_{lj}-p_{lj}^A|\le R_l+O_P(n^{-1}).
\]
The uniformly Lipschitz softmax map and $\sum_lR_l=O_P(1)$ give $\sum_l p_{lj}^A=N_j+O_P(1)$.
Write $N_A=\sum_{j\,\mathrm{act}}N_j$, $m=k_*$ and
$\omega_j=(N_j+\phi_0)/(N_A+m\phi_0)$ for the normalized active weights.
For each free mass $i$ against reference $a$, the point-mixture score is
\begin{align*}
 \partial_{\omega_i}\ell_n^A
 &=\sum_l\left(\frac{p_{li}^A}{\omega_i}
                     -\frac{p_{la}^A}{\omega_a}\right)\\
 &=(N_A+m\phi_0)
       \left(\frac{N_i}{N_i+\phi_0}-\frac{N_a}{N_a+\phi_0}\right)
        +O_P(1)=O_P(1),
\end{align*}
using $\min_{j\,\mathrm{act}}\omega_j\ge c>0$ on the retained compact event.
For the location score, $\nabla\log f_{\mu_j}(X_l)=T(X_l)-\nabla A(\mu_j)$, so
\begin{align*}
 \left\|\nabla_{\mu_j}\ell_n^A-\{U_j-N_j\nabla A(\mu_j)\}\right\|
 &\le O_P(n^{-1})\sum_l\{1+\|T(X_l)\|\}+C\sum_lR_l\{1+\|T(X_l)\|\}\\
 &=O_P(1)+O_P(\log n)=o_P(\sqrt n).
\end{align*}
Here $\ell_n^A$ is the normalized active point-mixture log likelihood. The first bound uses the law of large numbers; the second uses $\max_l\|T(X_l)\|=O_P(\log n)$ and the tight total redundant count.

\step{Step 3: The regular coordinate.}
Let $\zeta$ consist of the first $k_*-1$ normalized active masses and $\pi_i^*(\mu_i-\theta_i^*)$, with $\zeta_*$ the truth. On a fixed compact neighborhood $V$ of $\zeta_*$, all masses are bounded below and all locations lie in the interior of $\Theta$. Writing $p_\zeta$ for the corresponding active mixture, the exponential-family derivatives and the positive mass bound give, for $1\le r\le3$,
\[
 \sup_{\zeta\in V}\|\nabla_\zeta^r\log p_\zeta(X)\|
 \le C\{1+\|T(X)\|^3\},\qquad
 P_*\{1+\|T\|^3\}<\infty.
\]
The third-derivative envelope makes the Hessian Lipschitz in $\zeta$ with an integrable random constant. A finite-net law of large numbers therefore gives
\[
 \sup_{\zeta\in V}\left\|P_n\nabla_\zeta^2\log p_\zeta
 -P_*\nabla_\zeta^2\log p_\zeta\right\|\xrightarrow{P}0,
 \qquad P_*\nabla_\zeta^2\log p_{\zeta_*}=-J.
\]
Differentiating $\int p_\zeta=1$ twice identifies the score at $\zeta_*$ and its information:
\[
 \nabla_\zeta\log p_{\zeta_*}=\psi,\qquad P_*\psi=0,\qquad
 -P_*\nabla_\zeta^2\log p_{\zeta_*}=P_*(\psi\psi^\top)=J.
\]
For $\Delta_n=\widehat\zeta_n-\zeta_*=O_P(n^{-1/2})$, the uniform Hessian law and the integral score expansion give
\begin{align*}
 \sup_{0\le t\le1}\left\|P_n\nabla_\zeta^2\log p_{\zeta_*+t\Delta_n}+J\right\|&=o_P(1),\\
 n^{-1/2}\nabla_\zeta\ell_n^A(\widehat\zeta_n)
 &=\G_n\psi+\left\{\int_0^1P_n\nabla_\zeta^2\log p_{\zeta_*+t\Delta_n}\,dt\right\}\sqrt n\Delta_n\\
 &=\G_n\psi-J\sqrt n\Delta_n+o_P(1).
\end{align*}
Step~2 makes the left side $o_P(1)$, and therefore
\[
 \sqrt n(\widehat\zeta_n-\zeta_*)=J^{-1}\G_n\psi+o_P(1),\qquad
 \widehat h_n^{\rm VI}=\psi^\top J^{-1}\G_n\psi+o_P(1)
 \quad\text{in }L^2(P_*).
\]
The central limit theorem and the normal equation identify the density limit:
\[
 \G_n\psi\Rightarrow Z=\W(\psi)\sim N(0,J),\qquad
 \psi^\top J^{-1}Z=\Pi_{\T_{\rm reg}}\W.
\]

\step{Step 4: Transport.}
For $k_*\ge2$, Proposition~\ref{prop:wassdir} and its sequential transfer give, jointly with the density limit,
\[
 \sqrt n\,W_2^2(\widehat G_n^{\rm VI},G_*)\Rightarrow M_*(\alpha,0),\qquad
 n^{1/4}W_2(\widehat G_n^{\rm VI},G_*)\Rightarrow\sqrt{M_*(\alpha,0)}.
\]
For $k_*=1$, the active displacement and redundant weight bounds give
\[
 W_2^2(\widehat G_n^{\rm VI},\delta_{\theta_1^*})
 =\sum_j\bar w_{nj}\|\mu_j-\theta_1^*\|^2=O_P(n^{-1}).
\]
Theorem~\ref{thm:ef-sparse-finer} identifies the limit at that finer scale.
\end{proof}

\appendixtoolheading{The sparse profile}

Fixing the active counts and means exposes the regular count-matching cost. The subsequent bounded-count recovery restores the redundant labels while retaining this quadratic penalty.

Put
\begin{align*}
 C_{\rm anc}&=\log\Gamma(k\phi)-k\log\Gamma(\phi)+\frac{k_*-1}{2}\log(2\pi)+\sum_{i=1}^{k_*}\{a_\pi(\theta_i^*)+(\phi-\kappa)\log\pi_i^*\},\\
 c_n^0&=\ell_n(G_*)-\{(k-k_*)\phi+k_*\kappa-\tfrac12\}\log n+C_{\rm anc},\qquad c_n=c_n^0+r\max_{m\ge0}\Psi_\phi(m).
\end{align*}

For $m=k_*\ge2$ and a bounded regular coordinate $u=(\alpha,\beta)$,
define
\[
 w_{ni}=\pi_i^*+n^{-1/2}\alpha_i,\qquad
 \eta_{ni}=\theta_i^*+n^{-1/2}\beta_i/\pi_i^*,\qquad
 h_u=\psi^\top u.
\]
The fixed-count, fixed-mean fiber is
\[
 \mathcal F_n(u)=\left\{q:
 \begin{array}{ll}
 N_i=nw_{ni},\ E_{q_i}\theta=\eta_{ni}&(i\le m),\\
 N_j=0&(j>m),\\
 q_w=\operatorname{Dirichlet}(\phi\mathbf1+N)
 \end{array}\right\},
 \qquad F_n(u)=\sup_{q\in\mathcal F_n(u)}\operatorname{ELBO}_n(q).
\]
Uniformly on compact coordinate sets,
\begin{equation}\label{eq:empty-label-fiber}
 F_n(u)=c_n^0+(k-m)\log\Gamma(\phi)+\G_nh_u-\tfrac12\norm{h_u}_*^2-\tfrac12d_n(h_u)^\top \Xi_c^{-1}d_n(h_u)+o_P(1),
\end{equation}
with $\Xi_c$ and $d_n$ as in Proposition~\ref{prop:sd-countcost}. The scaled plug-in density of every law in this fiber is $h_u+o(1)$.

Indeed, apply~\eqref{eq:ka-sep} at $G_n^0=\sum_{i\le m}w_{ni}\delta_{\eta_{ni}}$. Empty factors maximize $-\KL(Q_j\Vert\Pi_\Theta)$ at the prior. The active factor suprema and allocation infimum separate because the means and counts are fixed. Lemma~\ref{lem:app-laplace}(b) and Proposition~\ref{prop:sd-countcost} attain them simultaneously, with exact means and counts and measurable fallbacks off the feasibility event.

Stirling's formula contributes $(k-m)\log\Gamma(\phi)$ from the empty labels and $c_n^0-\ell_n(G_*)$ from the active and total counts and their normalizers. Lemma~\ref{lem:laq} supplies the likelihood quadratic. Weight means differ from $w_{ni}$ by $O(n^{-1})$, proving the density assertion.

For the quadratic part $Q_n(u)$ of this fiber profile, let
$u_n^*=J^{-1}\G_n\psi$ and $L=\mathsf L_{\rm coord}$, where
$Lu=(\langle\tau_i,h_u\rangle_*)_{i<m}$.
Proposition~\ref{prop:sd-countcost} gives $d_n(h_{u_n^*})=0$, hence
\begin{equation}\label{eq:sparse-fiber-gap}
 Q_n(u_n^*)-Q_n(u)
 =\tfrac12(u-u_n^*)^\top(J+L^\top\Xi_c^{-1}L)(u-u_n^*).
\end{equation}
Since $J\succ0$, this proves uniqueness of the quadratic maximizer and quantifies its selection gap.

With $\mathsf L h=(\ip{\tau_i}h)_{i<k_*}$ and $Z_{\tau,n}=(\G_n\tau_i)_{i<k_*}$, put
\[
 Q_n(h)=\G_nh-\tfrac12\norm h_*^2-\tfrac12(\mathsf L h-Z_{\tau,n})^\top \Xi_c^{-1}(\mathsf L h-Z_{\tau,n}),
\]
with the last term absent for $k_*=1$.

\begin{theorem}[Sparse profile]\label{thm:sd-fullsparse}
On every bounded set of regular coordinates the following hold. Every sequence in the localized sparse occupancy window whose centered objective is bounded below in probability has redundant counts bounded in probability. For every such sequence with scaled density $h_n\to h\in\T_{\rm reg}$,
\[
 \operatorname{ELBO}_n(q_n)-c_n\le Q_n(h)+o_P(1),
\]
with the empirical term interpreted through stochastic equicontinuity when the limit is random. Every bounded regular direction has measurable recovery sequences with scaled densities tending to it and with equality up to $o_P(1)$. The comparisons are uniform over compact regular coordinates after truncation of the redundant counts, and the truncation is removed for near-maximizers.

\emph{Joint profile.} Under Assumptions~\ref{ass:ef-param}--\ref{ass:ef-grid}, if $\phi_0<\kappa$, Assumption~\ref{ass:profile} holds with $\mathfrak P_<\equiv0$, the centering of Theorem~\ref{thm:sd-fullsparse}, and $\mathsf L$, $\Xi_c$ and $Z_{\tau,n}$ of Equation~\eqref{eq:ka-V}. For one true atom the count vector is void. The selected direction is $\Pi_{\T_{\rm reg}}\W$.
\end{theorem}
\begin{proof}
\step{Step 1: Coercivity over the occupancy window.}
At the factor means,~\eqref{eq:ka-sep}, Gibbs' inequality and strong convexity give $J_N(Q,\mu)\le C-\tfrac d2\log(1+N)$
uniformly, including boundary means. The redundant count is at most $rn^{\epsilon_n}=o(\sqrt n)$, so removing it changes the scaled density by $o(1)$.

Lemma~\ref{lem:inverse} localizes the anchors at root-$n$ scale. On a fixed radius their likelihood gain is $O_P(1)$ by Lemma~\ref{lem:laq}. Stirling's formula and Lemma~\ref{lem:app-laplace}(a) give
\[
 \operatorname{ELBO}_n(q)-c_n\le O_P(1)-(\kappa-\phi)\sum_{\rm red}\log(1+N_j),
\]
uniformly on that radius. Let $B_n=O_P(1)$ denote the uniform upper remainder. For any sequence with $Y_n=\operatorname{ELBO}_n(q_n)-c_n$ bounded below in probability,
\[
 \mathbb P\{\max_{j\,\rm red}N_j>\bar K\}
 \le\mathbb P\{B_n-Y_n\ge(\kappa-\phi)\log(1+\bar K)\}.
\]
Since $B_n-Y_n$ is tight and $\kappa-\phi>0$,
 $\lim_{\bar K\to\infty}\limsup_n\Pr\{\max_{j\,\mathrm{red}}N_j>\bar K\}=0$.

\step{Step 2: Upper comparison for bounded counts.}
Fix $\bar K$ and restrict each redundant count to $[0,\bar K]$. The factor and count terms obey
\[
 J_{N_j}(q_j,\mu_j)\le R(N_j),\qquad
 \log\Gamma(\phi+N_j)-N_j\log N_j+N_j+J_{N_j}(q_j,\mu_j)
 \le\Psi_\phi(N_j).
\]
The active factors contribute their interior constants; the plug-in and count weights differ by $O(n^{-1})$.

For a vector $v$ indexed by active labels $1,\ldots,m$ and redundant labels,
define
 $(\mathsf Mv)_i=v_i$ for $i<m$ and $(\mathsf Mv)_m=v_m+\sum_{j\,\mathrm{red}}v_j$.
For assignment vectors $r_l$ and point-posterior vectors $p_l$, data processing gives
\[
 \sum_l\KL(r_l\Vert p_l)\ge
 \sum_l\KL(\mathsf M r_l\Vert\mathsf M p_l).
\]
Writing $N_A^{\mathsf M}$ for the merged target and $N_A$ for the active target, and $p_l^A$ for the normalized active point posterior,
\[
 \|N_A^{\mathsf M}-N_A\|_1=O(\bar K),\qquad
 \|\mathsf M p_l-p_l^A\|_1\le2\sum_{j\,\rm red}p_{lj},\qquad
 p_{lj}=\frac{w_j f_{a_j}(X_l)}{p_G(X_l)},
\]
where $w_j\le(\bar K+\phi)/n$ and $a_j\in\Theta$.

The anchors lie in shrinking neighborhoods of the true atoms and carry weights bounded below, so $p_G\ge c\,f_{\eta_1}$ with $\eta_1$ the anchor of $\theta_1^*$. For $\eta_1$ within $\epsilon'$ of $\theta_1^*$,
\[
 \sup_{a\in\Theta}\frac{f_a(x)}{f_{\eta_1}(x)}\le C\exp\Bigl\{\max_{v\in\mathcal V}(v-\theta_1^*)^\top T(x)+\epsilon'\norm{T(x)}\Bigr\}=:E_{\epsilon'}(x).
\]
The moment margin in Assumption~\ref{ass:ef-moments}(a) gives $P_*E_{\epsilon'}<\infty$ for sufficiently small $\epsilon'$. Thus, for fixed $\bar K$ and uniformly in the redundant locations,
\[
 \sum_l\sum_{j\,\rm red}p_{lj}
 \le\frac{r(\bar K+\phi)}n\sum_l\frac{E_{\epsilon'}(X_l)}c
 =O_P(\bar K+1).
\]
The merged count discrepancy and Hessian therefore satisfy
\[
 n^{-1/2}\left(N_A^{\mathsf M}-\sum_l\mathsf M p_l\right)
 =d_n(h)+o_P(1),\qquad n^{-1}H_{AA}\xrightarrow{P}\Xi_c.
\]
Proposition~\ref{prop:sd-countcost} gives the classification lower bound $\frac12d_n^\top\Xi_c^{-1}d_n+o_P(1)$. Summing the bounded profiles gives the upper comparison; $\bar K$ is removed after the sample limit.

\step{Step 3: Simultaneous recovery of the redundant labels.}
Choose $m_*\in\argmax\Psi_\phi$ and $Q_*$ attaining $R(m_*)$; upper semicontinuity on the weakly compact space $\mathcal P(\Theta)$ ensures attainment. Put $a_*=E_{Q_*}\theta$.

Give each redundant label count $m_*$ and factor $Q_*$. Follow the prescribed regular path for the active means and fractions, subtracting total count $rm_*$. For the resulting point mixture $G_n^0$ and its posterior probabilities $p^0_{ij}$,
\[
 \sum_i p^0_{ij}=m_*+o_P(1)\quad(j\text{ redundant}),\qquad
 N_A-\sum_i p^0_{iA}=\sqrt n\,d_n(h)+o_P(\sqrt n)
\]
in the active reference coordinates, with $N_A$ denoting their target counts. The first comparison follows uniformly from
$P_n(f_{a_*}/p_{G_n^0})\to P_*(f_{a_*}/p_{G_*})=1$.

Tilt the intercepts of all labels, with the last active intercept fixed at zero. By the envelope of Step~2, the active, redundant and cross Hessian blocks satisfy
 $H_{AA}=n\Xi_c+o_P(n)$, $H_{RR}=m_*I_r+o_P(1)$ and $H_{AR}=O_P(1)$.
The fixed-stratum inputs are
\[
 \inf_{n,i\,\mathrm{act}}N_i/n>0,\quad
 \eta_i\to\theta_i^*\ (i\,\mathrm{act}),\quad
 N_j=m_*>0\ (j\,\mathrm{red}),\quad
 \sup_n\|h_n\|_*<\infty.
\]
Lemma~\ref{next:lem:mixeddual} therefore gives a feasible measurable tilt. With the last active label as reference, its cluster-contrast and redundant intercepts satisfy
 $\gamma_A=n^{-1/2}\Xi_c^{-1}d_n(h)+o_P(n^{-1/2})$ and $\gamma_R=o_P(1)$.
For the reference-normalized dual $K_n$ in that lemma, the dual expansion and the Pythagorean identity of Lemma~\ref{lem:sd-multitilt} give
\[
 \inf_{r:\,\sum_l r_{lj}=N_j}\sum_l\KL(r_l\Vert p_l^0)
 =-\min_{\gamma}K_n(\gamma)
 =\tfrac12d_n(h)^\top\Xi_c^{-1}d_n(h)+o_P(1).
\]

Combining the exact-mean anchor factors of Lemma~\ref{lem:app-laplace}(b),
the redundant factors $Q_*$ and the tilted assignments gives
\[
 \operatorname{ELBO}_n(q_n)
 =c_n^0+\G_nh-\tfrac12\|h\|_*^2
  -\tfrac12d_n(h)^\top\Xi_c^{-1}d_n(h)
  +r\max_m\Psi_\phi(m)+o_P(1)
 =c_n+Q_n(h)+o_P(1).
\]
The redundant plug-in contribution to the scaled density is $o(1)$.

\step{Step 4: Truncation.}
For each fixed $\bar K$, Step~2 gives the uniform upper comparison on
$\{\max_{\mathrm{red}}N_j\le\bar K\}$; Step~3 gives matching recovery once
$\bar K\ge m_*$. Step~1 then gives

\[
 \lim_{\bar K\to\infty}\limsup_n
 \Pr\{\max_{\mathrm{red}}N_j>\bar K\}=0
\]

for near-maximizers, removing the truncation after the sample limit.
\end{proof}

For $k_*\ge2$, write $x=\mathsf Lh$ and $z=Z_{\tau,n}$. The count penalty is
\[
 \tfrac12(x-z)^\top\Xi_c^{-1}(x-z)
 =\tfrac12x^\top\Xi_c^{-1}x-x^\top\Xi_c^{-1}z
   +\tfrac12z^\top\Xi_c^{-1}z.
\]
Scalar centering removes only the last term. Since $\Cov_*(\tau)\succ0$ and $\mathsf L\ne0$, the random linear term remains in the profile criterion~\eqref{eq:elboexp}.

At the selected regular projection the penalty vanishes by~\eqref{eq:sparse-fiber-gap} and Theorem~\ref{thm:ef-sparse-law}. For $k_*=1$ it is absent.

\subsection{Proof of Theorem~\ref{thm:ef-sparse-counts}}

The regular density law leaves the redundant factors unresolved; the bounded-count comparison identifies their maximizing set.

\begin{proof}
\step{Step 1: Upper bound.}
Let $H_n=\Pi_{\T_{\rm reg}}\G_n$. By Theorem~\ref{thm:ef-main} and Step~1 of the proof of Theorem~\ref{thm:sd-fullsparse}, every $o_P(1)$-near-maximizer has tight redundant counts and is root-$n$ localized. On a fixed radius and count bound $\bar K$, Step~2 of that proof, with the redundant terms kept separate, gives
\[
 \operatorname{ELBO}_n(q)-c_n^0\le\G_nh-\tfrac12\norm h_*^2+\sum_{j\in\mathcal R_n}F(N_j,q_j)+o_P(1).
\]
For $h\in\T_{\rm reg}$, projection and the bounded-count profile give
\[
 \G_nh-\tfrac12\|h\|_*^2
 =\tfrac12\|H_n\|_*^2-\tfrac12\|h-H_n\|_*^2,\qquad
 F(N_j,q_j)\le\Psi_\phi(N_j)\le B_<:=\max_m\Psi_\phi(m).
\]
The upper comparison is therefore $\operatorname{ELBO}_n(q)-c_n^0\le\frac12\|H_n\|_*^2+rB_<+o_P(1)$.

\step{Step 2: Recovery.}
On $\{\|H_n\|_*\le L\}$, Step~3 of the proof of Theorem~\ref{thm:sd-fullsparse} recovers $H_n$ and $r$ maximizing pairs simultaneously. Hence
\[
 \sup_q\operatorname{ELBO}_n(q)-c_n^0
 \ge\tfrac12\|H_n\|_*^2+rB_<+o_P(1).
\]
Let
$V_n=\sup_q\operatorname{ELBO}_n(q)-c_n^0$ and
$A_n=\frac12\|H_n\|_*^2+rB_<$. The upper and recovery comparisons give $A_n+o_P(1)\le V_n\le A_n+o_P(1), V_n-A_n=o_P(1)$,
with $n\to\infty$ before $L$ and the count cutoff are exhausted.

\step{Step 3: Concentration.}
Comparing Steps~1 and~2 gives $0\le\sum_{j\in\mathcal R_n}\{B_<-F(N_j,q_j)\}=o_P(1)$.
Write $\Delta_n$ for this sum. On $K_{\bar K}=[0,\bar K]\times\mathcal P(\Theta)$,
$F$ is upper semicontinuous because KL is lower semicontinuous and the
moments of $A$ and $\theta$ are continuous. Count coercivity following
Equation~\eqref{eq:bounded-count-constant} gives
\[
 \varnothing\ne\mathcal Q^*=\{(m,Q):F(m,Q)=B_<\},\qquad
 \operatorname{proj}_m\mathcal Q^*\subset[\epsilon,M]\subset(0,\infty).
\]
For an open $U\supset\mathcal Q^*$, take $\bar K\ge M$. If
$K_{\bar K}\setminus U\ne\varnothing$, compactness and upper
semicontinuity give
\[
 \max_{K_{\bar K}\setminus U}F<B_<,\qquad
 \gamma_{U,\bar K}=B_<-\max_{K_{\bar K}\setminus U}F>0.
\]
If the complement is empty the conclusion is immediate; otherwise,
\begin{align*}
 &\Pr\{\exists j\in\mathcal R_n:(\widehat N_j,\widehat q_j)\notin U\}\\
 &\qquad\le
 \Pr\{\max_{j\in\mathcal R_n}\widehat N_j>\bar K\}
 +\Pr\{\Delta_n\ge\gamma_{U,\bar K}\},
\end{align*}
which tends to zero after the sample limit and exhaustion of the count and localization bounds. Projecting onto the count coordinate gives concentration on $\mathcal M$. Theorem~\ref{thm:ef-main}(b),(c) gives exactly $r$ redundant labels with probability tending to one.
\end{proof}

\begin{lemma}[Quadratic location-profile uniqueness]\label{lem:gc-unique}
For quadratic $A$ with positive definite Hessian and a log-concave prior on a compact convex set with nonempty interior, $a\mapsto Z_m(a)=\int e^{-mD_A(\theta,a)}\pi(\theta)d\theta$ has a unique maximizer for every fixed $m>0$. This verifies the location part of uniqueness for this class, not uniqueness of the selected count.
\end{lemma}
\begin{proof}
Write $D_A(\theta,a)=(\theta-a)^\top H(\theta-a)/2$, $H\succ0$. The prior, extended by zero, and the Gaussian kernel have a jointly log-concave product. Marginalization makes $Z_m$ log-concave by \citet[Theorem 6]{Prekopa1973}. Compact support gives $Z_m(a)\to0$ as $\norm a\to\infty$, so a global maximum exists. At any maximizer, $\nabla\log Z_m(a)=mH\{E_{Q_{m,a}}\theta-a\}=0$.
The tilted density is positive on the interior support, so its mean, and hence $a$, is interior.

Suppose $a_0\ne a_1$ both maximize $Z_m$, and set
$v=a_1-a_0$ and $B_m=\sup_aZ_m(a)>0$. Log-concavity and the
real-analytic identity theorem give
\begin{align*}
 Z_m(a_0)=Z_m(a_1)=B_m
 &\quad\Longrightarrow\quad Z_m(a_0+tv)=B_m\quad(0\le t\le1),\\
 &\quad\Longrightarrow\quad Z_m(a_0+tv)=B_m\quad(t\in\R).
\end{align*}
The second implication uses analyticity of the Gaussian integral along the
line, justified by compact support. But $\|a_0+tv\|\to\infty, (|t|\to\infty), Z_m(a_0+tv)\to0$,
a contradiction. The unique center determines its unique Gibbs factor at
this fixed count; the maximizing count remains governed by $\Psi_\phi$.
\end{proof}

\subsection{Proof of Theorem~\ref{thm:ef-sparse-finer}}
\begin{proof}
\step{Step 1: Regular upper and recovery comparison.}
Theorem~\ref{thm:ef-sparse-counts} gives tight redundant counts and concentration on $\mathcal Q^*$. The active count and score expansion of Theorem~\ref{thm:ef-sparse-law} give
\[
 N_{\rm act}=n-O_P(1),\qquad
 \sqrt n(\mu_{\rm act}-\theta_0)
 =I^{-1}\G_nT+o_P(1),\qquad
 I^{-1/2}\G_nT\Rightarrow Z\sim N_d(0,\operatorname{Id}).
\]
For vanishing-deficit laws the same center follows from the full sparse comparison.

\step{Step 2: Joint selection.}
Compact support and tight counts give, along a further subsequence,
\[
 \left(I^{-1/2}\G_nT,(N_j,q_j)_{j\in\mathcal R_n}\right)
 \Rightarrow\left(Z,(M_j,Q_j)_{j=1}^{k-1}\right),\qquad
 (M_j,Q_j)\in\mathcal Q^*\quad\text{a.s.}
\]
The joint selection need not be independent of $Z$ or across labels.
\step{Step 3: Transportation.} The exact identity is
\[
 nW_{2,H}^2(\bar G,\delta_{\theta_0})=n\bar w_{\rm act}\norm{\mu_{\rm act}-\theta_0}_H^2+
 \sum_{j\in\mathcal R_n}\frac{n(\phi_0+N_j)}{n+k\phi_0}\norm{E_{q_j}\theta-\theta_0}_H^2.
\]
Means are weakly continuous on compact $\Theta$. Define the joint loss
\[
 L=\|I^{-1/2}Z\|_H^2+
 \sum_{j=1}^{k-1}(\phi_0+M_j)\|E_{Q_j}\theta-\theta_0\|_H^2.
\]
Since $\bar w_{\rm act}\to_P1$, Step~2 and the exact identity give
\[
 \left(I^{-1/2}\G_nT,(N_j,q_j)_j,
             nW_{2,H}^2(\bar G,\delta_{\theta_0})\right)
 \Rightarrow\left(Z,(M_j,Q_j)_j,L\right)
\]
along each selected subsequence. All terms are tight, yielding
$W_{2,H}(\bar G,\delta_{\theta_0})=O_P(n^{-1/2})$.

In the scalar Gaussian specialization with a component prior symmetric and
log-concave about $\theta_0$, $I=H=1$. Lemma~\ref{lem:gc-unique} gives a unique
maximizing location at each $m>0$; reflection symmetry places it at $\theta_0$.
The maximizing Gibbs factor has that same mean, so $E_{Q_j}\theta=\theta_0$.
Thus
\[
 \|I^{-1/2}Z\|_H^2+
 \sum_j(\phi_0+M_j)\|E_{Q_j}\theta-\theta_0\|_H^2
 =Z^2+\sum_j(\phi_0+M_j)\,0=Z^2.
\]
Every selected subsequence has this same loss law, including at count ties,
so the full sequence converges.
\end{proof}

\appendixtoolheading{Joint-profile conclusion of Theorem~\ref{thm:sd-fullsparse}}
\begin{proof}
Apply Lemma~\ref{lem:profile-assembly} on each radius-$M$ section with
$T_M=\T_{\rm reg}\cap\{\|h\|_*\le M\}$ and $P_M=0$ on $T_M$, extended by $+\infty$ elsewhere. Use its continuous term $C_n$, including the count term when $k_*\ge2$, and let $R_{n,M}$ denote the resulting residual of $c_n-\operatorname{PELBO}_{n,<,M}$.

Steps~1--2 of Theorem~\ref{thm:sd-fullsparse} give the lemma's finite-level lower comparison after count truncation; Step~3 and finite meshes give the compact-uniform recovery comparison. For a boundary direction, use
$x^\delta=(1-\delta)x$, so $\|x^\delta\|_*<M$ and $\|x^\delta-x\|_*\le\delta M$.
Bounded-count recoveries lie in every admissible sparse window. The centering $c_n$ is independent of $M$, and the EF construction following Lemma~\ref{lem:profile-assembly} verifies Borel closed epigraphs. That lemma therefore gives
\[
 \operatorname{epi}\overline R_{n,M}\to_P\operatorname{epi}P_M,\qquad
 (\operatorname{epi}F_{n,<,M},\G_n,Z_{\tau,n})
 \Rightarrow(\operatorname{epi}(P_M+C),\W,Z_\tau).
\]
The count coordinates are projections of the same process. Since $\tau_i-\pi_i^*\in\T_{\rm reg}$, Proposition~\ref{prop:random-penalty} gives
$Z_\tau=\mathsf L\Pi_{\T_{\rm reg}}\W$ and $H_<^\dagger=\Pi_{\T_{\rm reg}}\W$.
Theorem~\ref{thm:ef-main} supplies tightness; Theorems~\ref{thm:vilimit} and~\ref{thm:joint} supply selection and transportation. For one true atom the count map is void.
\end{proof}

\appendixtoolheading{The dense regime}\label{app:ef-dense}

For one true atom, balanced splitting attains the dense upper bound with a constant limiting penalty, so Theorem~\ref{thm:ef-dense-multi} with its single allocation gives the projection law of Theorem~\ref{thm:ef-dense-law} and its Gaussian specialization in Corollary~\ref{cor:ef-dense-gauss}; with several truths, Theorem~\ref{thm:ef-dense-multi} retains the allocation-dependent constants.

\paragraph{One true atom.} Throughout this section $k_*=1$, $G_*=\delta_{\theta_0}$ and $\phi>\kappa$. Put
\[
 S=T-\nabla A(\theta_0),\quad I=\nabla^2A(\theta_0),\quad
 H_2=SS^\top-I,\quad q=\min(d,k-1).
\]
The merging cone consists of
\[
 \T_{\rm merge}=\{h_{b,C}=b^\top S+\tfrac12\tr(CH_2):
                  b\in\R^d,\ C\succeq0,\ \rank C\le q\}.
\]
Strong identifiability makes this parametrization injective. Its span is finite dimensional. It is closed, but need not be convex when $q<d$. A projection below is a metric projection onto this closed set, not a convex-projection operator.

Define
\begin{align*}
 C_{k,\phi,\pi}(\theta_0)={}&
 \log\Gamma(k\phi)-k\log\Gamma(\phi)
 +\frac{k-1}{2}\log(2\pi)+k a_\pi(\theta_0)\\
 &+k(\phi-\kappa)\log(1/k),\\
 c_{n,>}&=\ell_n(G_*)-(k\kappa-\tfrac12)\log n
                       +C_{k,\phi,\pi}(\theta_0).
\end{align*}
For $d=1$, $k=2$ and $I=1$, this is exactly the constant
$K_{\phi,\pi}(1/2)$ in the Gaussian dense profile.

\begin{lemma}[Dense upper bound for all location factors]\label{lem:sd-denseupper}
Fix a radius $M$ and an admissible $\epsilon_n$ as in Assumption~\ref{ass:profile}. For every $q\in\Q_{n,>}(M)$ with finite ELBO, let $s_j=N_j/n$. Uniformly on this class,
\begin{align}
 \operatorname{ELBO}_n(q)-c_{n,>}
 \le{}&\G_n h_n(q)-\tfrac12\norm{h_n(q)}_*^2\nonumber\\
 &+(\phi-\kappa)\sum_j\log(ks_j)+o_P(1).
 \label{eq:sd-dense-all-upper}
\end{align}
In particular the extra sum is nonpositive. Any bounded local sequence from this class has all its subsequential tangent limits in $\T_{\rm merge}$.
\end{lemma}
\begin{proof}
\step{Step 1: Uniform location expansion.}
Put $\mu_j=E_{q_j}\theta$. The inverse bound and dense window give,
uniformly over the stated class,
\begin{align*}
 \sum_js_j\|\mu_j-\theta_0\|^2&\le C_Mn^{-1/2},&
 \min_js_j&\ge n^{-\epsilon_n}(1+o(1)),\\
 \max_j\|\mu_j-\theta_0\|^2
 &\le\frac{C_Mn^{-1/2}}{\min_js_j}
 =O(n^{-1/2+\epsilon_n})\to0,&
 \min_jN_j&\ge n^{1-\epsilon_n}(1+o(1))\to\infty.
\end{align*}
Here replacing the profiled weight means by $s_j$ costs $O(n^{-1})$.
The means therefore lie in a fixed compact interior neighborhood for large $n$.
Apply the upper bound of Lemma~\ref{lem:app-laplace}(b) at each factor's mean;
coordinate optimality of the location factors is not required.

\step{Step 2: Classification and count algebra.}
Writing $G^\mu=\sum_js_j\delta_{\mu_j}$, the complete-data entropy identity gives
\[
 \operatorname{ELBO}_n(q)
 \le\ell_n(G^\mu)-\sum_l\KL(r_l\Vert p_l(G^\mu))
       +D_{w,n}(N)-\frac d2\sum_j\log N_j
       +\sum_ja_\pi(\mu_j)+o(1).
\]
Since $\min_jN_j\to\infty$ and $\mu_j\to\theta_0$ uniformly, Lemma~\ref{lem:efa-normalizers}(d) and the definition of $c_{n,>}$ give
\[
 D_{w,n}-\tfrac d2\sum_j\log N_j+\sum_ja_\pi(\mu_j)
 =c_{n,>}-\ell_n(G_*)+(\phi-\kappa)\sum_j\log(ks_j)+o(1).
\]
The count term satisfies $\sum_j\log(ks_j)\le k\log\left(\frac1k\sum_jks_j\right)=0$.

\step{Step 3: Likelihood and tangent transfer.}
Write $h_n^\mu=\sqrt n(p_{G^\mu}-p_*)/p_*$ and $h_n=h_n(q)$. Then
\begin{align*}
 \|h_n^\mu-h_n\|_*
 &=\sqrt n\rho_*(G^\mu,\bar G(q))=O(n^{-1/2}),\\
 \G_n(h_n^\mu-h_n)
 -\tfrac12(\|h_n^\mu\|_*^2-\|h_n\|_*^2)&=o_P(1).
\end{align*}
The second line uses stochastic equicontinuity and bounded sections.
Lemma~\ref{lem:laq}, the count identity and nonnegative classification KL
give Equation~\eqref{eq:sd-dense-all-upper}.
The classification in Step~3 of the proof of Theorem~\ref{thm:phase} gives
$\nu=0$ and $\operatorname{rank}C\le k-1$.
The normalizer calculation and count bookkeeping follow \citet[Appendix F.4]{WangYang2026}.
\end{proof}

\begin{lemma}[Dense recovery]\label{lem:sd-fullrecovery}
\begin{enumerate}[label=(\alph*)]
\item For every bounded $h=h_{b,C}\in\T_{\rm merge}$ there are jointly measurable laws $q_n^h$ with coordinate-optimal weight factors, exact counts $N_j=n/k$, and
\begin{align*}
 h_n(q_n^h)&\longrightarrow h,\\
 \operatorname{ELBO}_n(q_n^h)-c_{n,>}
 &=\G_n h_n(q_n^h)-\tfrac12\norm{h_n(q_n^h)}_*^2+o_P(1).
\end{align*}
The error is uniform over a compact balanced-frame parameter set for bounded $(b,C)$. The location factors need not be coordinate optimal.
\item Fix balanced bounded $v_j$, now allowing weights $s_j$ bounded away from zero, with $\sum_js_jv_j=0$. There is a random common shift $a_n=O_P(n^{-1/2})$ such that
\[
 \eta_j=\theta_0+a_n+n^{-1/4}v_j,
 \qquad \sum_js_j\nabla A(\eta_j)=P_nT.
\]
For these targets there are measurable multinomial logistic responsibilities with
\[
 N_j=ns_j,\qquad U_j=ns_j\nabla A(\eta_j),\qquad
 \sum_l\KL(r_l\Vert p_l(G_n))=O_P(n^{-1/2}),
\]
and dual increment $O_P(n^{-3/4})$. The profiled location modes are exactly $\eta_j$. All assertions are uniform on fixed compact weight/frame sets after bounding the empirical score.
\end{enumerate}
\end{lemma}
\begin{proof}
\noindent\emph{(a) Prescribed tangent.}
Fix $U_0\in\R^{q\times k}$ with
$U_0U_0^\top=\operatorname{Id}_q$ and $U_0\mathbf1=0$.
For $C\succeq0$ with $\operatorname{rank}C\le q$, use ordered eigenvalues
$\lambda_1\ge\cdots\ge\lambda_d$ and a Borel orthonormal eigenbasis $e_i(C)$,
chosen within each eigenspace by Gram--Schmidt on projected coordinate vectors.
Define
\[
 R_C=(\sqrt{\lambda_1}e_1(C),\ldots,\sqrt{\lambda_q}e_q(C)),\qquad
 v_j=\sqrt k\,R_CU_0e_j\quad(j\le k).
\]
Zero eigenvalues give zero columns, so this is one Borel construction across ranks.
It satisfies
\[
 R_CR_C^\top=C,\quad
 \frac1k\sum_jv_j=0,\quad\frac1k\sum_jv_jv_j^\top=C,\quad
 \max_j\|v_j\|^2\le k\|C\|_{\rm op}.
\]
Set
\[
 \eta_j=\theta_0+n^{-1/2}b+n^{-1/4}v_j,
 \qquad G_n=\frac1k\sum_j\delta_{\eta_j}.
\]
For bounded $(b,C)$ and frames, the preceding bound gives $\max_j\|\eta_j-\theta_0\|=O(n^{-1/4})=o(1)$.
Thus the locations are interior for large $n$. Taylor expansion with the common third-derivative envelope yields, uniformly over these sets,
\[
 \sqrt n\frac{p_{G_n}-f_{\theta_0}}{f_{\theta_0}}
 =b^\top S+\frac12\tr(CH_2)+O_{L^2}(n^{-1/4}).
\]
This is a balanced split with equal weights on all $k$ labels.

Let $p_{lj}$ be the point-posterior probabilities under $G_n$. Uniform Taylor expansion, $\sum_jv_j=0$, and the local empirical-process bound give
\begin{equation}\label{eq:sd-countdisc}
 \sum_lp_{lj}-n/k=O_P(n^{1/4}).
\end{equation}
To verify the cancellation, put $a_j=f_{\eta_j}/f_{\theta_0}-1$ and
$R=k^{-1}\sum_ja_j$. Then $P_*a_j=P_*R=0$ and
\[
 p_j-\frac1k=\frac{a_j-R}{k(1+R)},\qquad
 P_*\left(p_j-\frac1k\right)
 =-\frac1kP_*\frac{(a_j-R)R}{1+R}=O(n^{-3/4}).
\]
Here $a_j=O_{L^p}(n^{-1/4})$ and $R=O_{L^p}(n^{-1/2})$ on each fixed compact frame set. The reciprocal mixture ratio is bounded by a nearby-kernel reciprocal; the standing exponential moment margin therefore controls the displayed product uniformly by H\"older's inequality.

The first-order empirical term is
\[
 (P_n-P_*)\left(p_j-\frac1k\right)
 =\frac{n^{-1/4}}k(P_n-P_*)(v_j^\top S)+O_P(n^{-1})
 =O_P(n^{-3/4}).
\]
The uniform local empirical-process bound controls the second-order remainder. Combining the population and empirical bounds gives
\[
 \sum_l p_{lj}-\frac nk
 =nP_*\left(p_j-\frac1k\right)
  +n(P_n-P_*)\left(p_j-\frac1k\right)
 =O_P(n^{1/4}),
\]
which proves~\eqref{eq:sd-countdisc}.

Let $\Delta_n=(n/k-\sum_lp_{lj})_{j<k}$ and let $H_n$ be the reference-coordinate intercept Hessian. The count bound and $p_{lj}\to1/k$ in empirical mean, uniformly on the compact frame set, give
\[
 \Delta_n=O_P(n^{1/4}),\qquad
 n^{-1}H_n\to V_k:=k^{-1}I_{k-1}-k^{-2}\mathbf1\mathbf1^\top\succ0.
\]
Lemma~\ref{lem:sd-multitilt} with $v_l=1$ therefore supplies the feasible tilt with
\begin{align*}
 \norm{\widehat\lambda_n}&=O_P(\norm{\Delta_n}/n)=O_P(n^{-3/4}),\\
 \sum_l\KL(r_l\Vert p_l)&=O_P(\norm{\Delta_n}^2/n)=O_P(n^{-1/2}),\\
 N_j&=n/k,\qquad \bar w_j=\frac{\phi+n/k}{n+k\phi}=1/k.
\end{align*}

Take the exact-mean factors of Lemma~\ref{lem:app-laplace}(b) at $(N_j,\eta_j)=(n/k,\eta_j)$. Equation~\eqref{eq:ka-sep} and the count expansion in Lemma~\ref{lem:sd-denseupper}, now with equal fractions and $o_P(1)$ classification cost, give $\operatorname{ELBO}_n(q_n^h)=\ell_n(G_n)+c_{n,>}-\ell_n(G_*)+o_P(1)$.
The plug-in measure is exactly $G_n$, so LAQ proves (a).

At $\|h\|_*=M>0$, use the frame for $(1-n^{-1/8})(b,C)$.
The inward margin dominates the density error:
\[
 \|h_n\|_*\le(1-n^{-1/8})M+Cn^{-1/4}\le M,\qquad
 \frac{Cn^{-1/4}}{Mn^{-1/8}}\to0,\qquad h_n\to h.
\]
For $M=0$, take every factor mean equal to $\theta_0$.
Equal counts eventually belong to every admissible dense window.

Let $E_n(h)$ be the event that the target locations are interior and the
intercept tilt is feasible. The preceding uniform estimates give
$\inf_h\Pr(E_n(h))\to1$ on each compact frame set. With the exact-mean
factors and tilt denoted by $\widetilde q_n^h$, define
\[
 q_n^h=\begin{cases}
 \widetilde q_n^h,&E_n(h),\\
 q^0,&E_n(h)^c,
 \end{cases}
\]
The fallback has $r^0_{lj}=1/k$, $q_j^0=\Pi_\Theta$ and
$q_w^0=\operatorname{Dirichlet}((\phi+n/k)\mathbf1)$.
The Borel frame, continuous dual solution and measurable exact-mean factors
make this map jointly measurable.

\smallskip
\noindent\emph{(b) Optimized regular coordinate.}
The targets must satisfy $\sum_jU_j=nP_nT$. Put
\[
 \mathsf m_n(a)=\sum_js_j\nabla A(\theta_0+a+n^{-1/4}v_j),\qquad
 C=\sum_js_jv_jv_j^\top.
\]
Balance and Taylor expansion yield, uniformly on compact weights and frames,
\begin{align*}
 \mathsf m_n(0)&=\nabla A(\theta_0)+\frac{A^{(3)}(\theta_0):C}{2\sqrt n}+O(n^{-3/4}),\\
 D\mathsf m_n(a)&=I+o(1)\quad\text{uniformly for }a\to0.
\end{align*}
Since $P_nT=\nabla A(\theta_0)+n^{-1/2}\G_nS$, the inverse function theorem gives $\mathsf m_n(a_n)=P_nT$ and
\[
 \sqrt n\,a_n=I^{-1}\left\{\G_nS-\tfrac12 A^{(3)}(\theta_0):C\right\}
                    +O_P(n^{-1/4}),\quad C=\sum_js_jv_jv_j^\top.
\]
Here $[A^{(3)}:C]_a=\sum_{b,c}\partial_{abc}A\,C_{bc}$. For fixed $C$, the regular score equation is
\[
 \langle h_{b,C},S\rangle_*=Ib+\tfrac12A^{(3)}:C=\G_nS,
 \qquad b=I^{-1}\{\G_nS-\tfrac12A^{(3)}:C\}.
\]
Thus $\sqrt n\,a_n$ recovers the likelihood-optimal regular coordinate.

Before defining the moment targets, the common shift ensures $\sum_js_j\nabla A(\eta_j)=P_nT$.
Use $v(X)=(1,T(X)^\top)^\top$ in Lemma~\ref{lem:sd-multitilt}, with
\[
 t_j=ns_j\begin{pmatrix}1\\\nabla A(\eta_j)\end{pmatrix}\quad(j<k),
 \qquad t_k=nP_nv-\sum_{j<k}t_j
       =ns_k\begin{pmatrix}1\\\nabla A(\eta_k)\end{pmatrix}.
\]
Put $R=f_{G_n}/f_{\theta_0}-1$. Uniformly on the local compact sets,
\[
 \|R\|_{L^p(P_*)}=O(n^{-1/2}),\qquad
 \|f_{\eta_j}/f_{\theta_0}-1\|_{L^p(P_*)}=O(n^{-1/4})
\]
for each fixed finite $p$. Expanding $1/(1+R)$ gives
\begin{align*}
 P_n(p_jv)-s_j E_{\eta_j}v
 =s_j\{(P_n-P_*)v-P_*(Rv)\}+O_P(n^{-3/4}).
\end{align*}
The count coordinate vanishes, and the score-matching equation makes the second coordinate vanish:
\[
 (P_n-P_*)v-P_*(Rv)
 =\begin{pmatrix}0\\ P_nT-\sum_js_j\nabla A(\eta_j)\end{pmatrix}=0.
\]
Consequently $\sum_l p_{lj}v(X_l)-N_jE_{\eta_j}v=O_P(n^{1/4})$ uniformly. Exponential moments control the products and empirical remainder.

The dual Hessian divided by $n$ converges uniformly to $[\diag(s_{<k})-s_{<k}s_{<k}^\top]\otimes E_{\theta_0}[vv^\top]$.
Minimality makes the second factor positive definite, and interior weights make the first positive definite. For fixed $\Gamma$, the empirical third-moment envelope gives
\[
 \sup_{\|\delta\|\le\Gamma n^{-3/4}}
 \|\nabla^2F(\delta)-\nabla^2F(0)\|=o_P(n).
\]
Let $\Delta_n$ be the count/score target minus its posterior expectation.
Choose $B$ first so $\|\Delta_n\|\le Bn^{1/4}$ has the required high probability,
then choose $\Gamma>4B/c$, then $n$ large. On the same event,
\[
 cn\operatorname{Id}\preceq\nabla^2F(\delta)\preceq Cn\operatorname{Id}
 \quad(\|\delta\|\le\Gamma n^{-3/4}),
\]
Apply Lemma~\ref{lem:sd-multitilt} with $a=1$, $r=\Gamma n^{-3/4}$ and $g=\Delta_n$: its small-target condition holds because $\|\Delta_n\|\le Bn^{1/4}<cnr/4$. It gives a measurable feasible tilt with
\[
 \|\widehat\delta\|=O_P(n^{-3/4}),\qquad
 \sum_l\KL(r_l\Vert p_l)=O_P(n^{-1/2}),\qquad
 \frac{U_j}{N_j}=\nabla A(\eta_j).
\]
Strict convexity identifies each profiled mode as $\eta_j$. Since $N_j\asymp n$, Lemma~\ref{lem:app-laplace}(c) and the weight formula give, uniformly on the compact sets,
\[
 \max_j\|\bar\theta_j-\eta_j\|+\max_j|\bar w_j-s_j|=O(n^{-1}),\qquad
 \sqrt n\rho_*(\bar G(q),G_n)=O(n^{-1/2}).
\]
The last bound uses the kernel comparison of Lemma~\ref{lem:efa-bridge}(b).

This extends the two-label logistic construction of Lemma~\ref{lem:ge-dense-profile}.
\end{proof}

\begin{proposition}[Flat dense profile for one true atom]\label{prop:ef-dense-profile}
Under Assumptions~\ref{ass:ef-param}--\ref{ass:ef-grid}, let $k_*=1$, $G_*=\delta_{\theta_0}$, $k\ge2$ and $\phi_0>\kappa$. Assumption~\ref{ass:profile} holds in the dense regime with the constant limiting penalty $\mathfrak P_>\equiv0$ and centering
\[
\ell_n(G_*)-\Bigl(k\kappa-\frac12\Bigr)\log n+\log\Gamma(k\phi_0)-k\log\Gamma(\phi_0)+\frac{k-1}2\log(2\pi)+ka_\pi(\theta_0)+k(\phi_0-\kappa)\log\frac1k .
\]
\end{proposition}
\begin{proof}
Let $c_{n,>}$ be the displayed centering and let
$T_M=\T_{\rm merge}\cap\{\|h\|_*\le M\}$.
For the residual profile
$P_{n,M}(h)=c_{n,>}+\G_nh-\|h\|_*^2/2-\operatorname{PELBO}_{n,>,M}(h)$,
Lemma~\ref{lem:sd-denseupper} and Lemma~\ref{lem:sd-fullrecovery}(a) give
\[
 \inf_{h\text{ feasible}}P_{n,M}(h)\ge-o_P(1),\qquad
 \forall h\in T_M\ \exists h_n\to h:\quad P_{n,M}(h_n)\to_P0.
\]
The upper lemma also puts every convergent feasible sequence in $T_M$.
Recovery here uses the exact-mean factors of part~(a), whose location factors
need not be profiled; the profile in~\eqref{eq:defPELBO} permits them.
Compact-frame uniformity and finite meshes give the finite-level comparisons
of Lemma~\ref{lem:profile-assembly}. At the radius boundary use
\[
 h^\delta=(1-\delta)h,\qquad
 \|h^\delta\|_*<M,\qquad \|h^\delta-h\|_*\le\delta M
 \quad(\|h\|_*=M,\ 0<\delta<1).
\]
Choose $\delta$ before the sample limit, and then let $\delta\downarrow0$.
Exact counts $n/k$ lie in every admissible dense window. The model-specific
construction following Lemma~\ref{lem:profile-assembly} supplies Borel closed
epigraphs, and that lemma yields
\[
 \operatorname{epi}\overline P_{n,M}\to_P
 \operatorname{epi}(0\text{ on }T_M,\ +\infty\text{ off }T_M)
\]
jointly with the empirical process. The centering is independent of $M$,
the count map is void, Theorem~\ref{thm:ef-main} supplies tightness, and
Lemma~\ref{lem:gaussian-argmax} supplies uniqueness. These verify
Assumption~\ref{ass:profile} with $\mathfrak P_>\equiv0$.
\end{proof}

\subsection{Proof of Theorem~\ref{thm:ef-dense-law}}

\begin{proof}
With $k_*=1$ the allocation set $\mathcal A$ of Theorem~\ref{thm:ef-dense-multi} consists of the single allocation $m=(k)$, so $\mathfrak P_>\equiv0$ on $\T_{\rm merge}$. That theorem, whose proof does not use Theorem~\ref{thm:ef-dense-law}, therefore gives an almost surely unique limit
\[
 \widehat h_n^{\rm VI}\weakto H_>=\arg\max_{h\in\T_{\rm merge}}\{\W(h)-\tfrac12\|h\|_*^2\},
 \qquad \max_j|\bar w_{nj}-1/k|\xrightarrow{P}0,
\]
jointly with $\sqrt nW_2^2(\widehat G_n^{\rm VI},\delta_{\theta_0})\weakto\operatorname{tr}C(H_>)$, since $M_*(\alpha,0)=0$ for one truth and $\Omega(h_{b,C})=\operatorname{tr}C$. For $E=\operatorname{span}\T_{\rm merge}$ and $X=\Pi_E\W$,
\[
 \W(h)-\tfrac12\|h\|_*^2
 =\tfrac12\|X\|_*^2-\tfrac12\|h-X\|_*^2\quad(h\in E),
 \qquad
 H_>=\arg\min_{h\in\T_{\rm merge}}\|h-X\|_*,
\]
which is the metric projection onto the closed rank cone. Continuity of the square root on $[0,\infty)$ gives the fourth-root limit.
\end{proof}

\subsection{Proof of Corollary~\ref{cor:ef-dense-gauss}}
Write $\mathcal W=U\operatorname{diag}(\lambda_1,\ldots,\lambda_d)U^\top$,
with $\lambda_1\ge\cdots\ge\lambda_d$ and $U$ orthogonal.

\begin{proof}
\step{Step 1: Gaussian quadratic criterion.}
The regular and quadratic Hermite scores are orthogonal, and for symmetric $B$,
\[
 \left\|\tfrac12(y^\top By-\tr B)\right\|_*^2=\tfrac12\tr B^2,
 \quad \W\!\left(\tfrac12(y^\top By-\tr B)\right)=\tfrac12\tr(\mathcal WB).
\]
The fourth Gaussian moment formula gives these identities; odd moments
make the regular and quadratic scores orthogonal, hence independent in the
joint Gaussian limit. The full criterion is
\[
 Q(z,B)=\tfrac12\|Z\|^2-\tfrac12\|z-Z\|^2+
       \tfrac12\operatorname{tr}(\mathcal WB)-\tfrac14\operatorname{tr}(B^2),
 \qquad B\succeq0,\quad\operatorname{rank}B\le q.
\]

\step{Step 2: Spectral maximization.}
For eigenvalues $b_1\ge\cdots\ge b_d\ge0$ of $B$, the variational trace inequality aligns eigenspaces in descending order. The rank constraint and scalar maximization give
\[
 \operatorname{tr}(\mathcal WB)\le\sum_{i=1}^d\lambda_i b_i,\qquad
 \max_{b\ge0}\left\{\frac{\lambda_i b}{2}-\frac{b^2}{4}\right\}
 =\frac{(\lambda_i)_+^2}{4},\qquad
 b_i=(\lambda_i)_+\quad(i\le q),\quad b_i=0\quad(i>q).
\]
Aligned eigenspaces attain the trace bound, giving
\[
 B^*=U\operatorname{diag}((\lambda_1)_+,\ldots,(\lambda_q)_+,0,\ldots,0)U^\top.
\]
Gaussian symmetric matrices have distinct nonzero eigenvalues almost surely.
Selection follows from Theorem~\ref{thm:ef-dense-law}, with $z=Z$ and $B=B^*$.
Proposition~\ref{prop:efa-reparam} transfers the metric to mean coordinates:
\[
 \Omega_{\rm Euclidean}
 =\operatorname{tr}(\Sigma^{1/2}B^*\Sigma^{1/2})
 =\operatorname{tr}(\Sigma B^*),\qquad
 \Omega_{\rm Mahalanobis}=\operatorname{tr}B^*.
\]
For $d=1$ the Euclidean loss is $\sigma^2(\lambda_1)_+$ and the
Mahalanobis loss is $(\lambda_1)_+$.
\end{proof}

\appendixtoolheading{Several true atoms}

The dense profile now depends on how the $k$ labels are allocated among the true clusters. The feasible ranks determine which allocation constants can contribute to a given tangent.

Put $s=k_*$ and define
\[
 \mathcal A=\{m\in\mathbb N^s:m_i\ge1,\ \sum_im_i=k\},\qquad
 \mathcal T_m=\{h\in\T_{\rm merge}:\operatorname{rank}C_i(h)\le m_i-1\ (i\le s)\}.
\]
The allocation constants are
\begin{align*}
 C(m)&=\log\Gamma(k\phi_0)-k\log\Gamma(\phi_0)+\tfrac{k-1}{2}\log(2\pi)\\
 &\quad+\sum_i\{m_i a_\pi(\theta_i^*)+(\phi_0-\kappa)m_i\log(\pi_i^*/m_i)\},\\
 C^*(h)&=\max_{m:h\in\mathcal T_m}C(m),\qquad\mathfrak P_>(h)=\max_{m\in\mathcal A}C(m)-C^*(h),\qquad
 c_n^>=\ell_n(G_*)-(k\kappa-\tfrac12)\log n.
\end{align*}
With $\tau_i=\pi_i^*f_i/p_*$ and reference coordinates $i<s$, put
\begin{equation}\label{eq:ka-V}
 \Xi_c=E_*[\diag(\tau)-\tau\tau^\top],\quad
 \mathsf L h=(\langle\tau_i,h\rangle_*)_{i<s},\quad Z_{\tau,n}=(\mathbb G_n\tau_i)_{i<s}.
\end{equation}
The covariance of $Z_{\tau,n}$ is $\Cov_*(\tau)$; the matrix $\Xi_c$ is the expected conditional covariance of the allocation.

\paragraph{Count recovery for Theorem~\ref{thm:ef-dense-multi}.}
Fix an allocation, compact bounded merging coordinates, balanced within-cluster frames, and fractions $s_{ij}$ bounded below. For the corresponding point paths with tangent $h$,
\begin{equation}\label{eq:ka-counts}
 n^{-1/2}\Bigl(N_{ij}-\sum_lp_{l,ij}\Bigr)=\frac{s_{ij}}{\pi_i^*}\{(\mathsf L h)_i-Z_{n,i}\}+o_P(1).
\end{equation}
Here $Z_{n,i}=\mathbb G_n\tau_i$, including the omitted reference coordinate; the full $s$-coordinate discrepancy sums to zero. The count-matching cost is
\begin{equation}\label{eq:ka-cost}
 \tfrac12(\mathsf L h-Z_{\tau,n})^\top \Xi_c^{-1}(\mathsf L h-Z_{\tau,n})+o_P(1).
\end{equation}
It is $o_P(1)$ after optimizing the regular coordinate for any fixed split coordinates. The dual is feasible and measurable, uniformly on the retained compact sets.
\begin{proof}[Proof of count recovery]
On the retained compact frames, every label has a positive limiting fraction.
With $j$ indexing labels within cluster $i$, define
\[
 J_0=\varnothing,\qquad
 p_{ij}^0(x)=\frac{s_{ij}}{\pi_i^*}\tau_i(x),\qquad
 d_{n,i}(h)=\langle\tau_i,h\rangle_*-\G_n\tau_i .
\]
For the point path $G_n$, put $h_n=\sqrt n\,(p_{G_n}-p_*)/p_*, N_{ij}=ns_{ij}$.
The exact posterior discrepancy and its cluster limit are
\begin{align*}
 n^{-1/2}\left(N_{ij}-\sum_lp_{l,ij}\right)
 &=\langle p_{ij},h_n\rangle_*-\G_np_{ij}\\
 &=\frac{s_{ij}}{\pi_i^*}d_{n,i}(h)+o_P(1).
\end{align*}
Lemma~\ref{next:lem:mixeddual} gives Equation~\eqref{eq:ka-cost},
with feasible measurable tilt uniformly on these positive-fraction frame compacts.

For $h=v+g(C)$, choose $v_n=\Pi_{\T_{\rm reg}}\G_n-\Pi_{\T_{\rm reg}}g(C)$.
Since $\tau_i-\pi_i^*\in\T_{\rm reg}$ and all tangent densities have mean zero,
\begin{align*}
 (\mathsf L(v_n+g(C)))_i
 &=\langle\tau_i-\pi_i^*,\Pi_{\T_{\rm reg}}\G_n
                   +(\operatorname{Id}-\Pi_{\T_{\rm reg}})g(C)\rangle_*\\
 &=\G_n(\tau_i-\pi_i^*)=\G_n\tau_i=(Z_{\tau,n})_i,\\
 \tfrac12\|\mathsf L(v_n+g(C))-Z_{\tau,n}\|_{\Xi_c^{-1}}^2&=0.
\end{align*}
\end{proof}

\subsection{Proof of Theorem~\ref{thm:ef-dense-multi}}

\begin{proof}
\step{Step 1: Every near-maximizing representation.}
Dense localization puts the means near the true support. The dense count
comparison, Equation~\eqref{eq:efa-densegap}, also holds with an additional
$o_P(1)$ loss for a vanishing-total-deficit fit, and gives
\[
 \max_j\log\frac{2n}{1+N_j}=O_P(1)
 \quad\Longrightarrow\quad
 \lim_{\delta\downarrow0}\limsup_n\Pr\{\min_jN_j/n<\delta\}=0.
\]
Work at fixed positive-fraction cutoff and localization radius, and partition
the labels into their true clusters $J_i$. Equation~\eqref{eq:ka-sep},
Lemma~\ref{lem:app-laplace}(d) and Stirling's formula give
\[
 \log\Gamma(k\phi_0)-k\log\Gamma(\phi_0)+\tfrac{k-1}{2}\log(2\pi)
 +\sum_i m_i a_\pi(\theta_i^*)+(\phi_0-\kappa)\sum_j\log s_j+o_P(1).
\]
For $S_i=\sum_{j\in J_i}s_j\to\pi_i^*$, concavity gives the upper constant $C(m)$ with nonnegative gap
\begin{align*}
 D_n(s)&=(\phi_0-\kappa)\sum_i\sum_{j\in J_i}\log\frac{S_i}{m_is_j}\\
       &=(\phi_0-\kappa)\sum_i m_i\KL(u_i\Vert w_i),
 \qquad u_i=(1/m_i,\ldots,1/m_i).
\end{align*}
Here $w_{ij}=s_j/S_i$ is the within-cluster fraction.
The centered-moment classification in Step~3 of the proof of Theorem~\ref{thm:phase}, applied in each cluster, gives $\rank C_i\le m_i-1$. Dropping classification KL is a valid all-factor upper bound; on compact fractions it can instead be retained as~\eqref{eq:ka-cost}.
\step{Step 2: Uniform recovery across clusters.}
For each allocation $m$ and split tuple $C$, choose equal within-cluster
fractions and balanced local frames:
\[
 s_{ij}=\frac{\pi_i^*+n^{-1/2}\alpha_i}{m_i},\qquad
 \sum_{j\in J_i}s_{ij}v_{ij}=0,\qquad
 \sum_{j\in J_i}s_{ij}v_{ij}v_{ij}^\top=C_i.
\]
Choose the regular coordinate as in count recovery:
\[
 v_n=\Pi_{\T_{\rm reg}}\G_n-\Pi_{\T_{\rm reg}}g(C),\qquad
 \mathsf L\{v_n+g(C)\}=Z_{\tau,n}.
\]
Equation~\eqref{eq:ka-cost} supplies exact-count assignments with
$\operatorname{KL}_{\rm count}=o_P(1)$, and the exact-mean factors of
Lemma~\ref{lem:app-laplace}(b) give
\[
 \operatorname{ELBO}_n(q_n)-c_n^>
 =\G_n\{v_n+g(C)\}-\tfrac12\|v_n+g(C)\|_*^2+C(m)+o_P(1).
\]
No per-label sufficient-score constraints are imposed. Uniformity holds over
the finite allocations, compact frames and bounded score events, which are
exhausted after the sample limit.
\step{Step 3: Selection and weights.}
For $h_l\to h$, finiteness of $\mathcal A$ permits a subsequence attaining $\limsup_lC^*(h_l)$ with one maximizing allocation $m$. Closed rank constraints give
\[
 h_l\in\mathcal T_m\ \Longrightarrow\ h\in\mathcal T_m,
 \qquad \limsup_l C^*(h_l)=C(m)\le C^*(h).
\]
Thus $\mathfrak P_>$ is nonnegative and lower semicontinuous. Lemma~\ref{lem:gaussian-argmax} gives a unique density maximizer, whose optimized regular coordinate makes~\eqref{eq:ka-cost} zero. Writing $V_n$ for the recovered maximum on the retained compact set and $\delta_n=o_P(1)$ for the optimization deficit, the comparisons give
\[
 V_n-\delta_n-o_P(1)
 \le \operatorname{ELBO}_n(\widehat q_n)-c_n^>
 \le V_n-D_n(\widehat s_n)+o_P(1).
\]
Consequently,
\begin{align*}
 \frac{\phi_0-\kappa}{2}\sum_i m_i\norm{\widehat w_i-u_i}_1^2
 &\le D_n(\widehat s_n)=o_P(1),\\
 \widehat s_{ij}=S_i\widehat w_{ij}
 &=\frac{\pi_i^*}{m_i}+o_P(1),
\end{align*}
by Pinsker's inequality and $S_i\to\pi_i^*$. Compact argmax selection gives the value and joint subsequential laws,
with the tied-allocation restriction
\[
 (\widehat h_n,m_n)\Rightarrow(H_>,m)
 \quad\Longrightarrow\quad
 H_>\in\mathcal T_m,\qquad C(m)=C^*(H_>)\quad\text{a.s.}
\]
\step{Step 4: Transport.}
Proposition~\ref{prop:wassdir} and Theorem~\ref{thm:joint} give, jointly
with the selected density and objective value,
\[
 \sqrt nW_2^2(\widehat G_n^{\rm VI},G_*)
 \Rightarrow\sum_i\operatorname{tr}C_i(H_>)
                 +M_*(\alpha(H_>),0).
\]
This uses the full mass-flow cost in the natural parameter chart;
Proposition~\ref{prop:efa-reparam} transforms the metric for Gaussian mean
coordinates.
\end{proof}

\begin{remark}[Gaussian kernels with several atoms]\label{rem:ka-gauss-multi}
For several Gaussian atoms, the split functions are $f_i/p_{G_*}$ times local Hermite polynomials, and their Gram entries integrate products with weight $f_if_j/p_{G_*}$. Blocks belonging to different atoms are in general correlated, also after the regular projection. The Gaussian form of Theorem~\ref{thm:ef-dense-multi} is therefore a finite-dimensional quadratic optimization with the full Gram matrix and the rank constraints, not a separate eigenvalue truncation at each atom.
\end{remark}

\appendixtoolheading{The critical regime with one true atom}\label{app:ef-critical}

Theorem~\ref{thm:ef-critical-law} requires simultaneous recovery of local splits, nonlocal atoms and unused labels at criticality. The separating direction and transversality estimates below also determine the two-label selection statements of Section~\ref{sec:ef-critical}.

\appendixtoolheading{A separating direction and transversality}
Let $P_0=P_{\theta_0}$, $S=T-E_0T$, $I=E_0SS^\top$, and $E=\operatorname{span}\{S_1,\ldots,S_d\}$. All projections are in $L^2(P_0)$. For $\delta=\eta-\theta_0$ put
\[
 r_\delta=\frac{f_{\theta_0+\delta}}{f_{\theta_0}},\qquad
 g_\delta=(1-\Pi_E)(r_\delta-1),\qquad
 q_v=(1-\Pi_E)\{(v^\top S)^2-v^\top Iv\}.
\]
Define the normalized generator compactification by
\[
 \mathcal U=\overline{
 \left\{\frac{g_\delta}{\|g_\delta\|_*}:\theta_0+\delta\in\Theta,\ \delta\ne0\right\}
 \cup
 \left\{\frac{q_v}{\|q_v\|_*}:\|v\|=1\right\}}^{\,L^2(P_0)}.
\]
The support grid gives positive denominators. Taylor expansion at zero and
the standing moment margin make this set compact in $L^2(P_0)$; its continuous
bounded Gaussian version is the restriction of the normalized tangent
process of Lemma~\ref{lem:secantdonsker}.

\begin{lemma}[A bounded convex-order separator]\label{lem:separator}
Under Assumptions~\ref{ass:ef-param}--\ref{ass:ef-grid}, there is a bounded $b\in L^2(P_0)$ satisfying $E_0b=0$, $E_0(bS)=0$, and $\inf_{u\in\mathcal U}\ip bu>0$.
The construction does not require independence of the coordinates of $T$.
\end{lemma}
\begin{proof}
\step{Step 1: Positive and negative measures with the same barycenter.}
Choose three ordered grid points in each coordinate, with middle vector
$x_0$ and box vertices $x_l$. For sufficiently small disjoint balls define
\[
 B_l=B(x_l,\rho_l),\quad P_0^T(B_l)>0,\quad
 Q_l=P_0^T(\cdot\mid B_l),\quad m_l=E_{Q_l}T
 \qquad(l=0,1,\ldots,2^d),
\]
and set $M=[(1,m_l^\top)^\top]_{l=1}^{2^d}$ and $M_0=[(1,x_l^\top)^\top]_{l=1}^{2^d}$.
If $[L_r,U_r]$ is coordinate $r$ of the box, its middle coordinate has
$t_r=(x_{0r}-L_r)/(U_r-L_r)\in(0,1)$. Index vertices by
$\sigma\in\{0,1\}^d$ and set $a_\sigma^0=\prod_r t_r^{\sigma_r}(1-t_r)^{1-\sigma_r}>0$ and $M_0a^0=(1,x_0^\top)^\top$.
Full row rank persists for small balls, and
\[
 R=M^\top(MM^\top)^{-1},\qquad
 \lambda(x)=a^0+R\{(1,x^\top)^\top-Ma^0\},\qquad
 M\lambda(x)=(1,x^\top)^\top.
\]
Since $\lambda(x)\to a^0$ as $(M,x)\to(M_0,x_0)$, on a sufficiently small middle ball $\lambda_l(x)\ge c>0$, $\sum_l\lambda_l(x)=1$ and $\sum_l\lambda_l(x)m_l=x$.
Shrink $B_0$ into this neighborhood, retaining positive $P_0^T$ probability.
Define
\[
 a_l=E_{Q_0}\lambda_l(T),\qquad Q_+=\sum_la_lQ_l,\qquad
 b=\frac{dQ_+}{dP_0^T}-\frac{dQ_0}{dP_0^T}
 =\sum_l\frac{a_l\mathbf1_{B_l}}{P_0^T(B_l)}
                -\frac{\mathbf1_{B_0}}{P_0^T(B_0)}.
\]
The finite positive denominators make $b$ bounded, and
\[
 E_0b=\sum_la_l-1=0,\qquad
 E_0(bT)=\sum_la_lm_l-E_{Q_0}T
 =E_{Q_0}\{\textstyle\sum_l\lambda_l(T)m_l-T\}=0.
\]

\step{Step 2: Strict Laplace-transform inequality.}
For $\delta\ne0$, conditional Jensen twice gives
\[
 E_{Q_+}e^{\delta^\top T}
 =E_{X\sim Q_0}\sum_l\lambda_l(X)E_{Q_l}e^{\delta^\top T}
 \ge E_{X\sim Q_0}\sum_l\lambda_l(X)e^{\delta^\top m_l}
 > E_{Q_0}e^{\delta^\top T}.
\]
The last inequality is strict because all weights are positive and the affinely spanning $m_l$ cannot have equal $\delta^\top m_l$ for a nonzero $\delta$. For $x$ in the closed middle ball, set $V(x)=\sum_l\lambda_l(x)(m_l-x)(m_l-x)^\top$; then $\inf_x\lambda_{\min}\{V(x)\}>0$.
The minimum is positive by affine spanning and compactness. If $|\delta^\top m_l|,|\delta^\top x|\le B$, Taylor's inequality gives
\[
 \sum_l\lambda_l(x)e^{\delta^\top m_l}-e^{\delta^\top x}
 \ge\tfrac12e^{-B}\delta^\top V(x)\delta\ge c_1\norm\delta^2.
\]
Thus $\langle b,g_\delta\rangle_*
=e^{-A(\theta_0+\delta)+A(\theta_0)}(E_{Q_+}-E_{Q_0})e^{\delta^\top T}
\ge c_2\norm\delta^2$ uniformly on the compact parameter set.

\step{Step 3: Normalization and local directions.}
Taylor's formula and Step~2 give, for sufficiently small $\delta_0>0$,
\[
 \frac{\langle b,g_\delta\rangle_*}{\|g_\delta\|_*}\ge
 \begin{cases}
 c_2/C>0,&0<\|\delta\|\le\delta_0,\\
 \displaystyle\min_{\substack{\eta\in\Theta\\\|\eta-\theta_0\|\ge\delta_0}}
 \frac{\langle b,g_{\eta-\theta_0}\rangle_*}{\|g_{\eta-\theta_0}\|_*}>0,
 &\|\delta\|\ge\delta_0.
 \end{cases}
\]
The second minimum is positive by strict positivity, continuity and compactness.
Differentiating the Laplace inequality twice at zero yields
\[
 \langle b,q_v\rangle_*=E_0[b(v^\top S)^2]\ge c_3,
 \qquad\sup_{\norm v=1}\norm{q_v}_*<\infty.
\]
Here $b\perp\operatorname{span}\{1,S\}$. Dividing gives the required bound for local generators and hence all of $\mathcal U$.
\end{proof}

\begin{theorem}[A zero atom and a positive tail at criticality]\label{thm:atom}
For every standing natural exponential family, every fixed $d\ge1$, $k\ge2$ with one true atom, and $\phi_0=\kappa$, the critical first-order transportation limit satisfies
\[
 0<\Pr\{\Omega(H_=)=0\}<1.
\]
Its singular selection and transportation loss are independent of the efficient regular Gaussian coordinate.
\end{theorem}
\begin{proof}
\step{Step 1: Upper bound on the singular criterion.}
Diagonalizing the local covariance and retaining each nonlocal mass gives the canonical singular directions and their regular-optimized criterion as
\[
 t=\sum_l a_lu_l,\quad a_l\ge0,\quad u_l\in\mathcal U,
 \qquad Q_=(t)=\W(t)-\tfrac12\norm t_*^2-\mathfrak P_=(t),\quad t\perp E.
\]
The critical penalty is nonnegative and invariant under regular translations.

\step{Step 2: Positive-probability regular recovery event.}
Let $b$ be the separator of Lemma~\ref{lem:separator} and define $e=b/\|b\|_*$, $c=\inf_{u\in\mathcal U}\langle e,u\rangle_*>0$ and $Z=\W(e)\sim N(0,1)$.
\[
 \W_\perp(u)=\W(u)-Z\langle e,u\rangle_*,\qquad
 \W(u)=Z\langle e,u\rangle_*+\W_\perp(u),\qquad Z\perp\W_\perp.
\]
If $b$ has a component outside the generator span, extend the isonormal
process to that additional direction. Bounded continuous residual paths give $\Pr\{\|\W_\perp\|_{\infty,\mathcal U}\le R\}\uparrow1$ as $R\to\infty$.
Choose finite $R_\perp$ with this probability positive.
Independence gives the event
\[
 A=\{\norm{\W_\perp}_{\infty,\mathcal U}\le R_\perp,
       Z<-(R_\perp+1)/c\},\qquad
 \Pr(A)=\Pr\{\norm{\W_\perp}_{\infty,\mathcal U}\le R_\perp\}
          \Phi(-(R_\perp+1)/c)>0.
\]
On $A$, $\W(u)<-1$ for all $u\in\mathcal U$. For every nonzero $t=\sum_la_lu_l$, $a_l\ge0$,
\[
 \W(t)-\tfrac12\norm t_*^2-\mathfrak P_=(t)
 <-\sum_la_l<0=\W(0)-\mathfrak P_=(0).
\]
Thus the singular maximizer is zero on $A$.

\step{Step 3: Positive probability of a singular optimizer.}
Fix an interior $\eta\ne\theta_0$ and put $u=g_{\eta-\theta_0}/\norm{g_{\eta-\theta_0}}_*$. The ray cost $p_\eta=\Delta+\pen(\eta)$ is finite and nonnegative. Therefore $\sup_{a>0}\{a\W(u)-a^2/2-p_\eta\}=\W(u)_+^2/2-p_\eta$ and $\Pr\{\W(u)>\sqrt{2p_\eta}\}>0$.
On this event the best regular value is strictly exceeded. Lemma~\ref{lem:gaussian-argmax} supplies existence and uniqueness.

\step{Step 4: Transportation and independence.}
For one truth,
\[
 \Omega(h)=\tr C+\sum_lc_l\norm{\eta_l-\theta_0}^2=0
 \quad\Longleftrightarrow\quad C=0,\quad c_l=0\ \text{for all }l.
\]
The separator of Lemma~\ref{lem:separator} excludes cancellation among positive singular generators. Steps~2--3 thus prove both strict probability inequalities.

For every $v\in E$ and singular generator $u$,
\[
 \operatorname{Cov}\{\W(v),\W(u)\}=\langle v,u\rangle_*=0,
 \qquad \W|_E\perp\W|_{E^\perp}.
\]
Joint Gaussianity gives the independence. The measurable singular optimizer
and its transportation functional therefore remain independent of the regular
Gaussian coordinate.
\end{proof}

\paragraph{Cubic transversality.}
Let $\mathcal Q$ be the span of all projected quadratic polynomials in $S$, and define
\[
 Q(C)=\tfrac12(1-\Pi_E)\{S^\top CS-\tr(IC)\},\qquad
 R_v=(1-\Pi_{\mathcal P_2})(v^\top S)^3,
\]
where $\mathcal P_2$ is the space of polynomials of total degree at most two in $S$. The exponential-family moment margin gives finite moments. If $R_v=0$, some $P_2\in\mathcal P_2$ would satisfy $(v^\top s)^3-P_2(s)=0 , \text{on the support grid}$.
Successive univariate interpolation on its at least four points per coordinate
makes this polynomial identically zero. Its leading homogeneous part is
$(v^\top s)^3$, so $R_v=0\ \Longrightarrow\ v=0, \inf_{\|v\|=1}\|R_v\|_*>0$,
where the last bound uses continuity on the compact unit sphere.

\begin{theorem}[No positive pure split]\label{thm:nosplit}
For one true atom at criticality, every fixed fitted order and every dimension, the selected tangent is a positive pure local split with probability zero. Local and nonlocal singular coordinates may coexist; they are not excluded by this assertion.
\end{theorem}
\begin{proof}
\step{Step 1: Selection within the pure-split domain.}
Optimize the regular coordinate first. The support grid makes $C\mapsto Q(C)$ injective. The Gaussian argmax lemma
on the closed rank cone gives an almost-sure unique, measurable optimizer
\[
 C^*=\arg\max_{C\succeq0,\,\operatorname{rank}C\le k-1}
 \{\W(Q(C))-\tfrac12\|Q(C)\|_*^2-\operatorname{rank}(C)\Delta\}.
\]
Write $C=C^*$ and $\mathcal F_2=\sigma(\W|_{\mathcal Q})$.
On $C\ne0$, make one Borel spectral selection
\[
 \lambda>0,\quad\|v\|=1,\quad Cv=\lambda v,\quad
 C_-=C-\lambda vv^\top,\qquad
 \operatorname{rank}(C_-)+1=\operatorname{rank}(C).
\]
These quantities are $\mathcal F_2$-measurable; repeated eigenvalues are allowed.

\step{Step 2: Recovery of a transverse admissible path.}
For small signed $\epsilon\ne0$ define $t_\epsilon=Q(C_-)+\frac{\lambda}{\epsilon^2}g_{\epsilon v}$.
This uses $\rank C-1$ local labels and one nonlocal label, so it respects the original budget. The truth is interior, allowing either sign. In $L^2$,
\[
 t_v=(1-\Pi_E)\left\{(v^\top S)^3-3(v^\top Iv)(v^\top S)-A^{(3)}[v,v,v]\right\}.
\]
For $r_v(z)=f_{\theta_0+zv}/f_{\theta_0}$, define
\[
 R_{\epsilon,v}=\tfrac16\int_0^1(1-s)^3
          (1-\Pi_E)r_v^{(4)}(s\epsilon)\,ds,\qquad
 \mathcal R=\{R_{\epsilon,v}:|\epsilon|\le\epsilon_0,\ \|v\|=1\},
\]
where $\epsilon_0>0$ keeps all parameters interior. Taylor's formula gives
\[
 t_\epsilon=Q(C)+\epsilon\lambda t_v/6+\lambda\epsilon^2R_{\epsilon,v}.
\]
The moment margin bounds these derivatives and their first parameter
derivatives in $L^2$. Thus
\[
 N(2^{-j},\mathcal R,L^2)\le C2^{pj},\qquad
 \sup_{\text{nested mesh pairs}}\operatorname{Var}(\Delta_j\W)\le C^2 2^{-2j}.
\]
For sufficiently large $K$ the union and Gaussian tail bounds give
\[
 \sum_j\mathbb P\left\{\max_{\text{mesh increments}}|\Delta_j\W|
                  >K\sqrt j\,2^{-j}\right\}<\infty,
 \qquad \sum_j\sqrt j\,2^{-j}<\infty.
\]
The Gaussian remainder therefore has a bounded continuous version. Multiplication by $\lambda/\epsilon^2$ leaves an $O(\epsilon^2)$ remainder, uniformly in unit $v$, so the derivative expansion also holds at the subsequently selected random direction.

\step{Step 3: Conditional transversality.}
Put $\mathcal J(t)=\W(t)-\|t\|_*^2/2-\mathfrak P_=(t)$.
The uniform expansion and the local $C^1$ prior give
\begin{align*}
 \left.\frac d{d\epsilon}\{\W(t_\epsilon)-\tfrac12\|t_\epsilon\|_*^2\}
          \right|_{0}
 &=\frac\lambda6\{\W(t_v)-\langle Q(C),t_v\rangle_*\},\\
 \mathfrak P_=(t_\epsilon)
 &=\operatorname{rank}(C)\Delta+\operatorname{pen}(\theta_0+\epsilon v),\\
 \left.\frac d{d\epsilon}\mathcal J(t_\epsilon)\right|_0
 &=\frac\lambda6\{\W(t_v)-\langle Q(C),t_v\rangle_*\}
       -\nabla\operatorname{pen}(\theta_0)^\top v=:D.
\end{align*}
Conditional on $\mathcal F_2$, $C,\lambda,v$ are fixed. The part of $t_v$ orthogonal to $\mathcal Q$ is $R_v$, whose Gaussian coefficient is independent of $\mathcal F_2$. On $C\ne0$,
\[
 \operatorname{Var}(D\mid\mathcal F_2)=\lambda^2\norm{R_v}_*^2/36>0,
 \qquad\Pr(D=0\mid\mathcal F_2)=0.
\]
Choose the sign of $\epsilon$ to agree with $D$. Then
\[
 \mathcal J(t_\epsilon)-\mathcal J(t_0)
 =\epsilon D+o(|\epsilon|)>0\qquad(0<|\epsilon|\text{ sufficiently small}).
\]
A global pure-split optimizer would also maximize the restricted criterion,
contradicting this improvement. In the scalar Gaussian specialization,
$\mathcal Q$ and $R_v$ are the second and third Hermite spaces.
\end{proof}

\begin{proposition}[Critical constants and the process at the truth]\label{prop:gc-criticalaux}
Let $R(m)$ be the optimized factor correction and let $B_{\rm crit}$, $\Delta$ and $\pen$ be as in Section~\ref{sec:ef-critical}. Denote the centering in Theorem~\ref{thm:ef-critical-law} by $c_{n,k}$. In every dimension,
\begin{equation}\label{eq:ka-constants}
 \lim_{m\to\infty}\Psi_\kappa(m)=\tfrac12\log(2\pi)+\max_\Theta a_\pi,
 \qquad\Delta+\pen(\eta)\ge0,\quad\Delta\ge0.
\end{equation}
For $d=1$, define $K_m=a_\pi(\theta_0)+\Psi_\kappa(m)$, $K_\infty=\frac12\log(2\pi)+2a_\pi(\theta_0)$ and $K_{\rm bd}=a_\pi(\theta_0)+B_{\rm crit}$. Then $\lim_mK_m=K_\infty-\min\pen$ and $\Delta=K_{\rm bd}-K_\infty$.
\end{proposition}
\begin{proof}
\step{Step 1: Laplace constants.}
Apply Lemma~\ref{lem:app-laplace}(a),(d) to the variational formula~\eqref{eq:bounded-count-constant}. For every fixed interior $a$,
\[
 a_\pi(a)\le\liminf_m\{R(m)+\tfrac d2\log m\}
 \le\limsup_m\{R(m)+\tfrac d2\log m\}\le\max_\Theta a_\pi.
\]
Choose $a^*\in\arg\max_\Theta a_\pi$ and
$a_j\in\operatorname{int}\Theta$ with $a_j\to a^*$. Then
\[
 \liminf_m\{R(m)+\tfrac d2\log m\}
 \ge\sup_j a_\pi(a_j)=a_\pi(a^*)=\max_\Theta a_\pi.
\]
The weight expansion of Lemma~\ref{lem:efa-normalizers} therefore gives
\begin{align*}
 \Psi_\kappa(m)&\to\tfrac12\log(2\pi)+\max_\Theta a_\pi,\\
 B_{\rm crit}&\ge\tfrac12\log(2\pi)+a_\pi(\eta),\\
 \Delta+\operatorname{pen}(\eta)
 &=B_{\rm crit}-\tfrac12\log(2\pi)-a_\pi(\eta)\ge0,\\
 \Delta&\ge0\quad(\eta=\theta_0).
\end{align*}
The scalar definitions give
\[
 \lim_mK_m=K_\infty-\min\operatorname{pen},\qquad
 \Delta=K_{\rm bd}-K_\infty.
\]

\end{proof}

\begin{lemma}[Critical charges under collisions and random label limits]\label{lem:critical-charge-limits}
Under Assumptions~\ref{ass:ef-param}--\ref{ass:ef-grid} at $\phi_0=\kappa$, put $c_\pi(\eta)=B_{\rm crit}-\frac12\log(2\pi)-a_\pi(\eta)\ge0$ and
$P(h)=\sum_i\operatorname{rank}(C_i(h))c_\pi(\theta_i^*)+
\sum_{\eta\in\operatorname{supp}\nu(h)}c_\pi(\eta)$.
If $h_n\to h$ in $\T_k$, then $P(h)\le\liminf_nP(h_n)$.
Moreover, let $G_n=\sum_{j=1}^ks_{nj}\delta_{\eta_{nj}}$ satisfy
$\sqrt n(p_{G_n}-p_*)/p_*\to h$, with $N_{nj}=ns_{nj}$.
On any subsequence where each count has a finite limit or diverges and each location converges, choose one order-$n$ anchor per truth. If $J_\infty$ is the set of divergent labels other than these anchors and $\eta_j=\lim_n\eta_{nj}$, then
\[
 P(h)\le\sum_{j\in J_\infty}c_\pi(\eta_j).
\]
These statements are pathwise and therefore apply to random counts and locations on any representation where the displayed convergences hold almost surely.
\end{lemma}
\begin{proof}
\step{Step 1: A uniform coefficient bound.}
For a canonical tangent $h=h_{\alpha,\beta,C,\nu}$, assign each nonlocal atom to a nearest truth, put $\delta_l=\eta_l-\theta_{i(l)}^*$, and set
\[
 a_i=\alpha_i+\sum_{i(l)=i}c_l,\quad
 b_i=\beta_i+\sum_{i(l)=i}c_l\delta_l,\quad
 D_T=\sum_i(|a_i|+\|b_i\|+\operatorname{tr}C_i)+\sum_lc_l\|\delta_l\|^2.
\]
The exact secants of Lemma~\ref{lem:exact-secant} give
\[
 p_*h=\sum_i\{a_if_i+b_i^\top\nabla f_i+\tfrac12\operatorname{tr}(C_i\nabla^2f_i)\}
       +\sum_lc_l\|\delta_l\|^2Q_{i(l),\|\delta_l\|,\delta_l/\|\delta_l\|},
 \qquad D_T\le C\|h\|_*.
\]
To prove the inequality, otherwise divide by $D_T$ along a sequence with $\|h\|_*/D_T\to0$.
The normalized signed coefficients, positive-semidefinite matrices, nonnegative coefficients $c_l\|\delta_l\|^2/D_T$ and compact secant parameters have convergent subsequences.
At a nontrue limiting location, strong identifiability forces every nonnegative kernel coefficient to vanish. At a true location the limiting quadratic coefficient is
\[
 \widetilde C_i+\sum_{l\to i}t_lu_lu_l^\top=0,
 \quad\widetilde C_i\succeq0,\ t_l\ge0
 \quad\Longrightarrow\quad
 \operatorname{tr}\widetilde C_i+\sum_{l\to i}t_l=0.
\]
The remaining kernel and gradient coefficients vanish by the same identifiability condition. This contradicts the normalization $D_T/D_T=1$, proving the bound.

\step{Step 2: Canonical collisions and loss of rank.}
Take a subsequence attaining the penalty lower limit, with fixed ranks $r_i$ and a fixed number of nonlocal atoms. Pass further so all locations converge. Let $I_i$ contain those tending to $\theta_i^*$ and group the other atoms by their distinct limiting locations $\eta$.
Step~1 bounds the adjusted regular coefficients and the matrices
\[
 \widetilde C_{ni}=C_{ni}+\sum_{l\in I_i}c_{nl}\delta_{nl}\delta_{nl}^\top.
\]
For atoms not approaching a truth, $\|\delta_{nl}\|$ is bounded below, hence $c_{nl}$ is bounded. For colliding atoms the third-order remainder satisfies
\[
 \left\|\sum_i\sum_{l\in I_i}\frac{c_{nl}R_{3,i}(\delta_{nl})}{p_*}\right\|_*
 \le C\max_{i,l\in I_i}\|\delta_{nl}\|
          \sum_{i,l\in I_i}c_{nl}\|\delta_{nl}\|^2\longrightarrow0.
\]
Extract the bounded adjusted coefficients. Canonical uniqueness identifies their limits with $h$, so
\[
 \operatorname{rank}C_i(h)\le r_i+|I_i|,\qquad
 \nu(h)\{\eta\}=\lim_n\sum_{l:\eta_{nl}\to\eta}c_{nl}.
\]
Continuity and nonnegativity of $c_\pi$ now give
\[
 P(h)\le\sum_i(r_i+|I_i|)c_\pi(\theta_i^*)
       +\sum_{\eta\notin\{\theta_i^*\}}|I_\eta|c_\pi(\eta)
       =\lim_nP(h_n).
\]
A group with zero limiting mass is absent from $P(h)$; coalescing positive atoms use one charge rather than $|I_\eta|$ charges. Rank loss likewise removes nonnegative charges.

\step{Step 3: Counts and anchors.}
For the labeled measures, Lemma~\ref{lem:inverse} gives $D(G_n)=O(n^{-1/2})$.
A bounded count has $\sqrt n\,s_{nj}=N_{nj}/\sqrt n\to0$ and contributes neither a limiting nonlocal mass nor a second moment. Each positive nonlocal mass therefore needs at least one divergent label.
Let $m_i$ be the number of divergent labels approaching truth $i$ and let $L_i$ be this cluster. Its total weight $S_{ni}\to\pi_i^*>0$ and its weighted displacement satisfy
\[
 \bar\delta_{ni}=S_{ni}^{-1}\sum_{j\in L_i}s_{nj}(\eta_{nj}-\theta_i^*)=O(n^{-1/2}).
\]
The centered moment has at most $m_i-1$ independent columns, and
\[
 \sqrt n\sum_{j\in L_i}s_{nj}\delta_{nj}\delta_{nj}^\top
 =\sqrt n\sum_{j\in L_i}s_{nj}(\delta_{nj}-\bar\delta_{ni})(\delta_{nj}-\bar\delta_{ni})^\top
   +\sqrt nS_{ni}\bar\delta_{ni}\bar\delta_{ni}^\top,
 \qquad \operatorname{rank}C_i(h)\le m_i-1.
\]
The last term tends to zero. One label in each cluster is its anchor, leaving $m_i-1$ charges at $c_\pi(\theta_i^*)$. All unused divergent labels have nonnegative charges. Summing proves the labeled inequality. The proof applies to every such subsequence and every convergent sample path, without a deterministic-count assumption.
\end{proof}

\begin{lemma}[Recovery of an unattained bounded-label constant]\label{lem:critical-baseline-recovery}
Put $F(m,Q)=\log\Gamma(\kappa+m)-m\log m+m-\KL(Q\Vert\Pi_\Theta)-m\{E_QA-A(E_Q\theta)\}$.
For every $\epsilon>0$ there are a finite $m_\epsilon>0$ and a probability law $Q_\epsilon$ of finite relative entropy such that
$B_{\rm crit}-\epsilon\le F(m_\epsilon,Q_\epsilon)\le B_{\rm crit}$.
Any fixed critical recovery stratum with $u$ unused labels recovers its baseline constant within $u\epsilon+o_P(1)$ by giving each unused label this count and factor. Taking the sample limit first and then $\epsilon\downarrow0$ recovers the full baseline. A deterministic diagonal works simultaneously over each finite recovery mesh, including zero singular amplitude.
\end{lemma}
\begin{proof}
\step{Step 1: Positive finite approximants.}
Choose finite $m\ge0$ and $Q$ with finite KL such that $F(m,Q)>B_{\rm crit}-\epsilon/2$.
Compactness makes $E_QA-A(E_Q\theta)$ finite. Continuity of $F(\cdot,Q)$, including $0\log0=0$, permits $m_\epsilon>0$ with $|F(m_\epsilon,Q)-F(m,Q)|<\epsilon/2$ and $F(m_\epsilon,Q)>B_{\rm crit}-\epsilon$.
Set $Q_\epsilon=Q$. A supporting hyperplane with nonzero normal $a$
would give
\[
 a^\top(\theta-x)\le0\ (\theta\in\Theta),\quad
 a^\top(E_Q\theta-x)=0
 \quad\Longrightarrow\quad
 Q\{\theta:a^\top(\theta-x)=0\}=1.
\]
This contradicts $Q\ll\Pi_\Theta\ll\mathrm{Leb}$, so $E_Q\theta$ is interior.
\step{Step 2: Fixed-accuracy recovery.}
Fix $\epsilon$ and a compact positive-coefficient stratum. Give each unused label weight $m_\epsilon/n$, mean $E_{Q_\epsilon}\theta$ and factor $Q_\epsilon$. Subtract the total mass from an anchor. Anchor fractions stay positive for large $n$. Writing $h_n^0$ and $h_n^\epsilon$ for the directions before and after this change, apply Lemma~\ref{next:lem:mixeddual} to enforce all counts. Its quadratic remains at a prescribed regular coordinate and vanishes at the optimized coordinate.

The common $L^2(P_*)$ envelope, Equation~\eqref{eq:ka-sep} and Lemma~\ref{lem:app-laplace}(b) give, uniformly on the stratum,
\begin{align*}
 \|h_n^\epsilon-h_n^0\|_*&\le Cu m_\epsilon/\sqrt n\to0,\\
 \text{value loss}&\le\sum_{j=1}^{u}\{B_{\rm crit}-F(m_\epsilon,Q_\epsilon)\}+o_P(1)
 \le u\epsilon+o_P(1).
\end{align*}
The remainder consists of the uniform anchor and Stirling errors. At zero amplitude the corresponding label is unused and receives the same bounded-factor contribution.
\step{Step 3: A single simultaneous diagonal.}
Take $\epsilon_j=1/j$ and finite pairs $(m_j,Q_j)$. Let $E_{n,j}$ be the largest recovery error over the first $j$ finite meshes and their compact interior strata. At fixed $j$, $E_{n,j}\to0$ in probability. Choose increasing deterministic $n_j$ with $\sup_{n\ge n_j}\Pr(E_{n,j}>1/j)\le1/j$ and $\frac{Cu m_j}{\sqrt{n_j}}\le1/j$.
Increase $n_j$ so the anchors stay positive and the first $j$ inward approximations of Lemma~\ref{lem:diagonal} satisfy the same error bound.

Define
\[
 j(n)=\max\{j:n_j\le n\}\to\infty,
 \qquad (m_n,Q_n)=(m_{j(n)},Q_{j(n)}).
\]
Using this pair and mesh $j(n)$ gives
\[
 \|h_n-h_n^0\|_*\le1/j(n)\to0,\qquad
 \text{value loss}\le(k-k_*)/j(n)+o_P(1)\to_P0.
\]
Every fixed mesh is eventually included. In particular, the quantifiers are
\[
 \forall j\quad E_{n,j}\xrightarrow[n\to\infty]{P}0,
 \qquad \forall j\ \exists n_j\ \forall n\ge n_j:\quad
 \Pr(E_{n,j}>1/j)\le1/j,\quad Cu m_j/\sqrt n\le1/j.
\]
The count $m_j$, inward locations and finite mesh are selected before $n_j$; the sample limit precedes removal of all three approximation restrictions.
On any data subsequence choose a further one with summable failure probabilities to obtain the common-event recovery.

For a finite-level epigraph inclusion, first fix its tolerance and a finite energy-dense cover, then use the construction for that cover. At a zero-amplitude point keep the corresponding label unused throughout; no positive-amplitude penalty is introduced.
\end{proof}

\subsection{Proof of Theorem~\ref{thm:ef-critical-law}}
Let $\Pi_0$ project onto the regular score space. Write
\[
 g_\eta=(\operatorname{Id}-\Pi_0)(f_\eta/f_*-1),\qquad
 Q_C=(\operatorname{Id}-\Pi_0)\tfrac12\tr\{C(SS^\top-I)\}.
\]
For the unique canonical singular coordinates $t=Q_C+\sum_{l=1}^q c_lg_{\eta_l}$, with positive $c_l$, distinct nonlocal locations and $q+\rank C\le k-1$, define
\[
 \mathfrak P_=(t)=\rank(C)\Delta+\sum_{l=1}^q\{\Delta+\pen(\eta_l)\},\qquad\mathfrak P_=(0)=0,
\]
which is the penalty of Section~\ref{sec:ef-critical} evaluated at the singular part of $h$.

Write $Q_k(h)=\W(h)-\frac12\norm h_*^2-\mathfrak P_=((\operatorname{Id}-\Pi_0)h)$.

\begin{proof}
\step{Step 1: Upper bound.}
Use~\eqref{eq:ka-sep}, $F(N,Q)\le B_{\rm crit}$ and Lemma~\ref{lem:app-laplace}(d) above a fixed cutoff $\bar K$. For canonical $t_n\in(\operatorname{Id}-\Pi_0)\T_k$ converging to $t$, and localized variational laws with $h_n\to h$, $t=(\operatorname{Id}-\Pi_0)h$, Lemma~\ref{lem:critical-charge-limits} gives
\[
 \begin{gathered}
 \mathfrak P_=(t)\le\liminf_n\mathfrak P_=(t_n),\\
 \operatorname{ELBO}_n(q_n)-c_{n,k}
 \le L_n(h_n)-\mathfrak P_=(t)+o_P(1)+Ce(\bar K)+C/\bar K,
 \end{gathered}
\]
where $L_n(h)=\G_nh-\|h\|_*^2/2$. There is one anchor, so the centering is exactly $c_{n,k}$ above. Take $n\to\infty$ at fixed radius and cutoff before $\bar K\to\infty$.
\step{Step 2: Simultaneous recovery.}
Use one anchor and nonlocal weights $c_ln^{-1/2}$. For each positive eigenpair $(\lambda_l,v_l)$ of $C$, take
\[
 w_n=n^{a-1},\qquad\delta_{nl}=n^{1/4-a/2}\sqrt{\lambda_l}v_l,
 \qquad\tfrac12<a<1.
\]
Then $\sqrt n\,w_n\delta_{nl}\delta_{nl}^\top=\lambda_lv_lv_l^\top$.
For a target $h=b^\top S+t$, put
$[A^{(3)}(\theta_0):C]_i=\sum_{j,r}\partial_{ijr}A(\theta_0)C_{jr}$.
The regular projection correction is
\[
 \beta=b-I^{-1}\left\{\tfrac12 A^{(3)}(\theta_0):C+
                 \sum_lc_l(\nabla A(\eta_l)-\nabla A(\theta_0))\right\}.
\]
Let $r=\operatorname{rank}C$ and $u=k-1-r-q$. Before adding unused labels set
\[
 w_{n0}=1-rw_n-n^{-1/2}\sum_{l=1}^qc_l,
 \qquad
 G_n=w_{n0}\delta_{\theta_0+a_n}
   +\sum_{j=1}^rw_n\delta_{\theta_0+\delta_{nj}}
   +n^{-1/2}\sum_{l=1}^qc_l\delta_{\eta_l}.
\]
Take the anchor displacement
\[
 a_n=\frac{n^{-1/2}\beta-\sum_lw_n\delta_{nl}}{w_{n0}},
 \qquad w_{n0}\to1.
\]
Then its extra scaled second moment and the split cubic remainder satisfy
\[
 \sqrt n\,w_{n0}\|a_n\|^2=O(n^{a-1})+O(n^{-1/2})\to0,
 \qquad
 \sqrt n\sum_lw_n\|\delta_{nl}\|^3=O(n^{1/4-a/2})\to0.
\]
Taylor expansion of this measure, with the regular correction above, gives
\[
 \sqrt n(p_{G_n}/f_*-1)
 =\beta^\top S+\tfrac12\operatorname{tr}\{C(SS^\top-I)\}
       +\sum_lc_l(f_{\eta_l}/f_*-1)+o_{L^2}(1)=h+o_{L^2}(1).
\]
For fixed $\epsilon>0$, give each of the $u$ unused labels count $m_\epsilon$ and factor $Q_\epsilon$ from Lemma~\ref{lem:critical-baseline-recovery}, subtracting $um_\epsilon/n$ from the anchor.

The one-atom case of Lemma~\ref{next:lem:mixeddual} matches the counts. Lemmas~\ref{lem:app-laplace}(b) and~\ref{lem:critical-baseline-recovery} then give, uniformly on each compact positive-coefficient stratum,
\[
 h_n^{\epsilon}\to h,\qquad
 \operatorname{ELBO}_n(q_n^{\epsilon})-c_{n,k}
 \ge L_n(h_n^{\epsilon})-\mathfrak P_=(t)-(k-1)\epsilon-o_P(1).
\]
Use the deterministic diagonal of Lemma~\ref{lem:critical-baseline-recovery}, taking $n\to\infty$ before $\epsilon\downarrow0$. Lemma~\ref{lem:diagonal} exhausts frames, coefficients and interior locations with the same empirical process.

\step{Step 3: The profile condition and selection.}
For $\|h\|_*\le M$, write the full-fiber value and residual as
\[
 V_{n,M}(h)=\sup_{q:\,\sqrt n(p_{\bar G(q)}/f_*-1)=h}\operatorname{ELBO}_n(q),
 \qquad \mathfrak P_{n,M}(h)=L_n(h)-\{V_{n,M}(h)-c_{n,k}\},
\]
with residual $+\infty$ for an empty fiber, using the Borel closed-epigraph versions of Lemma~\ref{lem:profile-assembly}. On a joint compact-process representation, Steps~1--2 give
\begin{align*}
 h_n\to h&\quad\Longrightarrow\quad
 \liminf_n\mathfrak P_{n,M}(h_n)\ge\mathfrak P_=((\operatorname{Id}-\Pi_0)h),\\
 h\in\T_k,\ \norm h_*\le M&\quad\Longrightarrow\quad
 \exists h_n\to h:\quad
 \limsup_n\mathfrak P_{n,M}(h_n)\le\mathfrak P_=((\operatorname{Id}-\Pi_0)h).
\end{align*}
For zero amplitudes the recovery keeps the label unused and applies Lemma~\ref{lem:critical-baseline-recovery}; no positive-amplitude cost is inserted. Boundary points use inward scaling and Lemma~\ref{lem:diagonal}.

These lower/recovery comparisons, with the finite energy-dense covers of Lemma~\ref{lem:diagonal}, are the inputs of Lemma~\ref{lem:profile-assembly}. The centering $c_{n,k}$ is common to all radii, the count map is void, Theorem~\ref{thm:ef-main} gives tightness and Lemma~\ref{lem:gaussian-argmax} gives uniqueness. Thus Assumption~\ref{ass:profile} holds, and Theorem~\ref{thm:vilimit} yields
\[
 (\widehat h_n,\sup_q\operatorname{ELBO}_n(q)-c_{n,k})
 \Rightarrow(H_=,Q_k(H_=)).
\]
\step{Step 4: Transport and atom.}
Proposition~\ref{prop:wassdir} applies to every localized density sequence, and $\Omega$ is continuous. The convergence in Step~3 therefore extends to
\[
 \bigl(\widehat h_n,\ \sup_q\operatorname{ELBO}_n(q)-c_{n,k},\
       \sqrt n\,W_2^2(\widehat G_n^{\rm VI},\delta_{\theta_0})\bigr)
 \Rightarrow\bigl(H_=,\,Q_k(H_=),\,\Omega(H_=)\bigr).
\]
With one true atom, nonlocal mass can only be transported to $\theta_0$, so
\[
 \Omega(H_=)=\tr C(H_=)+\sum_lc_l(H_=)\norm{\eta_l(H_=)-\theta_0}^2 .
\]
Theorem~\ref{thm:atom} gives $0<\Pr\{\Omega(H_=)=0\}<1$, and Theorem~\ref{thm:nosplit} shows that a positive pure local split is selected with probability zero.
\end{proof}

\appendixtoolheading{Joint random profiles and critical multiple truths}\label{app:next-profile}

With several true clusters, exact count matching retains a random quadratic penalty. The mixed-stratum dual below treats positive-fraction labels and smaller labels together, providing the allocation recovery used by the global profile.

Write $C^*(h)=\max_{m:h\in\T_m}C(m)$, $C_{\max}=\max_mC(m)$ and $c_n^>=\ell_n(G_*)-(k\kappa-\frac12)\log n$. The cluster count map and covariance are those of Equation~\eqref{eq:ka-V}. The count contrast is $Z_{\tau,n}$ and its conditional covariance is $\Xi_c$, as in Assumption~\ref{ass:profile}.

\begin{lemma}[Uniform dual on a fixed mixed stratum]\label{next:lem:mixeddual}
Let $G_n=\sum_js_{nj}\delta_{\eta_{nj}}$ have counts $N_{nj}=ns_{nj}$ and density direction $h_n$ in a fixed compact localized section. Partition the labels into $J_+$ and $J_0$. On the stratum require
\begin{align*}
 \inf_{n,j\in J_+}s_{nj}&>0,&
 \eta_{nj}&\to\theta_i^*\quad(j\in J_i\subset J_+),&
 \sum_{j\in J_i}s_{nj}&\to\pi_i^*,\\
 \max_{j\in J_0}s_{nj}&\to0,&
 \inf_{n,j\in J_0}N_{nj}&\ge c>0.
\end{align*}
These convergences are uniform. Nonlocal limiting locations range over compact subsets, and anchors remain in fixed shrinking interior neighborhoods. Uniformly on this stratum and bounded score events,
\[
 \inf_{\substack{r:\sum_l r_{lj}=N_{nj}}}
 \sum_l\KL(r_l\Vert p_l)
 =\tfrac12d_n(h_n)^\top\Xi_c^{-1}d_n(h_n)+o_P(1),
\]
where $p_{lj}=s_{nj}f_{\eta_{nj}}(X_l)/p_{G_n}(X_l)$, $d_n(h)=\mathsf Lh-Z_{\tau,n}$, and the reference-coordinate matrices are those of~\eqref{eq:ka-V}. An optimizing intercept tilt exists measurably on events of probability tending to one. With one true atom the displayed quadratic is absent.
\end{lemma}
\begin{proof}
\step{Step 1: Discrepancy and the envelope.}
Let $e_j=N_j-\sum_lp_{lj}$. The identity $E_*[p_jp_{G_n}/p_*]=s_j$ gives exactly $e_j/\sqrt n=\ip{p_j}{h_n}-\G_np_j$.
For $j\in J_i\subset J_+$, put $\lambda_j=s_j/\pi_i^*$. Uniform $L^2$ convergence and stochastic equicontinuity give
\[
 p_j-\lambda_j\tau_i\to0,\qquad
 e_j/\sqrt n=\lambda_jd_{n,i}(h_n)+o_P(1),\qquad
 \sum_{j\in J_i}\lambda_j\to1.
\]
For $j\in J_0$, write $p_j=s_jR_j$. The anchor lower bound and moment margin supply $F\ge1$, $F\in L^{2+\epsilon'}$, such that $p_{G_n}\ge c\sum_i f_{\zeta_{ni}}$, $|R_j|\le CF$ and $|\nabla R_j|\le CF^2$, where $\zeta_{ni}$ lie in shrinking neighborhoods of the truths. For $0<\alpha<\min(1,\epsilon'/2)$, interpolation yields
\begin{align*}
 |R_\zeta-R_{\zeta'}|
 &\le C\min\{F,\norm{\zeta-\zeta'}F^2\}\\
 &\le C\norm{\zeta-\zeta'}^\alpha F^{1+\alpha}.
\end{align*}
No fourth moment of $F$ is used.

Absorb location-derivative polynomials by reducing the moment margin. Use finitely many parameter charts whose segments preserve the anchor lower bound. A mesh of width $\delta$ gives $N_{[]}(C\delta^\alpha,\{R_\zeta\},L^2(P_*))\le C\delta^{-p}$ and $E_*F^{2+2\alpha}<\infty$.
Hence $\int_0^1\sqrt{\log N_{[]}(\varepsilon)}\,d\varepsilon<\infty$, and the bracketing central limit theorem applies. Products $R_jR_l$ have envelope $C F^2\in L^1$ and finite $L^1$ brackets, giving the Hessian uniform laws.

Consequently $e_j=O_P(\sqrt n\,s_j), e_j/\sqrt{N_j}=O_P(\sqrt{s_j})=o_P(1)$.
All bounds are uniform on the fixed stratum. They use neither pointwise domination of $p_*$ nor a fourth-moment hypothesis for every relative density.

\step{Step 2: Hessian and exact reduction to cluster contrasts.}
Fix one positive-fraction label as reference and let
\[
 K_n(\gamma)=\sum_l\log\Big(\sum_jp_{lj}e^{\gamma_j}\Big)-\sum_jN_j\gamma_j,
 \qquad\gamma_{\rm ref}=0.
\]
Its Hessian is the sum of categorical covariance matrices under the tilt. Scale positive-label coordinates by $n^{-1/2}$ and small-label coordinates by $N_j^{-1/2}$. For small labels $j,l$, Step~1 gives
\begin{align*}
 \frac{\sum_ap_{aj}}{N_j}&=1-e_j/N_j=1+O_P(n^{-1/2}),&
 \frac{\sum_ap_{aj}^2}{N_j}&=O_P(s_j),\\
 \frac{\sum_ap_{aj}p_{al}}{\sqrt{N_jN_l}}&=O_P(\sqrt{s_js_l}),&
 \frac{\sum_ap_{aj}p_{ab}}{\sqrt{N_jn}}&=O_P(\sqrt{s_j})\quad(b\in J_+).
\end{align*}
Thus, with $D_n$ the diagonal scaling just specified,
\[
 D_n\nabla^2K_n(0)D_n=
 \begin{pmatrix}H_++o_P(1)&o_P(1)\\o_P(1)&I+o_P(1)\end{pmatrix}.
\]
For positive labels decompose an intercept as $\gamma_j=t_i+u_j$ within cluster $i$, with $\sum_{j\in J_i}\lambda_ju_j=0$. The limiting quadratic form is the sum of
\[
 E_*\{\sum_i\tau_it_i^2-(\sum_i\tau_it_i)^2\}
 \quad\hbox{and}\quad
 \sum_i\pi_i^*\sum_{j\in J_i}\lambda_ju_j^2.
\]
The cross term and contrast discrepancy vanish because $\sum_{j\in J_i}\lambda_ju_j=0$ and $\sum_{j\in J_i}(\lambda_jd_i)u_j=0$.
After reference normalization the cluster block is $\Xi_c$; both blocks have uniformly positive least eigenvalues. Consequently the limiting dual minimization separates:
\[
 \inf_{t,u}\left\{\tfrac12t^\top\Xi_ct-d_n^\top t
       +\tfrac12\sum_i\pi_i^*\sum_{j\in J_i}\lambda_ju_j^2\right\}
 =-\tfrac12d_n^\top\Xi_c^{-1}d_n.
\]

\step{Step 3: Feasible tilt, upper and recovery values.}
Put $\widetilde K_n(z)=K_n(D_nz)$, $z=(z_+,z_0)$. Before minimizing, the tilted categorical variance satisfies, for every $v$,
\[
 e^{-C\norm\gamma_\infty}v^\top\nabla^2K_n(0)v
 \le v^\top\nabla^2K_n(\gamma)v
 \le e^{C\norm\gamma_\infty}v^\top\nabla^2K_n(0)v.
\]
Indeed, each tilted probability ratio lies between $e^{-2\norm\gamma_\infty}$ and $e^{2\norm\gamma_\infty}$; use $\operatorname{Var}_p(v)=\inf_c\sum_jp_j(v_j-c)^2$.

Write $g_0=\nabla_0\widetilde K_n(0)$ and $H_{0+}(z)=\nabla^2_{0+}\widetilde K_n(z)$. On a bounded score event choose
\[
 R>2B/c,\qquad \epsilon_n\downarrow0,\qquad
 \frac{\|g_0\|+\max_{j\in J_0}\sqrt{s_j}+n^{-1/2}}{\epsilon_n}\to_P0,
\]
where $B$ bounds the positive discrepancy and $c>0$ is a lower curvature bound. Define $\mathcal R_n=\{z:\|z_+\|\le R,\ \|z_0\|\le\epsilon_n\}$.
Since $\min_{j\in J_0}N_j\ge c_0>0$,
\[
 \sup_{z\in\mathcal R_n}\|D_nz\|_\infty
 \le R/\sqrt n+\epsilon_n/\sqrt{c_0}\to0.
\]
The probability-ratio comparison holds throughout this rectangle. Applying Step~2's cross-product bounds to the tilted probabilities gives
\[
 \sup_{z\in\mathcal R_n}\|H_{0+}(z)\|
 =O_P(\max_{j\in J_0}\sqrt{s_j})=o_P(\epsilon_n),
 \qquad \|g_0\|=o_P(\epsilon_n).
\]
The same uniform covariance comparison preserves the lower curvature bound.

Taylor's integral formula gives the outward derivative bounds
\begin{align*}
 z_+^\top\nabla_+\widetilde K_n(z)
 &\ge cR^2-BR-o_P(1)>0\quad(\norm{z_+}=R),\\
 z_0^\top\nabla_0\widetilde K_n(z)
 &\ge c\epsilon_n^2-o_P(\epsilon_n^2)>0
       \quad(\norm{z_0}=\epsilon_n).
\end{align*}
Hence the constrained convex minimizer is interior with probability tending to one.

Since $N_j\ge c$, the resulting intercepts satisfy $\max_{j\in J_+}|\gamma_j|=O_P(n^{-1/2})$ and $\max_{j\in J_0}|\gamma_j|=o_P(1)$.

The same covariance comparison makes Taylor's integral remainder $o_P(1)$ in scaled coordinates. The entropy dual and this remainder give
\[
 \inf_{r:\,\sum_l r_{lj}=N_j}\sum_l\KL(r_l\Vert p_l)
 =-\min K_n=\tfrac12d_n^\top\Xi_c^{-1}d_n+o_P(1).
\]

Strict convexity and the positive reference-coordinate Jacobian give a unique tilt $\gamma^*(p,N)$, continuous on the feasible event $A_n$. Define the measurable recovery map by
\[
 r_{lj}=\begin{cases}
 p_{lj}e^{\gamma_j^*}/\sum_ap_{la}e^{\gamma_a^*},&A_n,\\
 N_j/n,&A_n^c.
 \end{cases}
\]
Both branches have the prescribed column counts.

\step{Step 4: Selection and transport consequence.}
Since $\tau_i-\pi_i^*\in\T_{\rm reg}$,
\[
 h=\Pi_{\T_{\rm reg}}\G_n+t,\quad t\perp\T_{\rm reg}
 \ \Longrightarrow\ \mathsf Lt=0,\quad d_n(h)=0.
\]
Thus the recovered cost is
\[
 \inf_r\sum_l\KL(r_l\Vert p_l)=
 \begin{cases}
 o_P(1),&h=\Pi_{\T_{\rm reg}}\G_n+t,\ t\perp\T_{\rm reg},\\
 \tfrac12d_n(h)^\top\Xi_c^{-1}d_n(h)+o_P(1),&\text{arbitrary regular coordinate}.
 \end{cases}
\]
Proposition~\ref{prop:wassdir} transfers the density recovery to transport.
\end{proof}

\begin{lemma}[Energy-dense recovery and boundary approximation]\label{lem:diagonal}
For the canonical critical penalty of Theorem~\ref{next:thm:criticalmulti}, every tangent has a countable energy-dense approximation by interior positive-coefficient strata with the same rank and label budget. Compact-stratum recovery therefore suffices for the optimizer lower bound, including a random limiting optimizer. 
\end{lemma}
\begin{proof}
\step{Step 1: Energy approximation.}
Fix a pattern $\mathfrak r=(r_1,\ldots,r_{k_*},q)$ with
$\sum_ir_i+q\le k-k_*$. Let $\gamma$ collect the regular coordinates, orthonormal eigenframes, positive eigenvalues $\lambda_{ij}$, nonlocal coefficients $c_l$ and locations $\eta_l$. For $j\ge1$, define $K_{\mathfrak r,j}$ by $\|\gamma_{\rm reg}\|\le j$, $V_i^\top V_i=I_{r_i}$ and $\lambda_{ij'},c_l\in[j^{-1},j]$, together with
\[
 \operatorname{dist}(\eta_l,\partial\Theta)\ge j^{-1},\quad
 \min_i\|\eta_l-\theta_i^*\|\ge j^{-1},\quad
 \|\eta_l-\eta_{l'}\|\ge j^{-1}\quad(l\ne l').
\]
Empty patterns contribute the regular tangents. On each nonempty compact $K_{\mathfrak r,j}$ choose a countable dense set $D_{\mathfrak r,j}$ and set $\mathcal H_0=\bigcup_{\mathfrak r,j}\{h_\gamma:\gamma\in D_{\mathfrak r,j}\}$.
For fixed pattern the tangent and penalty maps are continuous. Thus
\[
 \gamma_l\to\gamma\text{ in }K_{\mathfrak r,j}
 \ \Longrightarrow\ \|h_{\gamma_l}-h_\gamma\|_*\to0,
 \quad P(h_{\gamma_l})\to P(h_\gamma).
\]
For a boundary location set
\[
 \eta_\epsilon=(1-\epsilon)\eta+\epsilon\theta_1^*,\qquad
 B(\eta_\epsilon,\epsilon r)\subset\Theta
 \quad\text{if }B(\theta_1^*,r)\subset\Theta.
\]
Indeed, for $\|z\|<r$,
\[
 \eta_\epsilon+\epsilon z=(1-\epsilon)\eta+
               \epsilon(\theta_1^*+z)\in\Theta.
\]
Choose $\epsilon$ small enough to retain half the original nonlocal/truth and pairwise separations. Kernel continuity and continuity of $a_\pi$ give $\norm{h_\epsilon-h}_*\to0, P(h_\epsilon)\to P(h)$.
Ranks and label counts stay fixed. Zero amplitudes remain absent, so no positive label cost is added.
\step{Step 2: Fixed-interior factor recovery.}
For each fixed $j$, all nonlocal means in $K_{\mathfrak r,j}$ have a positive interior margin. Lemma~\ref{lem:app-laplace}(b) supplies exact-mean factors uniformly there as the divergent counts tend to infinity. Baseline factors are chosen at fixed accuracy by Lemma~\ref{lem:critical-baseline-recovery}. Thus the factor and recovery errors vanish with $n$ while the stratum, inward approximation and baseline accuracy remain fixed. Only the deterministic diagonal below lets these approximation indices grow; no moving-boundary inversion is needed.
\step{Step 3: Diagonal selection.}
Enumerate $\mathcal H_0=\{h_l:l\ge1\}$ and its compact strata. The fixed-pattern and inward approximations give, for every $h$,
\[
 \exists h_{l_m}:\quad \|h_{l_m}-h\|_*\to0,\quad
 P(h_{l_m})\to P(h),\quad
 Q(h_{l_m})=\W(h_{l_m})-\|h_{l_m}\|_*^2/2-P(h_{l_m})\to Q(h)
\]
on the common continuous-process representation. Consequently,
\[
 V_j=\max_{l\le j}Q(h_l)\uparrow V:=\sup_hQ(h)\quad\text{a.s.},
 \qquad\Pr(V-V_j>\varepsilon)\longrightarrow0.
\]
For fixed $j$, simultaneous recovery has maximum error $E_{n,j}=o_P(1)$. Thus $\limsup_n\Pr\{V-\max_{l\le j}Q_n(h_{n,l})>2\varepsilon\}\le\Pr(V-V_j>\varepsilon)$.
Choose strictly increasing deterministic $n_j\ge j$ so that $\sup_{n\ge n_j}\Pr(E_{n,j}>1/j)\le1/j$ and $j(n)=\max\{j:n_j\le n\}\to\infty$.
Then $\Pr(E_{n,j(n)}>1/j(n))\le1/j(n)\to0$ and $V_{j(n)}\to V$ almost surely. On a further subsequence, summable failure probabilities give a common-event recovery.
\step{Step 4: Transport.}
Sequential continuity gives $h_l\to h \Longrightarrow \Omega(h_l)\to\Omega(h)$,
so the same energy-dense approximants recover the transportation functional.
\end{proof}
\subsection{Proof of Theorem~\ref{next:thm:criticalmulti}}

With several truths, the critical comparison must also retain regular mass fluctuations and cluster-count matching.
\begin{proof}
\step{Step 1: Upper bound for all localized representations.}
Apply~\eqref{eq:ka-sep} at the factor means. Pass to a subsequence on which every count has a finite limit or diverges. The two label bounds are
\[
 F(m,Q)\le B_{\rm crit},\qquad
 J_N(Q,\eta)\le-\tfrac d2\log N+a_\pi(\eta)+e(\bar K)
 \quad(N>\bar K).
\]
Lemma~\ref{lem:efa-normalizers}(d) adds a Stirling error $O(1/\bar K)$. Take the sample limit before removing $\bar K$.

Each true cluster needs an anchor. Define the cost of an additional divergent label at limiting location $\eta$ by
\[
 c_\pi(\eta)=B_{\rm crit}-\mathfrak d_\pi(\eta),\qquad
 \mathfrak d_\pi(\eta)=\tfrac12\log(2\pi)+a_\pi(\eta),\qquad
 c_\pi(\eta)\ge0.
\]
Lemma~\ref{lem:critical-charge-limits} applies to the means and counts of every localized sequence, including random sequences on the common representation. After choosing one anchor in each true cluster, it gives
\[
 \sum_{j\,\rm additional,div}c_\pi(\eta_j)
 \ge \mathfrak P_{\rm crit}(h),\qquad
 \widetilde h_n\in\T_k,\ \widetilde h_n\to h\ \Longrightarrow\ 
 \mathfrak P_{\rm crit}(h)\le\liminf_n\mathfrak P_{\rm crit}(\widetilde h_n).
\]
The first inequality charges the limiting singular coordinates even when individual atoms collide or their coefficients diverge. Classification contributes $-\sum_l\KL(r_l\Vert p_l)\le0$.
With the centering $c_n$ of Theorem~\ref{next:thm:criticalmulti} and
$L_n(h)=\G_nh-\|h\|_*^2/2$, the label comparison and LAQ yield
\[
 \operatorname{ELBO}_n(q_n)-c_n
 \le L_n(h_n)-\mathfrak P_{\rm crit}(h)+Ce(\bar K)+C/\bar K+o_P(1).
\]
Here classification loss was dropped using the displayed sign. Take $n\to\infty$ at fixed radius and cutoff before $\bar K\to\infty$.
\step{Step 2: Mixed-scale recovery across clusters.}
Fix the orthogonal singular coordinate $t\perp\T_{\rm reg}$ and optimize the regular part:
\[
 h_n^*=t+\Pi_{\T_{\rm reg}}\G_n,\qquad
 \mathsf Lh_n^*=Z_{\tau,n}.
\]
Use one order-$n$ anchor per truth and the positive split eigenpair and nonlocal weights of Step~2 of Theorem~\ref{thm:ef-critical-law}, which is proved independently of the present theorem. Assign nonlocal and unused labels to anchors, and let $J_i$ denote the labels charged to cluster $i$. For a nonlocal label $l$, let $i(l)$ be its assigned anchor. The raw tangent is
\[
 U=\frac1{2p_*}\sum_i\operatorname{tr}\{C_i\nabla^2f_{\theta_i^*}\}
       +\sum_lc_l\frac{f_{\eta_l}-f_{\theta_{i(l)}^*}}{p_*},
 \qquad (\operatorname{Id}-\Pi_{\T_{\rm reg}})U=t.
\]
Define the regular corrections by
\[
 \sum_i\frac{\alpha_i f_{\theta_i^*}+\beta_i^\top\nabla f_{\theta_i^*}}{p_*}
 =\Pi_{\T_{\rm reg}}\G_n-\Pi_{\T_{\rm reg}}U,\qquad
 \sum_i\alpha_i=0.
\]
Regular identifiability determines these coefficients uniquely. The prescribed cluster-mass adjustment is $\alpha_i/\sqrt n$. Its total mass and anchor displacement are
\[
 M_{ni}=\pi_i^*+\alpha_i/\sqrt n,\qquad
 w_{ni0}=M_{ni}-\sum_{j\in J_i}w_{nj}\to\pi_i^*>0,
\]
\[
 a_{ni}=\frac{\beta_i/\sqrt n-
                    \sum_{j\in J_i^{\rm local}}w_{nj}\delta_{nj}}
                   {w_{ni0}}.
\]
The regular correction therefore satisfies
\[
 \sqrt n\left(w_{ni0}a_{ni}+
          \sum_{j\in J_i^{\rm local}}w_{nj}\delta_{nj}\right)=\beta_i.
\]
For the split scale $1/2<a<1$, the moment errors satisfy
\[
 \sqrt n\sum_iw_{ni0}\|a_{ni}\|^2
 =O_P(n^{a-1})+O_P(n^{-1/2})\to_P0,
 \qquad
 \sqrt n\sum_{i,j\in J_i^{\rm local}}w_{nj}\|\delta_{nj}\|^3
 =O(n^{1/4-a/2})\to0.
\]
Thus $h_n^0=h_n^*+o_P(1)$ in $L^2(P_*)$.

For $u$ unused labels take $(m_\epsilon,Q_\epsilon)$ from Lemma~\ref{lem:critical-baseline-recovery}. Their contributions satisfy
\[
 \norm{h_n^\epsilon-h_n^0}_*\le Cu m_\epsilon/\sqrt n,
 \qquad u\{B_{\rm crit}-F(m_\epsilon,Q_\epsilon)\}\le u\epsilon.
\]
The label count is the canonical budget. Lemma~\ref{next:lem:mixeddual} gives
\[
 \inf_r\sum_l\KL(r_l\Vert p_l)
 =\tfrac12(\mathsf Lh_n^*-Z_{\tau,n})^\top\Xi_c^{-1}
             (\mathsf Lh_n^*-Z_{\tau,n})+o_P(1)=o_P(1).
\]
Exact-mean factors from Lemma~\ref{lem:app-laplace}(b) and the baseline factors therefore give
\[
 \operatorname{ELBO}_n(q_n^\epsilon)-c_n
 \ge L_n(h_n^*)-\mathfrak P_{\rm crit}(t)-(k-k_*)\epsilon-o_P(1).
\]
Take $n\to\infty$ first and then $\epsilon\downarrow0$. The simultaneous diagonal is Lemma~\ref{lem:critical-baseline-recovery}; boundary and random-target recovery use Lemma~\ref{lem:diagonal}. Zero-amplitude labels remain unused throughout.
\step{Step 3: Direct joint selection.}
Write $E=\T_{\rm reg}$, $V_n=\sup_q\operatorname{ELBO}_n(q)-c_n$ and $Q_{\rm crit}(h)=\W(h)-\frac12\norm h_*^2-\mathfrak P_{\rm crit}(h)$.
Tight selected density sections and the upper comparison make $V_n$ bounded above in probability; recovery at zero supplies a tight lower bound. Along any subsequence, take a further joint representation of the process, selected density and value, and exhaust the localization radii afterward. Write their limits as $(\W,h,V)$.

The upper comparison of Step~1 gives $V\le Q_{\rm crit}(h)$. For each finite subset of the singular projections of the energy-dense mesh in Lemma~\ref{lem:diagonal}, Step~2 recovers all its points with the optimized regular coordinate. Its limit is $\Pi_E\W$, and the same process drives the recovery and the upper comparison. Taking the sample limit before the recovery-accuracy limit, then exhausting these finite subsets, gives
\[
 V\ge\sup_{t\perp E:\,t\in\T_k}Q_{\rm crit}(\Pi_E\W+t)
   =\sup_{u\in\T_k}Q_{\rm crit}(u).
\]
The equality uses translation invariance of the tangent domain and canonical penalty and orthogonality of the regular and singular coordinates. The baseline and boundary recoveries are exactly those of Lemmas~\ref{lem:critical-baseline-recovery} and~\ref{lem:diagonal}; zero-amplitude labels remain unused. Consequently
\[
 \sup_{\T_k}Q_{\rm crit}\le V\le Q_{\rm crit}(h)\le\sup_{\T_k}Q_{\rm crit}.
\]
Lemma~\ref{lem:gaussian-argmax} gives the unique maximizer $h=H$. The joint full-fiber measurability construction following Lemma~\ref{lem:profile-assembly} preserves the comparisons on the representation. Tightness removes the radius restriction, so every initial subsequence has the joint limit
\[
 (\widehat h_n,\sup_q\operatorname{ELBO}_n(q)-c_n)
 \Rightarrow(H,Q_{\rm crit}(H)).
\]
\step{Step 4: Transport and reduction.}
Proposition~\ref{prop:wassdir} applies to the joint localized density sequence, giving
\[
 (\widehat h_n,\operatorname{ELBO}_n(\widehat q_n)-c_n,
       \sqrt nW_2^2(\widehat G_n,G_*))
 \Rightarrow(H,Q_{\rm crit}(H),\Omega(H)).
\]
Here $\Omega$ is the full flow functional for several truths; for one truth it reduces to the canonical split/nonlocal loss.
\end{proof}
\subsection{Proof of Proposition~\ref{prop:next-split}}
\begin{proof}
Let $H$ be the selected critical tangent and $A_{\rm eff}$ the mass coordinate of $\Pi_{\T_{\rm reg}}\W$. The canonical nonnegative loss and regular cancellation give
\[
 \Omega(H)=0\ \Longrightarrow\ C_i=0\ (\forall i),\quad\nu=0,\quad\alpha=0,
 \qquad H\in\T_{\rm reg}\ \Longrightarrow\ \alpha=A_{\rm eff}.
\]
For $k_*\ge2$, nonsingular regular information makes the free $(k_*-1)$-dimensional mass covariance positive definite. Hence $\Pr\{\Omega(H)=0\}\le\Pr\{A_{\rm eff}=0\}=0$.
A regular-branch event may have positive probability without giving zero transportation loss.
\end{proof}

\appendixtoolheading{Optimization deficits and factor stability}\label{app:ef-opt}

Proposition~\ref{prop:optimization-error} transfers the profile comparisons to fits with an ELBO deficit. The factor concentration bound also controls the mean changes needed for Proposition~\ref{prop:profiling-stability}.

\begin{lemma}[Multivariate factor concentration]\label{lem:gc-subg}
For $Q_{N,U}(d\theta)\propto\pi(\theta)e^{U^\top\theta-NA(\theta)}d\theta$ on $\Theta$, there is $c_\pi<\infty$ such that
\[
 \log\E e^{v^\top(\theta-\E\theta)}\le\frac{c_\pi\norm v^2}{2(N+1)}\qquad(v\in\R^d,\ N\ge0,\ U\in\R^d).
\]
\end{lemma}
\begin{proof}
Put $a_0=\inf_\Theta\lambda_{\min}(\nabla^2A)>0$ and $R_\pi=\sup\pi/\inf\pi$. For $N\ge1$, let $Q^0$ omit the prior. The convex-domain variance inequality of \citet[Proposition~2.1]{BobkovLedoux2000} and $dQ/dQ^0\le R_\pi$ give
\[
 \operatorname{Var}_Q(v^\top\theta)
 =\inf_cE_Q(v^\top\theta-c)^2
 \le R_\pi\operatorname{Var}_{Q^0}(v^\top\theta)
 \le\frac{R_\pi\norm v^2}{Na_0}.
\]
Set $L(t)=\log E_Qe^{t v^\top(\theta-E_Q\theta)}$. Tilting replaces $U$ by $U+tv$, so
\[
 L(0)=L'(0)=0,\qquad L''(t)\le\frac{R_\pi\norm v^2}{Na_0},\qquad
 L(1)=\int_0^1(1-t)L''(t)\,dt\le\frac{R_\pi\norm v^2}{2Na_0}.
\]
Together with Hoeffding's bound, uniformly in $U\in\mathbb R^d$,
\[
 L(1)\le\begin{cases}
 \operatorname{diam}(\Theta)^2\|v\|^2/8,&0\le N<1,\\
 R_\pi\|v\|^2/(2Na_0),&N\ge1,
 \end{cases}
 \le\frac{c_\pi\|v\|^2}{2(N+1)},\qquad
 c_\pi=\max\{2R_\pi/a_0,\operatorname{diam}(\Theta)^2/2\}.
\]
\end{proof}

\subsection{Proof of Proposition~\ref{prop:optimization-error}}
\begin{proof}
\step{Step 1: Part (i).}
By definition, for each sparse or dense competitor,
\[
 \cL_n(\widetilde r_n)\ge\cL_n(r^{\rm comp})-\delta_n,
 \qquad\delta_n=O_P(1).
\]
Put $L_n=\ell_n(G_{\widetilde r_n}^\circ)-\ell_n(G_*)$ and
$\widetilde N_j=\sum_l\widetilde r_{lj}$. Substitution in the two comparisons of Step~3 of Theorem~\ref{thm:ef-main} gives
\begin{align*}
 \cK_n+(\kappa-\phi_0)\{\sum_j\log(1+\widetilde N_j)-k_*\log n\}
 &\le L_n+\delta_n+O_P(1),\\
 \cK_n+(\phi_0-\kappa)\sum_j\log\frac n{1+\widetilde N_j}
 &\le L_n+\delta_n+O_P(1).
\end{align*}
The consistency and anchor arguments in Steps~1--2 of Theorem~\ref{thm:ef-main} use only an $O_P(1)$ competitor deficit. On their anchor event, the two inequalities give $L_n\ge-\delta_n-O_P(1)=-O_P(1)$.
Proposition~\ref{prop:nearlik} and Lemma~\ref{lem:efa-bridge} then yield
\[
 \sqrt n\rho(G_{\widetilde r_n}^\circ)=O_P(1),\qquad
 L_n=O_P(1),\qquad\sqrt n\rho(\widetilde G_n)=O_P(1).
\]
Substitution back into the signed inequalities gives
\[
 \begin{cases}
 \sum_{l>k_*}\log(1+\widetilde N_{(l)})=O_P(1),
 \quad\sum_{l>k_*}\widetilde N_{(l)}=O_P(1),&\phi_0<\kappa,\\
 \sum_j\log\{2n/(1+\widetilde N_j)\}=O_P(1),&\phi_0>\kappa.
 \end{cases}
\]
These are the occupancy conclusions, with the tangent inclusions supplied by Corollary~\ref{cor:ef-phase}.

\step{Step 2: Part (ii).}
Put $D(s)=-(\phi_0-\kappa)\sum_j\log(ks_j)\ge0$, with $s_j=N_j/n$. On a fixed compact section, Lemmas~\ref{lem:sd-denseupper} and~\ref{lem:sd-fullrecovery}(a) give
\[
 \sup_hQ_n(h)-o_P(1)
 \le\sup_q\operatorname{ELBO}_n(q)-c_{n,>}
 \le\operatorname{ELBO}_n(\widetilde q_n)-c_{n,>}+\delta_n
 \le Q_n(\widetilde h_n)-D(\widetilde s_n)+\delta_n+o_P(1).
\]
Rearranging gives
\[
 -o_P(1)\le D(\widetilde s_n)+\sup_hQ_n(h)-Q_n(\widetilde h_n)
 \le\delta_n+o_P(1).
\]
For the lower comparison, choose a measurable merging tangent $h_n^\circ$
with $\|h_n^\circ-\widetilde h_n\|_*=o_P(1)$ on these tight sections.
Stochastic equicontinuity gives $Q_n(h_n^\circ)-Q_n(\widetilde h_n)=o_P(1)$;
since $D\ge0$, the supremum over merging tangents gives the stated lower
bound. The finite-sample secant itself need not lie in that cone.
Part (i) exhausts the compact sections, proving~\eqref{eq:dense-optimization-general}. The proof of Proposition~\ref{prop:optimization-error} in Appendix~\ref{app:explicit}, specialized to the model of Section~\ref{sec:ef-explicit}, uses the prior only through $K_{\phi_0,\pi}$, whose dependence on $s$ is that of $K_{\phi_0,\tau,M}$ (Theorem~\ref{thm:explicitdense}).

\step{Step 3: Part (iii).}
The sparse profile comparison in Theorem~\ref{thm:sd-fullsparse} and
Equation~\eqref{eq:sparse-fiber-gap}, and the dense sandwich give respectively
\begin{align*}
 0\le\tfrac12(u-u_n^*)^\top
 (J+\mathsf L_{\rm coord}^\top\Xi_c^{-1}\mathsf L_{\rm coord})(u-u_n^*)
 &\le\delta_n+o_P(1),\\
 -o_P(1)\le D(\widetilde s_n)+\sup_hQ_n(h)-Q_n(\widetilde h_n)
 &\le\delta_n+o_P(1).
\end{align*}
The dense display uses the one-truth notation of Step~2; for several truths the dense criterion includes the allocation comparison of Theorem~\ref{thm:ef-dense-multi}. With $F$ and $B_<$ as in the proof of Theorem~\ref{thm:ef-sparse-counts}, bounded-count factors additionally satisfy $0\le B_<-F(N_j,q_j)\le\delta_n+o_P(1)$.
Writing $A=J+\mathsf L_{\rm coord}^\top\Xi_c^{-1}\mathsf L_{\rm coord}\succ0$, the sparse line gives $\|u-u_n^*\|^2\le2\lambda_{\min}(A)^{-1}\{\delta_n+o_P(1)\}\to_P0$.
For a dense or critical compact section, let $\gamma_{M,\eta}>0$ be its limiting criterion gap outside the $\eta$-ball of the unique selected density and let $e_{n,M}=o_P(1)$ bound the upper/recovery errors. The same comparison gives
\[
 \Pr\{\|\widetilde h_n-H\|_*\ge\eta,\
       \|\widetilde h_n\|_*,\|H\|_*\le M\}
 \le\Pr\{\gamma_{M,\eta}\le\delta_n+2e_{n,M},\ \|H\|_*\le M\}\to0
\]
on the joint process representation. The several-truth dense comparison includes its finite allocation costs. Count/factor concentration uses the corresponding positive gap off the compact maximizing set; it does not require a unique count. At criticality, use the sequential upper comparison and energy-dense recovery
of Theorem~\ref{next:thm:criticalmulti}: the upper bound drops classification
KL, while recovery makes it vanish at the optimized regular coordinate.
An approximate fit loses at most $\delta_n$ in this same comparison, so the
compact criterion-gap argument applies without evaluating a canonical penalty
at a finite-sample secant outside its tangent domain.

For conditional transfer, the Gibbs and mean bounds in Steps~1--3 of the proof of Proposition~\ref{prop:profiling-stability}, which use only Lemmas~\ref{lem:efa-reduction},~\ref{lem:gc-subg} and~\ref{lem:subgaussian-factor} and so do not depend on the present proposition, give
\[
 \varepsilon(q)=\delta(r)+D(q),\qquad
 \varepsilon(q)=o_P(1)\ \Longrightarrow\ D(q)=o_P(1),
\]
\[
 d_{\rm TV}((T_n)_\#q,(T_n)_\#q^{\rm prof})\le\sqrt{D(q)/2}=o_P(1),
 \qquad\sqrt n\rho_*(\bar G(q),\bar G(q^{\rm prof}))=o_P(1).
\]
The same localized factor approximations and compact exhaustion therefore transfer the conditional density and transportation kernels of Theorem~\ref{s7:thm:nonsparse}. The TV bound uses a common measurable map $T_n$; the separate density bound preserves its center.
\end{proof}

\appendixtoolheading{Finite-dimensional optimization and a grid certificate}\label{app:ef-grid-certificate}
The exact profiled objective permits a deterministic certificate for the
optimization deficit. This argument uses compactness of the parameter set
and finite-dimensional sufficient statistics, without localization or a
choice of occupancy regime. Write $T_{it}=T_t(X_i)$ and let $\psi$ denote the
digamma function in this calculation.

\begin{proposition}[Softmax reduction and deterministic grid certificate]\label{prop:ef-grid-certificate}
Let $\Theta\subset\cN$ be compact, let the common component prior be a probability law on $\Theta$, and let $\phi_0>0$. For fixed $d$ and $k\ge2$, put
\[
 A_n=\psi(n+\phi_0)-\psi(\phi_0)+\max_\Theta A-\min_\Theta A,
 \qquad B_t=\max_{\theta\in\Theta}\theta_t-\min_{\theta\in\Theta}\theta_t.
\]
Use label $k$ as reference and, for $j<k$, set
\[
 \eta_{ij}=a_j+b_j^\top T(X_i),\quad \eta_{ik}=0,\qquad
 r_{ij}(z)=\frac{e^{\eta_{ij}}}{\sum_{l=1}^ke^{\eta_{il}}},\quad
 z\in D_n=[-A_n,A_n]^{k-1}\times\prod_{j<k}\prod_{t\le d}[-B_t,B_t].
\]
Every global maximizer of $\mathcal L_n$ has this representation, and
$\max_r\mathcal L_n(r)=\max_{z\in D_n}F_n(z)$ for $F_n(z)=\mathcal L_n\{r(z)\}$.
Define
\begin{equation}\label{eq:ef-grid-lipschitz}
 C_i=2A_n+2\sum_{t\le d}B_t|T_{it}|,\qquad
 L_{a,n}=\tfrac12\sum_iC_i,\qquad
 L_{b,t,n}=\tfrac12\sum_i|T_{it}|C_i.
\end{equation}
A rectangular product grid containing the endpoints, with coordinate spacings
at most $h_{a,j}$ and $h_{b,jt}$, and absolute objective-evaluation error at
most $e_n$, yields a profiled fit satisfying
\begin{equation}\label{eq:ef-grid-deficit}
 \delta_n\le\frac12\sum_{j<k}
       \left(L_{a,n}h_{a,j}+\sum_{t\le d}L_{b,t,n}h_{b,jt}\right)+2e_n.
\end{equation}
The bound holds for every finite dataset in the common support with finite sufficient statistics and finite $\log h(X_i)$.
Under the standing sampling assumptions, choosing all spacings $n^{-2}$ gives
$\delta_n=O_P(\log n/n)+2e_n$, hence $\delta_n=o_P(1)$ when $e_n=o_P(1)$.
\end{proposition}
\begin{proof}
\step{Step 1: Exact reduction.}
Compactness of $\Theta$ makes $\cZ(N,U)$ positive and smooth at finite $(N,U)$; the continuity argument in Lemma~\ref{lem:efa-reduction} therefore gives a maximizer on the compact responsibility simplex. At a boundary point choose a zero $r_{ij}$ and a positive entry
$r_{il}$ in the same row. The nonentropy part has bounded first derivatives
at a fixed dataset, since $\phi_0>0$ and the component support is compact.
Transferring mass $\epsilon$ from $l$ to $j$ gives
\[
 \mathcal L_n\{r+\epsilon(e_{ij}-e_{il})\}-\mathcal L_n(r)
 =-\epsilon\log\epsilon+O_X(\epsilon)>0
 \quad(\epsilon>0\text{ sufficiently small}).
\]
Thus every maximizing row is interior. The row-constrained derivative of
the exact profiling identity~\eqref{eq:efa-PELBO} gives, at a stationary point,
\begin{align*}
 \nabla_U\log\cZ(N,U)&=E_{N,U}\theta,\qquad \partial_N\log\cZ(N,U)=-E_{N,U}A,\\
 \log(r_{ij}/r_{ik})&=a_j^*+(b_j^*)^\top T(X_i),\\
 a_j^*&=\psi(N_j+\phi_0)-\psi(N_k+\phi_0)-E_{q_j}A+E_{q_k}A,\\
 b_j^*&=E_{q_j}\theta-E_{q_k}\theta.
\end{align*}
Monotonicity of $\psi$ and compact support give $|a_j^*|\le A_n$ and
$|b_{jt}^*|\le B_t$. The family therefore contains a global maximizer;
every family member is feasible, proving equality of the two maxima.

\step{Step 2: Derivative and grid bounds.}
At arbitrary $z\in D_n$, let $a_j^*,b_j^*$ be computed from the factors
profiled at $r(z)$. The row-relative derivative, with $g_{ik}=0$, is
\[
 g_{ij}=\frac{\partial\mathcal L_n}{\partial r_{ij}}
       -\frac{\partial\mathcal L_n}{\partial r_{ik}}
 =(a_j^*-a_j)+(b_j^*-b_j)^\top T(X_i),\qquad |g_{ij}|\le C_i.
\]
The softmax derivative gives
\begin{align*}
 \partial_{a_j}F_n&=\sum_i r_{ij}
                \left(g_{ij}-\sum_{l<k}r_{il}g_{il}\right),\\
 \left|r_{ij}\left(g_{ij}-\sum_{l<k}r_{il}g_{il}\right)\right|
 &\le2C_i r_{ij}(1-r_{ij})\le C_i/2,\\
 |\partial_{a_j}F_n|&\le L_{a,n},\qquad
 |\partial_{b_{jt}}F_n|\le L_{b,t,n}.
\end{align*}
The last derivative has the same summand multiplied by $T_{it}$.
For a maximizer $z^*$ and a coordinatewise nearest grid point $z_g$,
integration along the segment in the rectangular domain gives
\[
 F_n(z^*)-F_n(z_g)\le\frac12\sum_{j<k}
       \left(L_{a,n}h_{a,j}+\sum_tL_{b,t,n}h_{b,jt}\right).
\]
If $\widetilde F_n$ has uniform grid error at most $e_n$ and $\widehat z$
maximizes its grid values, then
\[
 \max_{z\text{ on grid}}F_n(z)-F_n(\widehat z)
 \le\max_{z\text{ on grid}}\widetilde F_n(z)+e_n
           -\widetilde F_n(\widehat z)+e_n=2e_n.
\]
Combining the bounds proves~\eqref{eq:ef-grid-deficit}.
The deterministic meshes used below and the stated tie rule give a measurable fit.
Finally, $A_n=O(\log n)$ and the standing moment margin gives
$P_n|T_t|+P_n|T_tT_s|=O_P(1)$ for every $t,s$.
Thus $L_{a,n}+\sum_tL_{b,t,n}=O_P(n\log n)$; fixed $d,k$ and the chosen
mesh give the asserted rate.
\end{proof}

\subsection{Proof of Proposition~\ref{prop:profiling-stability}}

The preceding deficit bounds concern profiled factors; we now control the effect of unprofiled global factors.
\begin{proof}
\step{Step 1: Profiling identity and factor distance.}
Apply the Gibbs identity from Lemma~\ref{lem:efa-reduction} to each global factor:
\[
 \varepsilon(q)=\delta(r)+D(q),\qquad
 D(q)=D_w+\sum_jD_j=\KL(q_{\rm global}\Vert q^p_{\rm global}).
\]
For any measurable map $T_n$, conditional on the observations,
\[
 d_{\rm TV}((T_n)_\#q_{\rm global},(T_n)_\#q^p_{\rm global})
 \le d_{\rm TV}(q_{\rm global},q^p_{\rm global})\le\sqrt{D(q)/2}.
\]
\step{Step 2: Dirichlet and location means.}
Put $a_j=N_j+\phi_0$, $a_+=n+k\phi_0$. Under the profiled Dirichlet law let $B=w_j$ and take $V\sim\operatorname{Gamma}(a_+,1)$ independently. Then $BV\sim\operatorname{Gamma}(a_j,1)$ and $E(BV\mid B)=a_+B$. Jensen gives $\log E\exp\{t(a_+B-a_j)\}\le-a_j\log(1-t)-a_jt, t<1$.
For positive and negative tilts, entropy duality gives
\begin{align*}
 a_+E_qB-a_j
 &\le\inf_{0<t<1}\left\{\frac{D_w}{t}+\frac{a_jt}{2(1-t)}\right\}
 =\sqrt{2a_jD_w}+D_w,\\
 a_j-a_+E_qB
 &\le\inf_{u>0}\left\{\frac{D_w}{u}+\frac{a_ju}{2}\right\}
 =\sqrt{2a_jD_w}.
\end{align*}
Divide by $a_+$ for the weight bounds. For a unit location direction $u$ and centered sub-Gaussian proxy $\sigma_N^2$, the same duality at both signs yields
\[
 |E_Qu^\top\theta-E_Pu^\top\theta|
 \le\inf_{t>0}\{D_j/t+t\sigma_N^2/2\}=\sqrt{2\sigma_N^2D_j}.
\]
Including $N=0$, the proxies are
\[
 \sigma_N^2=\begin{cases}
 c_\pi/(N+1),&\text{general factor, Lemma~\ref{lem:gc-subg}},\\
 (N+\lambda)^{-1},&\text{centered Gaussian, Lemma~\ref{lem:subgaussian-factor}}.
 \end{cases}
\]
\step{Step 3: Mean-measure comparison.}
The common relative kernel envelope gives finite constants $C_0,C_1$ for the kernel norms and their Lipschitz differences. Therefore
\[
 \rho_*\{\bar G(q),\bar G(q^p)\}
 \le C_0\sum_j|\bar w_j-a_j/a_+|
       +C_1\sum_j(a_j/a_+)\|\bar\theta_j-\bar\theta_j^p\|.
\]
For $N\ge0$ and fixed $\phi_0>0$, $\frac{(N+\phi_0)^2}{N+1}\le\max(1,\phi_0)(N+\phi_0)$.
Step~2 and Cauchy--Schwarz then give
\begin{align*}
 \sum_j|\bar w_j-a_j/a_+|
 &\le a_+^{-1}\{\sqrt{2D_w}\sum_j\sqrt{a_j}+kD_w\}
 \le\sqrt{2kD_w/a_+}+kD_w/a_+,\\
 \sum_j\frac{a_j}{a_+}\norm{\bar\theta_j-\bar\theta_j^p}
 &\le\frac{\sqrt{2c_\pi}}{a_+}
 \left(\sum_j\frac{a_j^2}{N_j+1}\right)^{1/2}
 \left(\sum_jD_j\right)^{1/2}
 \le C\sqrt{\frac{\sum_jD_j}{n}}.
\end{align*}
Here $\sum_j a_j^2/(N_j+1)\le C a_+$ and $a_+\asymp n$. Substitution proves~\eqref{eq:unprofiled-plugin-comparison}. For one truth the same comparison applies to the bounded Lipschitz function $\norm{\theta-\theta_0}_H^2$.
\step{Step 4: Vanishing deficit and posterior transfer.}
Both $\delta$ and $D$ vanish when the total deficit vanishes. Proposition~\ref{prop:optimization-error}(iii) applies to $q^p$, and Step 3 transfers its first-order plug-in laws. At the finer sparse scale, Step~2 gives
\[
 n|\bar w_j-\bar w_j^p|=o_P(1),\quad
 \norm{\bar\theta_j-\bar\theta_j^p}=o_P(1)\quad(j\text{ redundant}),
 \qquad
 \norm{\bar\theta_{\rm act}-\bar\theta_{\rm act}^p}=o_P(n^{-1/2}).
\]
Write $\mu_j=\bar\theta_j$, $\mu_j^p=\bar\theta_j^p$,
$e_A=\mu_A-\mu_A^p$ and $\Delta w_j=\bar w_j-\bar w_j^p$. For the active label,
\begin{align*}
 n\bar w_A\big|\|\mu_A-\theta_0\|_H^2-\|\mu_A^p-\theta_0\|_H^2\big|
 &\le Cn\|e_A\|(2\|\mu_A^p-\theta_0\|+\|e_A\|)=o_P(1),\\
 n|\Delta w_A|\|\mu_A^p-\theta_0\|_H^2
 &=O_P(|\Delta w_A|)=o_P(1).
\end{align*}
Here $\|e_A\|=o_P(n^{-1/2})$ and $\|\mu_A^p-\theta_0\|=O_P(n^{-1/2})$. Compact support bounds the redundant change by
\[
 C\sum_{j\,\rm red}\{n|\Delta w_j|+
          n\bar w_j^p\|\mu_j-\mu_j^p\|\}=o_P(1).
\]
Substitution in $nW_{2,H}^2(\bar G,\delta_{\theta_0})=\sum_jn\bar w_j\|\mu_j-\theta_0\|_H^2$ proves the finer loss transfer. Step~1 transfers the conditional laws through a common scaled map, while Step~3 separately adjusts the density center. The centered Gaussian constants and factorization specialize Steps~1--3.
\end{proof}

\section{Gaussian specializations and proofs}\label{app:explicit}

This appendix gives the Gaussian specializations of Section~\ref{sec:ef-explicit}, together with the stronger uniform profiles, recovery constructions and quantitative bounds used by the posterior and optimization arguments. The general regime laws follow from Appendix~\ref{app:ef}; the additional Gaussian calculations are proved here, using the shared tools in Appendix~\ref{app:auxiliary}.
\paragraph{Gaussian kernel assumptions.}
For known $\Sigma\succ0$, the Gaussian natural parameterization is $\theta=\Sigma^{-1}\mu$, $T(x)=x$ and $A(\theta)=\tfrac12\theta^\top\Sigma\theta$.
On a compact mean set, derivatives of order at most three satisfy
\[
 \sup_{\theta}\max_{0\le r\le3}
 \frac{\|D_\theta^r f_\theta(x)\|}{p_{G_*}(x)}
 \le C(1+\|x\|^3)e^{C\|x\|},\qquad
 E_*\!\left[\{(1+\|X\|^3)e^{C\|X\|}\}^{p}\right]<\infty\quad(p<\infty).
\]
Lemma~\ref{lem:ef-kernelass} verifies the kernel assumptions, and Proposition~\ref{prop:efa-reparam} transfers them to mean coordinates. The map $\theta\mapsto\Sigma\theta$ is a bijection on coupling sets, so
\[
 \inf_{\gamma\in\Pi(G_\theta,H_\theta)}
 \int\|\Sigma(\theta-\theta')\|^2\,d\gamma
 =W_2^2(\Sigma_\#G_\theta,\Sigma_\#H_\theta).
\]

\subsection{Gaussian model and regime results}\label{app:gaussian-specialization}

This subsection computes the scalar constants and the process of the sparse, dense and critical limits of Sections~\ref{sec:ef-sparse}--\ref{sec:ef-critical} in the two-component Gaussian model. The Hermite representation gives an explicit covariance kernel and transportation functional. For a general common component prior the critical penalty is $\log\{\pi(\theta_0)/\pi(\eta)\}$ after standardization. The centered truncated Gaussian family additionally permits explicit count-ordering calculations.

\paragraph{The model.} The observations are independent $N(\theta_0,\sigma^2)$ with $\sigma>0$ known, two components $N(\vartheta_j,\sigma^2)$ with $\vartheta_j\in\Theta=[\theta_-,\theta_+]$ are fitted, $\theta_0\in(\theta_-,\theta_+)$, the weight prior is $\operatorname{Beta}(\phi_0,\phi_0)$, and the component prior $\pi$ is any prior of Section~\ref{sec:model}. This is Section~\ref{sec:ef-setting} with $d=1$, $k=2$, $k_*=1$ and $\kappa=1$. The affine standardization and its ELBO, density and transport identities are justified in Equation~\eqref{eq:gaussian-standardization} below. We therefore take $\sigma=1$ and $\theta_0=0$, with a general interval $\Theta\ni0$ and a general prior $\pi$. Put $M_\Theta=\max(|\theta_-|,\theta_+)$ and
\[
\ell_\pi(\theta)=\log\pi(\theta)+\tfrac12\log(2\pi),\qquad\pen(\eta)=\ell_\pi(0)-\ell_\pi(\eta)=\log\frac{\pi(0)}{\pi(\eta)} .
\]
The running example is the centered truncated Gaussian prior on $\Theta=[-M,M]$,
\[
\pi_{\tau,M}(\mu)=\frac{\tau^{-1}\varphi(\mu/\tau)}{\zeta_{M,\tau}}\mathbf 1\{|\mu|\le M\},\qquad\zeta_{M,\tau}=2\Phi(M/\tau)-1,
\]
for which $\ell_\pi(0)=-\log\tau-\log\zeta_{M,\tau}$ and $\pen(\eta)=\eta^2/(2\tau^2)$. Here $\ell_\pi=a_\pi$, since $\nabla^2A=1$. Throughout, $Z_1\sim N(0,1)$ and $Z_2\sim N(0,2)$ are independent, with finite-sample versions $Z_{1n}=\sqrt n\bar X_n$ and $Z_{2n}=n^{-1/2}\sum_i(X_i^2-1)$.

For a responsibility vector $r$, write
\begin{align*}
 N_1&=\sum_ir_i,& N_2&=n-N_1,&
 S_1&=\sum_ir_iX_i,& S_2&=n\bar X_n-S_1,\\
 t_j&=S_j/N_j\ (N_j>0),&&&
 \eta_j&=\operatorname{proj}_\Theta(t_j),
\end{align*}
taking $\eta_j=0$ at zero counts. Thus $t_j$ is the complete-data mean and $\eta_j$ its projection onto $\Theta$ (equal to $\mu_M(N_j,S_j)$ for the centered model), and $G_r^\circ=\sum_jw_j^\circ\delta_{\eta_j}$ with $w_j^\circ=N_j/n$. With $\varphi$ the standard normal density, put $h_{n,G}=\sqrt n(p_G-\varphi)/\varphi$ and $h_r=h_{n,G_r^\circ}$. The objective $\mathcal L_n$ is the exact profiled ELBO~\eqref{eq:exactPELBO}.

For a probability measure $G$ on $\Theta$, put $h_G=(p_G-p_{G_*})/p_{G_*}$. Integrating the first two centered Gaussian moments gives
\begin{equation}\label{eq:gaussian-moment-identities}
\ip{h_G}{x}=\int u\,dG(u),\qquad\ip{h_G}{x^2-1}=\int u^2\,dG(u)=W_2^2(G,\delta_0),
\end{equation}
and, since $\norm{x^2-1}_*=\sqrt2$,
\begin{equation}\label{eq:gaussian-transport-lipschitz}
\bigl|W_2^2(G,\delta_0)-W_2^2(H,\delta_0)\bigr|\le\sqrt2\,\rho_*(G,H).
\end{equation}
A root-$n$ density limit therefore determines the first-order transportation limit through $h\mapsto\ip h{x^2-1}$. Where this functional vanishes, as on the regular tangent space, the finer $nW_2^2$ law needs additional information.

\appendixtoolheading{The centered component profile}
The centered profile and Hermite representation below give the count constant
and Gaussian process used in the regime and posterior results.
Throughout the Gaussian lemmas, $\lambda=\tau^{-2}$ denotes the prior precision, and $\pi_{\tau,M}(\mu)=e^{-\lambda\mu^2/2}/J_M(\lambda)$ on $[-M,M]$, where $J_M(a)=\int_{-M}^Me^{-au^2/2}\,du$. Recall $\mathcal Z_{M,\tau}(N,S)=\int_{-M}^M\exp\Bigl(S\mu-\frac N2\mu^2\Bigr)\pi_{\tau,M}(\mu)\,d\mu$.
For fixed $(N,S)$, $q_{N,S}$ denotes the normalized integrand, that is, the coordinate-optimal location factor. It is a $N(S/A,A^{-1})$ density truncated to $[-M,M]$, with $A=N+\lambda$. Its mean is
\begin{equation}\label{eq:factor-mean-derivative}
a(N,S):=\E_{q_{N,S}}\mu=\partial_S\log\mathcal Z_{M,\tau}(N,S),
\qquad
\partial_S a(N,S)=\operatorname{Var}_{q_{N,S}}(\mu).
\end{equation}

\begin{lemma}[Location centering and the limiting count constant]\label{lem:centered-profile}
For $m\ge0$ and $t\in\R$ define $F_m(t)=\log\mathcal Z_{M,\tau}(m,mt)-\frac m2t^2$.
For $m>0$, $F_m$ is even and
\begin{equation}\label{eq:profile-curvature}
F_m''(t)\le-\frac{m\lambda}{m+\lambda}<0\qquad\text{for all }t,
\end{equation}
so its unique maximizer is $t=0$; moreover $F_m(0)-F_m(t)\ge\frac{m\lambda}{2(m+\lambda)}t^2$. For every feasible $(N,S)$,
\begin{equation}\label{eq:variance-bound}
\operatorname{Var}_{q_{N,S}}(\mu)\le\frac1{N+\lambda} .
\end{equation}
For $m=0$, $F_0\equiv0$. The map $m\mapsto K_m(M,\tau)$ of Equation~\eqref{eq:Km} is continuous on $[0,\infty)$, satisfies $K_m\to K_\infty(M,\tau)$ as $m\to\infty$, and has finite supremum $K_{\rm bd}$. If $K_{\rm bd}>K_\infty$, the supremum is attained at a finite count.
\end{lemma}

\begin{proof}
Write $A=N+\lambda$ and $a=E_{q_{N,S}}\mu$. For every $N\ge0$ and $S\in\mathbb R$, integration by parts gives
\begin{align*}
 -A\operatorname{Var}_{q_{N,S}}(\mu)
 &=\int_{-M}^M(\mu-a)q'_{N,S}(\mu)\,d\mu\\
 &=(M-a)q_{N,S}(M)+(M+a)q_{N,S}(-M)-1\ge-1.
\end{align*}
This proves~\eqref{eq:variance-bound}, including zero counts and every real tilt needed in Lemma~\ref{lem:subgaussian-factor}.

Completing the square and using the even prior,
\[
 F_m(t)=\log\int_{-M}^M e^{-m(\mu-t)^2/2}\pi_{\tau,M}(\mu)\,d\mu
 =F_m(-t),\qquad F_0\equiv0.
\]
Bounded support permits differentiation. For $m>0$,
\begin{align*}
 F_m'(t)&=m\{E_{q_{m,mt}}\mu-t\},\qquad F_m'(0)=0,\\
 F_m''(t)&=-m+m^2\operatorname{Var}_{q_{m,mt}}(\mu)
 \le-\frac{m\lambda}{m+\lambda},\\
 F_m(0)-F_m(t)&=-t^2\int_0^1(1-u)F_m''(ut)\,du
 \ge\frac{m\lambda}{2(m+\lambda)}t^2.
\end{align*}
Thus zero is the unique maximizer.

Dominated convergence and $0\log0=0$ give continuity of $K_m$ at every finite count. For the Gaussian kernel $a_\pi=\ell_\pi$, and the centered prior has $\min_\Theta\pen=0$. Proposition~\ref{prop:gc-criticalaux} therefore gives
\[
 K_m\longrightarrow K_\infty
 =\tfrac12\log(2\pi)-2\log\tau-2\log\zeta_{M,\tau}.
\]
Continuity and the finite tail limit imply $K_{\rm bd}<\infty$. If $K_{\rm bd}>K_\infty$, choose $m_0$ such that
\[
 \sup_{m>m_0}K_m<\tfrac12(K_{\rm bd}+K_\infty)<K_{\rm bd}
 \quad\Longrightarrow\quad K_{\rm bd}=\max_{m\in[0,m_0]}K_m.
\]
\end{proof}

\Needspace{10\baselineskip}
\appendixtoolheading{A series representation of the critical Gaussian process}

With the factor constants fixed, we express the critical score process in independent Hermite coordinates.

\begin{lemma}[Hermite representation of the critical process]\label{lem:hermite-process}
Let $H_j$ be the probabilists' Hermite polynomials, $e^{tx-t^2/2}=\sum_{j\ge0}H_j(x)t^j/j!$, and let $(\xi_j)_{j\ge1}$ be independent $N(0,1)$ variables. The critical process has the version
\begin{equation}\label{eq:critical-series}
\widetilde W(\eta)=\sum_{j=2}^\infty\frac{\eta^j}{\sqrt{j!}}\,\xi_j,\qquad Z_1=\xi_1,\quad Z_2=\sqrt2\,\xi_2,
\end{equation}
and the series converges absolutely and uniformly on $[-M,M]$ almost surely. The normalized process $Y(\eta)=\widetilde W(\eta)/\sqrt{v(\eta)}$, with $Y(0)=\xi_2$, is continuous on $[-M,M]$. For $J\ge2$, let $Y_J(\eta)=\sum_{j=2}^J\eta^j\xi_j/\{\sqrt{j!}\sqrt{v(\eta)}\}$, with $Y_J(0)=\xi_2$. Then
\begin{equation}\label{eq:critical-series-error}
\E\sup_{|\eta|\le M}|Y(\eta)-Y_J(\eta)|\le\frac2{\sqrt\pi}\sum_{j>J}\frac{M^{j-2}}{\sqrt{j!}}\longrightarrow0 .
\end{equation}
\end{lemma}

\begin{proof}
For $X\sim N(0,1)$, $\E\{e^{tX-t^2/2}e^{sX-s^2/2}\}=e^{ts}$. Comparing coefficients of $t^js^\ell$ gives $P_*(H_jH_\ell)=j!\,\mathbf1\{j=\ell\}$.
Since $H_0=1$ and $H_1(x)=x$,
\[
g_\eta=e^{\eta x-\eta^2/2}-1-\eta x=\sum_{j=2}^\infty\frac{\eta^j}{j!}H_j\quad\text{in }L^2(P_*),
\qquad
v(\eta)=\norm{g_\eta}_*^2=\sum_{j=2}^\infty\frac{\eta^{2j}}{j!}=e^{\eta^2}-1-\eta^2 .
\]
Put $\xi_j=\W(H_j/\sqrt{j!})$. These are independent standard normal variables, because the $H_j/\sqrt{j!}$ are orthonormal, and linearity of $\W$ gives~\eqref{eq:critical-series}, with $Z_1=\W(H_1)=\xi_1$ and $Z_2=\W(H_2)=\sqrt2\,\xi_2$.

Since $\E|\xi_j|=\sqrt{2/\pi}$,
\[
\E\sum_{j\ge2}\frac{M^j|\xi_j|}{\sqrt{j!}}=\sqrt{\frac2\pi}\sum_{j\ge2}\frac{M^j}{\sqrt{j!}}<\infty,
\]
so the series converges absolutely and uniformly on $[-M,M]$ almost surely. For $\eta\ne0$,
\[
Y(\eta)=\frac{\mathcal N(\eta)}{\mathcal D(\eta)},\qquad
\mathcal N(\eta)=\sum_{j\ge2}\frac{\eta^{j-2}\xi_j}{\sqrt{j!}},\qquad
\mathcal D(\eta)=\Bigl(\sum_{j\ge2}\frac{\eta^{2j-4}}{j!}\Bigr)^{1/2}\ge\frac1{\sqrt2}.
\]
Both $\mathcal N$ and $\mathcal D$ are continuous on $[-M,M]$, with $\mathcal N(0)=\xi_2/\sqrt2$ and $\mathcal D(0)=1/\sqrt2$. Hence $Y$ extends continuously with $Y(0)=\xi_2$ and $Z_2=\sqrt2\,\xi_2$.

Since $Y-Y_J=\sum_{j>J}\eta^{j-2}\xi_j/\{\sqrt{j!}\,\mathcal D(\eta)\}$ and $\mathcal D\ge1/\sqrt2$,
\[
\E\sup_{|\eta|\le M}|Y(\eta)-Y_J(\eta)|\le\sqrt2\sum_{j>J}\frac{M^{j-2}\E|\xi_j|}{\sqrt{j!}}=\frac2{\sqrt\pi}\sum_{j>J}\frac{M^{j-2}}{\sqrt{j!}},
\]
which tends to zero as the tail of a convergent series.
\end{proof}

\paragraph{The sparse regime.} Let $0<\phi_0<1$. Here $A(\theta)=\theta^2/2$ and $D_A(\theta,a)=(\theta-a)^2/2$, so the count profile of Section~\ref{sec:ef-sparse} takes the following form. For $m>0$ and $t\in\R$ let $F_m(t)=\log\int_\Theta e^{-m(\theta-t)^2/2}\pi(\theta)\,d\theta$, with $F_0\equiv0$,
and
\begin{equation}\label{eq:sparse-count-profile}
\Psi_\pi(m)=\log\Gamma(m+\phi_0)-m\log m+m+\max_tF_m(t),\qquad\cM_\pi=\argmax_{m\ge0}\Psi_\pi(m).
\end{equation}
For $m>0$, define the factor and its mean by
\[
 q_{N,S}(d\theta)=\frac{e^{S\theta-N\theta^2/2}\pi(\theta)\,d\theta}
                         {\int_\Theta e^{Su-Nu^2/2}\pi(u)\,du},
 \qquad a(N,S)=\int_\Theta\theta\,q_{N,S}(d\theta).
\]
Lemma~\ref{lem:ge-location-profile} gives
\[
 \arg\max_{t\in\mathbb R}F_m(t)\subset\Theta,\qquad
 F_m'(t)=m\{a(m,mt)-t\},\qquad
 t\in\arg\max F_m\ \Longrightarrow\ a(m,mt)=t.
\]
For log-concave $\pi$, Pr\'ekopa's theorem gives concavity, and
Lemma~\ref{lem:gc-unique} supplies uniqueness. With symmetry about zero,
\[
 \arg\max F_m=\{t^*(m)\},\qquad F_m(t)=F_m(-t)
 \quad\Longrightarrow\quad t^*(m)=0.
\]
For $\pi_{\tau,M}$, put $\lambda=\tau^{-2}$ and
$J_M(a)=\int_{-M}^Me^{-au^2/2}\,du$. Lemma~\ref{lem:centered-profile} yields
\[
 \max_tF_m(t)=F_m(0)
 =\log\frac{J_M(m+\lambda)}{J_M(\lambda)},\qquad
 \Psi_\pi(m)=\Psi_{\phi_0,\lambda,M}(m)-\log J_M(\lambda),
\]
where $\Psi_{\phi_0,\lambda,M}(m)=\log\Gamma(m+\phi_0)-m\log m+m+\log J_M(m+\lambda)$.
We write
\begin{equation}\label{eq:sparse-count-set}
\cM_{\phi_0,\lambda,M}=\argmax_{m\ge0}\Psi_{\phi_0,\lambda,M}(m),\qquad D_{\phi_0,\lambda,M}=\tfrac12\log(2\pi)-2\log J_M(\lambda)-\log \mathrm{Beta}(\phi_0,\phi_0),
\end{equation}
so that $\cM_{\phi_0,\lambda,M}=\cM_\pi$ and $D_{\phi_0,\lambda,M}+\max\Psi_{\phi_0,\lambda,M}=D_\pi^\circ+\max\Psi_\pi$ for $\pi=\pi_{\tau,M}$, with $D_\pi^\circ$ as in Proposition~\ref{prop:sparse-count}. For $\pi_{\tau,M}$ the normalizer of a location factor is $\mathcal Z_{M,\tau}(N,S)=\int_\Theta e^{S\mu-N\mu^2/2}\pi_{\tau,M}(\mu)\,d\mu$, given in closed form in~\eqref{eq:ZMclosed}.

\begin{proposition}[Selection of the bounded effective count]\label{prop:sparse-count}
Let $0<\phi_0<1$ and $D_\pi^\circ=\ell_\pi(0)-\log \mathrm{Beta}(\phi_0,\phi_0)$. The set $\cM_\pi$ is a nonempty compact subset of $(0,\infty)$,
\begin{equation}\label{eq:sparse-count-concentration}
\dist(\widehat m_n,\cM_\pi)\xrightarrow{P}0,
\end{equation}
and
\begin{equation}\label{eq:sparse-elbo-limit}
\sup_r\cL_n(r)-\ell_n(G_*)+\Bigl(\phi_0+\frac12\Bigr)\log n=\frac12Z_{1n}^2+D_\pi^\circ+\max_{m\ge0}\Psi_\pi(m)+o_P(1).
\end{equation}

\end{proposition}

\begin{proof}
\emph{General prior.}
For a law $Q$ with mean $t$, Gibbs' inequality gives
\[
 -\KL(Q\Vert\pi)-\tfrac m2\operatorname{Var}_Q(\theta)
 =-\KL(Q\Vert\pi)-\tfrac m2 E_Q(\theta-t)^2\le F_m(t).
\]
At $t\in\argmax F_m$ and $m>0$, Lemma~\ref{lem:ge-location-profile} gives $Q_{m,t}(d\theta)=e^{-m(\theta-t)^2/2-F_m(t)}\pi(\theta)\,d\theta$ and $E_{Q_{m,t}}\theta=t$.
This law attains equality. At $m=0$, $Q=\pi$ attains value zero. Hence the functional of Theorem~\ref{thm:ef-sparse-counts} and its constants specialize to $R(m)=\max_tF_m(t)$ and $\ell_\pi(0)+\log\Gamma(2\phi_0)-2\log\Gamma(\phi_0)=D_\pi^\circ$.
That theorem gives compact positive maximizing counts, concentration and the value expansion.

For the centered prior the constant substitution is $D_\pi^\circ+\Psi_\pi(m)=D_{\phi_0,\lambda,M}+\Psi_{\phi_0,\lambda,M}(m)$.
Write $\Psi=\Psi_{\phi_0,\lambda,M}$ and $\mathcal M=\mathcal M_{\phi_0,\lambda,M}$. Positivity of $J_M(m+\lambda)$ and analyticity of $J_M$ and $\Gamma$ on this domain give
\[
 \Psi\text{ real analytic on }(0,\infty),\qquad
 \Psi(m)=(\phi_0-1)\log m+O(1)\to-\infty.
\]
Thus $\Psi$ is nonconstant and the zeros of $\Psi'$ are isolated. The general count theorem supplies the compact containment needed here:
\[
 \mathcal M\subset[a,b]\subset(0,\infty),\qquad
 \mathcal M\subset\{m:\Psi'(m)=0\}
 \quad\Longrightarrow\quad |\mathcal M|<\infty.
\]

If the maximizing set is a singleton, count concentration gives convergence to that count; no uniqueness assumption is needed for concentration on the compact maximizing set.
\end{proof}

\begin{theorem}[Sparse limits]\label{thm:explicitsparse}
Let $0<\phi_0<1$. Then $\sqrt n\,h_{\widehat G_n^{\rm VI}}\weakto Z_1x$ in $L^2(P_*)$. Suppose $\cM_\pi=\{m^*\}$ and $\argmax F_{m^*}=\{t^*\}$; the second condition holds whenever $\pi$ is log-concave. Then $\widehat m_n\to m^*$, $n\bar w_{n,\rm red}\to\phi_0+m^*$ and $\bar\vartheta_{n,\rm red}\to t^*$ in probability, and
\[
nW_2^2(\widehat G_n^{\rm VI},\delta_0)\weakto Z_1^2+(\phi_0+m^*)(t^*)^2,\qquad\sqrt n\,W_2(\widehat G_n^{\rm VI},\delta_0)\weakto\bigl\{Z_1^2+(\phi_0+m^*)(t^*)^2\bigr\}^{1/2}.
\]
For a log-concave prior symmetric about the truth, such as $\pi_{\tau,M}$, every selected redundant mean equals the truth and the limits are $Z_1^2$ and $|Z_1|$, without count uniqueness. In the original coordinates the two limits are multiplied by $\sigma^2$ and $\sigma$.
\end{theorem}

\begin{proof}
Theorem~\ref{thm:ef-sparse-law} with $S=x$ and $I=1$ gives the density limit. Under unique count and location selection, Theorem~\ref{thm:ef-sparse-counts} and equality in the Gibbs bound give $(\widehat m_n,\bar\vartheta_{n,\rm red})\to_P(m^*,t^*)$ and $n\bar w_{n,\rm red}\to_P\phi_0+m^*$.
Lemma~\ref{lem:ge-location-profile} identifies the selected factor mean as $t^*$. The active-score expansion of Theorem~\ref{thm:ef-sparse-finer} gives the joint limit
\[
 (\sqrt n\bar\vartheta_{n,\rm act},\widehat m_n,
       \bar\vartheta_{n,\rm red},n\bar w_{n,\rm red})
 \Rightarrow(Z_1,m^*,t^*,\phi_0+m^*).
\]
The one-point identity then yields
\[
 nW_2^2(\widehat G_n^{\rm VI},\delta_0)
 =\bar w_{n,\rm act}(\sqrt n\bar\vartheta_{n,\rm act})^2
    +n\bar w_{n,\rm red}\bar\vartheta_{n,\rm red}^2
 \Rightarrow Z_1^2+(\phi_0+m^*)(t^*)^2=:L.
\]
For a symmetric log-concave prior, the scalar Gaussian specialization in the proof of Theorem~\ref{thm:ef-sparse-finer} gives $L=Z_1^2$ for the full sequence, including count ties, without an independence assumption. The square-root map and Equation~\eqref{eq:gaussian-standardization} give, in the original coordinates, $nW_2^2\Rightarrow\sigma^2L, \sqrt nW_2\Rightarrow\sigma\sqrt L$.
\end{proof}

Without reflection symmetry the selected center may still equal the truth; asymmetry alone does not force $t^*\ne0$.

\paragraph{The dense regime.}\label{sec:dense} Let $\phi_0>1$. For responsibilities with both counts positive, write $s_n=N_1/n$, $\mu^\circ_{jn}=S_j/N_j$ with $S_j=\sum_ir_{ij}X_i$, and $C_n^\circ=\sqrt n\,s_n(1-s_n)(\mu^\circ_{1n}-\mu^\circ_{2n})^2$. Since $s_n\mu^\circ_{1n}+(1-s_n)\mu^\circ_{2n}=\bar X_n$, the ordinary location coordinate is already profiled. For $s\in(0,1)$, $C\ge0$ and $\delta_n\downarrow0$ slowly, let
\begin{equation}\label{eq:densefiber}
\Lambda_{n,>}(s,C)=\sup\bigl\{\cL_n(r):|s_n-s|\le\delta_n,\ |C_n^\circ-C|\le\delta_n\bigr\},
\end{equation}
and
\begin{equation}\label{eq:Kphis}
K_{\phi_0,\pi}(s)=\tfrac12\log(2\pi)+2\ell_\pi(0)-\log \mathrm{Beta}(\phi_0,\phi_0)+(\phi_0-1)\log\{s(1-s)\}.
\end{equation}
For $\pi_{\tau,M}$ we write $K_{\phi_0,\tau,M}=K_{\phi_0,\pi}$.

\begin{theorem}[Dense profile and limits]\label{thm:explicitdense}
Let $\phi_0>1$, and fix $0<\varepsilon<\frac12$ and $L<\infty$. Uniformly for $s\in[\varepsilon,1-\varepsilon]$ and $C\in[0,L]$,
\begin{equation}\label{eq:densePELBO}
\Lambda_{n,>}(s,C)-\ell_n(G_*)+\frac32\log n=\frac12Z_{1n}^2+\frac C2Z_{2n}-\frac14C^2+K_{\phi_0,\pi}(s)+o_P(1).
\end{equation}
The global optimizer satisfies $\widehat s_n\to\frac12$ and $\widehat C_n^\circ-(Z_{2n})_+\to0$ in probability, and
\begin{equation}\label{eq:densehlimit}
\sqrt n\,h_{\widehat G_n^{\rm VI}}\weakto Z_1x+\frac{(Z_2)_+}2(x^2-1),
\end{equation}
and
\[
\sqrt n\,W_2^2(\widehat G_n^{\rm VI},\delta_0)\weakto(Z_2)_+,\qquad n^{1/4}W_2(\widehat G_n^{\rm VI},\delta_0)\weakto\{(Z_2)_+\}^{1/2}.
\]
These limits do not depend on the component prior.
The profile expansion~\eqref{eq:densePELBO} itself holds for every $\phi_0>0$. For $\phi_0>1$ we in fact have the stronger sample-based conclusion $\left\|\sqrt n\,h_{\widehat G_n^{\rm VI}}-Z_{1n}x-\tfrac12(Z_{2n})_+(x^2-1)\right\|_*=o_P(1)$.
\end{theorem}

\begin{proof}
\step{Step 1: The constrained profile.}
Write $Q_n(s,C)=\tfrac12Z_{1n}^2+\tfrac C2Z_{2n}-\tfrac{C^2}4+K_{\phi_0,\pi}(s)$.
Apply Lemma~\ref{lem:ge-dense-profile} on $[\varepsilon/2,1-\varepsilon/2]\times[0,L+1]$. Its upper bound and exact-target recovery yield, uniformly on the original compact set,
\begin{align*}
 Q_n(s,C)+o_P(1)
 &\le\Lambda_{n,>}(s,C)-\ell_n(G_*)+\tfrac32\log n\\
 &\le\sup_{\substack{|s'-s|\le\delta_n\\|C'-C|\le\delta_n}}Q_n(s',C')+o_P(1),\\
 \sup_{\substack{|s'-s|\le\delta_n\\|C'-C|\le\delta_n}}
 |Q_n(s',C')-Q_n(s,C)|
 &\le O_P(1)\delta_n=o_P(1).
\end{align*}
The last bound uses $|Z_{2n}|=O_P(1)$ and the bounded derivatives of $K_{\phi_0,\pi}$ on this compact set. This proves~\eqref{eq:densePELBO} for every $\phi_0>0$.

\step{Step 2: Selection of weight and split.}
For each $\epsilon>0$, Theorem~\ref{thm:ef-main}(d) supplies $\varepsilon>0$ such that, for large $n$, $\Pr\{\widehat s_n\in[\varepsilon,1-\varepsilon]\}\ge1-\epsilon$.
On this event intersected with $\{\sqrt n\rho(G_{\widehat r_n}^\circ)\le R\}$, Lemma~\ref{lem:hermite-tangent} gives
\begin{align*}
 \sqrt n\sum_jw_j^\circ\eta_j^2&\le\sqrt2R,\qquad
 \max_j|\eta_j|^2\le\frac{\sqrt2R}{\varepsilon\sqrt n},\\
 \eta_j&\in\operatorname{int}\Theta,\qquad\eta_j=t_j
                  \quad(n\text{ sufficiently large}),\\
 \widehat C_n^\circ
 &=\sqrt n(\mathsf m_2-\mathsf m_1^2)(G_{\widehat r_n}^\circ)
 \le\sqrt2R.
\end{align*}
Thus there is $L$ with $\Pp(\widehat r_n\in\mathcal D_n)\ge1-2\epsilon$. On this event,~\eqref{eq:dense-upper} at $\widehat r_n$ and $\mathcal L_n(\widehat r_n)\ge\mathcal L_n(r^{1/2,(Z_{2n})_+\wedge L})$ give
\begin{equation}\label{eq:dense-selection}
-(\phi_0-1)\log\{4\widehat s_n(1-\widehat s_n)\}+\frac14\bigl\{\widehat C_n^\circ-(Z_{2n})_+\bigr\}^2+\frac12(Z_{2n})_-\widehat C_n^\circ\le o_P(1)+\mathbf 1\{(Z_{2n})_+>L\}\,O_P(1).
\end{equation}
Here the two gaps are
\begin{align*}
 \tfrac14z_+^2-\tfrac12Cz+\tfrac14C^2
 &=\tfrac14(C-z_+)^2+\tfrac12z_-C,\\
 K_{\phi_0,\pi}(\tfrac12)-K_{\phi_0,\pi}(s)
 &=-(\phi_0-1)\log\{4s(1-s)\}\\
 &\ge4(\phi_0-1)(s-\tfrac12)^2.
\end{align*}
All three terms in~\eqref{eq:dense-selection} are nonnegative. First take $n\to\infty$, then enlarge $L$ and remove the localization event. Thus $\widehat s_n\xrightarrow{P}\tfrac12$ and $\widehat C_n^\circ-(Z_{2n})_+\xrightarrow{P}0$.

\step{Step 3: Density and transportation.}
Equation~\eqref{eq:dense-tangent}, Step~2 and Lemma~\ref{lem:ee-bridge} give
\[
 \bigl\|\widehat h_n^{\rm VI}-Z_{1n}x-\tfrac12(Z_{2n})_+(x^2-1)\bigr\|_*
 \le \|\widehat h_n^{\rm VI}-h_{\widehat r_n}\|_*
 +\bigl\|h_{\widehat r_n}-Z_{1n}x-\tfrac12(Z_{2n})_+(x^2-1)\bigr\|_*
 =o_P(1).
\]
This is the asserted sample-based approximation. The ordinary weak density
and transport limits follow directly from Theorem~\ref{thm:ef-dense-law}
and Corollary~\ref{cor:ef-dense-gauss} at $d=1$, $k=2$ and unit variance.
\end{proof}

The profile expansion~\eqref{eq:densePELBO}, over the weight fraction and the split coordinate, refines Theorem~\ref{thm:ef-dense-law} in this model and is used in Section~\ref{sec:optimization-error}.

The empirical concentration of the smaller fitted weight near $1/2$ is examined in Appendix~\ref{sec:app-dense-balance}.

\paragraph{The critical regime.} Let $\phi_0=1$, so that the count-dependent logarithms cancel. Three candidate directions compete: a location shift, a local split, and vanishing mass at a nonlocal location $\eta$. Their constants are
\begin{equation}\label{eq:Kinfty}
K_\infty=\tfrac12\log(2\pi)+2\ell_\pi(0),
\end{equation}
\begin{equation}\label{eq:Km}
K_m=\ell_\pi(0)+\log\Gamma(m+1)-m\log m+m+\max_tF_m(t),\qquad m\ge0,
\end{equation}
\begin{equation}\label{eq:Kbd}
K_{\rm bd}=\sup_{m\ge0}K_m,\qquad\Delta=K_{\rm bd}-K_\infty .
\end{equation}
The map $m\mapsto K_m$ is continuous and $\lim_{m\to\infty}K_m=K_\infty-\min_\Theta\pen$. Hence $\Delta\ge-\min_\Theta\pen\ge0$ and $\Delta+\pen\ge0$ on $\Theta$. For $\pi_{\tau,M}$, $\min\pen=0$, and these are the constants $K_\infty(M,\tau)$, $K_m(M,\tau)$ and $\Delta_{M,\tau}$.

For $\eta\ne0$ let $r_\eta(x)=e^{\eta x-\eta^2/2}$, $g_\eta=r_\eta-1-\eta x$ and $v(\eta)=\norm{g_\eta}_*^2=e^{\eta^2}-1-\eta^2$, and put
\begin{equation}\label{eq:normalizedcritical}
u_\eta=\frac{g_\eta}{\sqrt{v(\eta)}}\quad(\eta\ne0),\qquad u_0=\frac{x^2-1}{\sqrt2}.
\end{equation}
Gaussian moments and the Hermite expansion of Lemma~\ref{lem:hermite-process} give
\[
 \|u_\eta\|_*=1,\qquad\langle u_\eta,x\rangle_*=0,\qquad
 \|u_\eta-u_0\|_*\to0\quad(\eta\to0).
\]
The rank-one label budget identifies the tangent set and its branches as
\[
 \T_2=\{zx+au_\eta:z\in\mathbb R,\ a\ge0,\ \eta\in\Theta\},\qquad
 \begin{array}{c|c}
 a=0&\text{regular}\\
 a>0,\ \eta=0&\text{local split}\\
 a>0,\ \eta\ne0&\text{nonlocal atom}.
 \end{array}
\]
For the isonormal process of Section~\ref{sec:likgeom}, set
\[
 Z_1=\W(x),\qquad Y(\eta)=\W(u_\eta),\qquad
 Y\in C(\Theta),\quad Y(0)=\W(H_2)/\sqrt2=Z_2/\sqrt2,
\]
using the continuous version of Lemma~\ref{lem:hermite-process}. Define
\begin{equation}\label{eq:criticalS}
\mathcal S_\pi=\sup_{\eta\in\Theta}\Bigl\{\frac{(Y(\eta)_+)^2}2-\pen(\eta)\Bigr\}.
\end{equation}
Define the critical penalty and criterion
\begin{equation}\label{eq:criticalpenalty}
\mathfrak P_\pi(zx+au_\eta)=\begin{cases}0,&a=0,\\\Delta+\pen(\eta),&a>0,\end{cases}\qquad
Q_\pi(h)=\W(h)-\frac12\norm h_*^2-\mathfrak P_\pi(h),\quad h\in\T_2 .
\end{equation}
Nonnegativity and lower semicontinuity of this penalty are verified in
\hyperref[par:ge-critical-constants]{the critical-constant calculation below}.
Lemma~\ref{lem:gaussian-argmax} then gives the almost-sure unique maximizer
$H_\pi=\arg\max_{h\in\T_2}Q_\pi(h)$. Orthogonality separates the criterion:
\[
 Q_\pi(zx+au_\eta)
 =zZ_1-z^2/2+
 \begin{cases}0,&a=0,\\
 aY(\eta)-a^2/2-\Delta-\operatorname{pen}(\eta),&a>0.
 \end{cases}
\]
Since $\arg\max_z(zZ_1-z^2/2)=Z_1$ and
$\sup_{a>0}(aY-a^2/2)=Y_+^2/2$, adding $K_{\rm bd}$ after removing
$Z_1^2/2$ gives the branch suprema
\[
 \begin{array}{c|c}
 a=0&K_{\rm bd}\\
 a>0,\ \eta\ne0&K_\infty+Y(\eta)_+^2/2-\operatorname{pen}(\eta)\\
 a>0,\ \eta=0&K_\infty+(Z_2)_+^2/4.
 \end{array}
\]
When $Y(\eta)\le0$, the positive-amplitude supremum is approached at zero and is a supremum rather than a maximum; Step~2 of the proof below uses it only as a supremum.

Theorem~\ref{thm:explicitcritical} is the case $d=1$, $k=2$ of Theorem~\ref{thm:ef-critical-law}, written in the Hermite coordinates of this model.

\begin{theorem}[Critical profile and weak limits]\label{thm:explicitcritical}
Let $\phi_0=1$. Then
\begin{equation}\label{eq:criticalvalue}
\sup_r\cL_n(r)-\ell_n(G_*)+\frac32\log n\weakto\frac12Z_1^2+\max\{K_{\rm bd},K_\infty+\mathcal S_\pi\},
\end{equation}
\begin{equation}\label{eq:criticaltangentlimit}
\sqrt n\,h_{\widehat G_n^{\rm VI}}\weakto H_\pi\qquad\text{in }L^2(P_*),
\end{equation}
and
\begin{equation}\label{eq:criticalWlimit}
\sqrt n\,W_2^2(\widehat G_n^{\rm VI},\delta_0)\weakto\Omega(H_\pi),\qquad\Omega(zx+au_\eta)=a\,b(\eta),\quad b(\eta)=\frac{\eta^2}{\sqrt{e^{\eta^2}-1-\eta^2}}\ (\eta\ne0),\quad b(0)=\sqrt2 .
\end{equation}
\end{theorem}

\begin{proof}
\step{Step 1: Constants and the selected density.}
The Gaussian kernel has $a_\pi=\ell_\pi$ and $\kappa=1$. With $d=1,k=2$, the constants in Theorem~\ref{thm:ef-critical-law} satisfy
\[
 \ell_\pi(0)+B_{\rm crit}=K_{\rm bd},\qquad
 \mathfrak P_\pi(zx+au_\eta)=
 \begin{cases}0,&a=0,\\ \Delta+\pen(\eta),&a>0.\end{cases}
\]
That theorem therefore gives the unique density limit and its joint transportation law. The scalar basis and loss are $u_0=H_2/\sqrt2$, $b(\eta)=\eta^2/\sqrt{v(\eta)}$ ($\eta\ne0$), and $b(0)=\sqrt2$.
\step{Step 2: The optimal value.}
By Lemma~\ref{lem:efa-reduction}, $\sup_r\mathcal L_n(r)=\sup_q\operatorname{ELBO}_n(q)$. With $k=2$, $\kappa=1$, $\Gamma(2)=\Gamma(1)=1$ and $\ell_\pi(0)+B_{\rm crit}=K_{\rm bd}$, the centering of Theorem~\ref{thm:ef-critical-law} is $\ell_n(G_*)-\tfrac32\log n+K_{\rm bd}$, and its value statement gives
\[
 \sup_r\mathcal L_n(r)-\ell_n(G_*)+\tfrac32\log n\weakto K_{\rm bd}+\sup_{h\in\T_2}Q_\pi(h).
\]
The branch suprema calculated above give $\sup_{h\in\T_2}Q_\pi(h)=\tfrac12Z_1^2+\max\{0,\mathcal S_\pi-\Delta\}$.
Since $K_{\rm bd}-\Delta=K_\infty$, the limit equals $\tfrac12Z_1^2+\max\{K_{\rm bd},K_\infty+\mathcal S_\pi\}$, which is~\eqref{eq:criticalvalue}.
\end{proof}

\begin{corollary}[Positive probability of zero limiting loss]\label{cor:critical-atom}
The regular coordinate of $H_\pi$ is $Z_1$ and is independent of the selected singular direction. Moreover,
\begin{equation}\label{eq:critical-atom}
\Pp\{\Omega(H_\pi)=0\}=\Pp\{\mathcal S_\pi\le\Delta\}\in\bigl(0,\Phi(\sqrt{2\Delta})\bigr],
\end{equation}
so the limiting transportation law has positive mass at zero and on $(0,\infty)$.
\end{corollary}

\begin{proof}
The regular/singular independence established in the proof of Theorem~\ref{thm:atom} applies with regular space $\operatorname{span}\{x\}$, so $Z_1$ is independent of the measurable selected singular coordinate. Almost-sure uniqueness excludes attained positive-amplitude ties, so
\[
 \Omega(H_\pi)=0\quad\Longleftrightarrow\quad\mathcal S_\pi\le\Delta
 \quad\text{almost surely}.
\]
Theorem~\ref{thm:atom} gives positive probability to this event and its complement. Since $\pen(0)=0$ and $Y(0)\sim N(0,1)$,
\[
 \mathcal S_\pi\ge\tfrac12(Y(0)_+)^2,
 \qquad
 \Pp\{\mathcal S_\pi\le\Delta\}
 \le\Pp\{Y(0)\le\sqrt{2\Delta}\}
 =\Phi(\sqrt{2\Delta}).
\]
Theorem~\ref{thm:nosplit} excludes a positive pure split.
\end{proof}

\paragraph{The split is not selected.}\phantomsection\label{rem:no-split}
Theorem~\ref{thm:nosplit} excludes a positive pure split, so
\[
 \Pr\{H_\pi=Z_1x\text{ or }H_\pi=Z_1x+au_\eta
              \text{ with }a>0,\ \eta\ne0\}=1.
\]
The split remains in the closed tangent set for recovery. The critical prior
contribution is visible in the branch values above. In particular,
\[
 \max_\Theta\pi>\pi(0)
 \ \Longrightarrow\ \min\operatorname{pen}<0
 \ \Longrightarrow\ \lim_mK_m=K_\infty-\min\operatorname{pen}>K_\infty.
\]
At fixed score and amplitude, changing location from $0$ to a prior maximizer
$\eta_\pi$ increases the prior term by
$-\operatorname{pen}(\eta_\pi)=\log\{\pi(\eta_\pi)/\pi(0)\}>0$.
This comparison alone does not determine the selected location.
On a symmetric parameter interval, the Gaussian score process is reflection-invariant,
whereas the prior term satisfies $\operatorname{pen}(-\eta)-\operatorname{pen}(\eta)=\log\frac{\pi(\eta)}{\pi(-\eta)}$.
Thus an asymmetric prior need not give a reflection-invariant critical criterion.
For the centered truncated Gaussian prior,
$\operatorname{pen}(\eta)=\eta^2/(2\tau^2)$.

\appendixtoolheading{The two-component Gaussian example under a general prior}\label{app:ef-gauss}

We prove the Gaussian results for a general known variance, compact interval and common prior, and then give the centered-prior specializations.

\paragraph{Standardization.}
Put $X_i'=(X_i-\theta_0)/\sigma$, $\Theta'=(\Theta-\theta_0)/\sigma$ and $\pi'(u)=\sigma\pi(\theta_0+\sigma u)$ on $\Theta'$. For a mean-field law $q$, let $q'$ be its image under $\vartheta_j\mapsto u_j=(\vartheta_j-\theta_0)/\sigma$, leaving the weight and allocation factors unchanged. For corresponding location factors,
\[
 \log f_{\vartheta_j,\sigma}(X_i)=\log\varphi(X_i'-u_j)-\log\sigma,
 \qquad \KL(q_j\Vert\pi)=\KL(q_j'\Vert\pi').
\]
The second identity follows by the change of variables $d\vartheta=\sigma\,du$. Summing the first identity with allocation probabilities, whose sum at each observation is one, gives
\begin{equation}\label{eq:gaussian-standardization}
 \operatorname{ELBO}_n(q)=\operatorname{ELBO}_n'(q')-n\log\sigma,
 \qquad W_2(G,\delta_{\theta_0})=\sigma W_2(G',\delta_0),
\end{equation}
where the primed model has $N(0,1)$ data, unit-variance components on $\Theta'$ and prior $\pi'$. The affine map is a bijection of the two mean-field classes, so global maximizers correspond and $\widehat G_n^{\rm VI}$ is the image of $\widehat G_n'^{\rm VI}$ under $u\mapsto\theta_0+\sigma u$. Both mixture and true densities acquire the same Jacobian, hence
\[
 \frac{p_G(x)-f_{\theta_0,\sigma}(x)}{f_{\theta_0,\sigma}(x)}
 =\frac{p_{G'}'(x')-\varphi(x')}{\varphi(x')},\qquad
 x'=\frac{x-\theta_0}{\sigma}.
\]
The transport identity in~\eqref{eq:gaussian-standardization} follows by pushing forward couplings under the same affine bijection.

\begin{lemma}[One-dimensional comparison of factor means and modes]\label{lem:ee-bridge}
For $r\in[0,1]^n$, let $q(r)$ have coordinate-optimal weight and location factors, and let $a(N,S)$ be the mean of the location factor with count $N$ and score $S$. Fix $R<\infty$. There are $C_R<\infty$ and $n_R$ such that, for every $n\ge n_R$, every data vector and every $r$ with $\sqrt n\,\rho(G_r^\circ)\le R$,
\begin{equation}\label{eq:ee-bridgeef}
\rho_*\bigl\{\bar G(q(r)),G_r^\circ\bigr\}\le C_Rn^{-3/4}.
\end{equation}
\end{lemma}

\begin{proof}
\step{Step 1: Global mean--mode bound.}
Specialize Lemma~\ref{lem:efa-bridge}(a) and its proof to $d=1$ and $A(\theta)=\theta^2/2$, so $\underline a=1$. The second-moment and diameter bounds there, followed by Jensen's inequality, give, including $N=0$,
\begin{equation}\label{eq:ee-uniform-mean-mode-ef}
|a(N,S)-\eta(N,S)|\le C_1(1+N)^{-1/2}
\qquad\text{for all feasible }(N,S).
\end{equation}

\step{Step 2: Interior bounds for large counts.}
Choose $\epsilon_0>0$ so that $\pi$ is $C^1$ on the $3\epsilon_0$-neighborhood of the truth inside $\Theta$. On $\sqrt n\rho(G_r^\circ)\le R$, Lemma~\ref{lem:inverse} gives, for all sufficiently large $n$, $\sum_{j=1}^2\frac{N_j}n(\eta_j-\theta_0)^2\le\frac{B_R}{\sqrt n}$.
Fix $A_R\ge1$ with $B_R/A_R\le\epsilon_0^2$. Then $N_j\ge A_R\sqrt n$ puts $\eta_j$ in the fixed compact interior interval of radius $\epsilon_0$ about $\theta_0$. Lemma~\ref{lem:app-laplace}(c) applies uniformly there and gives
\begin{equation}\label{eq:ee-bridge-large-ef}
|a(N_j,S_j)-\eta_j|\le C_2/N_j.
\end{equation}

\step{Step 3: Weighted comparison.}
Splitting the two labels at $A_R\sqrt n$ yields
\[
\sum_{j=1}^2\frac{N_j}n|a(N_j,S_j)-\eta_j|
\le\frac{C_1}n\sum_{N_j<A_R\sqrt n}\frac{N_j}{\sqrt{1+N_j}}
     +\frac{2C_2}n
\le2C_1\sqrt{A_R}\,n^{-3/4}+2C_2n^{-1}.
\]
Also $|\bar w_j-N_j/n|\le2\phi_0/n$. The relative kernel envelope and Lipschitz bound, as in Lemma~\ref{lem:efa-bridge}(b), therefore give
\[
\rho_*\{\bar G(q(r)),G_r^\circ\}
\le\|F\|_*\sum_{j=1}^2
 \left\{|\bar w_j-N_j/n|+(N_j/n)|a(N_j,S_j)-\eta_j|\right\}
\le C_Rn^{-3/4}.
\]
This proves Equation~\eqref{eq:ee-bridgeef} uniformly in the data and responsibilities.
\end{proof}

\paragraph{Centered Gaussian comparison.}
For the centered prior $\pi_{\tau,M}$, define
\begin{equation}\label{eq:centered-mode}
 \mu_M(N,S)=\begin{cases}
 \operatorname{proj}_{[-M,M]}(S/N),&N>0,\\
 0,&(N,S)=(0,0).
 \end{cases}
\end{equation}
With $\theta_0=0$ and $\Theta=[-M,M]$, Lemma~\ref{lem:ee-bridge} gives
\begin{equation}\label{eq:uniform-gaussian-bridge}
 \rho_*\{\bar G(q(r)),G_r^\circ\}\le C_Rn^{-3/4}
\end{equation}
uniformly on its data and responsibility class, without a count restriction. Bound~\eqref{eq:ee-uniform-mean-mode-ef} applies with $\eta=\mu_M$; both $a(0,0)$ and $\mu_M(0,0)$ are zero by symmetry.

For the explicit interior estimate, write $t_j=\mu_M(N_j,S_j)$. Lemma~\ref{lem:inverse} gives
\begin{equation}\label{eq:bridge-spread}
 \sum_{j=1}^2\frac{N_j}nt_j^2\le D(G_r^\circ)
 \le c^{-1}\rho(G_r^\circ)\le\frac{B_R}{\sqrt n},\qquad B_R=c^{-1}R.
\end{equation}
Choose $A_R\ge1$ with $B_R/A_R\le M^2/4$. If $N_j\ge A_R\sqrt n$, then $|t_j|\le M/2$ and $t_j=S_j/N_j$. With $A_j=N_j+\lambda$ and $c_j=S_j/A_j$, both standardized truncation endpoints are at least $M\sqrt{A_j}/2$ from zero. The exact truncated-normal mean formula therefore gives
\begin{equation}\label{eq:bridge-large}
 |a(N_j,S_j)-t_j|\le\frac{\lambda M}{N_j}
 +C_4N_j^{-1/2}e^{-M^2N_j/8}\le\frac{C_5}{N_j}.
\end{equation}

Continue with the standardized model and $M_\Theta$ defined above. Retain $\varrho_\pi$ from Appendix~\ref{app:ef} and $\ell_\pi,\pen$ from Section~\ref{app:gaussian-specialization}.

\paragraph{The profiled objective under this general prior.}
The Gaussian location kernel is the natural exponential family with $T(x)=x$ and $A(\theta)=\theta^2/2$, so $\underline a=\bar a=1$, $S=x$, $q=x^2-1$ and $s_0^2=2$. Assumptions~\ref{ass:ef-param}--\ref{ass:ef-grid} hold, so Lemmas~\ref{lem:efa-reduction} and~\ref{lem:ee-bridge} and Theorem~\ref{thm:ef-main} apply. In particular, $\cZ(N,S)=\int_\Theta e^{S\theta-N\theta^2/2}\pi(\theta)\,d\theta$,
the profiled objective has the decomposition~\eqref{eq:efa-decomp}, the global optimizer is root-$n$ localized, and the occupancy bounds hold, with sparse density tangent $Z_{1n}x$. One further fact is specific to the Gaussian kernel.

Use $F_m$, $q_{N,S}$ and $a(N,S)$ defined in the sparse-regime discussion above. Completing the square gives
\[
 F_m(t)=\log\cZ(m,mt)-mt^2/2.
\]

\begin{lemma}[The location profile]\label{lem:ge-location-profile}
Let $m>0$.
\begin{enumerate}[label=(\alph*)]
\item The set $\argmax_tF_m(t)$ is nonempty and contained in $\Theta$.
\item $F_m$ is real-analytic, and $F_m'(t)=m\{a(m,mt)-t\}$. Hence $a(m,mt)=t$ for every $t\in\argmax F_m$.
\item The map $(m,t)\mapsto F_m(t)$ is continuous on $[0,\infty)\times\R$, and $\max_tF_m(t)\le\log\max_\Theta\pi+\frac12\log(2\pi/m)$.
\item If $\pi$ is log-concave on $\Theta$, then $F_m$ is concave and $\argmax_tF_m=\{t^*(m)\}$ is a single point. If, in addition, $\pi$ is symmetric about $0$ on a symmetric $\Theta$, then $t^*(m)=0$.
\end{enumerate}
\end{lemma}

\begin{proof}
(a) For $t>\theta_+$ and $\theta\in\Theta$, $(\theta-t)^2>(\theta-\theta_+)^2$, and the analogous inequality holds at $\theta_-$. Thus
\[
 t>\theta_+\Longrightarrow F_m(t)<F_m(\theta_+),\qquad
 t<\theta_-\Longrightarrow F_m(t)<F_m(\theta_-).
\]
Continuity on compact $\Theta$ gives a maximizer there.

(b) Compactness makes the integral defining $e^{F_m(t)}$ entire in $t$ and positive on $\R$, so its logarithm $F_m$ is real-analytic on $\R$. With $q_{m,mt}$ the corresponding location factor, differentiation gives
\[
 q_{m,mt}(d\theta)\propto e^{-m(\theta-t)^2/2}\pi(\theta)\,d\theta,
 \qquad F_m'(t)=mE_{q_{m,mt}}(\theta-t)=m\{a(m,mt)-t\}.
\]
Hence every maximizer satisfies $a(m,mt)=t$.

(c) Dominated convergence gives continuity in $(m,t)$. For $m>0$,
\[
 e^{F_m(t)}\le\max_\Theta\pi\int_{\R}e^{-m(\theta-t)^2/2}\,d\theta
 =\max_\Theta\pi\sqrt{2\pi/m}.
\]
Taking logarithms gives the stated bound.

(d) Pr\'ekopa's theorem gives concavity of $F_m$ for log-concave $\pi$. For $A(\theta)=\theta^2/2$, $e^{F_m(t)}=Z_m(t)$ in Lemma~\ref{lem:gc-unique}, whose uniqueness conclusion applies. Under symmetry,
\[
 F_m(t)=F_m(-t),\qquad\arg\max F_m=\{t^*(m)\}
 \quad\Longrightarrow\quad t^*(m)=0.
\]
\end{proof}

For a general continuous prior, $\argmax F_m$ may contain several points. In particular, $t^*(m)$ can be nonzero when $\pi$ is log-concave but not symmetric about the truth. This is the source of the prior dependence of the sparse transportation law.

\subsection{Dense profile and transportation law}\label{sec:ge-dense}

The uniform dense profile retains the classification divergence until exact count-and-score recovery makes it negligible. This comparison determines both the selected split coordinate and its transportation loss.

Use $K_{\phi_0,\pi}$ from~\eqref{eq:Kphis} and the count, complete-data mean
and spread coordinates $s_n,t_j,C_n^\circ,h_r$ defined above.
These coordinates do not depend on the component prior.

\begin{lemma}[Dense profile]\label{lem:ge-dense-profile}
Fix $0<\varepsilon<\frac12$ and $L<\infty$, and let $\mathcal D_n=\{r:s_n\in[\varepsilon,1-\varepsilon],\ C_n^\circ\le L\}$.
\begin{enumerate}[label=(\alph*)]
\item Uniformly over $r\in\mathcal D_n$, with probability tending to one both $t_j$ are interior, $\eta_j=t_j$, and
\begin{align}
\norm{h_r-Z_{1n}x-\tfrac12C_n^\circ(x^2-1)}_*&\xrightarrow{P}0,\label{eq:dense-tangent}\\
\mathcal L_n(r)-\ell_n(G_*)+\frac32\log n&=\frac12Z_{1n}^2+\frac{C_n^\circ}2Z_{2n}-\frac{(C_n^\circ)^2}4+K_{\phi_0,\pi}(s_n)-\mathcal K_n(r)+o_P(1).\label{eq:dense-upper}
\end{align}
\item For each $(s,C)\in[\varepsilon,1-\varepsilon]\times[0,L]$ there is a measurable responsibility vector $r^{s,C}$ such that, with probability tending to one uniformly in $(s,C)$, $s_n(r^{s,C})=s$, $C_n^\circ(r^{s,C})=C$, and
\begin{equation}\label{eq:dense-recovery}
\sup_{s,C}\mathcal K_n(r^{s,C})=O_P(n^{-1/2}),
\end{equation}
so that the classification term in~\eqref{eq:dense-upper} is $o_P(1)$ at $r^{s,C}$, uniformly in $(s,C)$.
The construction is jointly Borel measurable in the sample and $(s,C)$.
\end{enumerate}
\end{lemma}

\begin{proof}
\step{Part I: Uniform expansion.}
The exact identity $s_nt_1+(1-s_n)t_2=\bar X_n$ holds for every $r$, because $S_1+S_2=n\bar X_n$. With $s_n(1-s_n)\ge\varepsilon/2$ and $C_n^\circ\le L$,
\[
|t_j-\bar X_n|\le|t_1-t_2|\le\varkappa_Ln^{-1/4},\qquad\varkappa_L=(2L/\varepsilon)^{1/2}.
\]
Put $b_0=\operatorname{dist}(0,\partial\Theta)>0$ and
\[
 E_n=\{|\bar X_n|+\varkappa_Ln^{-1/4}<b_0/2\},\qquad \Pp(E_n)\longrightarrow1.
\]
On $E_n$, uniformly over $\mathcal D_n$,
\begin{align*}
 \eta_j&=t_j, &G_r^\circ&=s_n\delta_{t_1}+(1-s_n)\delta_{t_2},\\
 \mathsf m_1(G_r^\circ)&=\bar X_n,
 &\sqrt n\,\mathsf m_2(G_r^\circ)&=\sqrt n\bar X_n^2+C_n^\circ,\\
 \varepsilon(G_r^\circ)&\le|\bar X_n|+\varkappa_Ln^{-1/4}=O_P(n^{-1/4}).
\end{align*}
 Lemma~\ref{lem:hermite-tangent} gives~\eqref{eq:dense-tangent} and
\begin{equation}\label{eq:dense-laq-terms}
\mathbb G_nh_r-\frac12\norm{h_r}_*^2=\frac12Z_{1n}^2+\frac{C_n^\circ}2Z_{2n}-\frac{(C_n^\circ)^2}4+o_P(1)
\end{equation}
uniformly. In particular $\sqrt n\rho(G_r^\circ)=\norm{h_r}_*\le R$ uniformly on $E_n\cap\{|Z_{1n}|\le B\}$, for $R$ depending on $(B,L)$.

\smallskip\noindent\emph{The normalizers.}
Lemma~\ref{lem:laq} on $\{\sqrt n\rho\le R\}$ and~\eqref{eq:dense-laq-terms} expand $\ell_n(G_r^\circ)-\ell_n(G_*)$. Lemma~\ref{lem:efa-normalizers}(d) gives
\[
D_{w,n}(N_1)=-\frac12\log n+\Bigl(\phi_0-\frac12\Bigr)\log\{s_n(1-s_n)\}+\frac12\log(2\pi)-\log \mathrm{Beta}(\phi_0,\phi_0)+o(1).
\]
Lemma~\ref{lem:app-laplace} on a compact interior neighborhood of zero gives
\begin{align*}
 D_\pi(N_1,S_1)+D_\pi(N_2,S_2)
 &=-\log n-\tfrac12\log\{s_n(1-s_n)\}
   +\ell_\pi(t_1)+\ell_\pi(t_2)+o(1)\\
 &=-\log n-\tfrac12\log\{s_n(1-s_n)\}+2\ell_\pi(0)+o_P(1).
\end{align*}
By the definition of $K_{\phi_0,\pi}$, the two normalizer contributions combine as
\[
 D_{w,n}(N_1)+\sum_{j=1}^2D_\pi(N_j,S_j)
 =-\tfrac32\log n+K_{\phi_0,\pi}(s_n)+o_P(1).
\]
Substitution in~\eqref{eq:efa-decomp} gives~\eqref{eq:dense-upper} as an equality with $\mathcal K_n(r)$ retained.

Uniformity over $\mathcal D_n$ follows from the fixed-radius LAQ remainder and the geometric bounds above
\[
 \sup_{r\in\mathcal D_n}\max_j|t_j|
 \le|\bar X_n|+\varkappa_Ln^{-1/4},\qquad
 \sup_{r\in\mathcal D_n}\sqrt n\,\mathsf m_2(G_r^\circ)
 \le\sqrt n\bar X_n^2+L.
\]
For $\epsilon_n=|\bar X_n|+\varkappa_Ln^{-1/4}$ and $M_n=\sqrt n\bar X_n^2+L$, the empirical and squared-norm remainders are bounded respectively by
\[
 M_n\epsilon_n\Xi_n=O_P(n^{-1/4}),\qquad
 e^{M_\Theta^2}M_n^2\epsilon_n^2=O_P(n^{-1/2}).
\]
The normalizer errors are uniform for $s_n\in[\varepsilon,1-\varepsilon]$, $|t_j|\le b_0/2$. Apply LAQ on $E_n\cap\{|Z_{1n}|\le B\}$ with its fixed radius $R(B,L)$, then increase $B$ after the sample limit. This proves the uniform equality, retaining $\mathcal K_n(r)$ within each fiber.

\step{Part II: Exact recovery.}
Fix $(s,C)$, put $a_s=s(1-s)$, $b_s=1-2s$, $d=\{C/(\sqrt na_s)\}^{1/2}$, and
\[
\mu_1=\bar X_n+(1-s)d,\qquad\mu_2=\bar X_n-sd,\qquad G^{s,C}=s\delta_{\mu_1}+(1-s)\delta_{\mu_2},
\]
so that $s\mu_1+(1-s)\mu_2=\bar X_n$ and $\sqrt na_s(\mu_1-\mu_2)^2=C$. The posterior probabilities of component~1 under $G^{s,C}$ are $p_i^\circ=\sigma(\ell_i)$, with $\sigma(u)=e^u/(1+e^u)$ and
\[
\ell_i=\log\frac s{1-s}+u_i,\qquad u_i=dY_i-\frac{b_s}2d^2,\qquad Y_i=X_i-\bar X_n,
\]
which is affine in $X_i$. Put $v_i=(1,X_i)^\top$ and $T=(sn,sn\mu_1) =\left(sn,sn\bar X_n+n\sqrt{a_sC/\sqrt n}\right)$.
On $E_n$ the exact moment constraint gives $N_1=sn, S_1=N_1\mu_1, S_2=(n-N_1)\mu_2$.
Hence
\[
 \sum_i r_iv_i=T\quad\Longrightarrow\quad
 (s_n,t_1,t_2,C_n^\circ)=(s,\mu_1,\mu_2,C),\qquad G_r^\circ=G^{s,C}.
\]
The classification loss is therefore $\sum_i\KL\{\operatorname{Bern}(r_i)\Vert\operatorname{Bern}(p_i^\circ)\}$.

\smallskip\noindent\emph{The moment gap.}
At $\log\{s/(1-s)\}$, the first two logistic derivatives are $a_s$ and $a_sb_s$. Boundedness of $\sigma'''$ gives
\[
 \sigma(\ell_i)=s+a_su_i+\tfrac12a_sb_su_i^2+R_i,
 \qquad |R_i|\le C_\sigma|u_i|^3.
\]
Write $\mathbb P_nf=n^{-1}\sum_i f(X_i)$; then $\mathbb P_nY=0$ and
\begin{align*}
\mathbb P_np^\circ-s&=\frac{a_sb_s}2d^2(\mathbb P_nY^2-1)+O\bigl(|d|^3\mathbb P_n|Y|^3+d^4\bigr),\\
\mathbb P_n(Yp^\circ)-a_sd&=a_sd(\mathbb P_nY^2-1)+\frac{a_sb_s}2d^2\mathbb P_nY^3+O\bigl(|d|^3\mathbb P_n(Y^2+Y^4)\bigr).
\end{align*}
Since $\mathbb P_nY^2-1=O_P(n^{-1/2})$, $\mathbb P_nY^3=O_P(n^{-1/2})$, $\mathbb P_nY^4=O_P(1)$ and $d=O(n^{-1/4})$, both differences are $O_P(n^{-3/4})$, uniformly in $(s,C)$. With $s\mu_1=s\bar X_n+a_sd$,
\[
g:=\sum_ip_i^\circ v_i-T=n\bigl(\mathbb P_np^\circ-s,\ \mathbb P_n(Yp^\circ)-a_sd+\bar X_n(\mathbb P_np^\circ-s)\bigr)^\top,\qquad\sup_{s,C}\|g\|=O_P(n^{1/4}).
\]

\smallskip\noindent\emph{Correcting the moments.}
Let $\mathcal A(\delta)=\sum_i\log(1+e^{\ell_i+\delta^\top v_i})$. Then $\nabla^2\mathcal A(0)=\sum_ip_i^\circ(1-p_i^\circ)v_iv_i^\top$, and $|p_i^\circ(1-p_i^\circ)-a_s|\le C(|d||Y_i|+d^2)$, so
\[
\frac1n\nabla^2\mathcal A(0)=a_s\,\mathbb P_n(vv^\top)+O_P(n^{-1/4})\longrightarrow a_sI_2
\]
uniformly. The Hessian bounds used in Lemma~\ref{lem:critical-iproj} give, for $\|\delta\|\le1$,
\begin{align*}
 \|\nabla^2\mathcal A(\delta)-\nabla^2\mathcal A(0)\|
 &\le n\|\delta\|\,\mathbb P_n(\|v\|^3e^{\|v\|}),\\
 \nabla^2\mathcal A(\delta)&\preceq\tfrac14\sum_i v_iv_i^\top.
\end{align*}
The constants are chosen in the following order. Fix a failure probability $\epsilon$. First, by the moment-gap bound and the display above, there are $c=\varepsilon/8$, $C'<\infty$ and $B<\infty$, not depending on any radius, such that with probability at least $1-\epsilon$ for large $n$,
\[
\sup_{s,C}\|g\|\le Bn^{1/4},\qquad 2cnI_2\preceq\nabla^2\mathcal A(0)\preceq\frac{C'}2nI_2\quad\text{for all }(s,C).
\]
Next fix $\Gamma>4B/c$. For this fixed $\Gamma$,
\[
 \sup_{s,C}\sup_{\|\delta\|\le\Gamma n^{-3/4}}
 \|\nabla^2\mathcal A(\delta)-\nabla^2\mathcal A(0)\|
 \le\Gamma n^{1/4}\mathbb P_n(\|v\|^3e^{\|v\|})
 =O_P(n^{1/4})=o_P(n).
\]
Hence, with probability at least $1-2\epsilon$ for large $n$,
\[
cnI_2\preceq\nabla^2\mathcal A(\delta)\preceq C'nI_2\qquad(\|\delta\|\le\Gamma n^{-3/4},\ \text{all }(s,C)).
\] Lemma~\ref{lem:entropy-projection}(b), with $a=n$ and radius $\Gamma n^{-3/4}$, gives $r_i^{s,C}=\sigma(\ell_i+\delta_*^\top v_i)$ with $\sum_ir_i^{s,C}v_i=T$ exactly and
\[
\sum_i\KL\{\operatorname{Bern}(r_i^{s,C})\|\operatorname{Bern}(p_i^\circ)\}\le\frac{C'\|g\|^2}{2c^2n}\le\frac{C'B^2}{2c^2}n^{-1/2}.
\]
By the exact target identities this proves part~(b) on the event above.

\step{Part III: Measurability.}
Define
\[
 \mathsf F_0=\{(X,T):X_i\text{ are not all equal},\
                         T\in\operatorname{int}\mathcal M_n(X)\}.
\]
The order-statistic bounds in~\eqref{eq:moment-feasibility} are continuous, so $\mathsf F_0$ is open. On this set the dual root $\delta(X,T)$ solves
\[
 \Phi(\delta;X,T)=\sum_i\sigma(\delta^\top v_i)v_i-T=0,\qquad \partial_\delta\Phi=\sum_i\sigma'(\delta^\top v_i)v_iv_i^\top\succ0.
\]
Uniqueness and the implicit function theorem make $\delta(X,T)$ continuous. The target $T(s,C)$ above is continuous even at $C=0$, where no derivative is needed. Define
\[
 \mathsf F=\{(X,s,C):(X,T(s,C))\in\mathsf F_0\},\qquad
 r_i^{s,C}=\begin{cases}
 \sigma(\delta(X,T(s,C))^\top v_i),&(X,s,C)\in\mathsf F,\\
 s,&(X,s,C)\notin\mathsf F.
 \end{cases}
\]
This composition is continuous on the relatively open set $\mathsf F$ and Borel with its fallback. Since $\ell_i$ is affine in $X_i$, the entropy maximizer equals the logistic correction in Part II whenever that correction exists. Its entries lie in $(0,1)$, placing the recovery event in $\mathsf F$.
\end{proof}

\subsection{Critical profile and prior-dependent selection}\label{sec:ge-critical}

At the threshold, the dense comparison must also retain bounded-count configurations and their prior-dependent constants.

Use $K_\infty,K_m,K_{\rm bd},\Delta$, $u_\eta$, $\mathcal S_\pi$ and
$\mathfrak P_\pi$ from Equations~\eqref{eq:Kinfty}--\eqref{eq:criticalpenalty}.
\paragraph{Critical constants and lower semicontinuity.}\label{par:ge-critical-constants}
For $A(\theta)=\theta^2/2$ and $\phi_0=1$, $a_\pi=\ell_\pi$ and the count corrections agree:
\[
 D_\pi^\circ+\Psi_\pi(m)
 =\ell_\pi(0)+\Psi_1(m)
 =\ell_\pi(0)+\log\Gamma(m+1)-m\log m+m+\max_tF_m(t)
 =K_m.
\]
Also $K_\infty=\tfrac12\log(2\pi)+2\ell_\pi(0)$.
Proposition~\ref{prop:gc-criticalaux} therefore gives $\lim_{m\to\infty}K_m=K_\infty-\min_\Theta\pen$, $\Delta+\pen(\eta)\ge0$, and $\Delta\ge0$.
Lemma~\ref{lem:ge-location-profile}(c) gives continuity at finite counts. If
$K_{\rm bd}>K_{\rm tail}:=\lim_mK_m$, choose $m_0<\infty$ with
\[
 \sup_{m>m_0}K_m<(K_{\rm bd}+K_{\rm tail})/2<K_{\rm bd}
 \quad\Longrightarrow\quad K_{\rm bd}=\max_{0\le m\le m_0}K_m.
\]
To prove lower semicontinuity, let $h_n\to h$ in $\T_2$ and write
$h_n=z_nx+a_nu_{\eta_n}$ and $h=zx+au_\eta$, with $a_n,a\ge0$ and $\eta_n,\eta\in\Theta$. Orthogonality and normalization give $z_n=\langle h_n,x\rangle_*\longrightarrow z$ and $a_n=\norm{h_n-z_nx}_*\longrightarrow a$.
If $a=0$, nonnegativity yields $\mathfrak P_\pi(h)=0\le\liminf_n\mathfrak P_\pi(h_n)$. If $a>0$, take a subsequence attaining the lower limit and, by compactness of $\Theta$, a further subsequence with $\eta_n\to\eta'$. Eventually $a_n>0$; continuity of $u$ gives $h=zx+au_{\eta'}$. Uniqueness of the canonical representation implies $\eta'=\eta$, and continuity of $\pen$ gives
\[
 \mathfrak P_\pi(h_n)=\Delta+\pen(\eta_n)
 \longrightarrow\Delta+\pen(\eta)=\mathfrak P_\pi(h).
\]
The zero- and positive-amplitude cases establish lower semicontinuity. The distinction between normalized amplitude and nonlocal mass coefficient is
\[
 au_\eta=cg_\eta,\qquad c=\frac a{\sqrt{v(\eta)}}
 \sim\frac{\sqrt2a}{\eta^2}\quad(\eta\to0,\ a>0).
\]
For $\pi_{\tau,M}$, substitute $\Theta=[-M,M]$ and
$\operatorname{pen}(\eta)=\eta^2/(2\tau^2)$.

\paragraph{Prior-dependent selection.}
An off-truth prior mode alone does not determine symmetry: an even prior gives an even penalty and a reflection-invariant Gaussian criterion. For the truncated Gaussian prior centered at $\mu_0'$, $\pen(\eta)=\{(\eta-\mu_0')^2-(\mu_0')^2\}/(2\tau^2)$.

\appendixtoolheading{The centered setting}\label{app:centered-setting}

Use the standardized Gaussian setup above with $\Theta=[-M,M]$, prior $\pi_{\tau,M}$ and $\lambda=\tau^{-2}$. Put $\zeta_{M,\tau}=2\Phi(M/\tau)-1$. The counts, scores, entropy $H$ and exact profiled objective are those of~\eqref{eq:efa-PELBO}; the common component normalizer becomes
\begin{equation}\label{eq:ZMdef}
 \mathcal Z_{M,\tau}(N,S)=\int_{-M}^M e^{S\mu-N\mu^2/2}\pi_{\tau,M}(\mu)\,d\mu.
\end{equation}
With $A=N+\tau^{-2}$ and $m=S/A$, $S\mu-\tfrac12(N+\tau^{-2})\mu^2 =\frac{S^2}{2A}-\frac A2(\mu-m)^2$.
Integrating the centered Gaussian kernel over $[-M,M]$ gives
\begin{equation}\label{eq:ZMclosed}
\mathcal Z_{M,\tau}(N,S)=
\frac{\exp\{S^2/(2A)\}}{\sqrt{1+\tau^2N}}
\frac{\Phi\{(M-m)\sqrt A\}-\Phi\{(-M-m)\sqrt A\}}{\zeta_{M,\tau}}.
\end{equation}
Substitution in the exact profiling identity~\eqref{eq:efa-PELBO} gives
\begin{align}\label{eq:exactPELBO}
 \mathcal L_n(r)={}&\ell_n(G_*)+\sum_iH(r_i)
 +\log\frac{\mathrm{Beta}(\phi_0+N_1,\phi_0+N_2)}{\mathrm{Beta}(\phi_0,\phi_0)}\notag\\
 &+\sum_{j=1}^2\log\mathcal Z_{M,\tau}(N_j,S_j).
\end{align}
Here $\ell_n(G_*)=-n\log(2\pi)/2-\sum_iX_i^2/2$ in the standardized model. Existence and measurable selection follow from Lemma~\ref{lem:efa-reduction}.

\paragraph{Localization and occupancy.}

Use the mode $\mu_M$ defined in~\eqref{eq:centered-mode}, and put $Q_M(N,S)=\sup_{|\mu|\le M}\{S\mu-N\mu^2/2\}$, with $Q_M(0,0)=0$. The measure $G_r^\circ$ is the responsibility-weighted mode measure defined above.
The shared identity~\eqref{eq:efa-decomp}, with $T(x)=x$ and $A(\theta)=\theta^2/2$, gives
\begin{equation}\label{eq:exactdecompcompact}
\mathcal L_n(r)=\ell_n(G_r^\circ)-\mathcal K_n(r)+D_{w,n}(N_1)+D_{\pi}(N_1,S_1)+D_{\pi}(N_2,S_2),
\end{equation}
where $\mathcal K_n(r)=\sum_i\KL\{q_{z_i}\|P_{G_r^\circ}(Z_i\in\cdot\mid X_i)\}\ge0$ and
\begin{align*}
D_{w,n}(N_1)&=\log\frac{\mathrm{Beta}(\phi_0+N_1,\phi_0+N_2)}{\mathrm{Beta}(\phi_0,\phi_0)}-\sum_jN_j\log\frac{N_j}n,\\
D_\pi(N,S)&=\log\mathcal Z_{M,\tau}(N,S)-Q_M(N,S).
\end{align*}
At a zero count,
\[
 N_j=0\ \Longrightarrow\ r_{ij}=0\ (1\le i\le n)
 \ \Longrightarrow\ S_j=0,\quad\mathcal Z_{M,\tau}(0,0)=1,\quad Q_M(0,0)=0.
\]
With $0\log0=0$ and zero contribution from common zero probabilities in the discrete divergence,~\eqref{eq:exactdecompcompact} holds on all of $[0,1]^n$.
By the symmetry of the Beta and component priors, $\mathcal L_n$ is invariant under exchanging the labels, so we may and do label the component with the smaller count as component $1$, and write $m=N_1\le n/2$ and $s=m/n$.

\appendixtoolheading{Hermite tools}

\paragraph{Hermite form of Gaussian tangents.}
Use the Hermite generating function and orthogonality established in Lemma~\ref{lem:hermite-process}. Define the mixture moments and support radius by
\[
 \mathsf m_k(G)=\int u^k\,dG(u),\qquad
 \varepsilon(G)=\max_{u\in\operatorname{supp}G}|u|,
 \qquad G\in\mathcal P([-M,M]).
\]
The residual $g_\eta$ and its norm $v(\eta)$ are those of Lemma~\ref{lem:hermite-process}.
Define
\[
\Xi_n=\sum_{k\ge3}\frac{M^{k-3}}{k!}\,|\mathbb G_nH_k|,\qquad\text{so that}\qquad\E\Xi_n\le\sum_{k\ge3}\frac{M^{k-3}}{\sqrt{k!}}<\infty,
\]
because $\E(\mathbb G_nH_k)^2=k!$. Thus $\Xi_n=O_P(1)$.

\begin{lemma}[Hermite form of Gaussian tangents]\label{lem:hermite-tangent}
For every probability measure $G$ on $[-M,M]$,
\begin{equation}\label{eq:hermite-tangent}
h_{n,G}=\sqrt n\sum_{k\ge1}\frac{\mathsf m_k(G)}{k!}H_k=\sqrt n\,\mathsf m_1(G)\,x+\sqrt n\int g_u\,dG(u),
\qquad
\norm{h_{n,G}}_*^2=n\sum_{k\ge1}\frac{\mathsf m_k(G)^2}{k!},
\end{equation}
with the series converging pointwise absolutely and in $L^2(P_*)$. In particular $\ip{h_{n,G}}{x}=\sqrt n\,\mathsf m_1(G)$ and $\ip{h_{n,G}}{x^2-1}=\sqrt n\,\mathsf m_2(G)\le\sqrt2\norm{h_{n,G}}_*$. Moreover, with $\varepsilon=\varepsilon(G)$,
\begin{align}
\Bigl|\mathbb G_nh_{n,G}-\sqrt n\,\mathsf m_1(G)Z_{1n}-\frac{\sqrt n\,\mathsf m_2(G)}2Z_{2n}\Bigr|&\le\sqrt n\,\mathsf m_2(G)\,\varepsilon\,\Xi_n,\label{eq:hermite-empirical}\\
\Bigl|\norm{h_{n,G}}_*^2-n\,\mathsf m_1(G)^2-\frac{n\,\mathsf m_2(G)^2}2\Bigr|&\le e^{M^2}\{\sqrt n\,\mathsf m_2(G)\}^2\varepsilon^2 .\label{eq:hermite-norm}
\end{align}
\end{lemma}

\begin{proof}
For fixed $x$, the generating series converges absolutely and uniformly on $|t|\le M$, so it can be integrated against $G$. Moreover,
\[
 \sum_{k\ge1}\frac{\mathsf m_k(G)^2}{k!}
 \le\sum_{k\ge1}\frac{M^{2k}}{k!}<\infty.
\]
Orthogonality therefore gives convergence in $L^2(P_*)$ and~\eqref{eq:hermite-tangent}. This also justifies passage of $P_*$ through the partial sums; finite point evaluations converge by the pointwise expansion. Hence $\mathbb G_n$ acts termwise.

For $k\ge3$,
\[
 |\mathsf m_k(G)|\le\varepsilon^{k-2}\mathsf m_2(G)
 \le M^{k-3}\varepsilon\,\mathsf m_2(G).
\]
Consequently,
\begin{align*}
 \left|\sqrt n\sum_{k\ge3}\frac{\mathsf m_k(G)}{k!}\mathbb G_nH_k\right|
 &\le\sqrt n\,\varepsilon\mathsf m_2(G)\,\Xi_n,\\
 n\sum_{k\ge3}\frac{\mathsf m_k(G)^2}{k!}
 &\le n\varepsilon^2\mathsf m_2(G)^2\sum_{k\ge3}\frac{M^{2(k-3)}}{k!}
 \le e^{M^2}n\varepsilon^2\mathsf m_2(G)^2.
\end{align*}
These are~\eqref{eq:hermite-empirical} and~\eqref{eq:hermite-norm}, since $\mathbb G_nH_1=Z_{1n}$ and $\mathbb G_nH_2=Z_{2n}$. Finally,
\[
 \sqrt n\,\mathsf m_2(G)=\langle h_{n,G},H_2\rangle_*
 \le\sqrt2\|h_{n,G}\|_*.
\]
\end{proof}

\appendixtoolheading{Gaussian constants in the grid certificate}\label{app:gaussian-grid}
For unit-variance two-component Gaussian kernels on a compact interval $\Theta$,
with any common prior of Section~\ref{sec:model}, put $M=\max_{u\in\Theta}|u|$.
The reduction in Proposition~\ref{prop:ef-grid-certificate} is
$r_i(a,b)=(1+e^{-a-bX_i})^{-1}$ on
$[-A_n,A_n]\times[-2M,2M]$, with
$A_n=\psi(n+\phi_0)-\psi(\phi_0)+M^2/2$.
For two labels the score derivative has only one nonreference term, improving
the factor $1/2$ in~\eqref{eq:ef-grid-lipschitz} to $1/4$. Thus
\[
 L_{a,n}=\frac n4(2A_n+4MP_n|X|),\qquad
 L_{b,n}=\frac n4(2A_nP_n|X|+4MP_nX^2),
\]
and a product grid with spacings $h_a,h_b$ and evaluation error $e_n$ gives
$\delta_n\le(L_{a,n}h_a+L_{b,n}h_b)/2+2e_n$.
These constants hold for every finite dataset and do not require a centered
component prior.

\subsection{Proof of Proposition~\ref{prop:gaussian-mixture-mean}}

We turn from transportation loss to the observable mean, whose calibration requires control of the common location shift.

\begin{proof}
Write $N_j=\sum_i r_{ij}$, $S_j=\sum_i r_{ij}X_i$, $\eta_j=\operatorname{proj}_{[-M,M]}(S_j/N_j)$ for $N_j>0$, and $G^\circ=\sum_j(N_j/n)\delta_{\eta_j}$. Let $\mathcal K_n$ be the classification loss from the profiled ELBO identity. The bounded-deficit comparison in Appendix~\ref{app:ef-opt}, retaining the nonnegative classification term, and the local likelihood expansion yield
\[
 \sqrt n\rho(G^\circ)=O_P(1),\qquad \mathcal K_n=O_P(1),\qquad
 \rho_*(\bar G,G^\circ)=O_P(n^{-3/4}).
\]
The last bound is~\eqref{eq:uniform-gaussian-bridge}. Retaining classification loss in the competitor comparison gives
\[
 \mathcal K_n\le\ell_n(G^\circ)-\ell_n(G_*)+\delta_n+O_P(1)
 +\begin{cases}
 -(1-\phi_0)\{\sum_j\log(1+N_j)-\log n\},&\phi_0<1,\\
 0,&\phi_0=1,\\
 -(\phi_0-1)\sum_j\log\{n/(1+N_j)\},&\phi_0>1.
 \end{cases}
\]
The first case uses~\eqref{eq:efa-sparsegap} and the anchor lower bound; the third uses~\eqref{eq:efa-densegap} and $\log\{n/(1+N_j)\}\ge-\log2$. At equality the coefficient is zero. Hence
\[
 0\le\mathcal K_n\le\ell_n(G^\circ)-\ell_n(G_*)+\delta_n+O_P(1)=O_P(1).
\]
We first control clipping. A zero-count label has $S_j=0$ and contributes zero; all normalized allocation vectors below concern positive counts. On $\sqrt n\rho(G^\circ)\le R$, the second identity in~\eqref{eq:gaussian-moment-identities} gives $\sum_j\frac{N_j}{n}\eta_j^2\le\frac{\sqrt2 R}{\sqrt n}$.
Thus a clipped label has $m=N_j\le\sqrt{2}R\sqrt n/M^2$; the other label, with count at least $n/2$, is not clipped for large $n$. For the clipped label put $t=S_j/m$, $b_i=p_i^\circ/\sum_l p_l^\circ$, and $t_b=\sum_i b_iX_i$, where $p_i^\circ$ is its point-posterior responsibility under $G^\circ$. The log-sum inequality gives $m\,\KL\{(r_{ij}/m)_i\Vert(b_i)_i\}\le\mathcal K_n$.
For $G=w\delta_u+(1-w)\delta_v$, define
\[
 H_{G,\eta,a,l}(x)=x^le^{ax}\frac{f_\eta(x)}{p_G(x)},\qquad
 w\in[0,1],\quad u,v,\eta\in[-M,M],\quad |a|\le1,\quad l=0,1,2.
\]
Writing $\varphi=f_0$, compactness gives
\[
 \frac{p_G(x)}{\varphi(x)}\ge e^{-M|x|-M^2/2},\qquad
 |H_{G,\eta,a,l}(x)|\le |x|^le^{(2M+1)|x|+M^2/2}.
\]
Parameter derivatives have an envelope $L(x)=C(1+|x|^r)e^{C|x|}$ for fixed $C,r$: differentiating a weight adds $(f_u-f_v)/p_G$, controlled by the same denominator bound. Hence $L\in L^2(P_*)$. Grid brackets on the compact parameter rectangle have $N_{[]}(\epsilon,\mathcal H,L^2(P_*))\le C\epsilon^{-5}$, after rescaling by $\|L\|_*$, and
\[
 \int_0^1\sqrt{\log N_{[]}(\epsilon,\mathcal H,L^2(P_*))}\,d\epsilon<\infty,
 \qquad \sup_{H\in\mathcal H}|(P_n-P_*)H|=O_P(n^{-1/2}).
\]
Continuity in parameters supplies a countable dense, pointwise measurable subclass. On $\rho(G)\le R/\sqrt n$, $|(P_G-P_*)H|\le\rho(G)\|H\|_*=O_R(n^{-1/2})$.
At $a=0$, the exact identities $P_GH_0=1$ and $P_GH_1=\eta$ therefore give, uniformly even for data-dependent $G$, $t_b=\frac{P_nH_1}{P_nH_0}=\eta+O_P(n^{-1/2})$.
Put $q_\eta=f_\eta/p_{G^\circ}$ and define the weighted cumulant and tilted probabilities by $L_n(a)=\log\sum_i b_i e^{a(X_i-t_b)}$ and $b_i(a)=\frac{b_ie^{aX_i}}{\sum_l b_le^{aX_l}}$.
The uniform empirical bounds apply to the first two tilted moments. Their denominator satisfies
\[
 P_{G^\circ}(q_\eta e^{aX})=e^{a\eta+a^2/2}\ge e^{-M},\qquad
 \sup_{|a|\le1}|(P_n-P_{G^\circ})(q_\eta e^{aX})|=O_P(n^{-1/2}).
\]
Consequently, for a tight $C_n\ge1$, uniformly over $|a|\le1$,
\begin{align*}
 L_n(0)&=L_n'(0)=0,\\
 0\le L_n''(a)
 &=\sum_i b_i(a)\left(X_i-\sum_l b_l(a)X_l\right)^2\\
 &\le\frac{P_n(X^2q_\eta e^{aX})}{P_n(q_\eta e^{aX})}\le2C_n,\\
 L_n(a)&=a^2\int_0^1(1-t)L_n''(ta)\,dt\le C_na^2.
\end{align*}
For $k=\mathcal K_n/m$ and $C_n\ge1$, entropy duality with both signs gives $|t-t_b|\le k/a+C_na, (0<a\le1)$.
Choose $a=\sqrt{k/C_n}$ when $0<k\le C_n$ and $a=1$ when $k>C_n$; for $k=0$ let $a\downarrow0$. Thus $|t-t_b|\le2\sqrt{C_nk}+k$,
which yields
\[
 m|t-\eta_j|\le 2\sqrt{C_nm\mathcal K_n}+\mathcal K_n+mO_P(n^{-1/2})=O_P(n^{1/4}).
\]
Since $\sum_j S_j/n=\bar X_n$, the first-moment identity in~\eqref{eq:gaussian-moment-identities} gives
\[
 \left|\int u\,dG^\circ(u)-\bar X_n\right|=O_P(n^{-3/4}),\qquad
 |\widehat\mu_n-\bar X_n|=O_P(n^{-3/4}).
\]

For the conditional law, write $u_j=E_q\mu_j$, $v_j=\operatorname{Var}_q(\mu_j)$, $\bar w_j=E_qw_j$, $a_j=N_j+\phi_0$ and $a_+=n+2\phi_0$. The centered draw decomposes as
\[
 \sqrt n\{\mu(G)-\widehat\mu_n\}
 =\sqrt n\sum_j\bar w_j(\mu_j-u_j)
 +\sqrt n\sum_j(w_j-\bar w_j)u_j
 +\sqrt n\sum_j(w_j-\bar w_j)(\mu_j-u_j).
\]
The Dirichlet covariance and~\eqref{eq:variance-bound} give
\begin{align*}
 n\operatorname{Var}_q\!\left(\sum_j(w_j-\bar w_j)u_j\right)
 &\le \frac{n}{a_++1}\sum_j\bar w_j u_j^2=o_P(1),\\
 nE_q\!\left[\left\{\sum_j(w_j-\bar w_j)(\mu_j-u_j)\right\}^2\right]
 &\le\frac{n}{a_++1}\sum_j\frac{\bar w_j}{N_j+\tau^{-2}}=O(n^{-1}).
\end{align*}
The first bound uses $W_2^2(\bar G,\delta_0)=o_P(1)$, by localization and the mean--mode bridge. Fix $\epsilon>0$ and define $A_\epsilon=\{j:N_j\ge\epsilon n\}$. For these labels, localization puts their normal centers in a compact interior neighborhood of zero, so their centered truncated-normal laws are asymptotically equivalent in total variation to $N\{0,(N_j+\tau^{-2})^{-1}\}$. The variance of their contribution is
\[
 v_{n,\epsilon}:=n\sum_{j\in A_\epsilon}\frac{\bar w_j^2}{N_j+\tau^{-2}}
 =\sum_{N_j\ge\epsilon n}\frac{N_j}{n}+O(n^{-1}).
\]
For the omitted sum $T_{n,\epsilon}=\sqrt n\sum_{N_j<\epsilon n}\bar w_j(\mu_j-u_j)$,
\[
 E_qT_{n,\epsilon}^2\le n\sum_{N_j<\epsilon n}\frac{\bar w_j^2}{N_j+\tau^{-2}}
 \le C\epsilon+C/n,\qquad
 1-2\epsilon\le\sum_{N_j\ge\epsilon n}N_j/n\le1.
\]
The retained centered normal sum has variance $v_{n,\epsilon}$. Combining its TV approximation, the omitted variance bound and a coupling with one standard normal gives
\begin{align*}
 &d_{\rm BL}\left(\mathcal L_q\{\sqrt n(\mu(G)-\widehat\mu_n)\},N(0,1)\right)\\
 &\qquad\le o_P(1)+\sqrt{C\epsilon+C/n}
             +C|\sqrt{v_{n,\epsilon}}-1|,\\
 &1-2\epsilon+o(1)\le v_{n,\epsilon}\le1+o(1).
\end{align*}
Take $n\to\infty$ first, then $\epsilon\downarrow0$.

For an unprofiled law with total deficit $o_P(1)$, Proposition~\ref{prop:profiling-stability} and the first-moment identity give
\[
\begin{gathered}
 d_{\rm TV}(q,q^{\rm prof})=o_P(1),\\
 \sqrt n|E_q\mu(G)-E_{q^{\rm prof}}\mu(G)| \le\sqrt n\rho_*(\bar G(q),\bar G(q^{\rm prof}))=o_P(1).
\end{gathered}
\]
Total variation contracts under the scaled mean map, transferring the conditional law. If $Q_{n,p}$ is its posterior $p$-quantile, continuity and strict increase of $\Phi$ give $\sqrt n(Q_{n,p}-\widehat\mu_n)=z_p+o_P(1), 0<p<1$.
Taking $p=\alpha/2,1-\alpha/2$ and using $\sqrt n\widehat\mu_n=\sqrt n\bar X_n+o_P(1)\rightsquigarrow N(0,1)$ proves the endpoint and coverage assertions.
\end{proof}

To examine profiling, tilt the active factor $q_A$ of a sparse global optimum, with fixed $b\ne0$: $d\widetilde q_A(u)=\frac{e^{b\sqrt n u}}{E_{q_A}e^{b\sqrt n\mu}}\,dq_A(u)$.
Its count is $n-O_P(1)$ and its normal center is interior. Completing the square gives
\[
 E_{\widetilde q_A}\mu-E_{q_A}\mu=\frac b{\sqrt n}+o_P(n^{-1/2}),\qquad
 \KL(\widetilde q_A\Vert q_A)=\frac{b^2}{2}+o_P(1).
\]
The centered conditional limit remains $N(0,1)$, while
\[
 \sqrt n\,\widehat\mu_n^{\rm tilt}\rightsquigarrow N(b,1),\qquad
 P_*\{0\in\mathrm{CI}_n^{\rm tilt}\}\longrightarrow
 \Phi(z_{1-\alpha/2}-b)-\Phi(-z_{1-\alpha/2}-b).
\]

\subsection{Optimization deficit and factor stability}

\begin{proof}[Gaussian refinements of Proposition~\ref{prop:optimization-error}]
The general assertions are proved in Appendix~\ref{app:ef-opt}. We establish the scalar comparison and its centered Gaussian consequences.

\step{Step 1: Localization with a tight deficit.}
Proposition~\ref{prop:optimization-error}(i), with $d=1,k=2,k_*=1,\kappa=1$, and Lemma~\ref{lem:ee-bridge} give, respectively,
\begin{align*}
 \rho(G_{\widetilde r_n}^\circ)&=O_P(n^{-1/2}),&
 \rho_*(\widetilde G_n^{\rm VI},G_{\widetilde r_n}^\circ)&=O_P(n^{-3/4}),\\
 (1-\phi_0)\log(1+\widetilde m_n)&=O_P(1)&& (\phi_0<1),\\
 (\phi_0-1)\log\{n/(1+\widetilde m_n)\}&=O_P(1)&& (\phi_0>1).
\end{align*}
For the centered prior on the sparse branch, label the redundant component as~1. Since $|S_1|\le\widetilde m_n\max_i|X_i|=O_P(\sqrt{\log n})$, the active factor has
\[
\begin{gathered}
 A_2=n-\widetilde m_n+\lambda,\qquad  c_2=\frac{\sqrt nZ_{1n}-S_1}{A_2} =\bar X_n+O_P(\sqrt{\log n}/n),\\
 \bar\vartheta_2=c_2+o_P(n^{-1/2}),\qquad  \bar w_1=\frac{\phi_0+\widetilde m_n}{n+2\phi_0}=O_P(n^{-1}).
\end{gathered}
\]
The mean estimate holds on the event $|c_2|\le M/2$, whose probability tends to one. For $r_u=f_u/f_0$, the Hermite identity of Lemma~\ref{lem:hermite-tangent} gives $\|r_u-1-ux\|_*^2=e^{u^2}-1-u^2\le C_Mu^4$ for $|u|\le M$. Writing $p_{\bar G}/\varphi-1=\bar w_1(r_{\bar\vartheta_1}-1)+\bar w_2(r_{\bar\vartheta_2}-1)$, the compact ratio envelope therefore gives $\|\widetilde h_n^{\rm VI}-Z_{1n}x\|_*\le\sqrt n\bar w_1\|r_{\bar\vartheta_1}-1\|_*+\sqrt n|\bar w_2\bar\vartheta_2-\bar X_n|+\sqrt{C_M}\sqrt n\bar w_2\bar\vartheta_2^2$, and hence
\[
 \|\widetilde h_n^{\rm VI}-Z_{1n}x\|_*
 =o_P(1).
\]
The one-point transport identity yields
\begin{align*}
 nW_2^2(\widetilde G_n^{\rm VI},\delta_0)
 &=\bar w_2(\sqrt n\bar\vartheta_2)^2+n\bar w_1\bar\vartheta_1^2\\
 &\le(Z_{1n}+o_P(1))^2+(\phi_0+\widetilde m_n)M^2=O_P(1).
\end{align*}
These bounds use tight counts; centering $S_1=o_P(1)$ and count selection require the vanishing deficit below.

For $\phi_0>1$, the tight-deficit localization above gives compact
positive weight fractions and bounded split coordinate with arbitrarily high
probability. Lemma~\ref{lem:ge-dense-profile} at the fit and its recovery at
$(1/2,(Z_{2n})_+)$, first truncated and then exhausted, give
\[
 Q_n(1/2,(Z_{2n})_+)-Q_n(\widetilde s_n,\widetilde C_n^\circ)
 \le\delta_n+o_P(1),\qquad
 Q_n(s,C)=\tfrac12Z_{1n}^2+\tfrac12CZ_{2n}-\tfrac14C^2+K_{\phi_0,\pi}(s).
\]
For $z\in\mathbb R$, $C\ge0$ and $s\in(0,1)$,
\begin{align*}
 \tfrac14z_+^2-\tfrac12Cz+\tfrac14C^2
 &=\tfrac14(C-z_+)^2+\tfrac12z_-C,\\
 K_{\phi_0,\pi}(1/2)-K_{\phi_0,\pi}(s)
 &=-(\phi_0-1)\log\{4s(1-s)\}
 \ge4(\phi_0-1)(s-1/2)^2.
\end{align*}
Substitution proves~\eqref{eq:dense-optimization-gap} and~\eqref{eq:dense-optimization-distance},
with the classification loss dropped only in the upper bound.

\step{Step 2: A fixed-error example.}
For $a>0$, set $C_n=(Z_{2n})_++a\mathbf1\{Z_{2n}>0\}$ and $\widetilde r_n=r^{1/2,C_n}$.
Use the jointly measurable recovery of Lemma~\ref{lem:ge-dense-profile}, including its balanced fallback. On each fixed event $C_n\le L$, its exact moment equations and vanishing classification loss give
\begin{align*}
 \delta_n
 &=\tfrac14\{C_n-(Z_{2n})_+\}^2+\tfrac12(Z_{2n})_-C_n+o_P(1)
 =\tfrac{a^2}4\mathbf1\{Z_{2n}>0\}+o_P(1),\\
 \sqrt nW_2^2(\widetilde G_n^{\rm VI},\delta_0)
 &=\langle\widetilde h_n^{\rm VI},H_2\rangle_*=C_n+o_P(1).
\end{align*}
The second line uses~\eqref{eq:dense-tangent},~\eqref{eq:gaussian-moment-identities} and the bridge from Step~1. Since $C_n=O_P(1)$, let $L\to\infty$ after the sample limit. The map $z\mapsto z_++a\mathbf1\{z>0\}$ is continuous off zero and $\Pp(Z_2=0)=0$, proving~\eqref{eq:fixed-error-example}.

\step{Step 3: Vanishing deficits.}
Now suppose $\delta_n=o_P(1)$. Simultaneously for every competitor $r$, $\mathcal L_n(\widetilde r_n)\ge\mathcal L_n(r)-\delta_n$.
On the sparse branch, the sparse comparison in Step~3 of the proof of Proposition~\ref{prop:optimization-error} in Appendix~\ref{app:ef}, with $d=1$, $k=2$ and $k_*=1$, gives count and factor concentration and the finer law of Theorem~\ref{thm:ef-sparse-finer}, including its centered scalar Gaussian form. To obtain the score centering deferred in Step~1, use the exact factor mean
$a(m,S)$ of Equation~\eqref{eq:factor-mean-derivative}. Symmetry and positivity
of the factor density give
\[
 a(m,0)=0,\qquad a(m,-S)=-a(m,S),\qquad
 \partial_Sa(m,S)=\operatorname{Var}_{q_{m,S}}(\mu)>0.
\]
For each fixed $K<\infty$ and $\epsilon>0$, continuity gives
\[
 c_{K,\epsilon}:=\min_{0\le m\le K}a(m,\epsilon)>0,
 \qquad
 \Pr(|S_1|\ge\epsilon)
 \le\Pr(\widetilde m_n>K)
    +\Pr\{|a(\widetilde m_n,S_1)|\ge c_{K,\epsilon}\}.
\]
The redundant mean is exactly $a(\widetilde m_n,S_1)=\bar\vartheta_1$ and
converges to zero. Take $n\to\infty$ first and then $K\to\infty$; tightness
of $\widetilde m_n$ proves $S_1=o_P(1)$ without discarding truncation.

On the dense branch, the nonnegative gaps in Step~1 give $\widetilde s_n\xrightarrow{P}1/2$ and $\widetilde C_n^\circ-(Z_{2n})_+\xrightarrow{P}0$.
On the critical branch, the critical comparison in Step~3 of the proof of Proposition~\ref{prop:optimization-error} in Appendix~\ref{app:ef}, with $d=1$, $k=2$ and $k_*=1$, transfers the joint selected density and transportation law.

The factors of $\widetilde q_n$ are exactly profiled. The posterior results thus use the same counts and scores; Equation~\eqref{eq:assignment-improvement} bounds the assignment-product KL by $\varepsilon_n=\delta_n=o_P(1)$, giving its separate allocation transfer.
\end{proof}

\appendixtoolheading{Gaussian stability under factor error}

\begin{proof}[Gaussian specialization of Proposition~\ref{prop:profiling-stability}]
Apply Appendix~\ref{app:ef-opt} with $d=1$, $k=2$ and $A(\theta)=\theta^2/2$. The Gibbs identity and Dirichlet bound give~\eqref{eq:profiling-gap} and~\eqref{eq:unprofiled-weight-mean}, with $a_+=n+2\phi_0$. For the centered prior the linear entropy bound uses $\sigma_N^2=(N+\lambda)^{-1}$, giving~\eqref{eq:unprofiled-location-mean}.

For $r_\mu=f_\mu/\varphi$ and $|\mu|,|\nu|\le M$,
\[
\begin{gathered}
 \|r_\mu\|_*\le e^{M^2/2},\qquad  \|r_\mu-r_\nu\|_*\le\sqrt{1+M^2}e^{M^2/2}|\mu-\nu|,\\
 \frac{a_j^2}{N_j+\lambda}\le\max(1,\phi_0/\lambda)a_j,\qquad  |\mu^2-\nu^2|\le2M|\mu-\nu|.
\end{gathered}
\]
Substitution of these constants into the weighted comparison in Proposition~\ref{prop:profiling-stability} gives, including zero counts,
\[
 \rho_*(\bar G(q),\bar G(q^p))+
 |W_2^2(\bar G(q),\delta_0)-W_2^2(\bar G(q^p),\delta_0)|
 \le C\{\sqrt{D/n}+D/n\}.
\]
The constants depend only on the fixed model parameters.

The finer sparse mean and weight estimates, the $nW_2^2$ expansion, and joint conditional transfer with allocations are already established in the proof of Proposition~\ref{prop:profiling-stability}. Its Pinsker bound applies before any data-dependent scaled map and the allocation factors are unchanged by profiling.
\end{proof}

\section{Proofs for variational posterior distributions}\label{app:fullvb}

The general theorem transfers an assumed regular variational Bernstein--von Mises approximation to density and transportation laws. For exponential families, the factor calculations below establish that approximation and the finer posterior and mean results; centered Gaussian formulas follow by specialization.

Conditional orders refer to the variational law for the observed data:
\begin{align*}
 R_n=o_{\widehat q_n}(1)
 &\quad\Longleftrightarrow\quad
 \widehat q_n(\|R_n\|>\epsilon)\xrightarrow{P}0\quad(\epsilon>0),\\
 R_n=O_{\widehat q_n}(1)
 &\quad\Longleftrightarrow\quad
 \forall\epsilon>0\ \exists K<\infty:\
 \limsup_n\Pp\{\widehat q_n(\|R_n\|>K)>\epsilon\}<\epsilon.
\end{align*}
Here $\xrightarrow{P}$ concerns sampling probability.

\appendixtoolheading{Uniform factor approximation and stability tools}\label{app:posterior-tools}
The following results give the uniform total-variation approximations and quantitative transfer bounds used in the posterior theorems. The redundant location factors are retained in the joint reference law.

\begin{lemma}[Uniform active-factor Laplace limit]\label{s7:lem:laplace}
Let $Q_{N,U}(d\theta)\propto\pi(\theta)e^{U^\top\theta-NA(\theta)}d\theta$. Suppose its likelihood mode $\eta=(\nabla A)^{-1}(U/N)$ lies in a fixed compact interior neighborhood of a truth. Uniformly there as $N\to\infty$, the law of $\sqrt N(\theta-E_Q\theta)$ tends in total variation to $N_d(0,I(\eta)^{-1})$, and its covariance times $N$ tends to $I(\eta)^{-1}$. There is also a uniform exponential tail bound for its centered squared rescaled norm.
\end{lemma}

\begin{proof}
For the interior mode $\eta=(\nabla A)^{-1}(U/N)$,
$U^\top\theta-NA(\theta)-\{U^\top\eta-NA(\eta)\}=-ND_A(\theta,\eta)$.
Thus the normalized factor is exactly the one in Lemma~\ref{lem:app-laplace}(a).
Its centered total-variation, covariance and exponential-moment conclusions
give all three assertions with the stated compact uniformity.
\end{proof}

\begin{lemma}[Uniform Dirichlet normal and Gamma approximation]\label{s7:lem:dir}\label{lem:beta-gamma}
Fix an active set $A$ of size $s\ge1$ and a redundant set $R$ of size $r=k-s$. Let $N_i\ge0$, $m_j\in[0,K]$, $\sum_{i\in A}N_i+\sum_{j\in R}m_j=n$, and
\[
 w\sim\operatorname{Dir}\big((N_i+\phi_0)_{i\in A},(m_j+\phi_0)_{j\in R}\big),\quad
 v_i=\frac{w_i}{\sum_{a\in A}w_a},\quad
 p_i=\frac{N_i+\phi_0}{\sum_{a\in A}(N_a+\phi_0)}.
\]
For $p_i\ge\delta>0$, uniformly over these counts,
\begin{equation}\label{eq:dirichlet-joint-tv}
 d_{\TV}\left(\mathcal L\{\sqrt n(v_{1:s-1}-p_{1:s-1}),(nw_j)_{j\in R}\},
 N_{s-1}(0,M(p))\otimes\bigotimes_{j\in R}\operatorname{Gamma}(\phi_0+m_j,1)\right)\longrightarrow0,
\end{equation}
where $M(p)=\operatorname{diag}(p_{1:s-1})-p_{1:s-1}p_{1:s-1}^\top$. Empty blocks are omitted. In particular, for $w\sim\operatorname{Beta}(\phi_0+m,\phi_0+n-m)$, $\sup_{0\le m\le K}d_{\TV}\{\mathcal L(nw),\operatorname{Gamma}(\phi_0+m,1)\}\longrightarrow0$.
\end{lemma}

\begin{proof}
Take independent rate-one Gamma variables with shapes $a_i=N_i+\phi_0$ for $i\in A$ and $b_j=m_j+\phi_0$ for $j\in R$. With $Y_A=\sum_{i\in A}Y_i$,
\[
 v_i=Y_i/Y_A,\qquad w_j=\frac{Y_j}{Y_A+\sum_{l\in R}Y_l},\qquad
 a_+=n+k\phi_0-b_+,\quad b_+=\sum_{j\in R}b_j.
\]
Gamma sum/proportion independence gives $v\perp(Y_A,(Y_j)_{j\in R}), v\perp w_R$.

\step{Step 1: Uniform Gamma approximation in total variation.}
For $r>0$, the density of $x=(nw_j)_{j\in R}$ on $x_j>0$, $t=\sum_jx_j<n$, divided by the product-Gamma density, is $\frac{\Gamma(n+k\phi_0)}{\Gamma(n+k\phi_0-b_+)n^{b_+}}(1-t/n)^{n+k\phi_0-b_+-1}e^t$.
Uniform Stirling expansion and the expansion of $\log(1-t/n)$ give
\[
 e_n(L):=\sup_{\substack{m_j\le K,\ x_j>0\\\sum_jx_j\le L}}
 |f_n(x)/g(x)-1|\longrightarrow0,
\]
where $f_n$ is the scaled Dirichlet density and $g$ the product-Gamma density. Their unit integrals and Markov's inequality give
\[
 d_{\TV}(f_n,g)=\int(g-f_n)_+
 \le e_n(L)+\mathbb P_g\Big\{\sum_jx_j>L\Big\}
 \le e_n(L)+\frac{r(\phi_0+K)}L.
\]
Taking $n\to\infty$ before $L\to\infty$ proves compact-uniform multivariate TV convergence. For $r=1,s=1$ this is the Beta-to-Gamma assertion.
\step{Step 2: Uniform active Dirichlet approximation.}
For $s>1$, use $s-1$ free coordinates $z_i=\sqrt n(v_i-p_i)$ and put $z_s=-\sum_{i<s}z_i$. Then $\sum_{i=1}^sz_i=0$, and the leading linear term is $\frac{a_+}{\sqrt n}\sum_i z_i=0$.
Uniformly for $p_i\ge\delta$ and $\|z\|\le L$,
\begin{align*}
 \log(p_i+z_i/\sqrt n)
 &=\log p_i+\frac{z_i}{p_i\sqrt n}-\frac{z_i^2}{2np_i^2}+O_L(n^{-3/2}),\\
 \sum_i(a_+p_i-1)\log\frac{p_i+z_i/\sqrt n}{p_i}
 &=-\frac{a_+}{2n}\sum_i\frac{z_i^2}{p_i}+O_L(n^{-1/2}).
\end{align*}
Stirling's expansion, the Jacobian $n^{-(s-1)/2}$ and $a_+/n=1+O(n^{-1})$ yield the density
\[
 f_{n,p}(z)=(2\pi)^{-(s-1)/2}\Big(\prod_{i=1}^sp_i\Big)^{-1/2}
 e^{-\frac12\sum_i z_i^2/p_i}\{1+o(1)\}.
\]
The leading density $g_p$ is $N_{s-1}(0,M(p))$, since in these free coordinates $\det M(p)=\prod_{i=1}^s p_i$ and $z_{1:s-1}^\top M(p)^{-1}z_{1:s-1}=\sum_{i=1}^s z_i^2/p_i$.
As in Step~1, $d_{\TV}(f_{n,p},g_p)\le\sup_{\|z\|\le L}|f_{n,p}/g_p-1|+\Pr_{g_p}(\|z\|>L)$.
The Gaussian tails vanish uniformly on the compact simplex. Take $n\to\infty$ and then $L\to\infty$. Exact independence gives the finite-product bound
\[
 d_{\rm TV}(P_{n,A}\otimes P_{n,R},G_A\otimes G_R)
 \le d_{\rm TV}(P_{n,A},G_A)+d_{\rm TV}(P_{n,R},G_R)\to0,
\]
where these are the active and redundant laws and references in~\eqref{eq:dirichlet-joint-tv}. For $s=1$ the active block is empty; for $r=0$ the redundant block is empty. Redundant zero counts are included because $b_j\ge\phi_0>0$.
\end{proof}

\begin{proposition}[Uniform joint approximation of profiled factors]\label{s7:prop:joint-tv}
Use the counts and active sets of Lemma~\ref{s7:lem:dir}. Let the active exponential-family factors be $Q_i(d\theta)\propto\pi(\theta)e^{U_i^\top\theta-N_iA(\theta)}d\theta$, with likelihood modes $\eta_i=(\nabla A)^{-1}(U_i/N_i)$ in fixed compact interior neighborhoods of their assigned truths, and means $\mu_i$. Let $Q_j$ denote each actual redundant location factor. Uniformly over $m_j\le K$, $p_i\ge\delta$ and these mode sets, the joint law under the profiled mean-field global factors of
\[
 \left(\sqrt n(v_{1:s-1}-p_{1:s-1}),
 (\sqrt{N_i}(\theta_i-\mu_i))_{i\in A},
 (nw_j)_{j\in R},(\theta_j)_{j\in R}\right)
\]
is within $o(1)$ total variation of
\begin{equation}\label{eq:joint-global-factor-tv}
 N_{s-1}(0,M(p))\otimes\bigotimes_{i\in A}N_d(0,I(\eta_i)^{-1})
 \otimes\bigotimes_{j\in R}\operatorname{Gamma}(\phi_0+m_j,1)
 \otimes\bigotimes_{j\in R}Q_j.
\end{equation}
For sparse optima the approximation holds in sampling probability after compact exhaustion. It also holds for vanishing-total-deficit laws, using their own location means and redundant factors and the profiled active modes. The discrepancy is bounded by the profiled approximation error plus $C\sqrt{D}+o_P(1)$, where $D$ is the global-factor profiling KL. The observed-count reference requires no unique maximizing count.
\end{proposition}

\begin{proof}
\step{Step 1: Profiled product approximation.}
Let $P_n$ be the transformed global-factor law and $Q_n$ the product in~\eqref{eq:joint-global-factor-tv}. Mean-field independence and Lemmas~\ref{s7:lem:dir} and~\ref{s7:lem:laplace} give
\[
 d_{\TV}(P_n,Q_n)
 \le d_{\TV}(\text{weight blocks})
       +\sum_{i\in A}d_{\TV}\{\mathcal L(\sqrt{N_i}(\theta_i-\mu_i)),N_d(0,I(\eta_i)^{-1})\}
 =o(1).
\]
The redundant factors are identical in the two products. The estimate is uniform on the stated count, fraction and interior-mode sets. Sparse localization puts the data in such sets with arbitrarily high probability, so compact exhaustion gives the sampling-probability assertion.
\step{Step 2: Approximately profiled laws.}
Let $q^p$ profile the global factors at the same responsibilities as $q$. Use the transformation $T_n$ in the statement, centered at $\mu_i(q)$, for both laws. The profiling identity, Pinsker and linear entropy bounds give
\[
\begin{gathered}
 D=\KL(q^{\rm glob}\Vert(q^p)^{\rm glob}),\qquad d_{\TV}\{T_{n\#}q^{\rm glob},T_{n\#}(q^p)^{\rm glob}\} \le\sqrt{D/2},\\
 \sqrt{N_i}\|\mu_i(q)-\mu_i(q^p)\|\le C\sqrt D.
\end{gathered}
\]

Let $\mathsf N_i^p$ be the active Gaussian translated by $\sqrt{N_i}\{\mu_i(q^p)-\mu_i(q)\}$, and let $Q_R^p,Q_R$ be the products of the redundant location factors. Uniform positive definiteness, marginal contraction and product factorization give $d_{\TV}\{\mathsf N_i^p,N_d(0,I(\eta_i)^{-1})\}\le C\sqrt D$ and $d_{\TV}(Q_R^p,Q_R)\le\sqrt{D/2}$.
If $e_n$ is the uniform profiled error from Step~1 and $\mathcal Q_n(q)$ is the reference product using the original means and redundant factors, the triangle inequality gives
\begin{align*}
 d_{\rm TV}\{T_{n\#}q^{\rm glob},\mathcal Q_n(q)\}
 &\le d_{\rm TV}\{T_{n\#}q^{\rm glob},T_{n\#}(q^p)^{\rm glob}\}
       +e_n\\
 &\quad+\sum_{i\in A}d_{\rm TV}\{\mathsf N_i^p,N_d(0,I(\eta_i)^{-1})\}
       +d_{\rm TV}(Q_R^p,Q_R)\\
 &\le\sqrt{D/2}+e_n+C\sqrt D+\sqrt{D/2}
 \le e_n+C'\sqrt D.
\end{align*}
The deficit decomposition gives $D=o_P(1)$. No location concentration of a redundant factor is required.
\step{Step 3: Centered Gaussian reduction.}
For $d=1,k=2,k_*=1$, the active-proportion block is absent. On bounded events for $m=N_1$ and $Z_{1n}$, with $S_1=o_P(1)$, the active untruncated normal has
\[
\begin{gathered}
 c_2=\frac{\sqrt nZ_{1n}-S_1}{n-m+\lambda},\qquad  \sigma_2^2=(n-m+\lambda)^{-1},\\
 \sqrt n c_2=Z_{1n}+o_P(1),\qquad n\sigma_2^2=1+o_P(1).
\end{gathered}
\]
Its truncation tails vanish uniformly, giving the $N(Z_{1n},1)$ factor. For the redundant law,
\[
 \frac{dQ_1}{d\pi_m}(u)=\frac{e^{S_1u}}{E_{\pi_m}e^{S_1U}},\qquad
 e^{-2M|S_1|}\le\frac{dQ_1}{d\pi_m}\le e^{2M|S_1|},\qquad
 d_{\TV}(Q_1,\pi_m)\le e^{2M|S_1|}-1=o_P(1).
\]
The product comparison gives
\begin{align*}
 &d_{\rm TV}\{\mathcal L_q(nw_1,\mu_1,\sqrt n\mu_2),
        \operatorname{Gamma}(\phi_0+m,1)\otimes\pi_m\otimes N(Z_{1n},1)\}\\
 &\quad\le d_{\rm TV}\{\mathcal L_q(nw_1),\operatorname{Gamma}(\phi_0+m,1)\}
       +(e^{2M|S_1|}-1)+o_P(1)\\
 &\qquad+C\{|\sqrt nc_2-Z_{1n}|+|n\sigma_2^2-1|\}=o_P(1).
\end{align*}
The $o_P(1)$ term is the active truncation error; Lemma~\ref{lem:beta-gamma} bounds the weight term. This proves~\eqref{eq:sparse-factor-tv} with the observed count $m$ and score $Z_{1n}$. For unprofiled fits, Step~2 and the root-$n$ mean bound preserve this observed-score center. Exhaust the bounded events before applying the nonlinear density and transportation maps.
\end{proof}

\begin{lemma}[Scaled quadratic moments from KL]\label{s7:lem:quad}
Let $P$ be a profiled location factor of count $N$, with the uniform sub-Gaussian proxy $c_\pi/(N+1)$. For $D=\KL(Q\Vert P)$ and fixed $H\succ0$,
\begin{equation}
 |E_Q\|\theta-E_P\theta\|_H^2-E_P\|\theta-E_P\theta\|_H^2|
 \le C_H(\sqrt D+D)/(N+1).                                \label{eq:s7-4}
\end{equation}
The centered variance traces obey the same bound.
\end{lemma}

\begin{proof}
Set $X=(N+1)\|\theta-E_P\theta\|_H^2$ and $Y=X-E_PX$. The sub-Gaussian bound of Lemma~\ref{lem:gc-subg} gives
\[
\begin{gathered}
 P(X>x)\le Ce^{-cx},\\
 E_PX^m=m\int_0^\infty x^{m-1}P(X>x)\,dx\le C_1^m m!,\qquad E_P|Y|^m\le C_3^m m!.
\end{gathered}
\]
Since $E_PY=0$, the centered exponential series implies, for sufficiently small $c_2>0$,
\[
 \log E_Pe^{tY}\le\log\left(1+\sum_{m\ge2}(C_3|t|)^m\right)
 \le C_2t^2\qquad(|t|\le c_2).
\]
Entropy duality \citep[Section 3.6]{WainwrightJordan2008}, at both signs, yields $|E_QY|\le D/t+C_2t, (0<t\le c_2)$.
For $D>0$, choose
\[
 t=\begin{cases}\sqrt{D/C_2},&D\le C_2c_2^2,\\c_2,&D>C_2c_2^2.\end{cases}
 \qquad
 |E_QY|\le\begin{cases}2\sqrt{C_2D},&D\le C_2c_2^2,\\
 D/c_2+C_2c_2,&D>C_2c_2^2,
 \end{cases}
 \le C(\sqrt D+D).
\]
When $D=0$, $Q=P$. Division by $N+1$ proves~\eqref{eq:s7-4}.

Linear entropy duality gives $\|E_Q\theta-E_P\theta\|_H^2\le CD/(N+1)$. Therefore
\[
 \operatorname{tr}\{H(\operatorname{Cov}_Q\theta-\operatorname{Cov}_P\theta)\} =E_Q\|\theta-E_P\theta\|_H^2-E_P\|\theta-E_P\theta\|_H^2 -\|E_Q\theta-E_P\theta\|_H^2,
\]
which gives the centered variance bound.
\end{proof}

\paragraph{Assignment improvement identity.}
For fixed global factors, let $b_{lj}=E\log w_j+E\log f_{\theta_j}(X_l)$ and $s_{lj}=\frac{e^{b_{lj}}}{\sum_a e^{b_{la}}}$.
Write $\cL_n(q,r)$ for the ELBO with these global factors and assignment probabilities $r$. The log-partition entropy identity gives
\begin{align}
 \cL_n(q,s)-\cL_n(q,r)
 &=\sum_l\left\{\log\sum_j e^{b_{lj}}-\sum_jr_{lj}b_{lj}-H(r_l)\right\}\notag\\
 &=\sum_l\KL(r_l\Vert s_l)
 \le \sup_{q',r'}\cL_n(q',r')-\cL_n(q,r).
 \label{eq:assignment-improvement}
\end{align}
The inequality holds because $(q,s)$ is admissible. Thus assignment improvement is bounded by the original law's total global deficit.

\subsection{Proof of the density part of Theorem~\ref{thm:fullvb}}
\begin{proof}
Let $\xi=(\widetilde w_1,\ldots,\widetilde w_{k_*-1},\theta_1,\ldots,\theta_{k_*})$ be the regular chart of Section~\ref{sec:posterior}, with $\widetilde w_{k_*}=1-\sum_{i<k_*}\widetilde w_i$, and let $G(\xi)=\sum_i\widetilde w_i\delta_{\theta_i}$. Write
\[
U_n=\sqrt n\bigl(\xi-\widehat\xi_n^{\rm VI}\bigr),\qquad \widehat d_{n,\rm reg}=\sqrt n\bigl(\widehat\xi_n^{\rm VI}-\xi_*\bigr),\qquad s=\nabla_\xi\log p_{G(\xi)}\big|_{\xi=\xi_*}.
\]

\step{Step 1: Tangent expansion.}
Put $r_\xi=p_{G(\xi)}/p_{G_*}$. On a compact convex neighborhood $\mathcal V$ of $\xi_*$, Assumption~\ref{ass:smooth} gives the operator bounds
\[
 \sup_{\xi\in\mathcal V}\|D_\xi r_\xi\|_{\rm op}\le C\|F\|_*,
 \qquad
 \sup_{\xi\in\mathcal V}\|D_\xi^2r_\xi\|_{\rm op}\le C\|F\|_*.
\]
Its derivative at $\xi_*$ is $\mathcal Du=u^\top s$. The integral Taylor remainder at two endpoints gives, for $\xi,\xi'\in\mathcal V$,
\begin{equation}\label{eq:chart-taylor}
\Bigl\|\frac{p_{G(\xi)}-p_{G(\xi')}}{p_{G_*}}-\mathcal D(\xi-\xi')\Bigr\|_*\le C_1\norm F_*\bigl(\|\xi-\xi_*\|+\|\xi'-\xi_*\|\bigr)\|\xi-\xi'\| .
\end{equation}
In particular $\langle \mathcal Du,\mathcal D v\rangle_*=u^\top P_*(ss^\top)v=u^\top Iv$, that is, $I=\mathcal D^*\mathcal D$.

For a variational draw, separate the active and redundant atoms and put
\[
 G=\sum_{i\in\mathcal A_n}w_i\delta_{\theta_i}
   +\sum_{j\in\mathcal R_n}w_j\delta_{\vartheta_j},\qquad
 \rho_n=\sum_{j\in\mathcal R_n}w_j,\qquad
 \sum_{i\in\mathcal A_n}w_i\delta_{\theta_i}=(1-\rho_n)G(\xi).
\]
The kernel envelope gives
\begin{equation}\label{eq:redundant-removal}
\Bigl\|\frac{p_G-p_{G(\xi)}}{p_{G_*}}\Bigr\|_*\le2\norm F_*\rho_n .
\end{equation}
Choose $b>0$ with $B(\xi_*,b)\subset\mathcal V$ and put
\[
 \Omega_n=\{\xi\in\mathcal V,\ \widehat\xi_n^{\rm VI}\in\mathcal V\},\qquad
 \widehat q_n(\Omega_n^c)
 \le\widehat q_n\{\|U_n\|>b\sqrt n/2\}
       +\mathbf1\{\|\widehat d_{n,\rm reg}\|>b\sqrt n/2\}=o_P(1).
\]
On $\Omega_n$, apply~\eqref{eq:chart-taylor} twice, at $(\xi,\widehat\xi_n^{\rm VI})$ and at $(\widehat\xi_n^{\rm VI},\xi_*)$, multiply by $\sqrt n$, and combine with~\eqref{eq:redundant-removal}:
\begin{equation}\label{eq:random-tangent}
\mathfrak h_n(G)=\widehat h_{n,\rm reg}+\mathcal D U_n+\mathcal E_n,\qquad
\|\mathcal E_n\|_*\le\frac{C_2}{\sqrt n}\bigl(\|U_n\|+\|\widehat d_{n,\rm reg}\|\bigr)^2+2\norm F_*\sqrt n\,\rho_n .
\end{equation}
Assumption~\ref{ass:vbBvM} gives
\[
 U_n=O_{\widehat q_n}(1),\qquad
 \widehat d_{n,\rm reg}=O_P(1),\qquad
 \sqrt n\rho_n=o_{\widehat q_n}(1).
\]
Define $\mathcal E_n$ by~\eqref{eq:random-tangent} on all draws. For each $\epsilon>0$,
\begin{align*}
 \widehat q_n(\|\mathcal E_n\|_*>\epsilon)
 &\le\widehat q_n(\Omega_n^c)\\
 &\quad+\widehat q_n\!\left\{
 C_2n^{-1/2}(\|U_n\|+\|\widehat d_{n,\rm reg}\|)^2
 +2\|F\|_*\sqrt n\rho_n>\epsilon\right\}=o_P(1).
\end{align*}
For the mean summary, use the separate mean redundant-weight clause of Assumption~\ref{ass:vbBvM}:
\[
 \|\widehat h_n^{\rm VI}-\widehat h_{n,\rm reg}\|_*
 \le Cn^{-1/2}\|\widehat d_{n,\rm reg}\|^2
       +2\|F\|_*\sqrt n\sum_{j\in\mathcal R_n}\bar w_{nj}=o_P(1).
\]

\step{Step 2: Conditional approximation.}
Let $Z\sim N_{r_0}(0,V_{\rm MF})$, independent of the data, so that $\nu_n:=\mathcal N_{\T_{\rm reg}}(\widehat h_{n,\rm reg},\Sigma_{\rm MF})=\cL(\widehat h_{n,\rm reg}+\mathcal D Z\mid X^n)$. For $f$ with $\|f\|_\infty\le1$ and $\operatorname{Lip}(f)\le1$, and every $\varepsilon>0$,
\[
\Bigl|\E_{\widehat q_n}f\{\mathfrak h_n(G)\}-\E f(\widehat h_{n,\rm reg}+\mathcal D Z)\Bigr|
\le\varepsilon+2\,\widehat q_n(\|\mathcal E_n\|_*>\varepsilon)+2\,d_{\TV}\bigl(\widehat q_n^{\rm act}\circ U_n^{-1},N(0,V_{\rm MF})\bigr),
\]
because $u\mapsto f(\widehat h_{n,\rm reg}+\mathcal Du)$ is bounded by one. Taking the supremum over $f$, the right side tends to $\varepsilon$ in probability by Step~1 and Assumption~\ref{ass:vbBvM}. Hence
\begin{equation}\label{eq:fullvb-BL}
d_{\BL}\bigl(\widehat{\mathsf Q}_n^G\circ\mathfrak h_n^{-1},\nu_n\bigr)\xrightarrow{P}0 .
\end{equation}

\step{Step 3: Sampling center and random conditional laws.}
The efficient center expansion and score CLT give
\[
 \widehat h_{n,\rm reg}=\mathcal D I^{-1}\mathbb G_ns+o_P(1),\qquad
 \mathbb G_ns\weakto\W(s)\sim N(0,I).
\]
For the standard coordinate vectors $\varepsilon_a$, put $e_a=\mathcal D I^{-1/2}\varepsilon_a$. Then
\[
\begin{gathered}
 (\mathcal D I^{-1/2})^*(\mathcal D I^{-1/2})=I_{r_0},\\
 \mathcal D I^{-1}\W(s) =\sum_a\W(e_a)e_a=\Pi_{\T_{\rm reg}}\W=H_{\rm reg}.
\end{gathered}
\]
Thus $\widehat h_{n,\rm reg}\weakto H_{\rm reg}$, without the flat-profile hypothesis of Corollary~\ref{cor:gauss}.

Coupling the same $\mathcal D Z$ gives
\[
 d_{\BL}\{\mathcal N_{\T_{\rm reg}}(c,\Sigma_{\rm MF}),
 \mathcal N_{\T_{\rm reg}}(c',\Sigma_{\rm MF})\}\le\|c-c'\|_*.
\]
The continuous mapping theorem and~\eqref{eq:fullvb-BL} therefore give the asserted convergence of random probability measures.
\end{proof}

\subsection{Proof of the sparse transportation part of Theorem~\ref{thm:fullvb}}
\begin{proof}
Use the density laws $\mu_n,\nu_n$ of the preceding proof. Equation~\eqref{eq:fullvb-BL} gives their bounded-Lipschitz approximation, and~\eqref{eq:random-tangent}, Assumption~\ref{ass:vbBvM} and the tight sampling center give conditional tightness. Lemma~\ref{lem:conditional-transport} therefore transfers the density approximation jointly to $\Psi_n(G)=\sqrt nW_2^2(G,G_*)$.

On $\T_{\rm reg}$, $\Omega(h_{A,B,0,0})=M_*(A,0)$, and $h\mapsto A$ is linear. Writing $\widehat A_n$ and $Z_A$ for the mass coordinates of $\widehat h_{n,\rm reg}$ and $\mathcal D Z$, the loss marginal gives
\[
d_{\BL}\Bigl(\widehat{\mathsf Q}_n^G\circ\Psi_n^{-1},\ \cL\{M_*(\widehat A_n+Z_A,0)\mid X^n\}\Bigr)\xrightarrow{P}0 .
\]

For zero-sum $a,b$, coupling the same $Z_A$ and using~\eqref{eq:mass-cost-lipschitz},
\[
d_{\BL}\Bigl(\cL\{M_*(a+Z_A,0)\},\cL\{M_*(b+Z_A,0)\}\Bigr)\le\E\min\Bigl\{2,\ \frac{D_*^2}2\|a-b\|_1\Bigr\}\le\frac{D_*^2}2\|a-b\|_1 .
\]
So $a\mapsto\cL\{M_*(a+Z_A,0)\}$ is continuous. By Step~3 of the density proof of Theorem~\ref{thm:fullvb}, $\widehat A_n\weakto A_<$. The continuous mapping theorem and the preceding approximation give the convergence in distribution of the random conditional laws.
\end{proof}

\subsection{Proof of Proposition~\ref{s7:prop:order}}
\begin{proof}
For the latent true class $Z$, the complete-data scores are
\[
 S_{{\rm mass},a}=\frac{\mathbf1\{Z=a\}}{p_a}-\frac{\mathbf1\{Z=k_*\}}{p_{k_*}},\qquad
 S_{{\rm loc},i}=\mathbf1\{Z=i\}\{T-\nabla A(\theta_i^*)\}.
\]
Conditional centering within each class gives
\begin{align*}
 \operatorname{Cov}(S_{\rm mass})
 &=\operatorname{diag}(1/p_a)_{a<k_*}+p_{k_*}^{-1}\mathbf1\mathbf1^\top=M^{-1},\\
 \operatorname{Cov}(S_{{\rm loc},i})&=p_iI_i,\\
 \operatorname{Cov}(S_{\rm mass},S_{{\rm loc},i})&=0,
 \qquad\operatorname{Cov}(S_{{\rm loc},i},S_{{\rm loc},j})=0\quad(i\ne j).
\end{align*}
This is the stated block matrix $I_c$. Differentiation under the exponential-family envelopes and conditional variance decomposition give
\[
 s(X)=E(S_c\mid X),\qquad I_{\rm obs}=\operatorname{Var}\{E(S_c\mid X)\},
 \qquad I_c-I_{\rm obs}=E\{\operatorname{Cov}(S_c\mid X)\}\succeq0.
\]
Both information matrices are positive definite. Congruence and inversion yield
\[
 I_c^{-1/2}I_{\rm obs}I_c^{-1/2}\preceq I
 \ \Longrightarrow\ I_c^{-1}\preceq I_{\rm obs}^{-1}.
\]
Under the chart change,
\[
 V_{\rm MF}'=J_{\rm chart}I_c^{-1}J_{\rm chart}^\top
 \preceq J_{\rm chart}I_{\rm obs}^{-1}J_{\rm chart}^\top=V_{\rm obs}'.
\]
With one atom, $\operatorname{Cov}(S_c\mid X)=0$ and the two covariances agree.

\end{proof}
\subsection{Proof of Theorem~\ref{s7:thm:regular}}
\begin{proof}
\step{Step 1: Conditional regular approximation.}
Theorems~\ref{thm:ef-sparse-counts} and~\ref{thm:ef-sparse-law} give bounded redundant counts, one order-$n$ anchor per truth and a tight efficient chart. Consequently
\begin{align*}
 \sqrt n\sum_{j\,\rm red}\bar w_j
 &=\frac{\sqrt n\sum_{j\,\rm red}(N_j+\phi_0)}{n+k\phi_0}=o_P(1),\\
 q\!\left(\sqrt n\sum_{j\,\rm red}w_j>\epsilon\right)
 &\le\frac{\sqrt n\sum_{j\,\rm red}\bar w_j}{\epsilon}=o_P(1).
\end{align*}
On fixed count, fraction and interior-mode compact sets, Proposition~\ref{s7:prop:joint-tv} gives the centered active Gaussian in TV. The location covariance rescales as
\[
 n\operatorname{Cov}_q(\theta_i)
 =\frac n{N_i}\{I(\eta_i)^{-1}+o_P(1)\}
 \to_P(\pi_i^*I_i)^{-1}
 \quad\text{by Lemma~\ref{s7:lem:laplace}},
\]
while the mass block is
\[
 a_A=\sum_{i\in A}(N_i+\phi_0),\qquad
 \operatorname{Cov}_q(\sqrt n\,v_{1:k_*-1})
 =\frac n{a_A+1}M(p)\to_P M
 \quad\text{(Dirichlet covariance).}
\]
Together these give $V_o$ in~\eqref{eq:s7-1}. Moreover,
\[
\begin{gathered}
 \mu_i-\eta_i=O_P(n^{-1}),\qquad \frac{\bar w_i}{\sum_{a\in A}\bar w_a}-\bar w_i=O_P(n^{-1}),\\
 \sqrt n(\widehat\xi_n^{\rm VI}-\xi_*)=I^{-1}\mathbb G_ns+o_P(1).
\end{gathered}
\]
The first line is Lemma~\ref{lem:app-laplace}(c); the second uses bounded redundant counts; the last follows from Theorem~\ref{thm:ef-sparse-law} and injectivity of the regular chart. Together with redundant-mass negligibility, these verify Assumption~\ref{ass:vbBvM}. Compact exhaustion removes the event restriction.

\step{Step 2: Approximate factors, density and transport.}
For a vanishing-total-deficit fit and its profiled law $q^p$,
\begin{align*}
 0\le\delta(r),D(q)&\le\varepsilon(q)=\delta(r)+D(q)=o_P(1),\\
 d_{\TV}(q^{\rm glob},(q^p)^{\rm glob})&\le\sqrt{D(q)/2}=o_P(1),\\
 \sqrt n\|\mu_i(q)-\mu_i(q^p)\|&\le C\sqrt{D(q)}=o_P(1),\\
 \sqrt n\|\widetilde{\bar w}_A(q)-\widetilde{\bar w}_A(q^p)\|
 &\le C\{\sqrt{D(q)}+D(q)/\sqrt n\}=o_P(1).
\end{align*}
The location and Dirichlet entropy estimates combine into
\[
 \sqrt n\|\widehat\xi_n(q)-\widehat\xi_n(q^p)\|
 \le C\{\sqrt D+D/\sqrt n\}=o_P(1).
\]
For the common covariance $V_o$, uniform positive definiteness gives the recentering cost
\[
 d_{\rm TV}\{N(\sqrt n\widehat\xi_n(q),V_o),
              N(\sqrt n\widehat\xi_n(q^p),V_o)\}
 \le C\sqrt n\|\widehat\xi_n(q)-\widehat\xi_n(q^p)\|=o_P(1).
\]
For the profiled responsibilities, Theorem~\ref{thm:sd-fullsparse} and~\eqref{eq:sparse-fiber-gap} give, in the regular coordinates $u$ used there,
\[
 \tfrac12(\widehat u_n-u_n^*)^\top
 (J+\mathsf L_{\rm coord}^\top\Xi_c^{-1}\mathsf L_{\rm coord})
 (\widehat u_n-u_n^*)\le\delta(r)+o_P(1)=o_P(1),
\]
so $\widehat u_n-u_n^*=o_P(1)$. Transforming back to the ordinary-location chart supplies the efficient-center clause without a stationarity assumption.

Theorem~\ref{thm:fullvb} now applies with $\Sigma=\mathcal D V_o\mathcal D^*$. Write $\mu_n^h$ and $\mu_n^W$ for the observed conditional density-tangent and scaled-loss laws. Its two observed-kernel conclusions are
\[
 d_{\rm BL}\{\mu_n^h,\mathcal N_{\T_{\rm reg}}(\widehat h_{n,\rm reg},\Sigma)\}\to_P0,
 \qquad
 d_{\rm BL}\{\mu_n^W,\mathcal L(M_*(\widehat A_n+Z_A,0)\mid X^n)\}\to_P0.
\]
The random limiting kernels converge instead in distribution, jointly with the sampling center:
\[
 (\mu_n^h,\mu_n^W)\Rightarrow
 \left(\mathcal N_{\T_{\rm reg}}(H_{\rm reg},\Sigma),
       \mathcal L(M_*(A_<+Z_A,0)\mid A_<)\right).
\]
\end{proof}
\subsection{Proof of Theorem~\ref{s7:thm:finer}}
\begin{proof}
\step{Step 1: Joint factor and transportation approximation.}
On fixed count and center truncations, the Dirichlet mean formula and the relative envelope give
\begin{align*}
 E_q\sum_{j\,\rm red}nw_j&=\frac{n\sum_{j\,\rm red}(m_{nj}+\phi_0)}{n+k\phi_0}=O_P(1),\\
 E_q\left\|\sqrt n\sum_{j\,\rm red}w_j\frac{f_{\theta_j}-f_{\theta_0}}{f_{\theta_0}}\right\|_*
 &\le\frac{2\|F\|_*}{\sqrt n}E_q\sum_{j\,\rm red}nw_j=o_P(1).
\end{align*}
For every $\epsilon>0$, Markov's inequality gives
\[
 q\{|w_{\rm act}-1|>\epsilon\}
 \le\frac{E_q\sum_{j\,\rm red}nw_j}{n\epsilon}=o_P(1).
\]
Proposition~\ref{s7:prop:joint-tv} gives the joint reference product
\[
 \mathcal P_n=N_d(z_n,I(\eta_{\rm act})^{-1})
 \otimes\bigotimes_{j\,\rm red}\operatorname{Gamma}(\phi_0+m_{nj},1)
 \otimes\bigotimes_{j\,\rm red}Q_{nj},
\]
whose active normal, redundant weights and actual redundant location laws are mutually independent.

For a draw, put $V_n^q=\sqrt n(\theta_{\rm act}-\theta_0)$ and $R_{nj}^q=nw_j$. Taylor expansion of the active kernel and the exact one-point identity give
\begin{align*}
 \mathfrak h_n(G)&=(V_n^q)^\top S+o_q(1),\\
 nW_{2,H}^2(G,\delta_{\theta_0})
 &=w_{\rm act}\|V_n^q\|_H^2
   +\sum_{j\,\rm red}R_{nj}^q\|\theta_j-\theta_0\|_H^2.
\end{align*}
Put $R_n^q=\sum_{j\,\rm red}R_{nj}^q$. The exact active-weight replacement error is
\[
 \left|w_{\rm act}\|V_n^q\|_H^2-\|V_n^q\|_H^2\right|
 =\frac{R_n^q\|V_n^q\|_H^2}{n}=o_q(1).
\]
Let $\mathcal K_n'$ be the image of $\mathcal P_n$ under the displayed density and loss map, with active covariance $I(\eta_{\rm act})^{-1}$. On fixed count and center truncations, conditional tightness and $w_{\rm act}\to1$ give
\[
 d_{\BL}\!\left(\mathcal L_q\{\mathfrak h_n(G),nW_{2,H}^2(G,\delta_{\theta_0})\},\mathcal K_n'\right)
 \xrightarrow{P}0.
\]
Interior localization gives $I(\eta_{\rm act})^{-1}\to I^{-1}$, so $d_{\BL}(\mathcal K_n',\mathcal K_n)\to0$ in probability. Exhausting the truncations proves~\eqref{eq:s7-3} along the full sequence.

\step{Step 2: Selection and approximate fits.}
Theorem~\ref{thm:ef-sparse-counts} gives, along selected joint subsequences,
\[
 \left(I^{-1/2}\mathbb G_nT,(m_{nj},Q_{nj})_j\right)
 \Rightarrow\left(Z,(M_j,Q_j)_j\right),\qquad (M_j,Q_j)\in\mathcal Q^*\quad\text{a.s.}
\]
Here $z_n=I^{-1}\mathbb G_nT+o_P(1)$, so the active center converges jointly as well. Positive Gamma shapes $\phi_0+m$ vary continuously, and weak convergence of laws on compact $\Theta$ preserves the continuous loss map. Thus the observed reference kernels converge along these joint subsequences, including at count ties; no independence of the selected pairs and sampling score is imposed.

For an approximate law, Proposition~\ref{prop:profiling-stability} transfers the global factors in total variation, also after applying the same data-dependent scaled map $T_n$ to both laws.
Weak transfer of the redundant factors and the sparse scaled mean/weight estimates in Proposition~\ref{prop:profiling-stability} then express the reference using the original observed factors. No normalizer formula for nonoptimal factors is needed.

For $d=1$, $k=2$ and the centered Gaussian prior, the factor limits specialize to Corollary~\ref{cor:sparse-posterior}, including its observed-count and tied-count conclusions.
\end{proof}

\subsection{Proof of Proposition~\ref{s7:prop:mean}}

Averaging the random mixing measure retains factor dispersion; we now compare this summary with the plug-in measure.
\begin{proof}
\step{Step 1: Variance, predictive density and transport bounds.}
Put $a_j=N_j+\phi_0$, $a_+=n+k\phi_0$, $D=D_w+\sum_jD_j$, and $\mu_j=E_q\theta_j$. Lemma~\ref{s7:lem:quad} and the linear entropy bound give
\[
 \operatorname{tr}\operatorname{Cov}_q(\theta_j)\le\frac{C(1+D_j)}{1+N_j},\qquad
 E_qw_j\le\frac{a_j+\sqrt{2a_jD_w}+D_w}{a_+}.
\]
Since $k$ is fixed and $a_j/(1+N_j),\sqrt{a_j}/(1+N_j)\le C$,
\begin{align*}
 \sum_j\bar w_j\operatorname{tr}\operatorname{Cov}_q(\theta_j)
 &\le\frac C{a_+}\sum_j
 \frac{(a_j+\sqrt{2a_jD_w}+D_w)(1+D_j)}{1+N_j}\\
 &\le\frac Cn(1+D_w)(1+\sum_jD_j)
 \le\frac Cn(1+D)^2.
\end{align*}
The same estimate holds for a fixed $H$-weighted trace after adjusting $C$.

The integrated first-order Taylor term vanishes, so
\[
 E_qf_{\theta_j}-f_{\mu_j}
 =E_q\int_0^1(1-t)(\theta_j-\mu_j)^\top
 \nabla^2f_{\mu_j+t(\theta_j-\mu_j)}(\theta_j-\mu_j)\,dt.
\]
The relative derivative envelope and the coupling of each factor draw to its mean yield
\begin{align*}
 \|(p_{G^{\rm av}}-p_{\bar G})/p_*\|_*
 &\le C\sum_j\bar w_j\operatorname{tr}\operatorname{Cov}_q(\theta_j),\\
 W_2^2(G^{\rm av},\bar G)
 &\le\sum_j\bar w_jE_q\|\theta_j-\mu_j\|^2,\\
 W_{2,H}^2(G^{\rm av},\delta_{\theta_0})-W_{2,H}^2(\bar G,\delta_{\theta_0})
 &=\sum_j\bar w_j\operatorname{tr}\{H\operatorname{Cov}_q(\theta_j)\}\ge0.
\end{align*}
These bounds include $D=0$. Define $i(j)$ as a nearest truth to $\mu_j$, using the least index at ties, and set
\[
 r_j=\|\mu_j-\theta_{i(j)}^*\|,\qquad
 \widetilde G=\sum_i\left(\sum_{j:i(j)=i}\bar w_j\right)\delta_{\theta_i^*},
 \quad a_i=\sum_{j:i(j)=i}\bar w_j-\pi_i^*.
\]
The collapse coupling and subsequent mass transfer give
\begin{align*}
 W_2^2(\bar G,\widetilde G)&\le\sum_j\bar w_jr_j^2,\\
 W_2^2(\widetilde G,G_*)&\le\tfrac12\operatorname{diam}(\Theta)^2\sum_i|a_i|,\\
 W_2^2(\bar G,G_*)&\le2W_2^2(\bar G,\widetilde G)+2W_2^2(\widetilde G,G_*)\\
 &\le2\sum_j\bar w_jr_j^2+\operatorname{diam}(\Theta)^2\sum_i|a_i|
 \lesssim D(\bar G)=O_P(n^{-1/2}).
\end{align*}
The last inequality uses Lemma~\ref{lem:inverse} and density localization for global or vanishing-deficit fits.
With $\delta_n=W_2(G^{\rm av},\bar G)=O_P(n^{-1/2})$, the triangle inequality yields
\[
 \sqrt n\left|W_2^2(G^{\rm av},G_*)-W_2^2(\bar G,G_*)\right|
 \le\sqrt n\,\delta_n\{2W_2(\bar G,G_*)+\delta_n\}
 =O_P(n^{-1/4}).
\]
Thus the first-order transport limits agree in every established regime, including several truths. The first bound in the preceding display gives the same conclusion for root-$n$ relative densities.

\step{Step 2: Sparse second moments.}
For profiled laws, Lemma~\ref{s7:lem:laplace} gives
\[
 n\bar w_{\rm act}\operatorname{Cov}(Q_{\rm act})\xrightarrow{P}I^{-1},
 \qquad n\bar w_j=\phi_0+m_{nj}+o_P(1)\quad(j\text{ redundant}).
\]
The exact mean/variance decomposition then gives
\begin{align*}
 nW_{2,H}^2(G^{\rm av},\delta_{\theta_0})
 &=n\bar w_{\rm act}\{\|\mu_{\rm act}-\theta_0\|_H^2+
                 \operatorname{tr}(H\operatorname{Cov}Q_{\rm act})\}\\
 &\quad+\sum_{j\,\rm red}n\bar w_jE_{Q_{nj}}\|\theta-\theta_0\|_H^2\\
 &=\|z_n\|_H^2+\operatorname{tr}(HI^{-1})
   +\sum_{j\,\rm red}(\phi_0+m_{nj})E_{Q_{nj}}\|\theta-\theta_0\|_H^2+o_P(1).
\end{align*}
Compact support controls the redundant moments.

For $D=o_P(1)$, compare the original and profiled laws. Lemma~\ref{s7:lem:quad}, linear entropy duality and the bounded-count weight bound give
\[
\begin{gathered}
 \Delta\operatorname{Cov}(\theta_{\rm act})=o_P(n^{-1}),\qquad  \Delta\mu_{\rm act}=o_P(n^{-1/2}),\\
 \Delta E\|\theta_j-\theta_0\|_H^2=o_P(1),\qquad  \Delta\bar w_j=o_P(n^{-1})\quad(j\text{ redundant}).
\end{gathered}
\]
The active weight tends to one. Substitution proves~\eqref{eq:s7-5} for the original law, without inferring moments from weak convergence.

Singleton selection replaces the observed pairs by their unique limits; otherwise take joint subsequences. For the centered scalar Gaussian model, the expression is $Z_{1n}^2+1+(\phi_0+m)EU_m^2$. The factor dispersion remains because $W_{2,H}^2(G^{\rm av},\delta_{\theta_0})=E_qW_{2,H}^2(G,\delta_{\theta_0})$.
\end{proof}

\subsection{Proof of Proposition~\ref{s7:prop:poisson}}

Parameter draws describe random mixing measures; allocation draws instead require a rare-event approximation.
\begin{proof}
\step{Step 1: Rare counts and Poisson approximation.}
Write $m_j=\sum_lr_{lj}$ for the observed redundant means. Profile the global factors without changing $r$, and let $s$ be their softmax assignment optimum. Writing $\delta_{\rm prof}$ for the profiled law's deficit, Equation~\eqref{eq:assignment-improvement} gives
\[
 D_A=\sum_l\KL(r_l\Vert s_l)\le\delta_{\rm prof}\le\varepsilon_n=o_P(1).
\]
On a fixed count/interior-anchor truncation, let $a(i)$ be the anchor for truth $i$ and $\zeta_{ni}=E\theta_{a(i)}$. The profiled weight and location formulas give
\[
 E\log w_j\le C_{\bar K}-\log n\quad(j\text{ redundant}),\qquad
 \sum_a e^{E\log w_a+E\log f_{\theta_a}(X_l)}
 \ge c\sum_i f_{\zeta_{ni}}(X_l).
\]
For an anchor, $E A(\theta_{a(i)})-A(\zeta_{ni})=O(n^{-1})$; its mean weight stays positive. For a redundant numerator Jensen gives
$e^{E\log f_{\theta_j}}\le f_{E\theta_j}$.
The moment-margin relative envelope therefore yields
\[
\begin{gathered}
 s_{lj}\le C_{\bar K}F_n(X_l)/n\quad(j\text{ redundant}),\qquad  P_nF_n^2=O_P(1),\\
 m'_j:=\sum_ls_{lj}=O_P(1),\qquad  \sum_l\left(\sum_{j\,\rm red}s_{lj}\right)^2=O_P(n^{-1}).
\end{gathered}
\]
For observation $l$, put $u_l=\sum_{j\,\rm red}s_{lj}$. Compare its rare
categorical vector with independent Poisson coordinates of means $s_{lj}$.
The zero, singleton and multiple-event masses give the exact distance
\[
 \tfrac12\{(e^{-u_l}-1+u_l)+u_l(1-e^{-u_l})
                +1-e^{-u_l}(1+u_l)\}
 =u_l(1-e^{-u_l})\le u_l^2.
\]
Product coupling, count summation and Pinsker give
\[
 d_{\TV}\left(\mathcal L_r(K_R),\bigotimes_{j\,\rm red}\operatorname{Pois}(m'_j)\right)
 \le\sqrt{D_A/2}+C\sum_lu_l^2=o_P(1).
\]

To replace the softmax means by observed means, use
\[
 \log E_s e^{t(K_j-m'_j)}\le m'_j(e^t-1-t).
\]
Entropy duality at both signs, with $0<t\le1$, gives
\[
 |m_j-m'_j|\le\inf_{0<t\le1}\{D_A/t+Cm'_jt\}
 \le C\{\sqrt{m'_jD_A}+D_A\}=o_P(1),
\]
where the second inequality uses the minimizing truncated choice of $t$. Combining Pinsker, rare-event coupling and Poisson-increment coupling gives
\[
 d_{\rm TV}\left(\mathcal L_rK_R,\bigotimes_{j\,\rm red}\operatorname{Pois}(m_j)\right)
 \le\sqrt{D_A/2}+C\sum_lu_l^2+\sum_j|m_j-m'_j|=o_P(1).
\]
Exhaust the count and anchor truncations after the sample limit. This proves the full-sequence count approximation without stationarity of $r$.

Mean-field factorization gives exact conditional independence from global draws.
For their conditional law $\mathsf Q_n^{\rm glob}$, tensorization yields
\[
 d_{\TV}\left(\mathcal L_q(K_R,\text{global draw}),
       \bigotimes_{j\,\rm red}\operatorname{Pois}(m_j)\otimes\mathsf Q_n^{\rm glob}\right)
 =d_{\TV}\left(\mathcal L_qK_R,\bigotimes_{j\,\rm red}\operatorname{Pois}(m_j)\right)=o_P(1).
\]
Continuity of the product-Poisson kernel in its means supplies the stated
joint-subsequence conclusion without a count-uniqueness or score-independence assumption.
\end{proof}

\subsection{Proof of Corollary~\ref{s7:cor:coverage}}
\begin{proof}
For $v_q,v_f>0$, Assumption~\ref{ass:vbBvM} gives the conditional quantiles and efficient sampling center:
\begin{align*}
 \mathrm{CI}_n(\ell)&:
 \quad\ell^\top\widehat\xi_n^{\rm VI}\pm z_{1-\alpha/2}\sqrt{v_q/n}+o_P(n^{-1/2}),\\
 \sqrt n\,\ell^\top(\widehat\xi_n^{\rm VI}-\xi_*)&\weakto N(0,v_f).
\end{align*}
Slutsky's theorem gives
\[
 \Pp\{\ell^\top\xi_*\in\mathrm{CI}_n(\ell)\}
 \longrightarrow\Pp\{|Z|\le z_{1-\alpha/2}\sqrt{v_q/v_f}\}
 =2\Phi(z_{1-\alpha/2}\sqrt{v_q/v_f})-1.
\]
Theorem~\ref{s7:thm:regular} verifies the posterior assumption for sparse exponential-family fits. Proposition~\ref{s7:prop:order} gives $v_q\le v_f, v_q=v_f, (k_*=1)$.
\end{proof}
\subsection{Proof of the density and dense-transport parts of Theorem~\ref{s7:thm:nonsparse}}

Outside sparse occupancy, posterior linearization must retain the singular coordinates of the selected center.
\begin{proof}
\step{Step 1: Conditional linearization and Gaussian limit.}
Work on a compact data event supplied by localization and occupancy. For profiled factors set $a_j=N_j+\phi_0$, $a_+=n+k\phi_0$, $\mu_j=E_q\theta_j$ and $r_\theta=f_\theta/p_*$. Then
\[
 \bar w_j=a_j/a_+,\qquad
 E_q\|\theta_j-\mu_j\|^2\le C/(1+N_j),\qquad
 \operatorname{Var}_q(w_j)\le C(N_j+1)/n^2.
\]
Taylor expansion in $L^2(P_*)$ gives
\begin{align*}
 \mathfrak h_n(G)-\widehat h_n&=L_n+R_n,\\
 L_n&=\sqrt n\sum_j(w_j-\bar w_j)r_{\mu_j}
   +\sqrt n\sum_j\bar w_j\nabla r_{\mu_j}^{\top}(\theta_j-\mu_j),\\
 E_q\|R_n\|_*
 &\le C\sqrt n\sum_j\bar w_j E_q\|\theta_j-\mu_j\|^2
   +C\sqrt n\sum_j\sqrt{\operatorname{Var}_q(w_j)E_q\|\theta_j-\mu_j\|^2}\\
 &\le Cn^{-1/2}.
\end{align*}
The relative derivative envelope controls both remainders; independence and Cauchy--Schwarz give the mixed bound. Thus $q(\|R_n\|_*>\epsilon)\le C/(\epsilon\sqrt n)$ on this event.

Along a further localized data subsequence, let $N_j/n\to s_j$. If $s_j=0$,
\[
 n\bar w_j^2E_q\|\theta_j-\mu_j\|^2\le C(N_j+1)/n\to0,
 \qquad n\operatorname{Var}_q(w_j)\le C(N_j+1)/n\to0.
\]
These bounds include zero counts. If $s_j>0$, localization assigns label $j$ to a truth $i$ and Lemma~\ref{s7:lem:laplace} applies. For the positive-fraction labels $J_i$ at that truth,
\[
 \operatorname{Cov}_q\left\{\sqrt n\sum_{j\in J_i}\bar w_j(\theta_j-\mu_j)\right\}
 \longrightarrow\sum_{j\in J_i}s_jI_i^{-1}=p_iI_i^{-1}.
\]
Define the aggregate positive-fraction coordinates
\[
 W_{n,i}=\sqrt n\sum_{j\in J_i}(w_j-\bar w_j)\quad(i<k_*),\qquad
 B_{n,i}=\sqrt n\sum_{j\in J_i}\bar w_j(\theta_j-\mu_j).
\]
For the weight aggregation, write independent
\[
 Y_{n,i}\sim\operatorname{Gamma}(A_{n,i},1),\qquad
 A_{n,i}=\sum_{j\in J_i}(N_j+\phi_0),\qquad A_{n,i}/n\to p_i.
\]
The Gamma CLT and normalization by the total sum give the mass Gaussian; zero-fraction weight fluctuations vanish by the preceding variance bound. The active-factor Gaussian approximation and exact weight/location independence therefore give the product limit
\[
 d_{\rm BL}\left\{\mathcal L_q(W_n,(B_{n,i})_i),
 N_{k_*-1}(0,M)\otimes\bigotimes_iN_d(0,p_iI_i^{-1})\right\}\to0
\]
along this localized convergent-fraction sequence; the omitted zero-fraction terms vanish by the preceding second-moment bounds. Replacing the kernels and derivatives by their truth values costs at most
\[
 \sum_{i,j\in J_i}\sqrt n|w_j-\bar w_j|\|r_{\mu_j}-r_{\theta_i^*}\|_*
 +\sum_{i,j\in J_i}\sqrt n\bar w_j\|\theta_j-\mu_j\|
   \|\nabla r_{\mu_j}-\nabla r_{\theta_i^*}\|_*=o_q(1).
\]
Here the scaled coefficients are conditionally tight and the derivative differences vanish. The limit of $L_n$ is the regular Gaussian with covariance $\Sigma$ in~\eqref{eq:s7-2}.

Let $e_n=d_{\rm BL}\{\mathcal L_q(L_n),N_{\T_{\rm reg}}(0,\Sigma)\}$. If sampling-probability convergence failed, some subsequence would satisfy $\Pr\{e_n>\epsilon\}\ge\eta>0$.
Choose localization truncations with complement probability less than $\eta/2$. A violating sequence inside the resulting good events has a further convergent-fraction subsequence by compactness of the simplex. The product Gaussian approximation and kernel-replacement estimate above imply $e_n\to0$ there, contradicting $e_n>\epsilon$. Exhausting the truncations proves $e_n\to_P0$. At one-truth criticality positive fractions are local; no positive lower fraction bound is imposed on every label.

\step{Step 2: Centering and approximate factors.}
Proposition~\ref{s7:prop:mean} gives $\sqrt n\|(p_{G^{\rm av}}-p_{\bar G})/p_*\|_*=o_P(1)$.
The dense/critical point-estimator laws give tightness and joint selection of $\widehat h_n$. For vanishing-total-deficit laws, Proposition~\ref{prop:profiling-stability} transfers the global factors in total variation through a common scaled density map and separately gives $\|\widehat h_n(q)-\widehat h_n(q^p)\|_*=o_P(1)$.
For exactly profiled fits, Step~1 gives $\mathfrak h_n(G)=\widehat h_n+L_n+R_n$. Since translation by $\widehat h_n$ does not change $d_{\rm BL}$,
\[
 d_{\rm BL}\left(\mathcal L_q\{\mathfrak h_n(G)\},\mathcal N(\widehat h_n,\Sigma)\right)
 \le e_n+E_q\min\{2,\|R_n\|_*\}\xrightarrow{P}0,
\]
which is~\eqref{eq:s7-8}. For a vanishing-deficit law $q$, the profiled law $q^p$ also has vanishing deficit, so this bound applies to $q^p$. Since $d_{\rm BL}\le2d_{\rm TV}$,
\[
\begin{aligned}
 d_{\rm BL}\left(\mathcal L_q\{\mathfrak h_n(G)\},\mathcal N(\widehat h_n(q),\Sigma)\right)
 \le{}&\sqrt{2D(q)}
 +d_{\rm BL}\left(\mathcal L_{q^p}\{\mathfrak h_n(G)\},\mathcal N(\widehat h_n(q^p),\Sigma)\right)\\
 &+\|\widehat h_n(q)-\widehat h_n(q^p)\|_*\xrightarrow{P}0.
\end{aligned}
\]

\step{Step 3: Transportation.}
Lemma~\ref{lem:conditional-transport} applies to the density approximation of Steps~1--2 and its conditionally tight Gaussian reference, after replacing the center by an asymptotically equivalent measurable tangent as constructed in the next proof. It gives joint density and transportation transfer for every tangent direction.

For an asymptotically equivalent measurable canonical center $\widetilde h_n$ and regular Gaussian $Z_{\rm reg}$, the coordinate map is
\[
 \operatorname{coord}(\widetilde h_n+Z_{\rm reg})
 =(\widetilde\alpha_n+Z_A,\widetilde\beta_n+Z_B,
       \widetilde C_n,\widetilde\nu_n).
\]
In the several-truth dense regime $\widetilde\nu_n=0$, so the conditional kernel is
\[
 \mathcal L\left\{\sum_i\operatorname{tr}\widehat C_{ni}
       +M_*(\widehat\alpha_n+Z_A,0)\mid X^n\right\}.
\]
For one truth the canonical first-order loss is invariant under regular translations, giving the stated conditional point mass at the selected singular loss. Pinsker before the scaled loss map gives the same transfer for approximate fits.
\end{proof}
\subsection{Proof of the critical-transport part of Theorem~\ref{s7:thm:nonsparse}}
\begin{proof}
For each integer $R$, choose a countable dense set $(h_{R,l})_{l\ge1}$ in the compact section $T_R=\T_k\cap\{\|h\|_*\le R\}$. Put
\begin{align*}
 R_n&=\lceil2\|\widehat h_n\|_*+1\rceil,\\
 j_n&=\min\{l:\|h_{R_n,l}-\widehat h_n\|_*
             \le\operatorname{dist}(\widehat h_n,T_{R_n})+1/n\},\\
 \widetilde h_n&=h_{R_n,j_n}.
\end{align*}
The selector is measurable. Localization and the tangent theorem imply
\[
 \|\widetilde h_n-\widehat h_n\|_*\le\operatorname{dist}(\widehat h_n,T_{R_n})+1/n=o_P(1),\qquad
 \widetilde h_n+Z_{\rm reg}\in\T_k.
\]
The second assertion is regular-translation invariance of the tangent set.

Couple the same regular Gaussian at both centers. The selector bound gives
\[
 d_{\BL}\{\mathcal L(\widehat h_n+Z_{\rm reg}\mid X^n),
          \mathcal L(\widetilde h_n+Z_{\rm reg}\mid X^n)\}
 \le\|\widehat h_n-\widetilde h_n\|_*=o_P(1).
\]
Let $\mu_n$ be the fitted conditional density-tangent law,
$\nu_n=\mathcal L(\widehat h_n+Z_{\rm reg}\mid X^n)$ and
$\widetilde\nu_n=\mathcal L(\widetilde h_n+Z_{\rm reg}\mid X^n)$.
The already proved density part gives $e_n=d_{\rm BL}(\mu_n,\nu_n)=o_P(1)$, while the coupling above gives
$d_{\rm BL}(\nu_n,\widetilde\nu_n)\le d_n:=\|\widehat h_n-\widetilde h_n\|_*=o_P(1)$.
Thus $d_{\rm BL}(\mu_n,\widetilde\nu_n)\le e_n+d_n=o_P(1)$. Conditional tightness and Lemma~\ref{lem:conditional-transport} give
\[
 d_{\rm BL}\left(\mathcal L_q\{\sqrt nW_2^2(G,G_*)\},
 \mathcal L\{\Omega(\widetilde h_n+Z_{\rm reg})\mid X^n\}\right)\to_P0.
\]
The full $\Omega$ retains the several-truth mass-flow term. For one truth,
$\Omega(\widetilde h_n+Z_{\rm reg})=\Omega(\widetilde h_n)$.

For a vanishing-deficit law $q$, choose $\widetilde h_n$ from $\widehat h_n(q)$. Proposition~\ref{prop:profiling-stability} gives $\|\widehat h_n(q)-\widehat h_n(q^p)\|_*=o_P(1)$, so $\widetilde h_n$ is also asymptotically equivalent to $\widehat h_n(q^p)$, and the argument above applies to $q^p$ with this center. Hence
\[
\begin{aligned}
 &d_{\rm BL}\left(\mathcal L_q\{\sqrt nW_2^2(G,G_*)\},
 \mathcal L\{\Omega(\widetilde h_n+Z_{\rm reg})\mid X^n\}\right)\\
 &\quad\le\sqrt{2D(q)}
 +d_{\rm BL}\left(\mathcal L_{q^p}\{\sqrt nW_2^2(G,G_*)\},
 \mathcal L\{\Omega(\widetilde h_n+Z_{\rm reg})\mid X^n\}\right)\xrightarrow{P}0.
\end{aligned}
\]
\end{proof}
\appendixtoolheading{Centered Gaussian posterior specialization}\label{app:gaussian-posterior}

For the sparse Gaussian experiment of Section~\ref{sec:explicit}, the exact variational factors verify the regular posterior assumptions and identify the second-order transportation uncertainty. Relabel the redundant component as 1 and write $\widehat m_n=\sum_{i=1}^n\widehat r_{i1}$ and $Z_{1n}=\sqrt n\,\bar X_n$.
For $m\ge0$, let $U_m$ have density
\begin{equation}\label{eq:sparse-posterior-location}
\pi_m(u)=\frac{e^{-mu^2/2}\pi_{\tau,M}(u)}{\mathcal Z_{M,\tau}(m,0)},
\qquad |u|\le M.
\end{equation}
Thus $U_m$ is a centered normal variable with precision $m+\tau^{-2}$, conditioned to lie in $[-M,M]$. Independently, let $R_m$ have a Gamma distribution with shape $\phi_0+m$ and rate one, and let $Z\sim N(0,1)$. Define a probability kernel on $L^2(P_*)\times\R_+$ by
\begin{equation}\label{eq:sparse-posterior-kernel}
\mathcal K_{z,m}
=\cL\left((z+Z)x,\,(z+Z)^2+R_mU_m^2\right).
\end{equation}
All auxiliary variables in this definition are mutually independent. When the kernel is evaluated at the data-dependent pair $(Z_{1n},\widehat m_n)$, its law is conditional on those values.

\begin{corollary}[Joint sparse Gaussian posterior approximation]\label{cor:sparse-posterior}\label{cor:sparse-posterior-limit}
In the compact Gaussian experiment with the centered component prior $\pi_{\tau,M}$, suppose $0<\phi_0<1$ and let $\widehat q_n$ be a global variational maximizer, or a measurable mean-field law whose total ELBO deficit tends to zero in probability, as in Proposition~\ref{prop:profiling-stability}. For a global-factor draw, label the redundant component as $1$ and put
$T_n=\sqrt n\,\theta_2$, $R_n=nw_1$, $U_n=\theta_1$. Then
\begin{equation}\label{eq:sparse-factor-tv}
 d_{\TV}\left(\mathcal L_{\widehat q_n}(T_n,R_n,U_n),
 N(Z_{1n},1)\otimes\operatorname{Gamma}(\phi_0+\widehat m_n,1)\otimes\mathcal L(U_{\widehat m_n})\right)\xrightarrow{P}0.
\end{equation}
Moreover,
\begin{equation}\label{eq:sparse-posterior-joint}
d_{\BL}\left(
\widehat{\mathsf Q}_n^G\circ
\left[\big(\mathfrak h_n(\cdot),nW_2^2(\cdot,\delta_0)\big)\right]^{-1},
\mathcal K_{Z_{1n},\widehat m_n}
\right)\xrightarrow{P}0,
\end{equation}
where $d_{\BL}$ uses the product of the $L^2(P_*)$ and Euclidean topologies. In particular, Assumption~\ref{ass:vbBvM} holds with active coordinate $\xi=\mu_2$ and $V_{\rm MF}=I^{-1}=1$.

The pairs $(Z_{1n},\widehat m_n)$ are tight. Along every subsequence with
$(Z_{1n},\widehat m_n)\weakto(Z_1,\mathsf m)$, the random conditional laws
in~\eqref{eq:sparse-posterior-joint} converge in distribution to
$\mathcal K_{Z_1,\mathsf m}$, where $Z_1\sim N(0,1)$ and
$\mathsf m\in\mathcal M_{\phi_0,\tau^{-2},M}$ almost surely; independence of
$Z_1$ and $\mathsf m$ is not assumed.

If this maximizing set is the singleton
$\{m_*\}$, the convergence holds along the full sequence with limit
$\mathcal K_{Z_1,m_*}$, as random probability measures on
$L^2(P_*)\times\R_+$.
\end{corollary}
\begin{proof}
Step~3 of Proposition~\ref{s7:prop:joint-tv} gives~\eqref{eq:sparse-factor-tv}, including vanishing-deficit laws. Specialize Theorem~\ref{s7:thm:finer} to $d=1,k=2,I=H=1$. Its loss map and active-weight replacement give the limiting map $T_n^2+R_nU_n^2$ and hence the reference kernel~\eqref{eq:sparse-posterior-kernel}, proving~\eqref{eq:sparse-posterior-joint}.

Continuity of $(z,m)\mapsto\mathcal K_{z,m}$ and Proposition~\ref{prop:sparse-count} give
\[
 (Z_{1n},\widehat m_n)\Rightarrow(Z_1,\mathsf m)
 \quad\Longrightarrow\quad
 \mathcal K_{Z_{1n},\widehat m_n}\Rightarrow\mathcal K_{Z_1,\mathsf m},
 \qquad\mathsf m\in\mathcal M_{\phi_0,\tau^{-2},M}\quad\text{a.s.}
\]
No independence of $Z_1$ and $\mathsf m$ is imposed. For a singleton maximizing set, $\mathsf m=m_*$; at ties the observed-count approximation remains full-sequence.
\end{proof}

The draw-loss term $R_mU_m^2$ retains redundant-factor dispersion; replacing that location law by its centered mean removes the term from the plug-in loss.

\paragraph{Posterior means in the centered Gaussian case.}
\begin{corollary}[Centered Gaussian posterior means]\label{cor:posterior-average}\label{cor:sparse-allocations}
In the centered two-label Gaussian model, the posterior mean satisfies
\begin{equation}\label{eq:predictive-comparison}
 \left\|(p_{G^{\rm av}(q)}-p_{\bar G(q)})/p_*\right\|_*
 \le C\{1+D(q)\}^2/n.
\end{equation}
\begin{equation}\label{eq:average-transport-comparison}
 0\le W_2^2(G^{\rm av}(q),\delta_0)-W_2^2(\bar G(q),\delta_0)
 \le C\{1+D(q)\}^2/n.
\end{equation}
For sparse vanishing-deficit fits,
\begin{equation}\label{eq:average-sparse-transport}
 nW_2^2(G^{\rm av},\delta_0)=Z_{1n}^2+1+(\phi_0+\widehat m_n)E U_{\widehat m_n}^2+o_P(1).
\end{equation}

\end{corollary}

\begin{proof}
Apply Proposition~\ref{s7:prop:mean} with $d=1$, $k=2$ and $I=H=1$.
Let $Q_{n,\mathrm{red}}$ be the observed redundant location factor.
Step~3 of Proposition~\ref{s7:prop:joint-tv} gives
\begin{align*}
 d_{\mathrm{TV}}\{Q_{n,\mathrm{red}},\mathcal L(U_{\widehat m_n})\}&=o_P(1),\\
 \left|E_{Q_{n,\mathrm{red}}}\theta^2-EU_{\widehat m_n}^2\right|
 &\le2M^2d_{\mathrm{TV}}\{Q_{n,\mathrm{red}},\mathcal L(U_{\widehat m_n})\}=o_P(1).
\end{align*}
Since $\widehat m_n=O_P(1)$ and $z_n=Z_{1n}+o_P(1)$, substitution in
Equation~\eqref{eq:s7-5} gives~\eqref{eq:average-sparse-transport}, including
the active variance contribution $\operatorname{tr}(HI^{-1})=1$.
\end{proof}

\appendixtoolheading{Centered Gaussian factor bound}
\begin{lemma}[Sub-Gaussian profiled location factors]\label{lem:subgaussian-factor}
For feasible $(N,S)$, let $q_{N,S}$ be the Gaussian profiled location factor of Appendix~\ref{app:explicit}, with mean $a(N,S)$ and $A=N+\lambda$. Then $Y=\sqrt A\{\mu-a(N,S)\}$ satisfies, for all $t\in\R$ and $0<s<\frac12$,
\begin{equation}\label{eq:factor-subgaussian}
\E_{q_{N,S}}e^{tY}\le e^{t^2/2},\qquad
\E_{q_{N,S}}e^{sY^2}\le(1-2s)^{-1/2} .
\end{equation}
\end{lemma}

\begin{proof}
Let $a=a(N,S)$ and $\psi(u)=\log\mathcal Z_{M,\tau}(N,S+u)-\log\mathcal Z_{M,\tau}(N,S)-ua$.
Equations~\eqref{eq:factor-mean-derivative} and~\eqref{eq:variance-bound} give, for every real tilt $u$,
\[
 \psi(0)=\psi'(0)=0,\qquad
 \psi''(u)=\operatorname{Var}_{q_{N,S+u}}(\mu)\le A^{-1},\qquad
 \psi(u)\le u^2/(2A).
\]
For $u=t\sqrt A$, $Ee^{tY}=\exp\{\psi(t\sqrt A)\}\le e^{t^2/2}$.
The variance bound includes $N=0$ and every real artificial tilted score.

For an independent standard normal $\zeta$, Tonelli's theorem yields
\[
 E e^{sY^2}=E_YE_\zeta e^{\sqrt{2s}Y\zeta}
 =E_\zeta E_Ye^{\sqrt{2s}\zeta Y}
 \le E_\zeta e^{s\zeta^2}=(1-2s)^{-1/2},\qquad 0<s<1/2.\qedhere
\]
\end{proof}

\section{Shared optimization and empirical-process tools}\label{app:auxiliary}\label{app:gaussian}

This appendix collects penalized-process uniqueness and entropy-based moment recovery used across the regime and posterior arguments. Gaussian factor and Hermite-process calculations are in Appendix~\ref{app:explicit}.

\subsection{Uniqueness under a correlated penalty}\label{app:correlated-penalty}
For general correlated penalties uniqueness is a hypothesis. On $\mathbb R$, take $\mathsf L=\Xi_c=1$, $Z_\tau=-W(1)$, and $\mathfrak P(h)=(h^2-1)^2$. The random linear coefficient cancels:
\[
 W(h)+hZ_\tau=h\{W(1)+Z_\tau\}=0.
\]
Up to an additive constant, the negative criterion is $h^2+(h^2-1)^2=(h^2-\tfrac12)^2+\tfrac34$, with $\argmin=\{-1/\sqrt2,1/\sqrt2\}$.
Thus the maximizers tie surely. The next lemma concerns a deterministic penalty and an isonormal linear term, without this correlated cancellation.

\subsection{Gaussian maximization with a lower-semicontinuous penalty}

The critical penalty jumps at the regular tangent. We extend the coordinate-conditioning argument of \citet[Lemma~B.3]{LePhamRinaldoHo2026}, which treats the unpenalized criterion, to deterministic lower-semicontinuous penalties. The related \citet[Lemma~2.6]{KimPollard1990} assumes continuous sample paths of the full criterion; the proof below does not require continuity of the penalty.

\begin{lemma}[Uniqueness under a lower-semicontinuous penalty]\label{lem:gaussian-argmax}
Let $T$ be a closed cone in a separable Hilbert space $\mathcal H$ whose closed bounded subsets are compact. Let $W$ be an isonormal process on the closed span of $T$ with continuous sample paths on bounded subsets of $T$, and put
\[
Z_T:=\sup_{h\in T:\,\|h\|\le1}|W(h)|<\infty\quad\text{almost surely}.
\]
Let $P:T\to[0,\infty]$ be deterministic and lower semicontinuous with $P(0)<\infty$, and set $Q(h)=W(h)-\frac12\|h\|^2-P(h)$ for $h\in T$.
Then $Q$ has a measurable, almost surely unique maximizer on $T$, and every maximizer satisfies
\begin{equation}\label{eq:argmax-norm-bound}
\|h\|\le Z_T+\sqrt{Z_T^2+2P(0)} .
\end{equation}
\end{lemma}

\begin{proof}
\step{Step 1: Attainment.}
If $T=\{0\}$, the conclusion is immediate. Otherwise choose a countable dense subset $T_0$ of the unit section. On one probability-one event, $W(ch)=cW(h), (h\in T_0,\ c\in\mathbb Q_+)$.
Continuity on bounded sections extends these identities to all rays in $T$. Thus
\begin{equation}\label{eq:argmax-upper}
 |W(h)|\le Z_T\|h\|,\qquad Q(h)\le Z_T\|h\|-\tfrac12\|h\|^2.
\end{equation}
Put $\rho=Z_T+\sqrt{Z_T^2+2P(0)}$ and $T_r=T\cap\{\|h\|\le r\}$. Then
\[
 Q(h)\ge Q(0)=-P(0)
 \quad\Longrightarrow\quad
 \|h\|^2-2Z_T\|h\|-2P(0)\le0
 \quad\Longrightarrow\quad \|h\|\le\rho.
\]
The upper-semicontinuous function $Q$ attains its maximum on compact $T_\rho$; outside this set, $Q(h)<Q(0)$. This proves attainment and~\eqref{eq:argmax-norm-bound}.

\step{Step 2: Measurability.}
For $m\in\mathbb N$ and $b\in\mathbb Q_+$, set
\[
 T_{m,b}=\{h\in T:\|h\|\le m,\ P(h)\le b\},\qquad
 S_{m,b}=\sup_{h\in T_{m,b}}\{W(h)-\tfrac12\|h\|^2\}-b.
\]
Use $\sup\emptyset=-\infty$. Each $T_{m,b}$ is deterministic and compact; continuity makes its supremum measurable by a countable dense subset. For finite $P(h)$, choose $m\ge\|h\|$ and rational $P(h)\le b\le P(h)+\epsilon$. Then $S_{m,b}\le\sup_TQ, Q(h)\le S_{m,b}+\epsilon$.
For each open $U\subset T$, the same compact-sublevel construction gives consecutively
\[
 \sup_TQ=\sup_{m,b}S_{m,b},\qquad
 \sup_{T\setminus U}Q=
 \sup_{m,b}\left[
 \sup_{h\in T_{m,b}\setminus U}\{W(h)-\|h\|^2/2\}-b\right].
\]
Both suprema are measurable.

After uniqueness is established, let $\widehat h$ be the maximizer. For
$\rho'=Z_T+\sqrt{Z_T^2+2P(0)+2}$,
\[
 \sup_{\|h\|>\rho'}Q(h)\le Z_T\rho'-\tfrac12(\rho')^2
 =-P(0)-1\le\sup_TQ-1.
\]
If $\widehat h\in U$, upper semicontinuity and uniqueness on the compact set $(T\setminus U)\cap T_{\rho'}$ give
\[
 \sup_{T\setminus U}Q
 \le\max\{\sup_{(T\setminus U)\cap T_{\rho'}}Q,\ \sup_TQ-1\}
 <\sup_TQ.
\]
Consequently $\{\widehat h\in U\}=\{\sup_{T\setminus U}Q<\sup_TQ\}$ up to a null set, proving measurability.

\step{Step 3: Uniqueness.}
Choose an orthonormal basis $(e_j)_{j\in J}$ of the closed span of $T$, with $J$ finite or countable. Define on the continuous version above $Z_j=W(e_j), W_{-j}(h)=W(h)-\langle h,e_j\rangle Z_j$.
For every $h\in T$,
\[
 \operatorname{Cov}\{W_{-j}(h),Z_j\}
 =\langle h,e_j\rangle-\langle h,e_j\rangle=0,\qquad Z_j\sim N(0,1).
\]
Joint Gaussianity on a countable dense subset and continuity give $W_{-j}\perp Z_j$ as processes. For almost every residual path,
 $B_j:=\sup_{h\in T,\ \|h\|\le1}|W_{-j}(h)|<\infty$ and $|W_{-j}(h)|\le B_j\|h\|$.
The random function
 $V_j(z)=\sup_{h\in T}\{z\langle h,e_j\rangle+W_{-j}(h)-\tfrac12\|h\|^2-P(h)\}$
is convex and finite, since
\[
 -P(0)\le V_j(z)\le\sup_{r\ge0}\{(|z|+B_j)r-r^2/2\}
 =\tfrac12(|z|+B_j)^2.
\]
Step~2's compact-sublevel construction makes $V_j(w,z)$ jointly measurable in the residual path $w$ and coordinate $z$. Its one-sided derivatives are limits of measurable difference quotients. Hence $\mathcal B_j=\{(w,z):V'_{j,-}(w,z)<V'_{j,+}(w,z)\}$
is measurable. Convexity gives Lebesgue-null sections $\mathcal B_j(w)$, so independence and Fubini give
\[
 \Pp\{V'_{j,-}(Z_j)<V'_{j,+}(Z_j)\mid W_{-j}\}
 =\int_{\R}\mathbf1\{V'_{j,-}(z)<V'_{j,+}(z)\}\varphi(z)\,dz=0.
\]
For any two maximizers $h_1,h_2$ and $k=1,2$,
\[
 V_j(z)\ge V_j(Z_j)+\langle h_k,e_j\rangle(z-Z_j),\qquad z\in\mathbb R.
\]
Therefore
\[
 \langle h_k,e_j\rangle\in\partial V_j(Z_j)\quad(k=1,2),\qquad
 \partial V_j(Z_j)=\{V_j'(Z_j)\}\quad\text{a.s.}
\]
Intersecting these events over countable $J$ gives
\[
 \langle h_1-h_2,e_j\rangle=0\ (j\in J)
 \quad\Longrightarrow\quad h_1=h_2.
\]
\end{proof}

\subsection{Entropy maximization at prescribed moments}

The feasible count-and-score set determines when an exact logistic assignment exists. Its convex geometry also identifies the entropy maximizer.

For observations $x_1,\ldots,x_n$, put $v_i=(1,x_i)^\top$, and let $\mathcal M_n=\bigl\{\sum_{i=1}^nr_iv_i:0\le r_i\le1\bigr\}$
be the compact convex image of the responsibility cube. For $0<m<n$, write $k_m=\lfloor m\rfloor$, $\theta_m=m-k_m$, and let $x_{(1)}\le\cdots\le x_{(n)}$ be the order statistics. For the minimum score, if $x_i>x_j$, $r_i>0$ and $r_j<1$, the exchange
\[
 (r_i,r_j)\mapsto(r_i-\epsilon,r_j+\epsilon),\qquad
 0<\epsilon\le\min(r_i,1-r_j),\qquad
 \Delta S=\epsilon(x_j-x_i)<0
\]
preserves the count. Thus the lower extreme fills the smallest observations first; reversing the exchange gives the upper extreme. Convexity then gives $(m,S)\in\mathcal M_n$ exactly when
\begin{equation}\label{eq:moment-feasibility}
\sum_{i=1}^{k_m}x_{(i)}+\theta_mx_{(k_m+1)}\le S\le\sum_{i=n-k_m+1}^nx_{(i)}+\theta_mx_{(n-k_m)},
\end{equation}
with empty sums equal to zero. In particular, $S/m\in(\min_ix_i,\max_ix_i)$ alone does not guarantee feasibility at a prescribed count. Let $\sigma(u)=1/(1+e^{-u})$ and $H(r)=-r\log r-(1-r)\log(1-r)$.

\begin{lemma}[Entropy maximization at prescribed moments]\label{lem:entropy-projection}
Assume at least two observations are distinct.
\begin{enumerate}[label=(\alph*)]
\item For every $T=(m,S)\in\operatorname{int}(\mathcal M_n)$ there is a unique $\delta\in\R^2$ such that $r_i^*=\sigma(\delta^\top v_i)$ satisfies $\sum_ir_i^*v_i=T$. This vector uniquely maximizes $\sum_iH(r_i)$ subject to $\sum_ir_iv_i=T$.
\item Fix $p_i\in(0,1)$, let $\ell_i=\log\{p_i/(1-p_i)\}$, and put
\[
\mathcal A(\delta)=\sum_{i=1}^n\log\bigl(1+e^{\ell_i+\delta^\top v_i}\bigr),\qquad g=\nabla \mathcal A(0)-T .
\]
Suppose there are $a,c,C,r>0$ with $caI_2\preceq\nabla^2\mathcal A(\delta)\preceq CaI_2$ on $\|\delta\|\le r$, and $\|g\|\le car/4$. Then there is a unique $\delta_*$ with $\|\delta_*\|<r$ such that $r_i^*=\sigma(\ell_i+\delta_*^\top v_i)$ satisfies $\sum_ir_i^*v_i=T$, and
\begin{equation}\label{eq:quantitative-iproj}
\|\delta_*\|\le\frac{\|g\|}{ca},\qquad
\sum_{i=1}^n\KL\bigl\{\operatorname{Bern}(r_i^*)\,\|\,\operatorname{Bern}(p_i)\bigr\}\le\frac{C\|g\|^2}{2c^2a}.
\end{equation}
The vector $r^*$ uniquely minimizes $\sum_i\KL\{\operatorname{Bern}(r_i)\|\operatorname{Bern}(p_i)\}$ subject to $\sum_ir_iv_i=T$. If $\ell_i$ is affine in $x_i$, it also uniquely maximizes $\sum_iH(r_i)$ under the same constraint.
\end{enumerate}
\end{lemma}

\begin{proof}
Write $K(r,p)=\sum_i\KL\{\operatorname{Bern}(r_i)\|\operatorname{Bern}(p_i)\}$. If $r_i^*=\sigma(\ell_i+\delta^\top v_i)$ and $r,r^*$ have the same moments, direct expansion gives
\begin{equation}\label{eq:pythagoras}
 K(r,p)-K(r,r^*)-K(r^*,p)
 =\delta^\top\sum_i(r_i-r_i^*)v_i=0.
\end{equation}
For $p_i=1/2$, this reduces to
\begin{equation}\label{eq:entropy-pythagoras}
 \sum_i\{H(r_i^*)-H(r_i)\}=K(r,r^*)\ge0,
\end{equation}
with equality exactly when $r=r^*$.

\emph{Part (a).} Put $\mathcal A_0(\delta)=\sum_i\log(1+e^{\delta^\top v_i})$ and $\Psi_0(\delta)=\mathcal A_0(\delta)-\delta^\top T$. For $\varepsilon=\operatorname{dist}(T,\partial\mathcal M_n)>0$,
\begin{align*}
 \Psi_0(\delta)&\ge\sum_i(\delta^\top v_i)_+-\delta^\top T
 =\sup_{y\in\mathcal M_n}\delta^\top(y-T)\ge\varepsilon\|\delta\|,\\
 \nabla^2\Psi_0(\delta)&=\sum_i\sigma'(\delta^\top v_i)v_iv_i^\top\succ0.
\end{align*}
The strict inequality follows from $\operatorname{span}\{v_i\}=\mathbb R^2$. Coercivity and strict convexity give a unique minimizer, satisfying $0=\nabla\Psi_0(\delta)=\sum_i\sigma(\delta^\top v_i)v_i-T$.
Equation~\eqref{eq:entropy-pythagoras} proves entropy optimality.

\emph{Part (b).} Apply Lemma~\ref{lem:sd-multitilt} with two labels, probabilities $(p_i,1-p_i)$, $v_i=(1,x_i)^\top$ and its scale $a_{\rm multi}=a/n$. Its target discrepancy is $-g$, which has the same norm. The curvature and discrepancy scales agree because
\[
 c\,a_{\rm multi}n=ca,\qquad C\,a_{\rm multi}n=Ca,\qquad
 \|g\|\le c\,a_{\rm multi}nr/4=car/4.
\]
The sharper strong-monotonicity estimate in that proof gives the multiplier bound in~\eqref{eq:quantitative-iproj}; its KL identity then yields
\[
 K(r^*,p)\le\tfrac12Ca\|\delta_*\|^2
 \le\frac{C\|g\|^2}{2c^2a}.
\]
The positive-definite logistic Hessian gives global uniqueness, and~\eqref{eq:pythagoras} gives the unique divergence minimizer. When $\ell_i=\alpha^\top v_i$, every feasible $r$ satisfies $K(r,p)=-\sum_iH(r_i)-\alpha^\top T-\sum_i\log(1-p_i)$.
The last two terms are constant on the constraint set, proving entropy optimality as well.
\end{proof}

\subsection{Information projection under sublinear occupancy}

We apply the preceding projection bounds to diverging counts that remain sublinear in the sample size.

\begin{lemma}[Moment recovery for diverging sublinear counts]\label{lem:critical-iproj}
Let $\ell_n\le m_n\le u_n$ with $\ell_n\to\infty$ and $u_n/n\to0$, let $T_n=(m_n,S_{1n})$ with $\eta_n:=S_{1n}/m_n\in[-M,M]$, and put $w_n=m_n/n$, $\mu_n=\frac{\bar X_n-w_n\eta_n}{1-w_n}$ and $G_n=w_n\delta_{\eta_n}+(1-w_n)\delta_{\mu_n}$.
Assume $\rho(G_n)\le Rn^{-1/2}$ for a fixed $R<\infty$. Let $p_i^\circ=w_nf_{\eta_n}(X_i)/p_{G_n}(X_i)$ be the posterior responsibilities of the first component under $G_n$, and $T_n^\circ=\sum_ip_i^\circ v_i$ with $v_i=(1,X_i)^\top$. Then, uniformly over the stated class,
\begin{equation}\label{eq:iproj-target}
\|T_n-T_n^\circ\|=O_P(m_n/\sqrt n).
\end{equation}
With probability tending to one, $T_n\in\operatorname{int}(\mathcal M_n)$, its entropy maximizer is a logistic tilt of $(p_i^\circ)$ with multiplier increment $O_P(n^{-1/2})$, and
\begin{equation}\label{eq:iproj-KL}
\inf_{r:\,\sum_ir_iv_i=T_n}\ \sum_{i=1}^n\KL\bigl\{\operatorname{Bern}(r_i)\,\|\,\operatorname{Bern}(p_i^\circ)\bigr\}=O_P\Bigl(\frac{m_n}n\Bigr)=o_P(1).
\end{equation}
\end{lemma}

\begin{proof}
\step{Step 1: Uniform moment gap.}
Since $w_n\le u_n/n\to0$ and $|\eta_n|\le M$, $\sup|\mu_n|\le\frac{|\bar X_n|+M u_n/n}{1-u_n/n}=o_P(1)$.
On the resulting event $|\mu_n|\le M$, $1-w_n\ge1/2$, set $q_n=f_{\eta_n}/p_{G_n}$. Then
\begin{equation}\label{eq:iproj-envelope}
 0\le q_n(x)\le2\frac{f_{\eta_n}(x)}{f_{\mu_n}(x)}
 \le2e^{2M|x|+M^2},\qquad p_i^\circ=w_nq_n(X_i).
\end{equation}
Every polynomial multiple of this envelope belongs to $L^2(P_*)$.
For $q=f_\eta/\{wf_\eta+(1-w)f_\mu\}$, let $b=f_\mu/p_G\le2$. Direct differentiation gives
\[
 \partial_\eta q=(x-\eta)q(1-wq),\qquad \partial_\mu q=-(1-w)(x-\mu)qb,\qquad \partial_w q=-q(q-b).
\]
Consequently, on $|\eta|,|\mu|\le M$, $0\le w\le1/2$, the classes $qv$ and $qvv^\top$ have a parameter-Lipschitz envelope
$C(1+|x|^4)e^{4M|x|+2M^2}\in L^2(P_*)$.
Finite-dimensional parameter brackets therefore give $\sup_{\eta,\mu,w}\|(P_n-P_*)(qv)\|=O_P(n^{-1/2})$.
The exact model moments and empirical target are $P_{G_n}(q_nv)=(1,\eta_n)^\top$, $T_n=m_nP_{G_n}(q_nv)$ and $T_n^\circ=m_nP_n(q_nv)$.
For $h_n=(p_{G_n}-p_*)/p_*$, Cauchy--Schwarz gives
\begin{align*}
 \|T_n^\circ-T_n\|/m_n
 &\le\|(P_n-P_*)(q_nv)\|+\|P_*(q_nvh_n)\|\\
 &\le O_P(n^{-1/2})+\|q_n\|v\|\|_*\rho(G_n)
 \le O_P(n^{-1/2})+CRn^{-1/2}.
\end{align*}
This proves~\eqref{eq:iproj-target} uniformly.

\step{Step 2: Curvature on the recovery ball.}
Let $\ell_i=\operatorname{logit}p_i^\circ$ and
$A_n(\delta)=\sum_i\log(1+e^{\ell_i+\delta^\top v_i})$.
The preceding empirical and model comparisons with $vv^\top$ give
\begin{align*}
 m_n^{-1}\nabla^2A_n(0)
 &=P_n(q_nvv^\top)-w_nP_n(q_n^2vv^\top)\\
 &=\begin{pmatrix}1&\eta_n\\\eta_n&1+\eta_n^2\end{pmatrix}+o_P(1)=:B(\eta_n)+o_P(1).
\end{align*}
Here the second empirical term is $w_nO_P(1)=o_P(1)$ by~\eqref{eq:iproj-envelope}, and
\[
 \det B(\eta)=1,\quad\operatorname{tr}B(\eta)\le2+M^2,
 \qquad (2+M^2)^{-1}I_2\preceq B(\eta)\preceq(2+M^2)I_2.
\]
The logistic derivative satisfies $|(\log\sigma')'(u)|\le1$ and $|\sigma'(u+t)-\sigma'(u)|\le\sigma'(u)|t|e^{|t|}$.
Since $\sigma'(\ell_i)\le p_i^\circ$, for fixed $A$,
\begin{align*}
 \|\nabla^2A_n(\delta)-\nabla^2A_n(0)\|
 &\le\|\delta\|m_nP_n\{q_n\|v\|^3e^{\|\delta\|\|v\|}\},\\
 \sup_{\|\delta\|\le A/\sqrt n}
 \frac{\|\nabla^2A_n(\delta)-\nabla^2A_n(0)\|}{m_n}
 &=O_P(A/\sqrt n)=o_P(1).
\end{align*}
The empirical average is uniformly $O_P(1)$: for $n\ge A^2$ its integrand is bounded by the integrable envelope in~\eqref{eq:iproj-envelope} times $\|v\|^3e^{\|v\|}$.

Fix $\epsilon>0$. Put $g_n=T_n^\circ-T_n$. First choose $B,c,C>0$, independently of the recovery radius $A$, with
\[
 \liminf_n\Pr(E_n)\ge1-\epsilon,\qquad
 E_n=\left\{\|g_n\|/m_n\le B/\sqrt n,\quad
 2cI_2\preceq m_n^{-1}\nabla^2A_n(0)\preceq(C/2)I_2\right\}.
\]
Next choose
\[
 A>4B/c,\qquad
 \sup_{\|\delta\|\le A/\sqrt n}
 \frac{\|\nabla^2A_n(\delta)-\nabla^2A_n(0)\|}{m_n}=o_P(1).
\]
For this fixed $A$, with probability at least $1-2\epsilon$ for large $n$,
\[
 cm_nI_2\preceq\nabla^2A_n(\delta)\preceq Cm_nI_2
 \quad(\|\delta\|\le A/\sqrt n),\qquad
 \|g_n\|\le\frac{cm_n}{4}\frac A{\sqrt n}.
\]

\step{Step 3: Exact recovery and entropy optimality.}
On these events, apply Lemma~\ref{lem:entropy-projection}(b) with $a=m_n$ and $r=A/\sqrt n$:
\begin{align*}
 r_i^*&=\sigma(\ell_i+\delta_n^\top v_i),\qquad\sum_ir_i^*v_i=T_n,\\
 \|\delta_n\|&\le B/(c\sqrt n),\\
 \sum_i\KL\{\operatorname{Bern}(r_i^*)\|\operatorname{Bern}(p_i^\circ)\}
 &\le\frac{CB^2m_n}{2c^2n}\le\frac{CB^2u_n}{2c^2n}\longrightarrow0.
\end{align*}
Since $\epsilon$ is arbitrary, these bounds hold uniformly with probability tending to one. The rank-two moment map is open, so
\[
 r^*\in(0,1)^n,\quad \operatorname{rank}(v_1,\ldots,v_n)=2
 \quad\Longrightarrow\quad T_n=\sum_i r_i^*v_i\in\operatorname{int}(\mathcal M_n).
\]
Moreover,
\[
 \ell_i=\log\frac{w_n}{1-w_n}+(\eta_n-\mu_n)X_i
                  -\tfrac12(\eta_n^2-\mu_n^2)=\alpha_n^\top v_i.
\]
Lemma~\ref{lem:entropy-projection}(b) therefore identifies $r^*$ as both the entropy maximizer and the divergence minimizer; the displayed KL bound proves~\eqref{eq:iproj-KL}.
\end{proof}

\ifdefined\MainPaperCompilation
\else
\stopcontents[appendices]
\bibliographystyle{plainnat}
\bibliography{references}
\end{document}
\fi

\clearpage
\ifdefined\MainPaperCompilation
\else
\documentclass[11pt]{article}
\usepackage[margin=1in]{geometry}
\usepackage{amsmath,amssymb,graphicx,booktabs,array}
\usepackage[hidelinks]{hyperref}
\graphicspath{{figures/}}
\renewcommand{\topfraction}{0.95}
\renewcommand{\bottomfraction}{0.95}
\renewcommand{\textfraction}{0.05}
\renewcommand{\floatpagefraction}{0.8}
\setcounter{topnumber}{3}
\setcounter{totalnumber}{4}
\title{Numerical Experiments}
\author{}
\date{}
\providecommand{\pref}[2]{#2}
\makeatletter\newcommand{\tablebody}[1]{\input{#1} }\makeatother
\begin{document}
\fi
\ifdefined\MainPaperCompilation
  \graphicspath{{appendix_experiment/figures/}}
  \renewcommand{\topfraction}{0.95}
  \renewcommand{\bottomfraction}{0.95}
  \renewcommand{\textfraction}{0.05}
  \renewcommand{\floatpagefraction}{0.8}
  \setcounter{topnumber}{3}
  \setcounter{totalnumber}{4}
  \newcommand{\pref}[2]{\ref{#1}}
  \makeatletter
  \newcommand{\tablebody}[1]{\input{appendix_experiment/#1} }
  \makeatother
\fi

\ifdefined\MainPaperCompilation
  \relax
\else
  \maketitle
  \appendix
\fi

\section{Numerical experiments}\label{app:experiments}

\subsection{Overview}
We examine how the fitted and posterior distributions compare with their limit laws at finite sample sizes, and how numerical approximation affects these comparisons. The studies also evaluate interval coverage and deterministic transport recovery. Unless stated otherwise, data follow $N(0,1)$ and the fit uses two unit-variance Gaussian location components on $[-3,3]$, a centered truncated-normal common prior with scale $\tau=1$, and symmetric Dirichlet weights. Fits use affine-logit responsibilities and the best of 30 initializations; study-specific settings and replication counts are given below.

E1 and E2 below check redundant counts, and the factor perturbations illustrate the stability bounds at selected configurations.

The values $\phi_0=0.5,1,1.5$ give the sparse, critical and dense regimes. The baseline critical reference uses 200{,}000 Gaussian draws, Hermite order 160 and a 1601-point location mesh. The baseline transportation study uses 1000 datasets per sample size through $16{,}000$ and 300 thereafter. For empirical CDFs based on $N$ fits and $M$ reference draws, we use the conservative $95\%$ DKW/union bound $b_{N,M}=\sqrt{\log(80)/(2N)}+\sqrt{\log(80)/(2M)}$. Against an exact CDF, the one-sample bound is $\sqrt{\log(40)/(2N)}$. These bounds concern simulation error, not the discrepancy between a finite-sample law and its asymptotic limit. Appendix~\ref{app:ef-numerics} varies priors, covariance, dimension, component budgets and the kernel family. Gaussian covariance is known and defaults to the identity, with the stated variance and anisotropic exceptions. Poisson locations use the natural parameter $\theta=\log\lambda$; each design specifies its common prior and symmetric Dirichlet parameter.

\makeatletter
\@ifundefined{exttablebody}{\newcommand{\exttablebody}[1]{\input{#1} }}{}
\makeatother
\subsection{The three occupancy regimes}\label{sec:app-regimes}

We begin with the baseline Gaussian model and vary the Dirichlet parameter across the three regimes.

\subsubsection{Transportation laws}
For the variational plug-in mixing measure, Theorems~\ref{thm:explicitsparse}, \ref{thm:explicitcritical} and~\ref{thm:explicitdense} give the sparse, critical and dense transportation laws. The compared statistics are
\[
 T_{n,<}=\sqrt n\,W_2(\widehat G_n^{\rm VI},G_*),\qquad
 T_{n,\ge}=n^{1/4}W_2(\widehat G_n^{\rm VI},G_*).
\]
Figure~\ref{fig:estimator-laws} uses their squares; Table~\ref{tab:app-laws} uses $T_{n,<}$ and $T_{n,\ge}$. Sparse and dense gaps are computed against the exact limiting CDFs. The critical gaps use the 200,000-draw reference. The sparse gap is the full Kolmogorov distance. For the dense law, which has an atom at zero, the CDF comparison uses $[0.2,4]$ on the fourth-root scale; critical comparisons use the same interval, together with the branch diagnostics below. Weak convergence to a law with an atom does not imply uniform CDF convergence there. The restricted distances therefore assess the positive part; branch frequencies are separate diagnostics and CDF gaps do not quantify tail magnitudes.

Across the cells with 1000 datasets, increasing $n$ from $250$ to $16{,}000$ reduces the sparse and dense gaps from $0.048$ and $0.165$ to $0.023$ and $0.029$, respectively. The critical gaps fall from $0.146$ to $0.042$ over this range, and reach $0.026$ at $n=256{,}000$, within the sampling bound $0.089$. The sparse gap of $0.106$ at $n=64{,}000$ reflects those 300 datasets: $\sqrt n|\bar X_n|$ from the same data has the same gap, and the fits match it to $6\times10^{-5}$. Finite-sample dense medians remain positive even though the limiting median is zero; the CDF comparison measures more than agreement of a single quantile.

\begin{table}[htbp]
\centering\small
\caption{Scaled Wasserstein error against its limit. Gap: Kolmogorov distance (sparse) or
CDF distance on $[0.2,4]$ (critical, dense) between fitted and limit laws. There are 1000 datasets for $n\le16{,}000$ and 300 thereafter. The $95\%$ sampling bounds are $0.043$ and $0.079$ against the exact sparse/dense CDFs, and $0.051$ and $0.089$ against the simulated critical reference. Table~\ref{tab:app-critical} separately compares selected branches.}
\label{tab:app-laws}
\begin{tabular}{|r|r|r|r|}\hline
$n$ & Median & 75\% quantile & Gap\\\hline
\multicolumn{4}{|l|}{\emph{Sparse, $\phi_0=0.5$: $\sqrt n W_2$ vs.\ $|Z_1|$}}\\
\multicolumn{4}{|l|}{Limit median $0.674490$; 75\% quantile $1.150349$}\\
250 & 0.699 & 1.202 & 0.048\\
1,000 & 0.682 & 1.169 & 0.034\\
4,000 & 0.674 & 1.176 & 0.030\\
16,000 & 0.681 & 1.136 & 0.023\\
64,000 & 0.751 & 1.225 & 0.106\\
256,000 & 0.633 & 1.150 & 0.048\\
\hline
\multicolumn{4}{|l|}{\emph{Critical, $\phi_0=1$: $n^{1/4}W_2$ vs.\ branch law}}\\
\multicolumn{4}{|l|}{Monte Carlo median $0.302$; 75\% quantile $1.151$}\\
250 & 0.367 & 0.955 & 0.146\\
1,000 & 0.287 & 1.080 & 0.083\\
4,000 & 0.251 & 1.111 & 0.043\\
16,000 & 0.166 & 1.103 & 0.042\\
64,000 & 0.382 & 1.165 & 0.024\\
256,000 & 0.346 & 1.122 & 0.026\\
\hline
\multicolumn{4}{|l|}{\emph{Dense, $\phi_0=1.5$: $n^{1/4}W_2$ vs.\ $\sqrt{(Z_2)_+}$}}\\
\multicolumn{4}{|l|}{Limit median $0$; 75\% quantile $0.976664$}\\
250 & 0.353 & 0.882 & 0.165\\
1,000 & 0.277 & 0.991 & 0.097\\
4,000 & 0.228 & 0.958 & 0.043\\
16,000 & 0.157 & 0.966 & 0.029\\
64,000 & 0.208 & 0.997 & 0.024\\
256,000 & 0.107 & 0.939 & 0.025\\
 
\hline
\end{tabular}
\end{table}

\subsubsection{Weight balance in the dense regime}\label{sec:app-dense-balance}
Above the threshold, Theorem~\pref{thm:explicitdense}{6.11} selects balanced weights.
Across $n=(250,1000,4000,16{,}000)$, the lower quartiles of the smaller fitted weight are $(0.477,0.476,0.479,0.486)$, and the shares exceeding $0.4$ are $(0.912,0.894,0.924,0.960)$. Its median and upper quartile, and the median smaller effective count divided by $n$, all equal $0.500$ at the displayed precision. Each cell uses 1000 fits with $\phi_0=1.5$. Concentration near $1/2$ distinguishes merging, where both labels retain positive weight, from sparse emptying.

\subsubsection{The critical regime and the branch rule}\label{sec:app-critical}
At the threshold, balanced dense splitting gives way to the regular/nonlocal comparison of Theorem~\ref{thm:explicitcritical}, governed by the critical score process and count profile. Table~\ref{tab:app-critical} compares fitted branches with the data-driven target for the baseline and prior/domain contrasts. Its fitted-zero diagnostic is
\[
 \Pr\{\sqrt nW_2^2(\widehat G_n^{\rm VI},G_*)\le n^{-1/4}\},
\]
which differs from both an exact finite-sample zero and the target's zero-loss branch. The baseline uses 1000 datasets per sample size; each contrast uses 300.

\begin{figure}[t]\centering
\includegraphics[width=.94\linewidth]{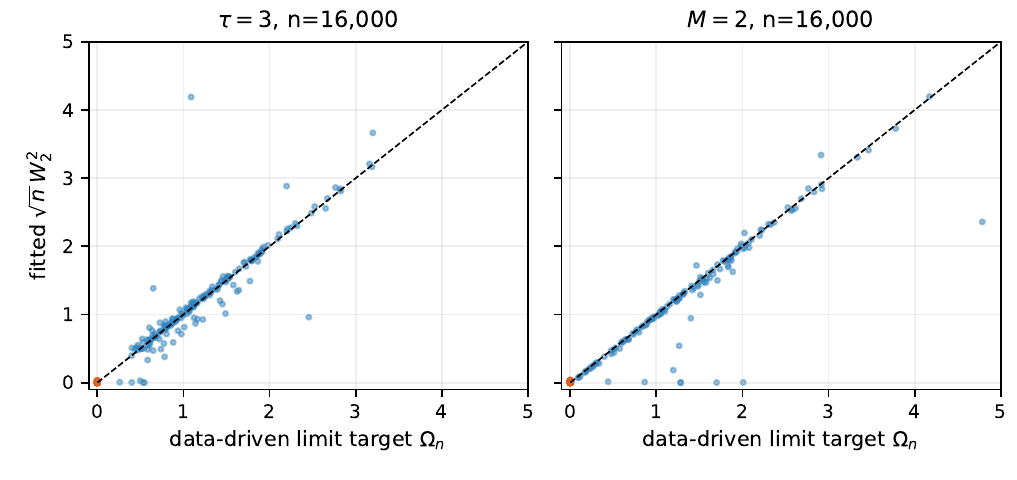}
\caption{Critical Gaussian fits against the data-driven target at $n=16{,}000$: left $(M,\tau)=(3,3)$, right $(2,1)$, with 300 datasets per setting. Both axes use the $\sqrt nW_2^2$ scale. The diagonal marks equality; blue and orange points denote positive-loss and zero-loss targets.}\label{fig:app-critical-targets}
\end{figure}

Table~\ref{tab:app-critical} reports branch agreement separately from transportation CDF distance. Figure~\ref{fig:app-critical-targets} compares fitted loss with the target computed from the same dataset. Near-diagonal points assess whether the fitted ELBO selects the branch predicted from that dataset; the unfitted targets below separately assess how this branch rule approaches its Gaussian limit. Fitted near-zero frequency, target-zero frequency and the limiting atom describe distinct events.

\begin{table}[htbp]
\centering\small
\caption{Critical-regime diagnostics. Fitted zero: $P(\sqrt nW_2^2\le n^{-1/4})$. Target zero:
frequency of the zero-loss branch under the data-driven target. Agreement: fraction of fits
on the branch assigned by the target. Atom: Monte Carlo zero-mass estimate. $|\eta|$: median
location ratio of positive-amplitude nonlocal targets. The prior/domain contrasts reuse the first 300 baseline datasets.}
\label{tab:app-critical}
\setlength{\tabcolsep}{4pt}
\begin{tabular}{|r|r|r|r|r|}\hline
$n$ & Fitted zero & Target zero & Agreement & $|\eta|$\\\hline
\hline\multicolumn{5}{|l|}{Baseline $(M,\tau)=(3,1)$; estimated atom 0.482}\\
1,000 & 0.549 & 0.492 & 0.927 & 0.26\\
16,000 & 0.539 & 0.503 & 0.964 & 0.25\\
\hline\multicolumn{5}{|l|}{$\tau=0.5$; estimated atom 0.498}\\
1,000 & 0.607 & 0.507 & 0.893 & 0.08\\
16,000 & 0.543 & 0.527 & 0.983 & 0.06\\
\hline\multicolumn{5}{|l|}{$M=2$; estimated atom 0.484}\\
1,000 & 0.540 & 0.473 & 0.927 & 0.37\\
16,000 & 0.537 & 0.507 & 0.970 & 0.25\\
\hline\multicolumn{5}{|l|}{$M=5$; estimated atom 0.482}\\
1,000 & 0.540 & 0.470 & 0.923 & 0.37\\
16,000 & 0.533 & 0.503 & 0.970 & 0.25\\
\hline
\end{tabular}
\end{table}

\paragraph{Finite-sample branch target.} Table~\ref{tab:app-target-n} evaluates the score-based target without fitting, using 2000 fresh datasets per sample size. This separates the target's approach to its limiting branch law from errors in fitting the variational mixture. An independent 200,000-draw calculation with Hermite order 160 gives zero-mass estimates $0.498$, $0.482$ and $0.357$ for $\tau=0.5,1,2$ at $M=3$, with Monte Carlo standard errors at most $0.0012$. Changing the location mesh from 401 to 1601 points changes each estimate by at most $0.000005$. All reported $\tau=1$ Wilson intervals contain the reference estimate, whereas the $\tau=2$ frequency $0.389$ at $n=10^6$ remains above its reference estimate. The reference curves and selected-location histogram use the same Gaussian draws. Their finite-sample comparisons are separate from the branch-frequency calculation.

\begin{table}[htbp]\centering\small
\caption{Zero-branch frequency of the data-driven critical target ($M=3$; 2000 fresh datasets per $n$;
no fitting), with 95\% Wilson intervals, and the zero atom of the limit law.}
\label{tab:app-target-n}
\setlength{\tabcolsep}{3.5pt}
\begin{tabular}{|l|r|r|r|r|r|r|r|}\hline
$\tau$ & Limit & $n=10^3$ & $4\times10^3$ & $1.6\times10^4$ & $6.4\times10^4$ & $2.56\times10^5$ & $10^6$\\\hline
$\tau=1$ & 0.482 & 0.489 & 0.461 & 0.481 & 0.466 & 0.462 & 0.477\\
 & & \scriptsize[0.468, 0.511] & \scriptsize[0.439, 0.482] & \scriptsize[0.460, 0.503] & \scriptsize[0.444, 0.488] & \scriptsize[0.440, 0.484] & \scriptsize[0.455, 0.499]\\
$\tau=2$ & 0.357 & 0.444 & 0.400 & 0.404 & 0.383 & 0.388 & 0.389\\
 & & \scriptsize[0.422, 0.466] & \scriptsize[0.378, 0.421] & \scriptsize[0.382, 0.425] & \scriptsize[0.362, 0.405] & \scriptsize[0.366, 0.409] & \scriptsize[0.368, 0.411]\\
\hline\end{tabular}\end{table}

\begin{figure}[htbp]\centering\includegraphics[width=0.82\linewidth]{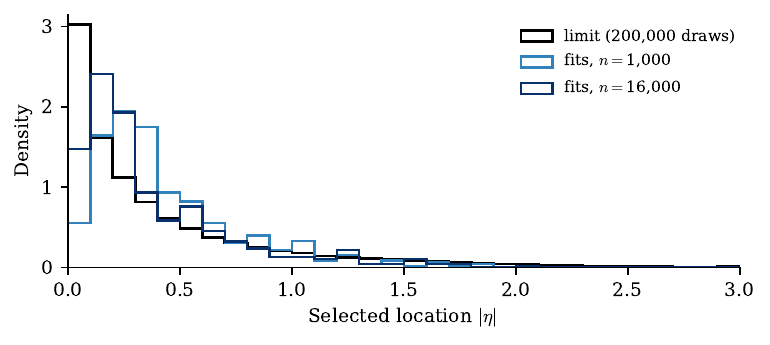}
\caption{Selected location $|\eta|$ at baseline $M=3$, $\tau=1$. The limit histogram uses 200,000 Gaussian draws conditional on positive selected amplitude. Fitted histograms use $n=1000$ and $16{,}000$, conditional on $\sqrt nW_2^2\ge n^{-1/4}$.}\label{fig:app-nosplit}\end{figure}

\paragraph{Selected nonlocal location.} Table~\ref{tab:app-nosplit} gives quantiles of the refined selected location, and Figure~\ref{fig:app-nosplit} compares its conditional distribution with fitted locations. This comparison examines where positive-loss configurations place their nonlocal atom, beyond checking how often the regular branch is selected. The no-positive-pure-split theorem concerns exact limiting selection, not whether a finite-mesh maximizer falls at zero.

\begin{table}[htbp]\centering\small
\caption{Selected nonlocal location. Top: quantiles of refined $|\eta|$ among positive-amplitude selections in the 200,000-draw reference. Bottom: critical fits with $\sqrt nW_2^2\ge n^{-1/4}$ and the median fitted $|\eta|$.}\label{tab:app-nosplit}
\begin{tabular}{|l|r|r|r|}\hline
Setting & $|\eta|_{0.05}$ & median & $|\eta|_{0.95}$\\\hline
Baseline $(3,1)$ & 0.009 & 0.228 & 1.505\\
$\tau=0.5$ & 0.002 & 0.053 & 0.321\\
$M=2$ & 0.009 & 0.226 & 1.448\\
$M=5$ & 0.009 & 0.229 & 1.509\\
 
\hline\end{tabular}

\medskip
\begin{tabular}{|r|r|r|}\hline
$n$ & Positive loss & Median $|\eta|$\\\hline
1{,}000 & 451 & 0.348\\
16{,}000 & 461 & 0.248\\
\hline\end{tabular}\end{table}

\subsection{Prior, variance, dimension and order comparisons}\label{app:ef-numerics}

We next vary the prior and component budget to evaluate the prior-dependent sparse limits and the rank-constrained dense laws. The sample sizes are $n\in\{1000,4000,16{,}000\}$, with 300 independent datasets per cell. Every fitted outcome is included; the fitting protocol is specified in the overview.

The theory-to-study correspondence is as follows. E1 examines the prior-dependent maximizing count/factor set and finer loss in Theorems~\ref{thm:ef-sparse-counts}--\ref{thm:ef-sparse-finer}. E2 examines the same bounded-count and finer laws with more redundant labels and larger dimension. E3 compares the rank restriction and Euclidean/Mahalanobis costs in Corollary~\ref{cor:ef-dense-gauss}. E4 compares the non-Gaussian one-atom finer sparse and dense laws; E5 examines the several-atom mass-flow law of Theorem~\ref{thm:ef-sparse-law}. E6 examines allocation selection and within-cluster weights in Theorem~\ref{thm:ef-dense-multi}.

\paragraph{Models and priors.} In E1, $d=1$, $k=2$, $k_*=1$ and $\phi_0=0.5$. Gaussian kernels have known standard deviation $\sigma\in\{1,2\}$ and truth $\theta_0\in\{0,0.7\}$, with mean support $[-3,3]$. The common prior densities, normalized on this interval, are proportional to
\[
\pi_A(\theta)\propto e^{-\theta^2/2},\qquad
\pi_B(\theta)\propto e^{-(\theta-1)^2/2},\qquad
\pi_C(\theta)\propto e^{0.8\theta},\qquad
\pi_D(\theta)\propto e^{-(\theta-1.5)^2/2}+e^{-(\theta+1.5)^2/2}.
\]
E2 examines the effect of two redundant labels and increasing dimension: it uses $k=3$, $k_*=1$, $\phi_0=0.5$, unit covariance, truth zero and prior A (a product prior on $[-3,3]^2$ when $d=2$). E3 compares dense splitting under different rank budgets and covariance metrics. It uses $d=2$, $k\in\{2,3\}$, $k_*=1$, $\phi_0=2.5$, truth zero, covariance $I$ or $\operatorname{diag}(1,4)$ and the product of prior A on the mean coordinates. Gaussian fits are computed in whitened coordinates and transformed back to the mean coordinates for Euclidean transportation.

The Poisson kernel is $\operatorname{Pois}(e^\theta)$ with natural-parameter support $[0,\log12]$ and common uniform prior. The one-atom study E4 uses truth $\log4$, $k=2$ and $\phi_0=0.5$ (sparse) or $1.5$ (dense). The two-atom study E5 uses $\frac12\delta_{\log2}+\frac12\delta_{\log8}$, $k=3$ and $\phi_0=0.5$. Transportation uses Euclidean distance in the natural parameter.

E6 examines dense allocation across two true atoms using unit-variance Gaussian kernels, truth $\frac12\delta_{-1.5}+\frac12\delta_{1.5}$, $k=4$, $\phi_0=1.5$ and prior A.

\paragraph{Reference calculations.} Count profiles use normalized quadrature with 6001 nodes. Every detected local maximum on a 41-point location mesh is refined. The count search includes zero and 400 logarithmically spaced values from $10^{-4}$ to $10^4$, followed by local refinement.

Dense references use $2\times10^5$ Gaussian-criterion draws and, for two true Gaussian atoms, the full correlated Gram matrix of the regular and quadratic scores. The one-truth Poisson reference uses the joint Gram matrix of the linear and quadratic sufficient-statistic scores, retaining their nonzero cross term. The two-atom Poisson mass reference uses the weight block of the inverse observed Fisher information. Fitting grids resolve the smallest location-factor scale; optimization uses at most 2000 iterations and gradient tolerance $10^{-8}$.

Table~\ref{tab:ext-sparse-prior} separates count and location selection from agreement with the prior-dependent transportation law. The changes in selected counts and redundant means show how the prior enters the finer loss even when the redundant weight vanishes: a mean displaced from the truth retains the nonzero shift in the reference distribution. The tilted-prior settings exhibit larger discrepancies. The one-sample $95\%$ bound for the exact E1 reference is approximately $0.079$ at 300 fits. For E3, with 300 fits and 200,000 reference draws, the conservative bound is $0.089$.

\begin{figure}[t]\centering
\includegraphics[width=\linewidth]{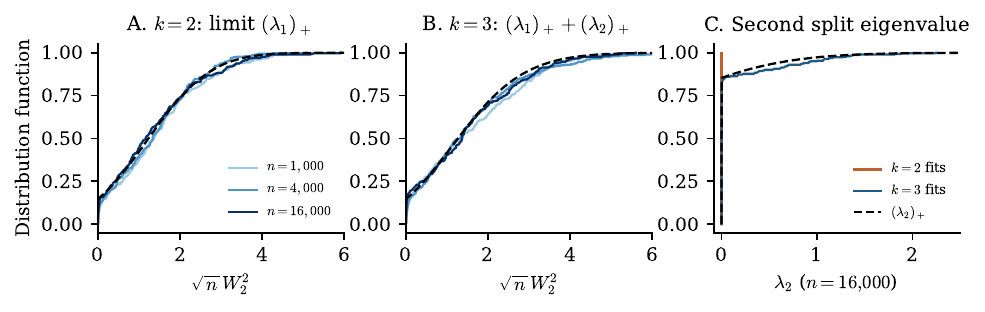}
\caption{Dense Gaussian rank budgets. Panels A and B compare $\sqrt nW_2^2$ for $k=2$ and $k=3$ with dashed reference laws $(\lambda_1)_+$ and $(\lambda_1)_++(\lambda_2)_+$, where $\lambda_1\ge\lambda_2$ are the Gaussian reference-matrix eigenvalues. Panel C shows the second split eigenvalue at $n=16{,}000$; a two-label fit allows at most one nonzero split eigenvalue.}\label{fig:ext-dense-rank}
\end{figure}

Table~\ref{tab:ext-dense-d2} compares weight balance and transportation in the two metrics. Euclidean and Mahalanobis distances coincide under identity covariance but differ under anisotropic covariance; Figure~\ref{fig:ext-dense-rank} displays the split-rank restriction. The second eigenvalue distinguishes the single split direction allowed by two labels from the additional direction available with three; the two transport metrics then compare how the same spread is measured before and after whitening.

\begin{table}[tp]\centering\footnotesize
\caption{E1. Sparse counts, redundant means and $nW_2^2$ under selected prior and truth settings. Here $m_*$ and $a_*$ are the maximizing redundant count and the corresponding factor mean from the sparse count/factor profile of Section~\ref{sec:ef-sparse}, in the original reported parameter coordinates. The numerical profile checks detected no loss-distinct maximizing ties in these E1 designs. Count share: fraction of fits with $|\widehat N_{\rm red}-m_*|\le0.05$. KS: Kolmogorov distance to $\sigma^2Z_1^2+(\phi_0+m_*)(a_*-\theta_0)^2$.}
\begin{tabular}{|r|r|r|r|r|r|r|}\hline
 & \multicolumn{2}{|c|}{$n=16{,}000$} & \multicolumn{2}{|c|}{Count share} & \multicolumn{2}{|c|}{KS}\\
\cline{2-3}\cline{4-5}\cline{6-7}
$\theta_0$ & Count & Mean & $1{,}000$ & $16{,}000$ & $1{,}000$ & $16{,}000$\\\hline
\multicolumn{7}{|l|}{A: centered, $\sigma=1$, $(m_*,a_*)=(0.189,0.000)$}\\
$0$ & 0.189 & 0.000 & 0.96 & 0.99 & 0.083 & 0.042\\
$0.7$ & 0.189 & 0.000 & 0.96 & 0.99 & 0.050 & 0.068\\
\hline
\multicolumn{7}{|l|}{A: centered, $\sigma=2$, $(m_*,a_*)=(0.521,0.000)$}\\
$0$ & 0.521 & 0.000 & 1.00 & 0.99 & 0.059 & 0.041\\
$0.7$ & 0.521 & 0.000 & 0.97 & 0.99 & 0.066 & 0.067\\
\hline
\multicolumn{7}{|l|}{B: centered at 1, $\sigma=1$, $(m_*,a_*)=(0.203,0.961)$}\\
$0$ & 0.203 & 0.961 & 0.96 & 0.97 & 0.101 & 0.058\\
$0.7$ & 0.203 & 0.961 & 0.98 & 0.98 & 0.055 & 0.086\\
\hline
\multicolumn{7}{|l|}{B: centered at 1, $\sigma=2$, $(m_*,a_*)=(0.550,0.956)$}\\
$0$ & 0.550 & 0.956 & 0.97 & 0.98 & 0.079 & 0.074\\
$0.7$ & 0.550 & 0.956 & 0.99 & 0.99 & 0.053 & 0.047\\
\hline
\multicolumn{7}{|l|}{C: tilted $e^{0.8\theta}$, $\sigma=1$, $(m_*,a_*)=(0.188,1.951)$}\\
$0$ & 0.185 & 1.946 & 0.47 & 0.86 & 0.250 & 0.150\\
$0.7$ & 0.187 & 1.951 & 0.78 & 0.92 & 0.156 & 0.083\\
\hline
\multicolumn{7}{|l|}{C: tilted $e^{0.8\theta}$, $\sigma=2$, $(m_*,a_*)=(0.493,1.908)$}\\
$0$ & 0.492 & 1.907 & 0.43 & 0.93 & 0.184 & 0.091\\
$0.7$ & 0.493 & 1.908 & 0.87 & 0.95 & 0.105 & 0.076\\
\hline
\multicolumn{7}{|l|}{D: bimodal $\pm1.5$, $\sigma=1$, $(m_*,a_*)=(0.051,0.000)$}\\
$0$ & 0.051 & 0.000 & 0.95 & 0.96 & 0.065 & 0.073\\
$0.7$ & 0.051 & 0.000 & 0.95 & 0.96 & 0.049 & 0.059\\
\hline
\multicolumn{7}{|l|}{D: bimodal $\pm1.5$, $\sigma=2$, $(m_*,a_*)=(0.245,0.000)$}\\
$0$ & 0.245 & 0.000 & 0.95 & 0.98 & 0.055 & 0.053\\
$0.7$ & 0.245 & 0.000 & 0.95 & 0.98 & 0.076 & 0.053\\\hline\end{tabular}\label{tab:ext-sparse-prior}\end{table}

\paragraph{Two redundant labels (E2).} At $n=(1000,4000,16{,}000)$, both redundant-count medians equal the theoretical target to three decimals: $m_*=0.189$ for $d=1$ ($\kappa=1$), and $m_*=0.080$ for $d=2$ ($\kappa=1.5$). The shares with both counts within $0.05$ of the target are $(0.98,0.99,0.98)$ and $(0.96,0.99,1.00)$, respectively. The KS distances of $nW_2^2$ to $\chi_d^2$ are $(0.055,0.030,0.025)$ and $(0.048,0.063,0.031)$. The design is E2 above. These settings illustrate that bounded redundant counts and a regular quadratic plug-in loss can persist with more than one redundant label.

\begin{table}[tp]\centering\footnotesize
\caption{E3. Dense Gaussian regime in $d=2$: median smallest weight (limit $1/k$) and CDF distances on $[n^{-1/4},\infty)$ of $\sqrt nW_2^2$ against $\operatorname{tr}(\Sigma B^*)$ (Euclidean) and $\operatorname{tr}B^*$ (Mahalanobis).}
\begin{tabular}{|r|c|c|c|}\hline
$n$ & smallest weight & KS Eucl. & KS Mahal.\\\hline
\hline\multicolumn{4}{|l|}{$k=2$, $\Sigma=I$}\\
$1{,}000$ & 0.479 & \multicolumn{2}{|c|}{0.057}\\
$4{,}000$ & 0.483 & \multicolumn{2}{|c|}{0.052}\\
$16{,}000$ & 0.490 & \multicolumn{2}{|c|}{0.046}\\
\hline\multicolumn{4}{|l|}{$k=2$, $\Sigma=\mathrm{diag}(1,4)$}\\
$1{,}000$ & 0.487 & 0.077 & 0.099\\
$4{,}000$ & 0.486 & 0.103 & 0.068\\
$16{,}000$ & 0.493 & 0.065 & 0.054\\
\hline\multicolumn{4}{|l|}{$k=3$, $\Sigma=I$}\\
$1{,}000$ & 0.324 & \multicolumn{2}{|c|}{0.092}\\
$4{,}000$ & 0.326 & \multicolumn{2}{|c|}{0.041}\\
$16{,}000$ & 0.326 & \multicolumn{2}{|c|}{0.060}\\
\hline\multicolumn{4}{|l|}{$k=3$, $\Sigma=\mathrm{diag}(1,4)$}\\
$1{,}000$ & 0.328 & 0.087 & 0.075\\
$4{,}000$ & 0.328 & 0.045 & 0.045\\
$16{,}000$ & 0.329 & 0.083 & 0.068\\
\hline\end{tabular}\label{tab:ext-dense-d2}\end{table}

\paragraph{Sparse Poisson laws (E4--E5).} For $n=(1000,4000,16{,}000)$, the one-atom fits have count $0.083=m_*$ and redundant mean $1.217=a_*$ at every sample size. Their KS distances to $Z^2/4+(\phi_0+m_*)(a_*-\log4)^2$ on the $nW_2^2$ scale are $(0.074,0.076,0.046)$. For two true atoms and $k=3$, the medians of $n^{1/4}W_2$ are $(1.010,0.930,0.937)$ against reference $0.928$; the KS distances to $|\alpha_1|(\log4)^2$ on the $\sqrt nW_2^2$ scale are $(0.105,0.039,0.036)$. Both designs use the uniform prior on the natural parameter $\theta\in[0,\log12]$. The change from $nW_2^2$ with one truth to $\sqrt nW_2^2$ with two truths isolates the effect of between-atom mass fluctuations, while both fits remain in the sparse regime.

\begin{figure}[t]\centering
\includegraphics[width=\linewidth]{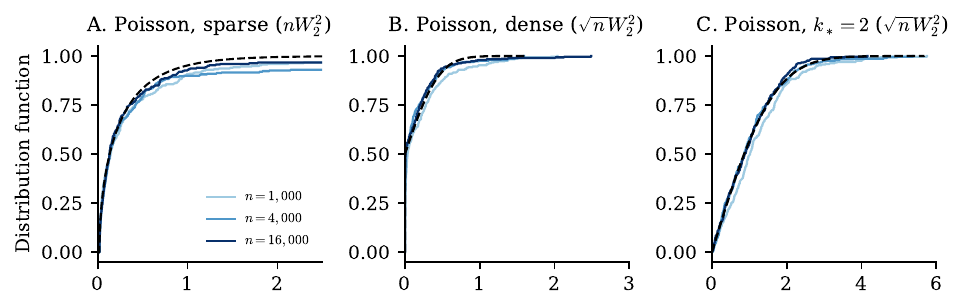}
\caption{Poisson transportation laws at $n=1000,4000,16{,}000$ (solid curves) and their limiting references (dashed). A: one truth, sparse $nW_2^2$. B: one truth, dense $\sqrt nW_2^2$. C: two truths, sparse $\sqrt nW_2^2$. Locations and transport use the natural parameter $\theta=\log\lambda$.}\label{fig:ext-poisson-laws}
\end{figure}

\paragraph{Dense Poisson law.} With $\phi_0=1.5$, the smaller-weight medians are $(0.499,0.500,0.500)$ at $n=(1000,4000,16{,}000)$, against $1/2$. The transportation CDF gaps are $(0.058,0.070,0.037)$; Figure~\ref{fig:ext-poisson-laws} compares these laws alongside the sparse studies. The near-zero shares under the cutoff $\sqrt nW_2^2\le n^{-1/4}$ are $(0.65,0.70,0.61)$, falling to $0.55$ and $0.52$ at $n=64{,}000$ and $256{,}000$. The two larger samples use 300 and 100 datasets, respectively. The near-balanced weights and transportation comparison examine merging beyond Gaussian kernels, while the shrinking-cutoff frequencies track the approach to the limiting zero mass $1/2$ rather than exact finite-sample zeros.

\paragraph{Dense allocation with two true atoms (E6).} For truth $\frac12\delta_{-1.5}+\frac12\delta_{1.5}$, $k=4$ and $\phi_0=1.5$, the allocation shares for $(1,3),(2,2),(3,1)$ are $(0.33,0.37,0.29)$ at $n=1000$, $(0.14,0.69,0.18)$ at $n=4000$, and $(0.03,0.94,0.03)$ at $n=16{,}000$. Conditional on $(2,2)$, the median label weights are $(0.250,0.249,0.249)$, against limit $1/4$. The KS distances of $\sqrt nW_2^2$ to $c_1+c_2+9|\alpha|$ are $(0.115,0.070,0.059)$, using Theorem~\ref{thm:ef-dense-multi}. The increasing $(2,2)$ share and near-quarter weights show how the labels are divided between the true atoms; the loss comparison additionally assesses the mass-transfer cost $9|\alpha|$.

\subsection{Multiple true atoms}\label{sec:app-atoms}

We next examine estimator transportation with several true atoms, retaining mass fluctuations between distinct true atoms.

\subsubsection{Sparse Gaussian mixtures}
To examine the several-atom sparse law of Theorem~\ref{thm:ef-sparse-law} and its mass-flow cost from Proposition~\ref{prop:transport-dual}, we vary separation and assess recovery of the true atoms. The limiting reference retains regular mass fluctuations between the fixed true atoms. The study fits $k_*+1$ labels with $\phi_0=0.5$ to $\frac12\delta_{-a}+\frac12\delta_a$, $a\in\{0.5,1.5\}$, and $\frac14\delta_{-2}+\frac12\delta_0+\frac14\delta_2$, using the baseline common prior and 200 datasets per cell. The sparse exponential-family reference is the square root of the transport program evaluated at a centered Gaussian mass vector. Its covariance is the weight block of the inverse observed Fisher information; the reference uses 20{,}000 draws.

\begin{figure}[htbp]\centering\includegraphics[width=\linewidth]{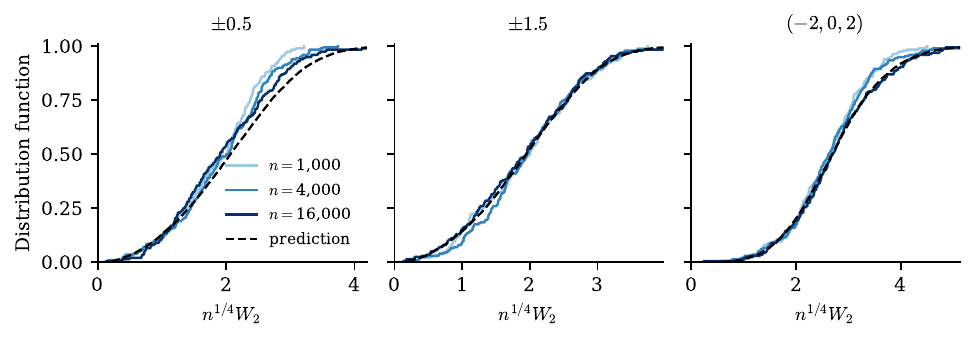}
\caption{Sparse Gaussian mass-flow laws for the equal-weight truths at $\pm0.5$ and $\pm1.5$, and the three-atom truth with weights $(1/4,1/2,1/4)$ at $(-2,0,2)$. Curves compare fitted $n^{1/4}W_2$ at $n=1000,4000,16{,}000$ with the Gaussian mass-flow reference.}\label{fig:app-atom-laws}\end{figure}

In Table~\ref{tab:app-atoms}, the closer two-atom design has 52 missing-atom fits at $n=1000$ and one at $n=16{,}000$, while its CDF gap falls from $0.166$ to $0.078$. For $a=1.5$, both endpoint missing-atom counts are zero and the gaps are $0.044$, $0.066$ and $0.036$. The three-atom gap changes from $0.092$ to $0.030$. At the largest sample size, all three gaps are below the reported sampling bound $0.116$. Figure~\ref{fig:app-atom-laws} displays these distributional comparisons; missing-atom frequency measures a separate aspect of fitting.

\begin{table}[htbp]\centering\small
\caption{Sparse Gaussian mixtures: median $n^{1/4}W_2$ and Kolmogorov distance to the Gaussian mass-flow reference. Each cell has 200 datasets; the empirical-CDF sampling bound is $0.116$. Group headings give missing-true-atom counts at $n=1000$ and $16{,}000$, respectively.}\label{tab:app-atoms}\label{tab:app-atom-laws}
\begin{tabular}{|r|r|r|}\hline
$n$ & Median $n^{1/4}W_2$ & KS\\\hline
\multicolumn{3}{|l|}{$\frac12\delta_{-0.5}+\frac12\delta_{0.5}$; missing atoms: $52/1$}\\
$1{,}000$ & 2.003 & 0.166\\
$4{,}000$ & 2.023 & 0.126\\
$16{,}000$ & 1.905 & 0.078\\
\hline\multicolumn{3}{|l|}{$\frac12\delta_{-1.5}+\frac12\delta_{1.5}$; missing atoms: $0/0$}\\
$1{,}000$ & 2.001 & 0.044\\
$4{,}000$ & 1.961 & 0.066\\
$16{,}000$ & 1.947 & 0.036\\
\hline\multicolumn{3}{|l|}{$\frac14\delta_{-2}+\frac12\delta_0+\frac14\delta_2$; missing atoms: $1/0$}\\
$1{,}000$ & 2.666 & 0.092\\
$4{,}000$ & 2.623 & 0.084\\
$16{,}000$ & 2.697 & 0.030\\
\hline\end{tabular}\end{table}

\subsubsection{Critical Poisson mixtures}
To evaluate joint regular and singular selection, the critical study in Figure~\ref{fig:multiatom-limits} fits $k=3$ labels to $\frac12\delta_{\log2}+\frac12\delta_{\log8}$ with $\phi_0=\kappa=1$ and a common Jeffreys prior on $\lambda\in[1,12]$. Its density in the natural parameter is proportional to $e^{\theta/2}$ on $[0,\log12]$. Each cell uses 300 datasets.

For the follow-up CDF comparisons, the conservative $95\%$ bound is $0.097$. These bounds do not account for mesh or quadrature error.

The reference in Theorem~\ref{next:thm:criticalmulti} is computed from the full regular and singular score process, including local splitting and nonlocal generators. Poisson expectations are evaluated on $\{0,\ldots,90\}$; nonlocal locations use an 801-point mesh followed by refinement. The selected transportation functional includes the Gaussian mass fluctuation and the singular cost. Proposition~\ref{prop:next-split} gives no zero atom.

In Table~\ref{tab:fu-critical-atoms}, the medians of $\sqrt nW_2^2$ range from $1.21$ to $1.33$, against reference $1.33$. CDF gaps range from $0.046$ to $0.075$, below the sampling bound $0.097$. Frequencies below the positive threshold $0.05$ range from $0.003$ to $0.020$, against reference $0.012$; this diagnostic differs from an atom at exactly zero. The CDF comparison examines the joint split and mass-transfer loss, while the positive cutoff probes its lower tail after regular mass fluctuations remove the one-truth zero atom.

\begin{table}[htbp]\centering\small
\caption{Critical Poisson mixture with two true atoms: transportation median and near-zero frequency, and Kolmogorov distance. The reference median is $1.33$, reference near-zero frequency $0.012$, and sampling bound $0.097$ at every sample size.}\label{tab:fu-critical-atoms}
\begin{tabular}{|r|c|c|c|}\hline
$n$ & Median $\sqrt nW_2^2$ & Share $\le0.05$ & Gap\\\hline
$1{,}000$ & 1.30 & 0.020 & 0.046\\
$4{,}000$ & 1.21 & 0.003 & 0.054\\
$16{,}000$ & 1.33 & 0.010 & 0.054\\
$64{,}000$ & 1.26 & 0.017 & 0.075\\
 
\hline\end{tabular}\end{table}

\subsubsection{Dense Gaussian mixtures and the full Gram matrix}
The dense study examines whether the full joint Gram metric describes splitting across two true atoms. It fits $k=4$ labels to a two-dimensional Gaussian mixture with equal weights and means $(-s/2,0)$ and $(s/2,0)$, with $s\in\{1,1.5\}$. The common component prior is the product of centered unit-scale Gaussian densities on the fitting box and $\phi_0=3>\kappa=3/2$. Each cell uses 300 datasets.

The reference in Theorem~\ref{thm:ef-dense-multi} uses the full Gram matrix of the mass, location and quadratic score coordinates. Allocation $(2,2)$ permits a rank-one split at each atom; allocations $(1,3)$ and $(3,1)$ permit a rank-two split at one atom and include their allocation constants. To specify the full-Gram reference, let $r$ collect the regular coefficients, beginning with the mass coordinate $\alpha$, and let $c$ collect the distinct entries of $(C_1,C_2)$. In the corresponding density basis, write the Gram matrix as $\Gamma$ and draw $g\sim N(0,\Gamma)$. For each allocation $m$, the reference maximizes
\[
 g_r^\top r+g_c^\top c-\frac12
 \begin{pmatrix}r\\c\end{pmatrix}^{\!\top}
 \Gamma\begin{pmatrix}r\\c\end{pmatrix}-d(m),
 \qquad C_i\succeq0,\quad\operatorname{rank}C_i\le m_i-1.
\]
Here $d(2,2)=0$ and
\[
 d(1,3)=d(3,1)=\frac32\{4\log(1/4)-\log(1/2)-3\log(1/6)\}
 =0.7848722156\ldots .
\]
The regular maximizer at fixed $c$ is
$r(c)=\Gamma_{rr}^{-1}(g_r-\Gamma_{rc}c)$. Substitution gives the constrained quadratic criterion
\[
 (g_c-\Gamma_{cr}\Gamma_{rr}^{-1}g_r)^\top c
 -\frac12c^\top(\Gamma_{cc}-\Gamma_{cr}\Gamma_{rr}^{-1}\Gamma_{rc})c-d(m),
\]
up to a common constant. Under $(2,2)$, each nonzero matrix is parameterized by its nonnegative amplitude and angle; the reference uses a paired 90-angle grid. Under $(1,3)$ or $(3,1)$, one matrix is zero and the other ranges over the full cone of positive-semidefinite matrices of order two. These alternatives retain the Schur-complement metric and the cross terms with the regular coordinates. The allocation with the largest full criterion is selected. Its transportation value is
\[
 \operatorname{tr}C_1+\operatorname{tr}C_2+s^2|\alpha|,
\]
where $\alpha$ is recovered from the selected $r(c)$, rather than from a separate regular fit. The separate-cut comparison optimizes each atom's split from its own Gram block and adds the regular mass flow.

Table~\ref{tab:fu-dense-atoms} shows the dependence on separation. At $s=1.5$, the full-reference gap decreases from $0.300$ to $0.063$, the median changes from $5.33$ to $8.04$ against reference $8.05$, and the $(2,2)$ share rises from $0.67$ to $0.99$. At $s=1$, the final median is $9.07$ against $11.50$, and the full-reference gap is $0.189$, compared with sampling bound $0.097$. Separate cuts have smaller gaps in six of eight cells. At $s=1.5$, $n=64{,}000$, both gaps ($0.063$ and $0.090$) are below the conservative $0.097$ bound. Figure~\ref{fig:multiatom-limits} displays $s=1.5$.

\begin{table}[htbp]\centering\small
\caption{Dense two-atom Gaussian mixtures: transportation median and CDF distances to full-Gram and separate-cut laws, with observed allocation frequency. The sampling bound is $0.097$ in every cell.}\label{tab:fu-dense-atoms}
\begin{tabular}{|r|c|c|c|c|}\hline
$n$ & Median & Gap, full & Gap, separate & Share $(2,2)$\\\hline
\multicolumn{5}{|l|}{$s=1.5$; reference median $8.05$}\\
$1{,}000$ & 5.33 & 0.300 & 0.234 & 0.67\\
$4{,}000$ & 5.69 & 0.279 & 0.275 & 0.92\\
$16{,}000$ & 7.26 & 0.145 & 0.079 & 0.97\\
$64{,}000$ & 8.04 & 0.063 & 0.090 & 0.99\\
 
\hline\multicolumn{5}{|l|}{$s=1$; reference median $11.50$}\\
$1{,}000$ & 5.16 & 0.630 & 0.641 & 0.42\\
$4{,}000$ & 6.43 & 0.429 & 0.390 & 0.60\\
$16{,}000$ & 7.04 & 0.262 & 0.255 & 0.84\\
$64{,}000$ & 9.07 & 0.189 & 0.150 & 0.93\\
 
\hline\end{tabular}\end{table}

\subsubsection{Sequential transport calculations}

To examine the transport geometry separately from fitting, we evaluate the first-order
transport cost $\Omega$ from Propositions~\pref{prop:wassdir}{4.1} and~\pref{prop:transport-dual}{4.3}, whose linear program allows relay through intermediate true atoms. In 1080 three-atom checks (two support geometries, three weight vectors, 20 transfer
directions, nine scales) the primal and dual programs agree with exact one-dimensional
quantile couplings to $5.6\times10^{-15}$ (largest scaled discrepancy
$1.6\times10^{-12}$).

\begin{figure}[htbp]
\centering\includegraphics[width=\linewidth]{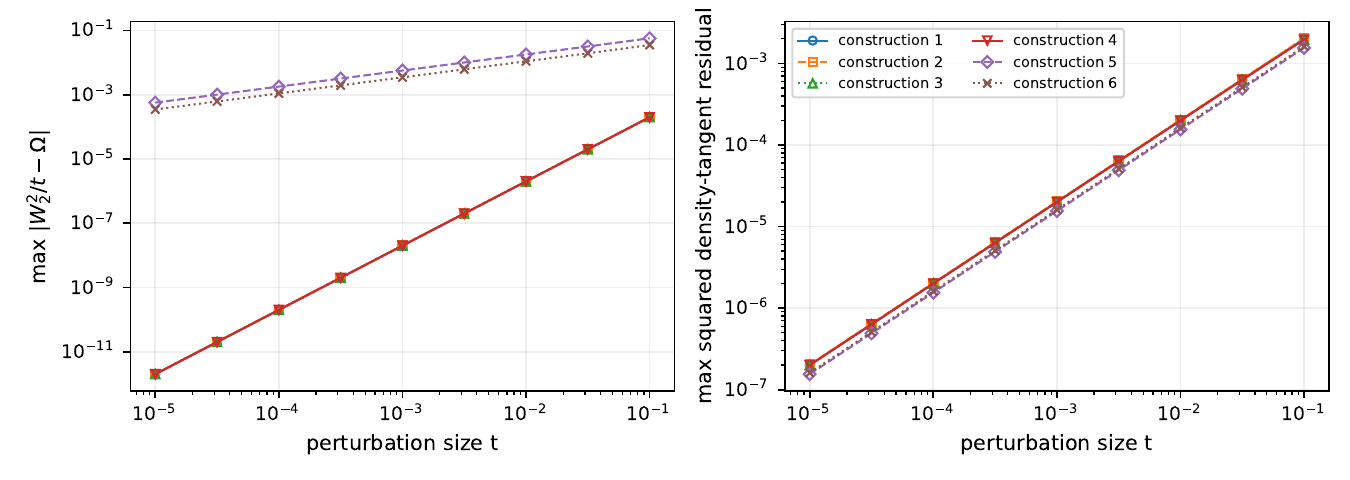}
\caption{Two-dimensional recovery paths. Left: absolute error between $W_2^2/t$ and the prescribed transport cost $\Omega$. Right: squared density-tangent residual. Each numbered curve is the maximum over four rotations and two higher-order variants of a recovery construction; curves with the same rate overlap.}
\label{fig:app-paths}
\end{figure}

Figure~\ref{fig:app-paths} evaluates 432 two-dimensional recovery paths of
rank-one and rank-two local spreads, nonlocal mass and multi-atom transfers. As the
perturbation size $t$ decreases, $W_2^2/t$ converges to $\Omega$ (error of order $t^{1/2}$ or $t^2$,
depending on the construction) and the squared density-tangent residual vanishes linearly in
$t$, consistent with the prescribed tangent direction and transport cost. These are deterministic recovery-path checks, separate from the fitted-data simulations.

\subsection{Critical prior dependence}\label{sec:app-critical-prior-profiles}

\begin{figure}[htbp]
\centering\includegraphics[width=\linewidth]{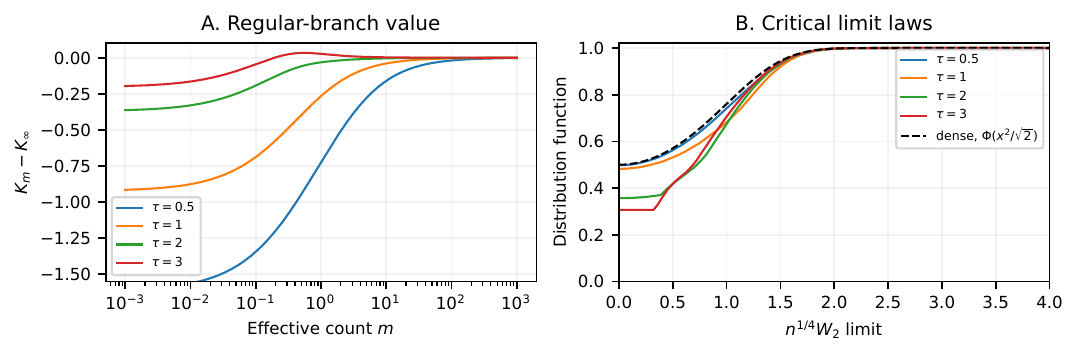}
\caption{Critical Gaussian limiting laws under centered truncated Gaussian priors. Left: bounded-count profile relative to its large-count limit. Right: limiting transportation distributions for the indicated prior scales and the dense-regime reference. Critical CDFs use 200,000 Gaussian draws; the dense reference CDF is analytic.}\label{fig:critical-prior-comparison}
\end{figure}

We next isolate the objective terms that select a direction: the critical penalty in Theorem~\ref{thm:ef-critical-law} retains both the bounded-count profile and the common component prior. Figure~\ref{fig:critical-prior-comparison} illustrates both contributions for the centered Gaussian model with $M=3$: the first panel displays $K_m-K_\infty$, and the second compares the resulting critical limiting loss distributions. The same Gaussian-process draws are used across prior scales; the calculation uses 200,000 draws, Hermite order 160 and a 1601-point location mesh with quadratic local refinement that retains the mesh maximizer whenever refinement lowers the criterion. The dense curve is the positive-part Gaussian reference. Separation of the critical CDFs under a common kernel and occupancy threshold shows that the prior changes the limiting selection law itself, rather than only the finite-sample fit; the left panel identifies the corresponding change in the bounded-count baseline.

\subsection{Optimization and factor accuracy}\label{sec:app-optimization}
\subsubsection{Initialization sensitivity}\label{sec:app-starts}
Proposition~\ref{prop:optimization-error} distinguishes the global objective accuracy needed for rates from that needed for limiting laws. This diagnostic examines sensitivity to additional starts in the fitted studies; it does not estimate or certify the global deficit appearing in that proposition.

For a separate small-case check, three two-observation Gaussian problems, one in each regime, were evaluated on the full responsibility square with spacing $0.0005$. Exact truncated-normal normalizers and a continuity bound give global objective-gap upper bounds below $0.014$; the 30-start fitter agrees with local refinement of the exact objective to $5\times10^{-9}$. This checks these small problems only, not the deficits of the reported large-sample fits.

The initialization comparison compares the best of 30 and 300 initializations on the first 50 datasets in each reported setting at $n\in\{1000,4000,16{,}000\}$. The settings are the critical product-Poisson model, the critical two-atom Poisson model of Section~\ref{sec:app-atoms}, the sparse overfitted Poisson model of Table~\ref{tab:fu-coverage-overfit}, and the dense Gaussian model of Table~\ref{tab:fu-dense-atoms}. The product-Poisson model has truth $\lambda=(4,4)$, $k=2$, $\phi_0=3/2$ and a product Jeffreys prior on $\lambda\in[e^{-8},8]^2$. Additional starts leave the reported sparse and dense objectives unchanged and improve some critical objectives.

For $n=(1000,4000,16{,}000)$, the critical product-Poisson model has improvement shares $(0.02,0.02,0.04)$ above $10^{-6}$ and $(0.00,0.02,0.04)$ above $0.1$. Its maximum ELBO gains are $(0.019,0.256,0.889)$.

The critical two-atom model has corresponding shares $(0.06,0.04,0.10)$ and $(0.00,0.02,0.08)$, with maxima $(0.067,0.104,0.619)$.

Both improvement shares and the maximum gain are zero at every sample size for the sparse and dense two-atom fits. Restarting all 4,000 baseline critical Gaussian fits with $n\le16{,}000$ from new points improved one, by $0.003$.

For the critical product-Poisson model at $n=64{,}000$, the share with $\sqrt nW_2^2\le0.05$ is $0.260$, against reference $0.146$. Its full CDF gap is $0.132$, but finite-sample losses are positive while the reference has a zero atom of mass $0.120$; the gap at the origin is therefore not a weak-convergence diagnostic. A post-hoc count-based regular-branch frequency is also $0.260$ and concerns a different event. A follow-up with additional starts on the same 300 datasets gives frequency $0.217$. Its $90\%$ loss quantile is $3.2$, against limiting reference $11.1$. The prior support extends to $\lambda=e^{-8}$, where location factors remain diffuse at counts of order $\sqrt n$. A grid-based diagnostic replaces the Laplace location-factor costs by their finite-count values, omitting classification cost: with 800 simulated datasets at $n=64{,}000$, it gives frequency $0.205$ and $90\%$ quantile $3.45$, close to $0.217$ and $3.2$ in the fits with additional starts. The calculation uses an $88\times88$ location grid and 60 amplitudes; it supports delayed location-factor concentration as a source of the finite-sample discrepancy.

\subsubsection{Perturbing the global factors}\label{sec:app-factor-perturbations}
\begin{figure}[t]\centering
\includegraphics[width=.95\linewidth]{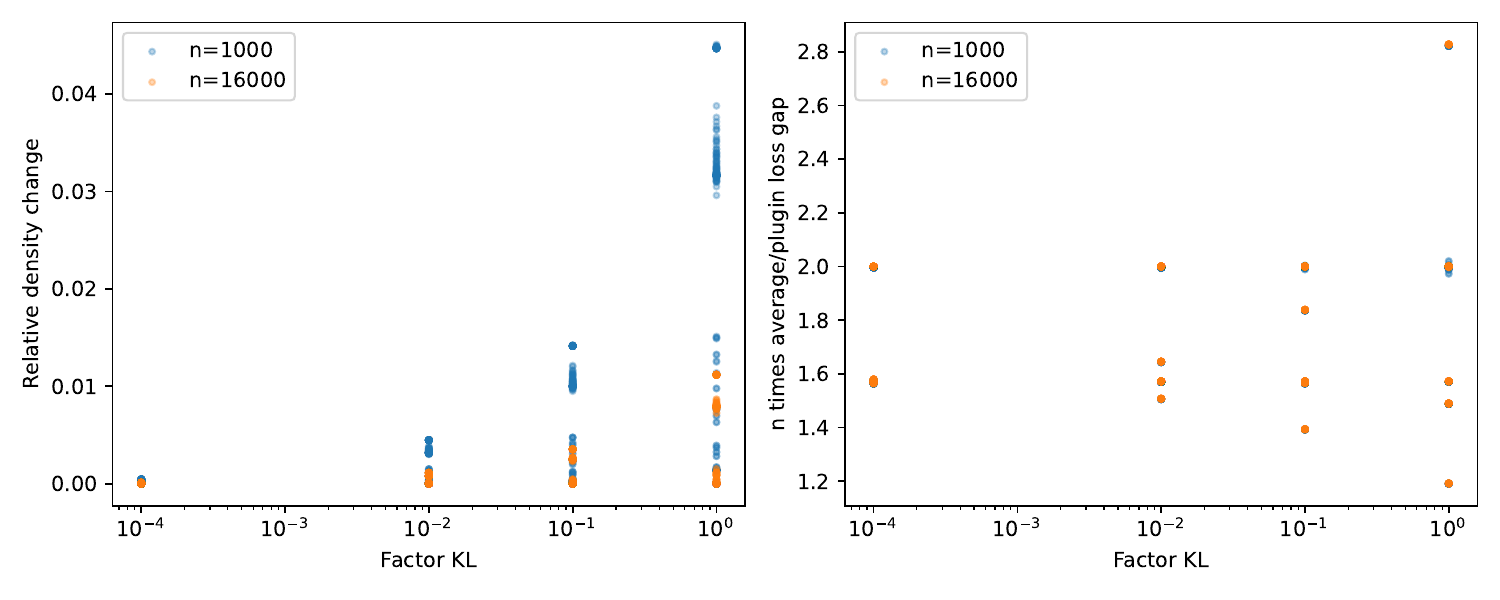}
\caption{Global-factor perturbations at prescribed profiling KL $D$. Left: relative density change from the corresponding profiled fit. Right: $n\{W_2^2(G^{\rm av},\delta_0)-W_2^2(\bar G,\delta_0)\}$. Colors identify sample sizes. Factor error can affect the fitted density and the retained location dispersion.}\label{fig:app-factor-perturbations}
\end{figure}

To examine factor error, the Gaussian study uses 2400 weight and location factor perturbations at prescribed total profiling KL $D$, with $n=1000$ and $16{,}000$. Figure~\ref{fig:app-factor-perturbations} shows the relative density change and the scaled posterior-mean versus plug-in loss gap. The recorded profiling identity $\varepsilon=\delta+D$ has maximum residual below $6\times10^{-11}$. The identity separates responsibility error $\delta$ from factor error $D$, so changes in the density and retained dispersion can be attributed to perturbing the factors at fixed responsibilities. This illustrates why an accurate plug-in estimate alone does not determine the transportation spread of the variational law (Propositions~\ref{prop:profiling-stability} and~\ref{s7:prop:mean}).

\subsection{Variational posterior}\label{sec:app-posterior}

We now move from the fitted measures to conditional posterior draws, mean measures and interval coverage.

\subsubsection{Sparse regime}
Table~\ref{tab:app-posterior} uses the sparse fits and 2000 posterior draws per dataset. The regular density coordinate is compared with Theorem~\pref{thm:fullvb}{7.2}. The transportation statistic is $nW_2^2(G,\delta_0)$, and its reference is the observed-data kernel
\[
 \mathcal L\{(Z_{1n}+Z)^2+R_{\widehat m_n}U_{\widehat m_n}^2\mid X^n\},
\]
where $Z\sim N(0,1)$, $R_m\sim\operatorname{Gamma}(\phi_0+m,1)$ and $U_m$ has density in Equation~\eqref{eq:sparse-posterior-location}, independently. This is Corollary~\pref{cor:sparse-posterior}{7.4}, the centered specialization of Theorem~\ref{s7:thm:finer}. The conditional CDF gaps are approximately $0.026$, compared with the sampling bound $0.066$; this compares the Monte Carlo laws at their simulation resolution.

The posterior-mean measure adds $1+(\phi_0+\widehat m_n)\mathbb E U^2$ to the plug-in $nW_2^2$ statistic (Corollary~\pref{cor:posterior-average}{7.6}). At $n=16{,}000$, the observed correction is $1.5720$, compared with $1.5721$ predicted. The positive correction shows the dispersion retained by the posterior-mean measure but omitted by the plug-in estimate, even when the latter has the regular sparse limit.

\begin{table}[htbp]
\centering\small
\caption{Sparse posterior diagnostics: median conditional CDF gaps for the regular
coordinate and $nW_2^2$ with their 95\% sampling bound (1000 datasets per $n$); median observed and
predicted posterior-mean correction to $nW_2^2$. The conditional-CDF sampling bound is approximately $0.066$ throughout, using 2000 posterior draws and 2000 independent reference draws per dataset, rather than the number of datasets.}
\label{tab:app-posterior}
\begin{tabular}{|r|c|c|c|c|}\hline
& \multicolumn{2}{|c|}{Conditional laws} & \multicolumn{2}{|c|}{Posterior mean}\\
\cline{2-3}\cline{4-5}
$n$ & coordinate & $nW_2^2$ & observed & predicted\\\hline
250 & 0.0260 & 0.0260 & 1.5642 & 1.5725\\
1,000 & 0.0265 & 0.0270 & 1.5702 & 1.5722\\
4,000 & 0.0260 & 0.0260 & 1.5716 & 1.5722\\
16,000 & 0.0255 & 0.0255 & 1.5720 & 1.5721\\
 
\hline
\end{tabular}
\end{table}

\subsubsection{Finer Poisson posterior law}
To assess the finer posterior approximation beyond Gaussian kernels, Table~\ref{tab:fu-poisson-posterior} evaluates Theorem~\ref{s7:thm:finer} and Proposition~\ref{s7:prop:mean} for $\operatorname{Pois}(4)$ data fitted with $k=2$, $\phi_0=1/2$ and a common uniform prior on the Poisson mean $\lambda\in[1,12]$. In the natural parameter this prior has density $\pi(\theta)=e^\theta/11$ on $[0,\log12]$. Each sample-size cell uses 300 datasets and 2000 draws from each conditional law; quadrature draws are sampled within their grid cells. With $z_n=\sqrt n(\mu_{\rm act}-\log4)$, the observed-factor transportation reference is
\[
 V^2+R(U-\log4)^2,\qquad
 V\sim N(z_n,1/4),\quad R\sim\operatorname{Gamma}(\phi_0+\widehat m_n,1),\quad U\sim\widehat Q_n,
\]
with independent reference variables. For each dataset, write
\[
 D_n=n\{W_2^2(G^{\rm av},\delta_{\log4})-W_2^2(\bar G,\delta_{\log4})\},\qquad
 R_n=\frac14+(\phi_0+\widehat m_n)\operatorname{Var}_{\widehat Q_n}(U).
\]
Proposition~\ref{s7:prop:mean} predicts $D_n-R_n=o_P(1)$. In Table~\ref{tab:fu-poisson-posterior}, the empirical $90\%$ quantile of $|D_n-R_n|$ decreases from $0.0069$ to $0.0019$, while the signed medians approach zero. Both conditional CDF gaps remain near the equal-law reference median $0.026$. The plug-in gap is a separate distributional comparison, with sampling bound $0.097$; its reported values are not monotone.

\begin{table}[htbp]\centering\small
\caption{Sparse Poisson posterior: median conditional CDF distances, equal-law reference median, median signed error in the scaled posterior-mean correction, its absolute-error quantile, and plug-in CDF distance with sampling bound. The equal-law reference median is $0.026$ and the plug-in sampling bound is $0.097$ at every $n$.}\label{tab:fu-poisson-posterior}
\begin{tabular}{|r|c|c|c|c|c|}\hline
$n$ & $nW_2^2$ gap & Coord. gap & Median $D_n-R_n$ & $Q_{.90}|D_n-R_n|$ & Plug-in gap\\\hline
$1{,}000$ & 0.026 & 0.027 & -0.0007 & 0.0069 & 0.057\\
$4{,}000$ & 0.026 & 0.026 & -0.0001 & 0.0033 & 0.067\\
$16{,}000$ & 0.025 & 0.026 & -0.0000 & 0.0019 & 0.048\\
 
\hline\end{tabular}\end{table}

\subsubsection{Active-location coverage}
\begin{figure}[htbp]\centering
\includegraphics[width=.85\linewidth]{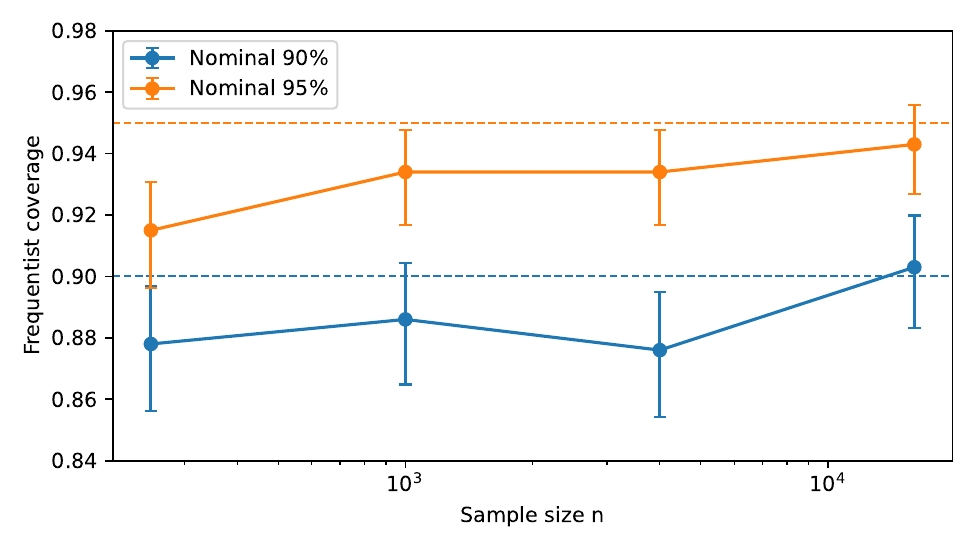}
\caption{Sparse Gaussian active-location intervals: empirical coverage at nominal levels $90\%$ and $95\%$. Dashed horizontal lines mark those levels; Table~\ref{tab:app-sparsecov} gives the corresponding Wilson intervals.}\label{fig:app-sparse-coverage}
\end{figure}

We next examine interval coverage in the sparse one-atom Gaussian model. Theorem~\ref{s7:thm:regular}, Proposition~\ref{s7:prop:order} and Corollary~\ref{s7:cor:coverage} predict calibrated active-location intervals. Figure~\ref{fig:app-sparse-coverage} and Table~\ref{tab:app-sparsecov} show undercoverage at several sample sizes: five of eight Wilson intervals exclude the nominal level. At $n=16{,}000$, both intervals include their nominal levels, consistent with the active parameter recovering regular calibration after the redundant component empties.

\begin{table}[htbp]
\centering\small
\caption{Coverage of sparse-regime credible intervals for the active location (1000 datasets
per $n$), with 95\% Wilson intervals.}
\label{tab:app-sparsecov}
\begin{tabular}{|r|r|r|r|r|}\hline
$n$ & Nominal & Coverage & Wilson interval & Mean width\\\hline
250 & 0.90 & 0.878 & [0.856, 0.897] & 0.2087\\
250 & 0.95 & 0.915 & [0.896, 0.931] & 0.2487\\
1,000 & 0.90 & 0.886 & [0.865, 0.904] & 0.1042\\
1,000 & 0.95 & 0.934 & [0.917, 0.948] & 0.1242\\
4,000 & 0.90 & 0.876 & [0.854, 0.895] & 0.0520\\
4,000 & 0.95 & 0.934 & [0.917, 0.948] & 0.0620\\
16,000 & 0.90 & 0.903 & [0.883, 0.920] & 0.0260\\
16,000 & 0.95 & 0.943 & [0.927, 0.956] & 0.0310\\
 
\hline
\end{tabular}
\end{table}

\subsubsection{Conditional and sampling covariance}
For the sparse overfitted fits, Theorem~\ref{s7:thm:regular} and Proposition~\ref{s7:prop:order} identify the two covariance matrices, and Corollary~\ref{s7:cor:coverage} converts their directional ratios into coverage. The correctly specified fits serve as a regular-model baseline for the same variance comparison, rather than an additional overfitting theorem.

Missing information separates conditional and sampling uncertainty when there are several true atoms. We compare equal-weight Poisson mixtures with means $(2,8)$ and unit-variance Gaussian mixtures with means $\pm1.5$, using a common uniform prior on each fitting box. The correctly specified fit has $k=k_*=2$, $\phi_0=1$; the overfitted fit has $k=3$, $\phi_0=1/2$. Each cell uses 1000 datasets.

Matching labels by weight and by nearest true atom selects the same active labels in every fit in these covariance studies. The regular coordinates are $(w_1,\theta_1,\theta_2)$, with $\theta_i=\log\lambda_i$ for Poisson and the component mean for Gaussian mixtures. Weight intervals use Beta quantiles; location intervals use factor means and standard deviations. The covariance references are
\[
 V_{\rm MF}=I_c^{-1},\qquad V_{\rm sampling}=I_{\rm obs}^{-1},
\]
with interval coverage given by Corollary~\ref{s7:cor:coverage}. Tables~\ref{tab:fu-coverage-baseline} and~\ref{tab:fu-coverage-overfit} report conditional variances and sampling variances across datasets, both multiplied by $n$.

\begin{figure}[htbp]\centering
\includegraphics[width=\linewidth]{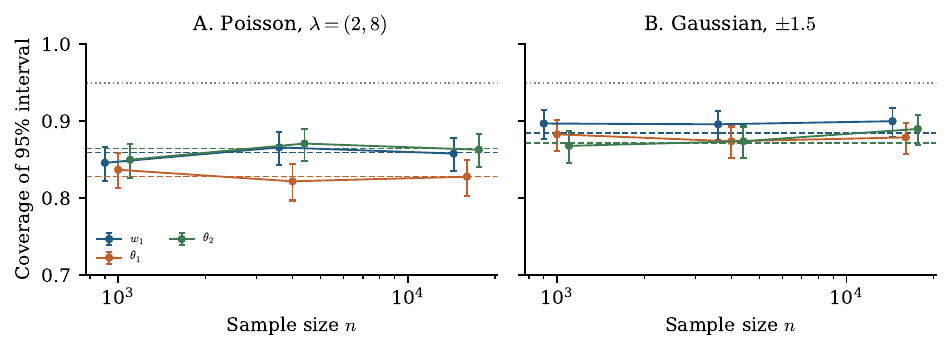}
\caption{Correctly specified interval coverage: panel A uses Poisson means $(2,8)$ and panel B Gaussian locations $\pm1.5$. Colors identify $w_1,\theta_1,\theta_2$; colored dashed lines give their directional limiting coverages, and the gray dotted line marks nominal $95\%$ coverage.}\label{fig:fu-coverage}
\end{figure}

At $n=16{,}000$, the overfitted Poisson $\theta_1$ posterior variance is $1.001$ against $1.000$ predicted, while its sampling variance is $2.405$ against $2.057$. The correctly specified values are $0.999$ and $2.125$. For overfitted Gaussian $\theta_1$, coverage is $0.866$ against the predicted $0.871$ and nominal $0.95$. Agreement with the lower theoretical coverage, rather than nominal coverage, is the predicted effect of the difference between conditional and sampling variance. Figure~\ref{fig:coverage} shows the overfitted curves; Figure~\ref{fig:fu-coverage} shows the correctly specified curves. For the overfitted weight coordinate, the sampling variances are also elevated: $0.535$ versus $0.442$ for Poisson and $0.514$ versus $0.387$ for Gaussian. The conditional variance approximation is accurate; the all-fit sampling variances exceed their asymptotic references. The excess is concentrated in fits whose redundant label retains a count of at least $2$. Their shares at $n=(1000,4000,16{,}000)$ are $(4.6,3.4,2.7)\%$ for Gaussian and $(2.2,1.6,0.7)\%$ for Poisson fits. Excluding these fits, with the cutoff chosen after inspecting the data, gives weight variances $0.397$ and $0.463$ at $n=16{,}000$, against $0.387$ and $0.442$. Tables~\ref{tab:fu-coverage-baseline} and~\ref{tab:fu-coverage-overfit} retain all fits.

\begin{table}[htbp]\centering\small
\caption{Correctly specified Gaussian and Poisson mixtures: scaled posterior and sampling variances, observed coverage with Wilson intervals, and the theoretical reference values.}\label{tab:fu-coverage-baseline}
\begin{tabular}{|r|c|c|c|}\hline
$n$ & $n\operatorname{Var}_q$ & $n\operatorname{Var}$ & Coverage [95\% Wilson interval]\\\hline
\hline\multicolumn{4}{|l|}{Poisson, $w_1$: $(V_{\rm MF},I_{\rm obs}^{-1})=(0.250,0.442)$, coverage limit 0.859}\\
$1{,}000$ & 0.249 & 0.457 & 0.846 [0.822, 0.867]\\
$4{,}000$ & 0.250 & 0.441 & 0.866 [0.843, 0.886]\\
$16{,}000$ & 0.250 & 0.455 & 0.858 [0.835, 0.878]\\
\hline\multicolumn{4}{|l|}{Poisson, $\theta_1$: $(V_{\rm MF},I_{\rm obs}^{-1})=(1.000,2.057)$, coverage limit 0.828}\\
$1{,}000$ & 1.004 & 1.982 & 0.837 [0.813, 0.859]\\
$4{,}000$ & 1.002 & 2.144 & 0.822 [0.797, 0.844]\\
$16{,}000$ & 0.999 & 2.125 & 0.828 [0.803, 0.850]\\
\hline\multicolumn{4}{|l|}{Poisson, $\theta_2$: $(V_{\rm MF},I_{\rm obs}^{-1})=(0.250,0.431)$, coverage limit 0.865}\\
$1{,}000$ & 0.251 & 0.450 & 0.850 [0.827, 0.871]\\
$4{,}000$ & 0.250 & 0.418 & 0.871 [0.849, 0.890]\\
$16{,}000$ & 0.250 & 0.438 & 0.863 [0.840, 0.883]\\
\hline\multicolumn{4}{|l|}{Gaussian, $w_1$: $(V_{\rm MF},I_{\rm obs}^{-1})=(0.250,0.387)$, coverage limit 0.885}\\
$1{,}000$ & 0.249 & 0.370 & 0.897 [0.877, 0.914]\\
$4{,}000$ & 0.250 & 0.357 & 0.896 [0.876, 0.913]\\
$16{,}000$ & 0.250 & 0.352 & 0.900 [0.880, 0.917]\\
\hline\multicolumn{4}{|l|}{Gaussian, $\theta_1$: $(V_{\rm MF},I_{\rm obs}^{-1})=(2.000,3.328)$, coverage limit 0.871}\\
$1{,}000$ & 2.002 & 3.184 & 0.883 [0.862, 0.901]\\
$4{,}000$ & 2.002 & 3.247 & 0.874 [0.852, 0.893]\\
$16{,}000$ & 2.000 & 3.286 & 0.879 [0.857, 0.898]\\
\hline\multicolumn{4}{|l|}{Gaussian, $\theta_2$: $(V_{\rm MF},I_{\rm obs}^{-1})=(2.000,3.328)$, coverage limit 0.871}\\
$1{,}000$ & 2.004 & 3.206 & 0.868 [0.846, 0.888]\\
$4{,}000$ & 2.000 & 3.513 & 0.874 [0.852, 0.893]\\
$16{,}000$ & 2.000 & 2.963 & 0.890 [0.869, 0.908]\\
 
\hline\end{tabular}\end{table}

\begin{table}[htbp]\centering\small
\caption{Sparse overfitted Gaussian and Poisson mixtures: scaled posterior and sampling variances, observed coverage with Wilson intervals, and the theoretical reference values.}\label{tab:fu-coverage-overfit}\label{tab:app-multicov}
\begin{tabular}{|r|c|c|c|}\hline
$n$ & $n\operatorname{Var}_q$ & $n\operatorname{Var}$ & Coverage [95\% Wilson interval]\\\hline
\hline\multicolumn{4}{|l|}{Poisson, $w_1$: $(V_{\rm MF},I_{\rm obs}^{-1})=(0.250,0.442)$, coverage limit 0.859}\\
$1{,}000$ & 0.250 & 0.505 & 0.844 [0.820, 0.865]\\
$4{,}000$ & 0.250 & 0.568 & 0.852 [0.829, 0.873]\\
$16{,}000$ & 0.250 & 0.535 & 0.836 [0.812, 0.858]\\
\hline\multicolumn{4}{|l|}{Poisson, $\theta_1$: $(V_{\rm MF},I_{\rm obs}^{-1})=(1.000,2.057)$, coverage limit 0.828}\\
$1{,}000$ & 1.006 & 3.318 & 0.832 [0.808, 0.854]\\
$4{,}000$ & 1.006 & 3.765 & 0.815 [0.790, 0.838]\\
$16{,}000$ & 1.001 & 2.405 & 0.821 [0.796, 0.844]\\
\hline\multicolumn{4}{|l|}{Poisson, $\theta_2$: $(V_{\rm MF},I_{\rm obs}^{-1})=(0.250,0.431)$, coverage limit 0.865}\\
$1{,}000$ & 0.252 & 0.663 & 0.826 [0.801, 0.848]\\
$4{,}000$ & 0.250 & 0.497 & 0.854 [0.831, 0.875]\\
$16{,}000$ & 0.250 & 0.500 & 0.869 [0.847, 0.889]\\
\hline\multicolumn{4}{|l|}{Gaussian, $w_1$: $(V_{\rm MF},I_{\rm obs}^{-1})=(0.250,0.387)$, coverage limit 0.885}\\
$1{,}000$ & 0.250 & 0.412 & 0.868 [0.846, 0.888]\\
$4{,}000$ & 0.250 & 0.475 & 0.881 [0.859, 0.900]\\
$16{,}000$ & 0.250 & 0.514 & 0.877 [0.855, 0.896]\\
\hline\multicolumn{4}{|l|}{Gaussian, $\theta_1$: $(V_{\rm MF},I_{\rm obs}^{-1})=(2.000,3.328)$, coverage limit 0.871}\\
$1{,}000$ & 2.009 & 4.011 & 0.846 [0.822, 0.867]\\
$4{,}000$ & 2.004 & 3.979 & 0.861 [0.838, 0.881]\\
$16{,}000$ & 2.001 & 3.916 & 0.866 [0.843, 0.886]\\
\hline\multicolumn{4}{|l|}{Gaussian, $\theta_2$: $(V_{\rm MF},I_{\rm obs}^{-1})=(2.000,3.328)$, coverage limit 0.871}\\
$1{,}000$ & 2.006 & 3.963 & 0.854 [0.831, 0.875]\\
$4{,}000$ & 2.003 & 4.268 & 0.872 [0.850, 0.891]\\
$16{,}000$ & 2.001 & 3.654 & 0.865 [0.842, 0.885]\\
 
\hline\end{tabular}\end{table}

\ifdefined\MainPaperCompilation
  \let\FinishExperimentAppendix\relax
\else
  \def\FinishExperimentAppendix{\end{document}}
\fi
\FinishExperimentAppendix

\stopcontents[appendices]
\clearpage

\bibliographystyle{plainnat}
\bibliography{references}

\end{document}